%% file: article.tex
\pdfoutput=1
\documentclass[11pt,a4paper,reqno]{amsart}
\usepackage[T1]{fontenc}
\usepackage[utf8]{inputenc}
\usepackage[english]{babel}
\usepackage{amsmath,amssymb,amsthm,microtype}
\usepackage[a4paper,margin=2.7cm]{geometry}
\usepackage{xcolor,booktabs,longtable,array}

\newcommand{\step}[1]{\par\medskip\noindent\textbf{#1.}\enspace\ignorespaces}
\newcommand{\substep}[1]{\par\smallskip\noindent\emph{#1.}\enspace\ignorespaces}
\numberwithin{equation}{section}
\definecolor{ink}{RGB}{17,66,100}
\usepackage{tikz}
\usetikzlibrary{arrows.meta,decorations.markings}
\tikzset{>={Stealth[length=4.5pt,width=3.6pt]},
  every picture/.style={line cap=round,line join=round},
  orbit/.style={line width=0.9pt},
  thinorbit/.style={line width=0.45pt},
  aux/.style={line width=0.4pt},
  lbl/.style={font=\footnotesize},
  midarrow/.style={postaction={decorate,decoration={markings,
    mark=at position #1 with {\arrow{Stealth[length=5pt,width=4pt]}}}}}}
\usepackage[unicode,colorlinks,linkcolor=blue,citecolor=blue,urlcolor=blue,bookmarksnumbered,bookmarksdepth=3,bookmarksopen=true,bookmarksopenlevel=0]{hyperref}
\hypersetup{pdftitle={The Hilbert--Arnold Problem: Uniform Finiteness of Limit Cycles in Generic Families of Smooth Vector Fields on the Sphere},
  pdfauthor={Aleksandr Gulkanov}}
\newtheorem{thm}{Theorem}[section]
\newtheorem{lem}[thm]{Lemma}
\newtheorem{prop}[thm]{Proposition}
\newtheorem{cor}[thm]{Corollary}
\newtheorem{mainthm}{Theorem}

\newtheorem{maincor}[mainthm]{Corollary}
\theoremstyle{definition}
\newtheorem{defn}[thm]{Definition}
\newtheorem{setting}[thm]{Setting}
\newtheorem{problem}{Problem}
\theoremstyle{remark}
\newtheorem{rem}[thm]{Remark}
\newtheoremstyle{quoted}{}{}{\itshape}{}{\bfseries}{.}{ }{\thmnote{#3}}
\theoremstyle{quoted}
\newtheorem*{quotedthm}{}
\theoremstyle{plain}
\newenvironment{ostate}[2][]{\def\ostatetitle{#1}%
  \begin{quotedthm}[{\cite[#2]{Poly}\ifx\ostatetitle\empty\else\ \textup{(#1)}\fi}]}{\end{quotedthm}}
\newcommand{\Pc}[1]{\hyperref[cond:P#1]{\textup{(P#1)}}}
\newcommand{\LC}{\operatorname{LC}}
\newcommand{\Nhyp}{N_{\mathrm{hyp}}}
\newcommand{\sect}[1]{Section~\ref{#1}}
\makeatletter
\renewcommand{\paragraph}{\@startsection{paragraph}{4}{\parindent}{\z@}{-.5em}{\normalfont\itshape}}
\makeatother
\makeatletter

\newcommand{\part@numberline}[1]{\noindent{\Large #1\par}\nobreak\vskip.6\linespacing}
\renewcommand{\part}{\clearpage\thispagestyle{plain}\vspace*{\linespacing}%
  \@startsection{part}{0}\z@{\linespacing\@plus\linespacing}{2\linespacing}%
  {\normalfont\LARGE\bfseries\centering
   \def\@secnumfont{\bfseries}\let\@secnumpunct\@empty\let\@hangfrom\part@numberline}}
\makeatother
\title[The Hilbert--Arnold problem]{The Hilbert--Arnold Problem:\\
Uniform Finiteness of Limit Cycles in Generic\\
Families of Smooth Vector Fields on the Sphere}
\author{Aleksandr Gulkanov}
\makeatletter
\g@addto@macro\@setauthors{{\centering\small
  Applied Physics, Rice University, 6100 Main St., Houston, Texas 77005, USA\par
  E-mail: \href{mailto:Aleksandr.Gulkanov@rice.edu}{Aleksandr.Gulkanov@rice.edu}\par}}
\makeatother
\begin{document}
\begin{abstract}
The Hilbert--Arnold problem asks one to prove that, in a generic finite-parameter family of smooth vector fields on the two-dimensional sphere with a compact base, the number of limit cycles is bounded uniformly in the parameter. We solve this problem in a strengthened form: for every compact base, the families admitting a common bound on the number of limit cycles over some neighborhood of the family and all parameter values form an open dense set. First we reduce the problem to two statements about planar polynomial vector fields. The first says that the closure of the set of fields with many neutral periodic orbits in general position has no interior points in certain linear subspaces of the coefficient space. The second bounds the number of nested hyperbolic periodic orbits of a field of a given degree. The reduction uses the o-minimality of generic smooth functions, uniform bounds for Rolle leaves, and the Malgrange preparation theorem. Both statements then follow from the OpenAI manuscript on uniform bounds for planar polynomial limit cycles: the first from its intermediate results, the second from its main theorem, the finiteness of the Hilbert numbers. Conversely, the assertion of the Hilbert--Arnold problem implies the finiteness of the Hilbert numbers, and under the first statement the two are equivalent.
\end{abstract}
\maketitle
\tableofcontents
\part{Statement of the results}\label{part:statement}
\input{sections/01-introduction}
\part{Reduction to polynomial fields}\label{part:reduction}
\input{sections/02-reduction}
\input{sections/03-variations}
\input{sections/04-neutral}
\input{sections/05-annuli}
\input{sections/06-reduction-proof}
\part{Polynomial fields and the main theorem}\label{part:polynomial}
\input{sections/07-polynomial}
\input{sections/08-main-proof}
\input{sections/09-remarks}
\clearpage
\input{sections/10-appendix}
\section*{Use of AI tools}
\phantomsection
By long-standing habit, the author tests proved theorems numerically, by
a computer search for counterexamples aimed at catching obvious errors. The
code for these tests was generated with the help of AI and checked in full by
the author. The tests play no role in the proofs.
\input{sections/references}

\end{document}

%% file: sections/01-introduction.tex
\section{Introduction}\label{intro}

\subsection{The Hilbert--Arnold problem}\label{problem}

The second part of Hilbert's sixteenth problem~\cite{Hil} asks about the
number and position of limit cycles of a polynomial vector field in the plane.
Denote by $H(n)$ the supremum of the number of limit cycles over all fields of
degree at most $n$. Each individual field has finitely many limit cycles: this
statement goes back to Dulac~\cite{Dul} and was proved by
Ilyashenko~\cite{Il91} and \'Ecalle~\cite{Ec}. The question whether the
numbers $H(n)$ themselves are finite is called the existential Hilbert
problem. Until recently the answer was not known for any $n\ge2$,
see~\cite{Il02}. A proof that $H(n)$ is finite for all $n$ is given in the
OpenAI
manuscript~\cite{Poly}. The author has studied this manuscript, considers it
correct, and in this paper relies on its results as on known theorems.

After compactification of the plane, the fields of degree at most $n$ form an
analytic family of fields on the sphere with a compact base, so the
existential problem is a question about one special family~\cite{Rou,Il02}. In
the mid-1980s V.\,I.~Arnold proposed to study generic families of smooth
fields first, see~\cite{Kal2}. This led to the following
problem~\cite{Il02,Kal}.

\begin{quote}
\noindent\textbf{The Hilbert--Arnold problem.} Prove that in a generic finite-parameter
family of smooth vector fields on the sphere $S^2$ with a compact base, the
number of limit cycles is bounded uniformly in the parameter.
\end{quote}

The known results have been obtained by a local approach. By compactness, it
suffices to bound the cyclicity of the polycycles that occur in generic
families, that is, the number of limit cycles born from a polycycle under
a small change of the parameter~\cite{Kal2}. A polycycle is called elementary
if each of its vertices has a nonzero eigenvalue. Ilyashenko and
Yakovenko~\cite{IY} proved that the cyclicity of elementary polycycles in
generic $k$-parameter families is bounded by a number $E(k)<\infty$.
Kaloshin~\cite{Kal} obtained the bound $E(k)\le 2^{25k^2}$. This solves the
problem for families all of whose singular points are elementary. However,
singular points with nilpotent linear part occur already in generic
two-parameter families, and as the number of parameters grows, singular points
with zero jet of any prescribed order appear. For polycycles with such
vertices, cyclicity bounds are known only for a small number of parameters,
see~\cite{Kal2}.

We do not study polycycles in this paper. We show that the Hilbert--Arnold
problem, in a strengthened form, reduces to two statements about planar
polynomial fields, and we derive these statements from the results of the
manuscript~\cite{Poly}. The reduction is Theorem~\ref{reduction}, and the
resulting theorem on
smooth families, which solves the Hilbert--Arnold problem in a strengthened
form, is Theorem~\ref{main}. Both
are stated in Section~\ref{results}, after the definitions of
Section~\ref{defs}.

\subsection{Definitions}\label{defs}

\begin{defn}[Families and genericity]\label{def:family}
Let $B$ be a compact smooth manifold of finite dimension, possibly with
boundary. A \emph{family with base $B$} is a smooth section of the bundle
over $B\times S^2$ pulled back from $TS^2$ by the projection to the sphere.
The field on the fiber over $\lambda\in B$ is denoted by $V_\lambda$. The
space $\mathcal F(B)$ of all such families is endowed with the $C^\infty$
topology jointly in the parameters and the phase variables. Near the boundary
of the base we use smooth extensions in charts. All spaces of smooth families
occurring below are Baire spaces. A property is called \emph{generic} if it
holds on a residual set.
\end{defn}

\begin{defn}[Periodic orbits]\label{def:orbits}
A \emph{periodic orbit} of a field $X$ is the image of a nonconstant periodic
solution. We denote by $\LC(X)$ the set of isolated periodic orbits of the
field $X$, that is, the set of its limit cycles. Geometrically distinct
orbits are counted once each. For the first return map $T$ near a periodic
orbit through a point $x$ of a transversal with a regular local coordinate,
the function $\Delta=T-\mathrm{id}$ is called the \emph{displacement}. The
\emph{multiplier} $T'(x)$ is positive and does not depend on the choice of the
transversal and of the coordinate. A periodic orbit is called \emph{neutral}
if its multiplier equals one, and \emph{hyperbolic} otherwise. In a planar
chart, periodic orbits are called \emph{nested} if the Jordan domains they
bound are strictly nested one inside another.
\end{defn}

The two conditions of Section~\ref{results} concern planar polynomial fields
with several periodic orbits. We identify a planar field of degree at most
$d$ with the vector $P\in\mathbb R^N$ of all its coefficients in the standard
monomial basis, $N=(d+1)(d+2)$, and use the letter $P$ for both. For
$D\le d$ we denote by $E_{D,d}\subset\mathbb R^N$ the subspace of fields all
of whose coefficients of degree less than $D$ vanish. Its codimension is
$q=D(D+1)$. A box is a product of bounded intervals.

\begin{defn}[Regular graph]\label{def:graph}
Let $X=(X_1,X_2)$ be a field in the plane. A compact arc of one of its orbits
is called a \emph{regular graph} over the $x$-axis if $X_1\ne0$ at all points
of the arc, including the endpoints. Such an arc is the graph of a function
$y=g(x)$ over a segment and extends through both endpoints with this property
preserved. The size of this extension may depend on the arc. Regular graphs over
the $y$-axis are defined in the same way with $X_1$ replaced by $X_2$. We say
that a periodic orbit is \emph{cut into at most $L$ regular graphs} if one
turn of it is a union of at most $L$ such arcs, successively adjoining one
another at their endpoints. These endpoints are called the \emph{vertices} of
the cutting.
\end{defn}

The displacement after one turn in the next definition is considered along
the chosen turn of the orbit: for nearby fields and nearby initial points we
take the continuation of the same crossing of the transversal. The derivatives
with respect to $P$ are taken with the inputs on the transversal held fixed.

\begin{defn}[Witness and the set $S_{d,L,b,K}$]\label{def:S}
Let $d,L,b\ge1$ be integers, and let $K$ be a pair consisting of a bounded
box in the coefficient space $\mathbb R^N$ and a square in the phase
plane. For brevity we call $K$ a pair of boxes. A \emph{witness} is a tuple
$(P;\gamma_1,\ldots,\gamma_b;x_1,\ldots,x_b)$ with the following properties.
\begin{enumerate}
\item The field $P$ lies in the box, and $\gamma_1,\ldots,\gamma_b$ are
distinct periodic orbits of the field $P$ lying in the square. Each orbit is
taken with a single turn.
\item The orbit $\gamma_i$ crosses the horizontal line $y=0$, fixed in
advance, transversally at the point with abscissa $x_i$ and is cut into at
most $L$ regular graphs.
\item For a field $\widetilde P$ close to $P$ and a point $\widetilde x$
close to $x_i$, denote by $\Delta_i(\widetilde P,\widetilde x)$
the displacement after one turn near $\gamma_i$. Namely, the trajectory of
the field $\widetilde P$ starts at the point $(\widetilde x,0)$ and after one
turn returns to the horizontal line near $(x_i,0)$, and $\Delta_i$ is the
abscissa of the return minus $\widetilde x$. Set
$\Theta=(\Delta_i,\partial_{x_i}\Delta_i)_{i=1}^b$. At the point
$(P,x_1,\ldots,x_b)$ we have $\Theta=0$, and the matrix $\Theta_P$ of
derivatives with respect to the coefficients of the field has rank $2b$.
\end{enumerate}
We denote by $S_{d,L,b,K}$ the set of those fields $P$ for which
at least one witness exists. By the \emph{fixed countable exhaustion} we mean
the sequence of pairs of boxes $K_k=([-k,k]^N,[-k,k]^2)$, $k=1,2,\ldots$.
\end{defn}

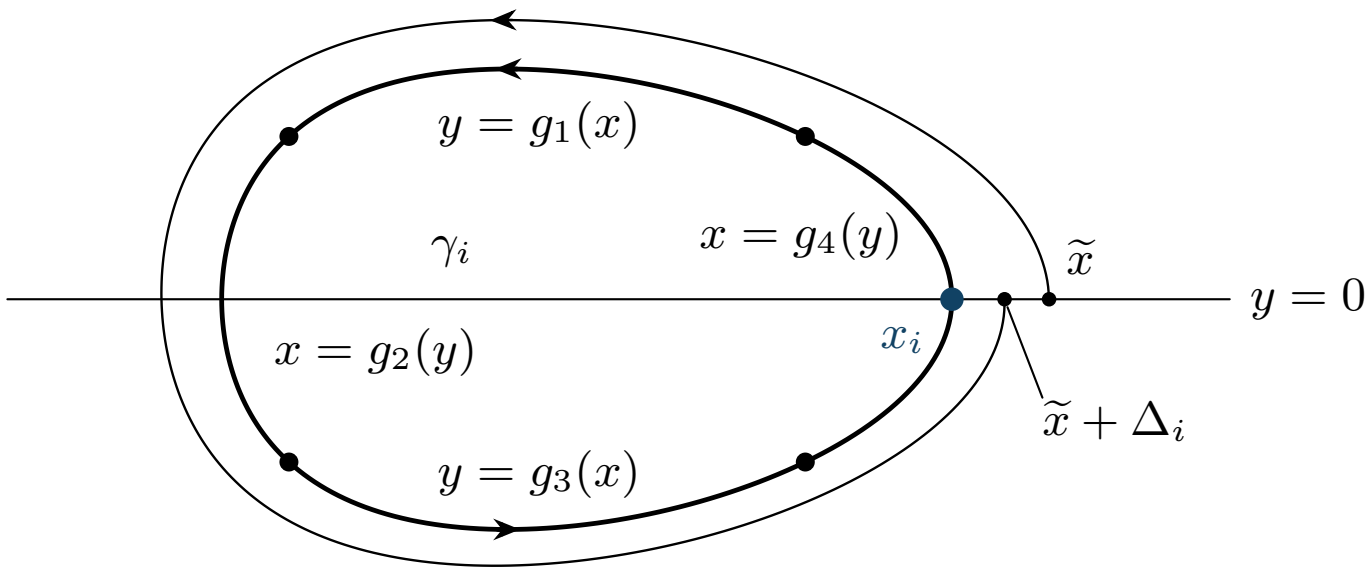
\begin{figure}[ht]
\centering
\input{figures/fig-witness}
\caption{A periodic orbit $\gamma_i$ of a witness
(Definition~\ref{def:S}). It crosses the line $y=0$ transversally at the
marked point $x_i$ and is cut by four vertices into regular graphs:
$y=g_1(x)$ and $y=g_3(x)$ over the $x$-axis, $x=g_2(y)$ and $x=g_4(y)$ over
the $y$-axis. The thin curve is one turn of a trajectory of a nearby field: it
starts at the point $\widetilde x$ of the line and returns to the line with
displacement $\Delta_i$.}
\label{fig:witness}
\end{figure}

Thus the set $S_{d,L,b,K}$ consists of the fields in the box that have $b$
distinct neutral periodic orbits in the square, each crossing the line $y=0$
transversally at a marked point and cut into at most $L$ regular graphs, for
which the $2b$ functions $\Delta_i$, $\partial_{x_i}\Delta_i$ have rank
$2b$ with respect to the coefficients of the field. Figure~\ref{fig:witness} shows one orbit of a witness, its
cutting into regular graphs, and the displacement $\Delta_i$.

\begin{rem}\label{rem:witness}
The orbits of a witness need not be isolated. The zero of the displacement
in the condition $\Theta=0$ may be multiple, and orbits inside
a period annulus are allowed. The set $S_{d,L,b,K}$ consists of fields only.
All the additional data of a witness, including the curves themselves, are
forgotten in it, and the closure of this set is always taken in $\mathbb R^N$
with respect to the norm of the coefficients.
When both boxes of the pair $K$ are enlarged, the set $S_{d,L,b,K}$ can only
grow, and every pair of boxes is contained in one of the pairs $K_k$ of the
fixed countable exhaustion.
\end{rem}

\subsection{Main results}\label{results}

To separate the smooth part of the proof from the analytic one, we state two
conditions on polynomial fields.
\begin{itemize}
\item[\textup{(P1)}]\phantomsection\label{cond:P1} There exists an unbounded
set of integers $D\ge2$ with the following property. Let $q=D(D+1)$ and
$b=q+1$. Then for all $d\ge D$, $L\ge1$ and all pairs of boxes $K$ from the
fixed countable exhaustion, the set
$E_{D,d}\cap\overline{S_{d,L,b,K}}$ has no interior points relative to
$E_{D,d}$. The closure is taken in $\mathbb R^N$.
\item[\textup{(P2)}]\phantomsection\label{cond:P2} For all $d,L\ge1$ there
exists a number $\Nhyp(d,L)$ such
that for every planar field of degree at most $d$, any collection of pairwise
nested hyperbolic periodic orbits that lie in the unit disk and are each cut
into at most $L$ regular graphs consists of at most $\Nhyp(d,L)$ orbits.
\end{itemize}

\begin{mainthm}[Reduction to polynomial fields]\label{reduction}
Assume that conditions \Pc{1} and \Pc{2} hold. Then for every
base $B$ there exists an open dense set $\mathcal U_B\subset\mathcal F(B)$
with the following property. For every $V\in\mathcal U_B$ there exist an open
neighborhood $\mathcal O\subset\mathcal F(B)$ of the family $V$ and an integer
$M$ such that
\[
 \#\LC(Y_\lambda)\le M\qquad\text{for all }Y\in\mathcal O,\ \lambda\in B .
\]
\end{mainthm}

The bound $M$ is the same on the whole product $\mathcal O\times B$. It
survives any sufficiently small perturbation of the family, not only a change
of the parameter. Since an open dense set is residual, for a generic family
the number of limit cycles is bounded uniformly in the parameter. This is
exactly the assertion of the Hilbert--Arnold problem.

The theorem does not give a value of $M$. The bound may grow as one passes
from one family in $\mathcal U_B$ to another, and this is unavoidable: already
a single field can have arbitrarily many hyperbolic cycles. The cyclicity of
every polycycle of any family in $\mathcal U_B$ is finite, but we do not
obtain cyclicity bounds that depend only on the number of parameters.

The proof of Theorem~\ref{reduction} occupies
Sections~\ref{red}--\ref{final} and does not use~\cite{Poly}. The
proof of the next theorem uses, in addition, the following results of the
manuscript~\cite{Poly}: \textup{(O1)}--\textup{(O8)} on geometric preparation,
primitive passages, the asymptotic calculus, and elimination, and
\textup{(O9)}, its final theorem.\phantomsection\label{hyp:O}
\begin{itemize}
\item[\textup{(O1)}] \emph{Geometric preparation}:
\cite[Theorems~9.1 and~9.7]{Poly} and the further finite refinements
of~\cite[Theorem~10.1]{Poly}.
\item[\textup{(O2)}] \emph{Links}: \cite[Theorem~10.1(1) and~(2),
Lemma~10.3]{Poly} and the construction of the matching systems
in~\cite[\S\,11.2]{Poly}, including formula~\cite[(11.6)]{Poly}.
\item[\textup{(O3)}] \emph{Connectors}: formula~\cite[(11.3)]{Poly} and its
behavior in a bounded limit.
\item[\textup{(O4)}] \emph{Exact decomposition}: \cite[Theorem~10.1(3),
Lemmas~10.5 and~10.6]{Poly}.
\item[\textup{(O5)}] \emph{Lifting and clearing}:
\cite[Lemmas~11.5--11.7]{Poly}.
\item[\textup{(O6)}] \emph{Flags}: the results of~\cite[\S\,2]{Poly}, in
particular~\cite[Lemmas~2.2 and~2.9]{Poly}.
\item[\textup{(O7)}] \emph{Primitives}: \cite[Theorems~6.1, 7.1 and~8.1,
Lemmas~8.6 and~8.11, Proposition~8.12]{Poly}.
\item[\textup{(O8)}] \emph{Calculus and elimination}: \cite[Theorems~3.2,
4.4 and~5.7, Lemma~4.13, Proposition~5.5(1)]{Poly}.
\item[\textup{(O9)}] \emph{Finiteness of the Hilbert numbers}:
\cite[Theorem~1.1]{Poly}.
\end{itemize}
What exactly is used from each group, with page references, is specified in
\sect{analytic}, and the statements themselves are collected in
Appendix~\ref{app:O}.

\begin{mainthm}[Solution of the Hilbert--Arnold problem]\label{main}
The conclusion of Theorem~\ref{reduction} holds for every base $B$. In
particular, in a generic finite-parameter family of smooth vector fields on
the sphere with a compact base the number of limit cycles is bounded
uniformly in the parameter.
\end{mainthm}

In \sect{poly} we derive condition \Pc{1} from the results
\textup{(O1)}--\textup{(O8)} and condition \Pc{2} from \textup{(O9)}.
Theorem~\ref{closure} bounds the number of cubes covering the closure of the
sets $S_{d,L,b,K}$, and this bound implies \Pc{1}. Condition \Pc{2} is the
content of Proposition~\ref{endbound}. Theorem~\ref{main} is then proved in
\sect{mainproof} by the same chain of arguments as Theorem~\ref{reduction}.
The extent to which the proof of Theorem~\ref{main} relies on the manuscript
is discussed in Section~\ref{status}.

Condition \Pc{2} certainly holds if $H(d)<\infty$ for all $d$: one can take
$\Nhyp(d,L)=H(d)$. It cannot be dispensed with. By
Proposition~\ref{necessity}, already the uniform boundedness of the number of
limit cycles in generic families with $(d+1)(d+2)$ parameters implies
$H(d)<\infty$. This gives the following statement, which is proved in
Section~\ref{converse}.

\begin{maincor}\label{equiv}
Assume that condition \Pc{1} holds. Then the following statements are
equivalent.
\begin{enumerate}
\item For every compact base $B$ the conclusion of Theorem~\ref{reduction}
holds.
\item For every compact base $B$, in a generic family in $\mathcal F(B)$
the number of limit cycles is bounded uniformly in the parameter.
\item $H(d)<\infty$ for all $d$.
\end{enumerate}
\end{maincor}

Thus under condition \Pc{1} the Hilbert--Arnold problem is equivalent to the
existential Hilbert problem.

Condition \Pc{1} expresses the expected dimension count. Neutrality of
a periodic orbit is given by two equations $\Delta=0$,
$\partial_x\Delta=0$ on the pair formed by the field and one point of the
transversal, that is, by one condition on the field. It is therefore natural to expect that the
dimension of the set $S_{d,L,b,K}$ does not exceed $N-b$. For $b>q$ this is
less than the dimension $N-q$ of the subspace $E_{D,d}$. The difficulty is
that \Pc{1} speaks about the closure: the closure of a set of small dimension
may turn out to be large if the number of its pieces and their complexity are
not controlled.

\subsection{Outline of the proof of Theorem~\ref{reduction}}\label{outline}

\paragraph{Stage I. A single field instead of a family.}
A finite collection of limit cycles of a single field can be made hyperbolic
by a small perturbation without changing the curves themselves. Hence it
suffices to bound the number of hyperbolic periodic orbits, and moreover in
a disk of a single stereographic chart: for a generic family, every periodic
orbit avoids one of two suitable small disks on the sphere.

In the chart, we approximate the family by a polynomial $P_\lambda(z)$ in the
phase variables and take an integer $D>\deg P_\lambda$. Let $F_*$ be a field
whose jet of order $D-1$ at the origin vanishes, and let $H_*$ be its
homogeneous part of degree $D$. Set
\[
 Y_{\epsilon,\lambda}(x)=F_*(x)+c^{-1}\epsilon^{D}P_\lambda(x/\epsilon),
 \qquad\text{so that}\qquad
 c\,\epsilon^{-D}Y_{\epsilon,\lambda}(\epsilon z)
 =P_\lambda(z)+cH_*(z)+O(\epsilon).
\]
For small $c$ and $\epsilon$ the right-hand side of the second equality is
close to $P_\lambda$, while the fields $Y_{\epsilon,\lambda}$ are close to
$F_*$ uniformly in $\lambda$ (Figure~\ref{fig:scales}). In other words, an arbitrary family can be
approximated arbitrarily well by a family all of whose fields become, after
rescaling the chart, small perturbations of one and the same field $F_*$. It
therefore suffices to prove a local statement, Theorem~\ref{local}: for every
$D$ there is a field $F_*$ with a zero of order $D$ such that for all smooth
fields sufficiently close to $F_*$ the number of hyperbolic periodic orbits in
a small disk is bounded by a single constant. This statement involves
neither a base nor a family, but it allows any small perturbation of
a single field. We carry out the reduction in \sect{red}.

\paragraph{Stage II. The choice of the field $F_*$.}
The field $F_*$ must have a degenerate singular point and be generic in every
other respect. To reconcile these requirements, we consider an auxiliary
family $V$ with $q=D(D+1)$ parameters that is close to the family
\[
 V^0_a(x)=(x_1^D,x_2^D)+\sum_{j=1}^{2}\sum_{|\alpha|<D}a_{j,\alpha}x^\alpha e_j ,
\]
whose parameters are all the coefficients of degree less than $D$. Every
nearby family has exactly one fiber $F_*=V_{a_*(V)}$ near zero on which these
coefficients vanish. Genericity is now required of the family $V$, not of the
field $F_*$. It yields three properties.
\begin{enumerate}
\item The jets of all orders $d\ge D$ of the field $F_*$ at the origin lie
outside the closures of the sets $S_{d,L,b,K}$ with $b=q+1$. This is the
avoidance property of Definition~\ref{def:avoid}. It follows from \Pc{1},
because the jet of the marked fiber can be varied independently inside
$E_{D,d}$.
\item The components of a generic family are definable in an o-minimal
structure by Grigoriev's theorem~\cite{G}. The orbit arcs of its fields are
Rolle leaves, and the uniform bounds of Fratarcangeli~\cite{F} apply to them.
From this we derive Theorem~\ref{variation}. Consider a finite collection of
passages along orbit arcs of a single field together with their jets, and
multiply an arbitrary smooth field $Z$ by a fixed polynomial weight $W$. Then
the first variations of the whole collection in the direction $WZ$ coincide
with the variations in the direction $WQ$, where $Q$ is a polynomial of
bounded degree whose coefficients are estimated in terms of the norm of $Z$.
The degree and the constant depend only on the size of the collection, not on
the position of the arcs. The underlying observation, Lemma~\ref{mom}, is the
following: a signed measure in the plane, all of whose one-dimensional
projections have distribution functions with a bounded number of sign changes,
is bounded in terms of its moments of bounded order.
\item By Proposition~\ref{graphs}, every simple periodic orbit is cut into
a bounded number of graphs over the coordinate axes.
\end{enumerate}

We first obtain the bounds in properties 2 and 3 for a generic family and
then extend them, by the Baire theorem, to a whole neighborhood of it. Hence,
by Corollary~\ref{fieldcor}, they apply to all fields close to $F_*$.
Property~1 is derived from \Pc{1} in \sect{final}, and properties 2 and 3
make up \sect{var}.

\paragraph{Stage III. Exclusion of $b$ nested neutral orbits.}
Suppose that fields $Y_n\to F_*$ have $b$ nested neutral orbits each, lying in
disks that shrink to the origin. The ideal generated by the components of the
field $F_*$ contains a power of the maximal ideal. Therefore the Malgrange
preparation theorem~\cite{M}, in the form of Lemma~\ref{division}, yields
polynomials $P_n$ of one and the same degree $d$ that differ from $Y_n$ by an
element of a high power of the ideal generated by the components of $Y_n$ and
converge to the jet $T_0^dF_*$.

We join $Y_n$ to $P_n$ by the path
\[
 X_{\tau}=Y_n+\tau\chi_n(P_n-Y_n)+\chi\,WQ_{c(\tau)},\qquad 0\le\tau\le1 .
\]
Here $\chi_n$ and $\chi$ are cutoff functions (Figure~\ref{fig:disks}), $W$
is a polynomial weight vanishing exactly at the singular points, and the polynomial $Q_{c(\tau)}$ of
bounded degree is chosen so that the marked orbits, together with the second
jets of their return maps, are preserved along the path. Only finitely many
points of these orbits are pinned; the arcs between them may move slightly
(Figure~\ref{fig:vertices}). Stage~II ensures that
a small correction $c(\tau)$ exists: the rate of change of the
field along the path is divisible by $W$, and its action on a finite
collection of observations is reproduced by a polynomial with small
coefficients. The construction of the path is the content of
Lemma~\ref{move}.

At the end of the path we obtain polynomial
fields of degree at most $d$ with $b$ nested neutral orbits of full rank,
converging to $T^d_0F_*$. This contradicts the first property of the field
$F_*$. Thus fields close to $F_*$ never have $b$ nested neutral orbits in
a small disk. This is Theorem~\ref{ban}, which we prove in \sect{neutral}.

\paragraph{Stage IV. From neutral orbits to hyperbolic ones.}
Suppose that for fields $Y_n\to F_*$ the number of hyperbolic orbits in the
shrinking disks is unbounded. The number of singular points in these disks is
bounded, so one can choose $b$ pairwise separated nested annuli without
singular points whose boundaries are hyperbolic orbits, the number of orbits
inside each annulus tending to infinity (Figure~\ref{fig:annuli}).

We apply the deformation of Stage~III,
preserving the boundaries of the annuli. By Lemma~\ref{constant}, as long as
an annulus contains no neutral orbits, the number of periodic orbits in it
does not change. At the end of the path the field is polynomial, and by
condition \Pc{2} the annulus contains at most $\Nhyp(d,L)$ orbits. Hence
a neutral orbit appears in some annulus along the way. We stop at the first
such moment and mark this orbit. Marked orbits are preserved under further
deformations, so the number of annuli with a marked neutral orbit can be
increased. When all $b$ annuli are marked, we arrive at a contradiction with
Stage~III. The precise argument in \sect{rings} works with the largest attainable
number of marked annuli.

\paragraph{Order of choice of the constants.}
Two degrees are involved in the proof. The order $D$ of the zero of the field
$F_*$ is determined by the degree of the polynomial approximation of the
family and fixes the numbers $q=D(D+1)$ and $b=q+1$. The degree $d$ of the
polynomial end of the deformation depends on the number of arcs to be pinned
and may be much larger. Therefore the properties of the field $F_*$ from
Stage~II are required for all $d$ and $L$ at once, which is possible because the
conditions are countably many. By contrast, at each step of the induction $d$
and $L$ are fixed first, and only then is a sufficiently far term of the
sequence $Y_n$ chosen.

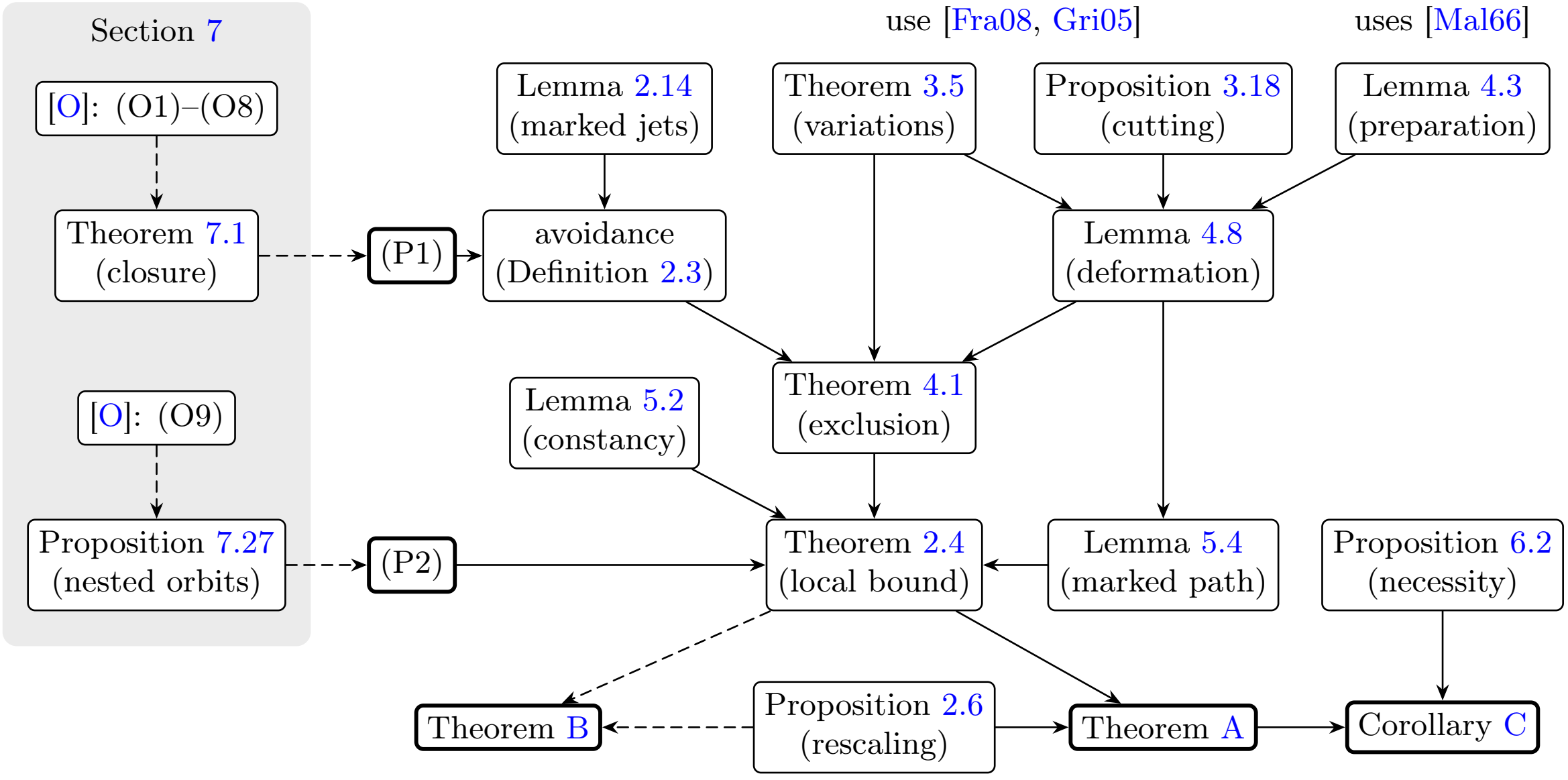
\begin{figure}[ht]
\centering
\input{figures/fig-logic}
\caption{The logical structure of the proof. An arrow from one statement to
another means that the first is used in the proof of the second; an arrow
into \Pc{1} or \Pc{2} means that the condition follows from the statement.
Solid arrows show the proof of Theorem~\ref{reduction}, in which \Pc{1} and
\Pc{2} are hypotheses, and the proof of Corollary~\ref{equiv}. Dashed arrows
show the additional steps for Theorem~\ref{main}, which relies on the results
of~\cite{Poly}. Thick frames mark Theorems~\ref{reduction} and~\ref{main},
Corollary~\ref{equiv} and the two conditions. Only the main
dependencies are shown: for example, the proof of Theorem~\ref{local} also
uses Proposition~\ref{graphs} and Lemma~\ref{division} directly.}
\label{fig:logic}
\end{figure}

\paragraph{Logical structure.}
The dependencies between the main statements are shown in
Figure~\ref{fig:logic}. Solid arrows show the proof of
Theorem~\ref{reduction}, in which \Pc{1} and \Pc{2} are hypotheses and the
avoidance property is needed for $b=q+1$, and the proof of
Corollary~\ref{equiv}. Dashed arrows
show the additional steps for Theorem~\ref{main}: \sect{poly} derives
the two conditions from the results of~\cite{Poly}, and the theorem then
follows by the same chain as Theorem~\ref{reduction}. In the proof of Theorem~\ref{main} in
\sect{mainproof} the avoidance property is taken directly from
Proposition~\ref{avoid}, which is not shown in the figure.

\paragraph{Organization of the paper.}
Sections~\ref{red}--\ref{final} contain the proof of
Theorem~\ref{reduction} and do not depend on~\cite{Poly}.
\sect{red} reduces the conclusion of Theorem~\ref{reduction} to the local
bound of Theorem~\ref{local}. \sect{var} contains Theorem~\ref{variation} on
polynomial variations of passages and the cutting of orbits
into graphs. In \sect{neutral} we prove Theorem~\ref{ban} on the exclusion of
nested neutral orbits, and in \sect{rings} the local bound.
In \sect{final} the proof of Theorem~\ref{reduction} is assembled, and the
necessity of condition \Pc{2} and Corollary~\ref{equiv} are proved.
In \sect{poly} we derive conditions \Pc{1} and \Pc{2} from the results
of~\cite{Poly}, and in
\sect{mainproof} we prove Theorem~\ref{main} and give a relative form of it
for families with prescribed values near the boundary of the base.
Section~\ref{remarks} discusses the ineffectiveness of the bounds and open
problems. Appendix~\ref{app:O}
collects the notions and statements of the manuscript~\cite{Poly} used in
\sect{poly}. Appendix~\ref{app:grid} proves an elementary lemma on counting
lattice cells. Appendix~\ref{app:SA} verifies the subanalyticity property of
the preparation data that is needed in \sect{poly}.

\subsection{External inputs}\label{status}

The proof of Theorem~\ref{reduction} uses three external results. These are
Grigoriev's theorem~\cite{G} on the o-minimality of the expansion of the real
field by a generic smooth function on a cube (see also the related result of
Le~Gal~\cite{LG}), Fratarcangeli's theorem~\cite{F}, which gives a version,
uniform over the leaves, of Speissegger's theorem~\cite{Sp} on the Pfaffian
closure, and the Malgrange preparation theorem~\cite{M}. This part does not
depend on the manuscript~\cite{Poly}.

Conditions \Pc{1} and \Pc{2} are derived from~\cite{Poly} in \sect{poly}.
Condition \Pc{2} follows directly from the final
theorem~\cite[Theorem~1.1]{Poly} on the finiteness of $H(d)$, which is
result~\textup{(O9)}. For \Pc{1} the final theorem is not enough. One needs
intermediate results of~\cite{Poly} on the preparation of individual passages,
on their joint asymptotic calculus, and on elimination. They are the results
\textup{(O1)}--\textup{(O8)} listed in
Section~\ref{results}; \sect{analytic} specifies what exactly is used from
each of them, and the required notions and statements of the manuscript are
collected in Appendix~\ref{app:O}. One property needed in
\sect{poly} is not stated in~\cite{Poly} as a single assertion: the
preparation data that depend only on the field must be globally subanalytic
functions of its coefficients. In \sect{analytic} it is denoted by
\textup{(SA)}. In~\cite{Poly} this is asserted for part of the data, and for
the rest it follows from the way they are constructed. This derivation is
carried out in Appendix~\ref{app:SA}.

Moreover, \cite{Poly} studies the equations of a single closed orbit, whereas
\Pc{1} requires systems of several non-closed returns of one field whose levels
vary independently. The statement of~\cite{Poly} on absolute finiteness does
not apply to such systems. But its proof deals with one fixed system with
finitely many transfers and does not use the closedness of the orbit.
In Lemma~\ref{open} it is repeated for the systems we need. We indicate which
statements of the manuscript are used in doing so, but we do not reproduce
their proofs.

As said in Section~\ref{problem}, we rely on the results of~\cite{Poly} as on
known theorems. In the two places just described, Lemma~\ref{open} and
Appendix~\ref{app:SA}, we use not only the statements but also the
constructions of the manuscript. Theorem~\ref{reduction} does not depend
on~\cite{Poly}.

The proof of Theorem~\ref{reduction} in Sections~\ref{red}--\ref{final} can
be read independently of Sections~\ref{poly} and~\ref{mainproof} and of the
appendices. All references of the form \cite[Theorem~9.1]{Poly} are to the
statements, definitions, formulas and pages of the version of the manuscript
that is listed in the references.

\subsection{Conventions and notation}\label{notation}

All transversals are equipped with regular local coordinates. A neutral orbit
need not be isolated: it may lie in an annulus filled with periodic orbits.
The cutting of an orbit into arcs always refers to a single turn.

Three parameter spaces are involved in the proof.
\begin{itemize}
\item $\lambda\in B$ indexes the fields of the original family. The dimension
of the base is arbitrary. Its compactness is used only in \sect{red}.
\item $a\in\mathbb T^q$ is the parameter of the auxiliary family of Stage~II.
Only one fiber $F_*=V_{a_*(V)}$ of this family is used. The fields that are
compared with it need not belong to the family.
\item $P\in\mathbb R^N$ is the vector of all coefficients of a planar field of
degree at most $d$. The same letter denotes the field itself. The rank in the
definition of the set $S_{d,L,b,K}$ is computed with respect to all $N$
coordinates.
\end{itemize}
In addition, the parameter $\tau\in[0,1]$ of the deformation path in Stages
III and~IV varies a single field on the phase plane and is not a coordinate on any
of these bases.

The notation whose meaning is the same throughout the paper is collected in
the index of notation at the end of the paper. The other letters have a local
meaning within a single proof. In \sect{analytic} part of the
notation is taken from \cite{Poly}, and we point this out where it occurs.

%% file: figures/fig-witness.tex
\begin{tikzpicture}[scale=1.05]
  \draw[aux] (-3.4,0) -- (4.3,0) node[right,lbl] {$y=0$};
  \draw[thinorbit]
    plot[domain=0:360,samples=145,smooth,variable=\t]
    ({(1.24-0.11*\t/360)*(2.3*cos(\t)+0.25*cos(2*\t))},
     {(1.24-0.11*\t/360)*1.45*sin(\t)});
  \draw[thinorbit,-{Stealth[length=5pt,width=4pt]}] (-0.22,1.759) -- (-0.36,1.757);
  \draw[orbit] plot[domain=0:360,samples=121,smooth cycle,variable=\t]
    ({2.3*cos(\t)+0.25*cos(2*\t)},{1.45*sin(\t)});
  \draw[orbit,-{Stealth[length=5pt,width=4pt]}] (-0.19,1.45) -- (-0.33,1.45);
  \draw[orbit,-{Stealth[length=5pt,width=4pt]}] (-0.31,-1.45) -- (-0.17,-1.45);
  \foreach \t in {45,135,225,315}
    \fill ({2.3*cos(\t)+0.25*cos(2*\t)},{1.45*sin(\t)}) circle (1.7pt);
  \fill[ink] (2.55,0) circle (2.1pt);
  \fill (3.162,0) circle (1.3pt);
  \fill (2.8815,0) circle (1.3pt);
  \node[lbl,ink] at (2.24,-0.26) {$x_i$};
  \node[lbl] at (3.36,0.27) {$\widetilde x$};
  \draw[aux] (2.9,-0.05) -- (3.12,-0.62);
  \node[lbl,anchor=north west,inner sep=1pt] at (3.08,-0.6) {$\widetilde x+\Delta_i$};
  \node[lbl] at (-0.6,0.3) {$\gamma_i$};
  \node[lbl] at (-0.05,1.1) {$y=g_1(x)$};
  \node[lbl] at (-1.08,-0.33) {$x=g_2(y)$};
  \node[lbl] at (-0.05,-1.1) {$y=g_3(x)$};
  \node[lbl] at (1.6,0.4) {$x=g_4(y)$};
\end{tikzpicture}

%% file: figures/fig-logic.tex
\begin{tikzpicture}[x=0.95cm,
    stmt/.style={draw,rounded corners=2pt,inner sep=3pt,align=center,
                 font=\footnotesize,line width=0.5pt,fill=white},
    hyp/.style={stmt,line width=1.1pt},
    imp/.style={->,line width=0.5pt},
    cond/.style={->,line width=0.5pt,densely dashed}]
  \fill[gray!16,rounded corners=4pt] (-1.75,1.05) rectangle (1.45,-5.3);
  \node[lbl] at (-0.15,0.78) {\sect{poly}};
  \node[stmt] (poly) at (-0.15,0) {\cite{Poly}: (O1)--(O8)};
  \node[stmt] (t71) at (-0.15,-1.45) {Theorem~\ref{closure}\\(closure)};
  \node[stmt] (fin) at (-0.15,-3.05) {\cite{Poly}: (O9)};
  \node[stmt] (p727) at (-0.15,-4.5)
    {Proposition~\ref{endbound}\\(nested orbits)};
  \node[hyp] (P1) at (2.5,-1.45) {(P1)};
  \node[hyp] (P2) at (2.5,-4.5) {(P2)};
  \node[stmt] (l214) at (4.5,0) {Lemma~\ref{jetopen}\\(marked jets)};
  \node[stmt] (t35) at (7.3,0) {Theorem~\ref{variation}\\(variations)};
  \node[stmt] (p318) at (10.3,0) {Proposition~\ref{graphs}\\(cutting)};
  \node[stmt] (l43) at (13.2,0) {Lemma~\ref{division}\\(preparation)};
  \node[lbl] at (8.75,0.85) {use~\cite{F,G}};
  \node[lbl] at (13.2,0.85) {uses~\cite{M}};
  \node[stmt] (av) at (4.5,-1.45) {avoidance\\(Definition~\ref{def:avoid})};
  \node[stmt] (l48) at (10.3,-1.45) {Lemma~\ref{move}\\(deformation)};
  \node[stmt] (t41) at (7.3,-2.95) {Theorem~\ref{ban}\\(exclusion)};
  \node[stmt] (l52) at (4.5,-3.1) {Lemma~\ref{constant}\\(constancy)};
  \node[stmt] (t24) at (7.3,-4.5) {Theorem~\ref{local}\\(local bound)};
  \node[stmt] (l54) at (10.3,-4.5) {Lemma~\ref{path}\\(marked path)};
  \node[stmt] (p26) at (7.3,-6.1) {Proposition~\ref{transfer}\\(rescaling)};
  \node[stmt] (p62) at (13.2,-4.5)
    {Proposition~\ref{necessity}\\(necessity)};
  \node[hyp] (tb) at (3.5,-6.1) {Theorem~\ref{main}};
  \node[hyp] (ta) at (10.3,-6.1) {Theorem~\ref{reduction}};
  \node[hyp] (cc) at (13.2,-6.1) {Corollary~\ref{equiv}};
  \draw[cond] (poly) -- (t71);
  \draw[cond] (fin) -- (p727);
  \draw[cond] (t71) -- (P1);
  \draw[cond] (p727) -- (P2);
  \draw[cond] (t24) -- (tb);
  \draw[cond] (p26) -- (tb);
  \draw[imp] (P1) -- (av);
  \draw[imp] (l214) -- (av);
  \draw[imp] (t35) -- (l48);
  \draw[imp] (p318) -- (l48);
  \draw[imp] (l43) -- (l48);
  \draw[imp] (av) -- (t41);
  \draw[imp] (l48) -- (t41);
  \draw[imp] (t35) -- (t41);
  \draw[imp] (t41) -- (t24);
  \draw[imp] (P2) -- (t24);
  \draw[imp] (l52) -- (t24);
  \draw[imp] (l48) -- (l54);
  \draw[imp] (l54) -- (t24);
  \draw[imp] (t24) -- (ta);
  \draw[imp] (p26) -- (ta);
  \draw[imp] (ta) -- (cc);
  \draw[imp] (p62) -- (cc);
\end{tikzpicture}

%% file: sections/02-reduction.tex
\section{Reduction to a single zero of prescribed order}\label{red}

In this section we derive the conclusion of Theorem~\ref{reduction} from
a local bound near a single field $F_*$ with a zero of order $D$. The field
$F_*$ must have two properties of different nature. First, its jet of order
$D-1$ at the origin must vanish. Then, by Lemma~\ref{scales}, after rescaling
the chart any polynomial family of degree less than $D$ becomes a small
perturbation of the field $F_*$.

Second, the field $F_*$ must be generic. We use genericity in two ways.
Together with condition \Pc{1} it yields the
avoidance of the closures of the sets $S_{d,L,b,K}$, which is formulated
below as Definition~\ref{def:avoid} and derived from \Pc{1} in \sect{final}.
It also yields the uniform bounds
of Theorem~\ref{variation} and Proposition~\ref{graphs}, which are based on
definability in an o-minimal structure.

We cannot impose both requirements directly on an individual field: the
fields with zero jet of order $D-1$ at a given point form a closed subspace of
finite codimension in the space of all fields, and genericity in the space of
all fields says nothing about its elements.

We therefore turn the lower-order
coefficients into parameters. We consider an auxiliary family $V$
in which all coefficients of degree less than $D$ vary independently. Over
a chosen ball in the base it has exactly one fiber with zero jet, and we now
require genericity of the family $V$ as a function of the
parameter and of the phase point. Definability is inherited by every fiber,
and the jets
of the marked fiber can be varied freely by small perturbations of the family.
The auxiliary family is not related to the family of
Theorem~\ref{reduction}. Its base has dimension $q=D(D+1)$, and we use only
one of its fibers.

\subsection{The auxiliary family and the local bound}\label{sub:auxiliary}
Let \(D\ge2,\ q=D(D+1)\). The number $q$ is the number of monomials in two
variables of degree less than $D$, counted for both components of the field.
Choose a local chart $x$ on the auxiliary
sphere and a chart $a$ on the torus $\mathbb T^q$, both centered at the origin.
We use only a chart near one point of the torus, so the choice of the torus
as the base is immaterial.
In smaller rectangles we define the family ($e_1,e_2$ are the coordinate
vectors)
\[
 V^0_a(x)=(x_1^D,x_2^D)+
       \sum_{j=1}^2\sum_{|\alpha|<D}a_{j,\alpha}x^\alpha e_j .
\]
We extend it to a smooth family $V^0\in\mathcal F(\mathbb T^q)$.
For a family $V\in\mathcal F(\mathbb T^q)$ we denote by
$J_V(a)\in\mathbb R^q$ the vector of the coefficients of degree less than $D$
of the field $V_a$ at the point $x=0$. The map $J_{V^0}$ is the identity. Fix
a closed ball of radius $\rho$ centered at the origin inside the chart on the
torus.

\begin{defn}[The neighborhood $\mathcal V_D$ and the marked field]\label{def:VD}
We denote by $\mathcal V_D$ an open neighborhood of the family $V^0$
in $\mathcal F(\mathbb T^q)$ such that the following three conditions hold for
all families $V$ in it.
\begin{enumerate}
\item On the chosen ball $\|dJ_V-I\|<1/2$, and $|J_V(0)|<\rho/4$. Then this
ball contains exactly one point $a_*(V)$ at which $J_V=0$.
\item The coefficients of degree $D$ of the field $V_{a_*(V)}$ at the origin
are less than two in absolute value.
\item The two forms that make up the homogeneous part of degree $D$ of the
field $V_{a_*(V)}$ at the origin generate, after multiplication by all forms
of degree $D-1$, the space of forms of degree $2D-1$.
\end{enumerate}
The fiber over the point $a_*(V)$ is called marked, and the field
$F_*=V_{a_*(V)}$ is called the marked field of the family $V$. We identify the
jet $T^d_0F_*$ with its Taylor polynomial.
\end{defn}

\begin{rem}[Existence of $\mathcal V_D$ and of the marked fiber]\label{rem:VD}
Let us check that such a neighborhood exists and that the marked fiber is
well defined. All three conditions hold for $V^0$: its map
$J_{V^0}$ is the identity, $a_*(V^0)=0$, the nonzero coefficients of degree $D$
are equal to one, and every monomial of degree $2D-1$ is divisible by $x_1^D$
or by $x_2^D$.

The first condition is open. Suppose that it holds. Then for
$|u|<\rho/4$ the map $a\mapsto a+u-J_V(a)$ is a contraction of the ball into
itself, because the image of a point $a$ has norm at most
$|a|/2+|u|+|J_V(0)|<\rho$. Its fixed point $a_V(u)$ is the unique solution of
the equation $J_V(a)=u$ in the ball, and $a_*(V)=a_V(0)$.

The derivative $dJ_V$ is invertible on the whole ball. The implicit function
theorem gives smoothness of $a_V$ in $u$, and the contraction estimate gives
continuity in $V$. In particular, all finite jets of the marked field depend
continuously on $V$. Hence the other two conditions are open as well. The
third of them is equivalent to the nonvanishing of the determinant of a map
between spaces of the same dimension $2D$.
\end{rem}

The first property required of the marked field concerns the sets
$S_{d,L,b,K}$ of Definition~\ref{def:S}.

\begin{defn}[Avoidance property]\label{def:avoid}
Let $D\ge2$, $q=D(D+1)$, and let $b\ge1$ be an integer. We say that the
\emph{avoidance property} holds for $(D,b)$ if for a generic family
$V\in\mathcal V_D$ the jet $T^d_0F_*$ of its marked field does not belong to
the closure of the set $S_{d,L,b,K}$, simultaneously for all integers
$d\ge D$, $L\ge1$ and all pairs of boxes $K$ from the fixed countable
exhaustion.
\end{defn}

For the orders $D$ of condition \Pc{1} we derive the avoidance property for
$b=q+1$ from that condition in the proof of Theorem~\ref{reduction} in
\sect{final}. By Proposition~\ref{avoid} it holds for all $D\ge2$ and all
$b>q$.

\begin{thm}[Local bound]\label{local}
Let $D\ge2$, $q=D(D+1)$ and $b=q+1$. Assume that the avoidance property holds
for $(D,b)$ and that condition \Pc{2} holds. Then for a generic
family $V\in\mathcal V_D$ there exist a disk $U$ centered at the origin,
a coordinate rectangle $K^+$ whose interior contains the closure of $U$,
an integer $h_*\ge0$ and numbers $\varepsilon_*>0$ and $M$ with the following
property. Every smooth field $X$ on $K^+$ with
$\|X-F_*\|_{C^{h_*}(K^+)}<\varepsilon_*$ has at most $M$
hyperbolic periodic orbits lying entirely in $U$.
\end{thm}

We prove Theorem~\ref{local} in Section~\ref{sub:localproof}. It is
essential that the bound
applies to all small perturbations of a single field $F_*$, not only to the
fields of the family $V$. For the reduction we shall need one such field for
each $D$ in an unbounded set of orders. This is exactly what is assumed in
Proposition~\ref{transfer}.

\begin{rem}[Sequential form of the local problem]\label{rem:sequential}
In Sections~\ref{neutral} and~\ref{rings} we prove the local bound by
contradiction in the following form.
Fix $K^+$ containing the origin in its interior. From \sect{var} on, we take
for $K^+$ the larger of the two squares chosen
at the beginning of \sect{var}. It suffices to rule out a sequence
$X_n\to F_*$ in $C^\infty(K^+)$ for which the number of hyperbolic orbits
in $|x|<1/n$ tends to infinity. If the local bound fails, such a sequence
exists: one can
require simultaneously
\[
 \|X_n-F_*\|_{C^n(K^+)}<1/n,\qquad
 \#\{\text{hyperbolic orbits in } |x|<1/n\}>n.
\]
If necessary, we discard the initial values of $n$ for which the disk is not
contained in the rectangle. Conversely, any such
sequence violates every fixed bound on a smaller
disk and in a neighborhood defined by finitely many norms on the same
rectangle $K^+$.
We assume that all fields on closed rectangles extend smoothly to
a neighborhood.
\end{rem}

\subsection{Rescaling the chart and an open bound}\label{sub:rescaling}
In this subsection we show that the local bound of Theorem~\ref{local}, once
it is available for an unbounded set of orders $D$, implies the conclusion of
Theorem~\ref{reduction}.

\begin{prop}\label{transfer}
Assume that for every $D$ in some unbounded set of integers there exists
a field $F_*$ satisfying the conclusion of
Theorem~\ref{local}. Namely, $F_*$ is a smooth field on a coordinate
rectangle $K^+$, its jet of order $D-1$ at the origin vanishes,
and there exist a disk $U$ centered at the origin whose closure lies in the
interior of $K^+$, an integer $h_*\ge0$ and numbers $\varepsilon_*>0$ and $M$
with the property stated in the theorem. Then the conclusion of
Theorem~\ref{reduction} holds for every base $B$.
\end{prop}

The proof occupies the rest of this subsection. First, in
Lemmas~\ref{bernstein}--\ref{chart}, we construct, in a single
stereographic chart, an open dense set of families with a bound
on the number of hyperbolic orbits in a disk. Then we extend the bound to all
periodic orbits by Lemma~\ref{hyper}, and to the whole sphere by
Lemmas~\ref{nonzero} and~\ref{twodiscs}: every periodic
orbit avoids one of two small disks, so two charts suffice.

A stereographic chart with pole $p\in S^2$ is the stereographic
projection $S^2\setminus\{p\}\to\mathbb R^2$. In such a chart we write a
family in $\mathcal F(B)$ as a family of planar
fields depending smoothly on $(\lambda,z)\in B\times\mathbb R^2$. We take the
$C^h$ norms on the product of a compact set and the base jointly in $z$ and in
$\lambda$, in a finite collection of charts of the base. Near the boundary of
the base we use smooth extensions.

\begin{lem}[Polynomial approximation in the phase variables]\label{bernstein}
Let $F_\lambda(z)$ be a family of planar fields with base $B$, smooth in
$(\lambda,z)$ and defined in a neighborhood of a compact set
$K\subset\mathbb R^2$. Then for every integer $h\ge0$ and every number
$\eta>0$ there is a family $P_\lambda(z)$, polynomial in $z$ with coefficients
smooth in $\lambda$, such that $\|P-F\|_{C^h(K\times B)}<\eta$.
\end{lem}
\begin{proof}
Multiplying $F$ by a cutoff function and making an affine change of
variables, we may assume that $F$ is defined and smooth on the unit square,
which contains $K$. Apply to the components of
$F_\lambda$ the tensor-product Bernstein polynomials of order $m$ in $z$.
Their coefficients are the values of $F_\lambda$ at the nodes of the grid and
hence depend smoothly on $\lambda$. The Bernstein operator is linear and acts
only in $z$, so it commutes with differentiations in $\lambda$ in charts of
the base. It remains to check convergence together with the derivatives in
$z$.

Consider a function $f$ of one variable on the unit interval. The derivative
of order $j$ of its Bernstein polynomial of order $m$ is a Bernstein
polynomial of order $m-j$ with coefficients $(m)_j\Delta_{1/m}^jf(k/m)$, where
$(m)_j=m!/(m-j)!$ and $\Delta_{1/m}$ denotes the finite difference with step
$1/m$. By the iterated Newton--Leibniz formula, $m^j\Delta_{1/m}^jf(k/m)$ is an
average of $f^{(j)}$ over shifts of the point $k/m$ by at most $j/m$. As
$m\to\infty$, the factor $(m)_j/m^j$ tends to one,
and the shift of the node from $k/m$ to $k/(m-j)$ is uniformly small. Hence
the derivative of order $j$ of the Bernstein polynomial of $f$ differs from
the Bernstein polynomial of order $m-j$ of the function $f^{(j)}$ by
a quantity that tends to zero and is estimated in terms of the modulus of
continuity of $f^{(j)}$. The latter polynomial converges uniformly to
$f^{(j)}$.

Applying this in both coordinates, we obtain convergence of the derivatives
in $z$ up to order $h$, with a common modulus of continuity on each compact
piece of the base. The same holds for a finite collection of derivatives in
$\lambda$. Near the boundary of the base we differentiate the extension. Since
only finitely many pieces and derivatives have to be checked, a single
$m$ works for all of them.
\end{proof}

\begin{lem}[Two scales]\label{scales}
Let $D\ge2$, and let $F_*$ be a smooth field whose jet of order $D-1$ at the
origin vanishes, defined on a rectangle $K^+$ containing the origin in its
interior.
Denote by $H_*=T^D_0F_*$ its homogeneous part of degree $D$. Let
$P_\lambda(z)$ be a family that is polynomial in $z$ of degree less than $D$
with coefficients smooth in $\lambda\in B$, and let $K_2\subset\mathbb R^2$
be a compact set. For $c>0$ and $\epsilon>0$ set
\begin{equation}\label{eq:scale}
Y_{\epsilon,\lambda}(x)=F_*(x)+
       c^{-1}\epsilon^D P_\lambda(x/\epsilon),
\end{equation}
\begin{equation}\label{eq:pull}
Z_{\epsilon,\lambda}(z)=c\epsilon^{-D}Y_{\epsilon,\lambda}(\epsilon z).
\end{equation}
Then for fixed $c$ and $\epsilon\to0$ the following holds.
\begin{enumerate}
\item $Y_{\epsilon,\lambda}\to F_*$ in every norm $C^j(K^+)$, uniformly
in $\lambda$.
\item $Z_{\epsilon,\lambda}\to P_\lambda+cH_*$ in every norm
$C^j(K_2\times B)$.
\end{enumerate}
\end{lem}
\begin{proof}
The coefficient of the field $c^{-1}\epsilon^DP_\lambda(x/\epsilon)$ at
a monomial of degree $k$ equals the corresponding coefficient of $P_\lambda$
multiplied by $c^{-1}\epsilon^{D-k}$. Since $k<D$, all the exponents are
positive. This gives the first assertion.

Next,
\[
 Z_{\epsilon,\lambda}(z)=P_\lambda(z)+cH_*(z)
 +c\,\epsilon^{-D}(F_*-H_*)(\epsilon z).
\]
The derivative of order $j$ in $z$ of the last term contains the factor
$\epsilon^{j-D}$. For $j\le D$ it is multiplied by the derivative of order $j$
of the field $F_*-H_*$ at the point $\epsilon z$, which is
$O(\epsilon^{D+1-j})$ by Taylor's formula. For $j>D$ it is itself
$O(\epsilon)$. The last term does not depend on $\lambda$, so its derivatives
with respect to the parameter vanish. Hence it tends to zero in every norm
$C^j(K_2\times B)$, whatever the relation between $j$ and $D$. This gives the
second assertion.
\end{proof}

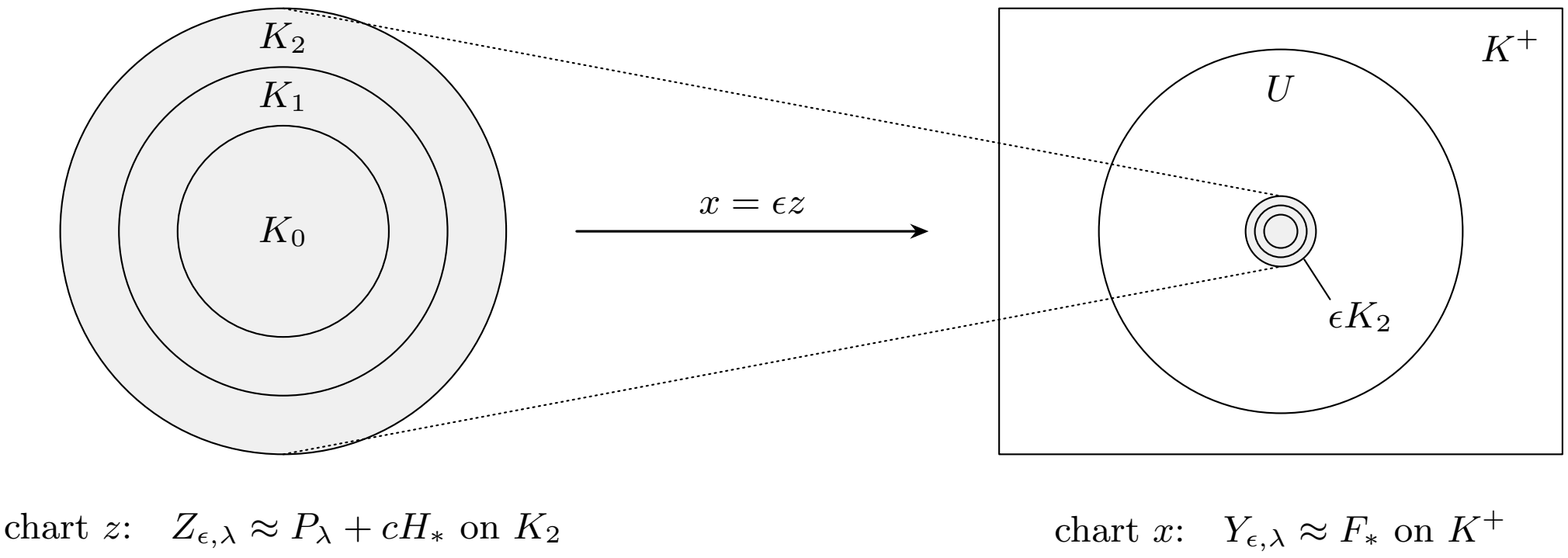
\begin{figure}[ht]
\centering
\input{figures/fig-scales}
\caption{The rescaling $x=\epsilon z$ in the proof of Lemma~\ref{chart}. In
the chart $z$ the fields $Z_{\epsilon,\lambda}$ are close to
$P_\lambda+cH_*$ on the disk $K_2$. In the chart $x$ the fields
$Y_{\epsilon,\lambda}$ are close to $F_*$ on the rectangle $K^+$, and the
disk $\epsilon K_2$ lies in $U$.}
\label{fig:scales}
\end{figure}

\begin{lem}[A bound in a single chart]\label{chart}
Assume that the hypothesis of Proposition~\ref{transfer} holds, and let
closed disks $K_0\Subset K_1\Subset K_2$ be given in a stereographic chart.
Denote by $\mathcal U(K_0)$ the set of
families in $\mathcal F(B)$ that have a neighborhood
$\mathcal N\subset\mathcal F(B)$ and a number $M$ with the following
property: for all $X\in\mathcal N$ and $\lambda\in B$ the field $X_\lambda$
has at most $M$ hyperbolic periodic orbits lying in $K_0$. Then the set
$\mathcal U(K_0)$ is open and dense in $\mathcal F(B)$.
\end{lem}
\begin{proof}
Openness follows from the definition. Let us prove density. Let $\mathcal O$
be a nonempty open set in $\mathcal F(B)$ and let $F\in\mathcal O$.
Fix a smooth cutoff function $\psi$ supported in the interior of $K_2$ and
equal to one near $K_1$. There exist an integer $h$ and a number $\eta>0$ such
that for every family $G$ defined near $K_2$ and satisfying the inequality
$\|G-F\|_{C^h(K_2\times B)}<\eta$, the family $\psi G+(1-\psi)F$ lies
in $\mathcal O$.

\substep{Construction of the family}
By Lemma~\ref{bernstein} take a family
$P$, polynomial in $z$, such that
$\|P-F\|_{C^h(K_2\times B)}<\eta/3$. Choose $D>\deg P$ from the set
specified in Proposition~\ref{transfer}, together with the corresponding
$F_*$, $U$, $K^+$, $h_*$, $\varepsilon_*$ and $M$. Define
$Y_{\epsilon,\lambda}$ and $Z_{\epsilon,\lambda}$ by
formulas~\eqref{eq:scale} and~\eqref{eq:pull}, see Figure~\ref{fig:scales}.
First choose $c$ so that $\|cH_*\|_{C^h(K_2)}<\eta/3$. Then, by
Lemma~\ref{scales}, choose $\epsilon$ so that
\[
 \|Z_\epsilon-P-cH_*\|_{C^h(K_2\times B)}<\eta/3,\qquad
 \epsilon K_2\subset U,\qquad
 \|Y_{\epsilon,\lambda}-F_*\|_{C^{h_*}(K^+)}<\varepsilon_*/2
 \quad(\lambda\in B).
\]
Then $\|Z_\epsilon-F\|_{C^h(K_2\times B)}<\eta$. Hence the family
$\widehat F=\psi Z_\epsilon+(1-\psi)F$ lies in $\mathcal O$. It coincides
with $Z_\epsilon$ near $K_1$. From now on we fix the scales $c$ and $\epsilon$.

\substep{The neighborhood}
Let us show that $\widehat F\in\mathcal U(K_0)$. Fix
a cutoff function $\chi$ supported in the interior of $K_1$ and equal to one
near $K_0$. For a family $X\in\mathcal F(B)$ set
\[
 Y^X_\lambda(x)=Y_{\epsilon,\lambda}(x)+\frac{\epsilon^D}{c}
 \bigl[\chi(X_\lambda-\widehat F_\lambda)\bigr](x/\epsilon),
\]
extending the second term by zero to $K^+$. Its norm in $C^{h_*}(K^+)$ does
not exceed the norm of the difference $X-\widehat F$ in
$C^{h_*}(K_1\times B)$ multiplied by a constant depending on the scales
already chosen. This constant may be large: under the rescaling, a derivative
of order $j$ acquires the factor $\epsilon^{D-j}/c$. But the scales are fixed
and the base is compact.
Hence $\widehat F$ has a neighborhood $\mathcal N\subset\mathcal O$ such that
for all families $X$ in it
\[
 \|Y^X_\lambda-F_*\|_{C^{h_*}(K^+)}<\varepsilon_*\qquad(\lambda\in B).
\]
By the choice of $F_*$, every such field $Y^X_\lambda$ has at most $M$
hyperbolic periodic orbits in $U$.

Near $K_0$ we have $\chi=1$ and $\widehat F=Z_\epsilon$. Since
$(\epsilon^D/c)Z_{\epsilon,\lambda}(x/\epsilon)=Y_{\epsilon,\lambda}(x)$,
the exact equality
\[
 Y^X_\lambda(x)=\frac{\epsilon^D}{c}X_\lambda(x/\epsilon)
\]
holds in a neighborhood of the disk $\epsilon K_0$.
Therefore the rescaling $z\mapsto\epsilon z$ maps the orbits of the field
$X_\lambda$ lying in $K_0$, including those that touch its boundary, to
orbits of the field $Y^X_\lambda$ lying
in $\epsilon K_0\subset U$. A similarity and multiplication of the field by
a positive constant preserve hyperbolicity. Hence for $X\in\mathcal N$
and $\lambda\in B$ the field $X_\lambda$ has at most $M$ hyperbolic
periodic orbits lying in $K_0$.
\end{proof}

\begin{lem}[Hyperbolization]\label{hyper}
Let $X\in\mathcal F(B)$, $\lambda_0\in B$, and let
$\gamma_1,\ldots,\gamma_m$ be distinct periodic orbits of the field
$X_{\lambda_0}$. Then every neighborhood of the family $X$
in $\mathcal F(B)$ contains a family $\widetilde X$ for which the same
curves $\gamma_1,\ldots,\gamma_m$ are hyperbolic periodic
orbits of the field $\widetilde X_{\lambda_0}$.
\end{lem}
\begin{proof}
For each orbit $\gamma_i$ choose a flow box of the field $X_{\lambda_0}$
near one of its points. We take the boxes pairwise disjoint and disjoint
from the other chosen orbits, and so small that
the $i$-th box meets the orbit $\gamma_i$ in a single arc. In rectifying
coordinates $(s,y)$
of the box the field equals $\partial_s$, time coincides with $s$, and the
orbit $\gamma_i$ is given by the equation $y=0$. Add to the field in the
$i$-th box the term $t_i\,\varphi(s)\,\theta(y)\,y\,\partial_y$. Here $\varphi$
has compact support inside the range of $s$ and a nonzero
integral, and the cutoff function $\theta$ has compact support and equals one
near $y=0$.

On the line $y=0$ the added term vanishes, so $\gamma_i$
remains an orbit with the same parametrization. The normal variational
equation along $\gamma_i$ inside the box takes the form
$\dot u=t_i\varphi(s)u$, and on the remaining part of the turn it does not
change. Consequently, the logarithm of the multiplier of the orbit $\gamma_i$
changes by $t_i\int\varphi\,ds$. This logarithm vanishes for at most one
value of $t_i$. Choose arbitrarily small $t_i$ different from these values,
independently for each box.

The resulting perturbation of the fiber $X_{\lambda_0}$ is arbitrarily small
in $C^\infty$. We extend it to the family by multiplying it by a cutoff
function in the parameter equal to one at the point $\lambda_0$; if
$\lambda_0$ lies
on the boundary of the base, we take the restriction of an ordinary cutoff
function from the ambient chart. The family $\widetilde X$ so obtained lies
in the given neighborhood of $X$, and the curves $\gamma_1,\ldots,\gamma_m$
are hyperbolic periodic orbits of its fiber over $\lambda_0$.
\end{proof}

\begin{lem}[Nonzero fibers]\label{nonzero}
The set of families in $\mathcal F(B)$ none of whose fibers vanishes
identically is open and dense in $\mathcal F(B)$.
\end{lem}
\begin{proof}
Openness follows from the positivity of the minimum of $\|X_\lambda\|_{C^0}$
over $\lambda\in B$. Let us prove density. Take $l$ distinct points of the
sphere, where $2l>\dim B$. The map that assigns to a parameter $\lambda$ the
values of the field $X_\lambda$ at these points acts from the base to
$\mathbb R^{2l}$. By Sard's theorem, applied in each chart of the base to the
extension, its image has measure zero. Hence there are arbitrarily small
vectors $v\in\mathbb R^{2l}$ outside the image. Subtract from all fibers one
and the same field, supported near the chosen points and taking at them the
values that make up $v$. No fiber of the resulting family vanishes at all
$l$ points simultaneously.
\end{proof}

\begin{lem}[Two disks]\label{twodiscs}
Let $X\in\mathcal F(B)$, $\lambda_0\in B$, and suppose that the fiber
$X_{\lambda_0}$ does not vanish identically. Then there exist two disjoint
closed disks $A_1,A_2\subset S^2$, a neighborhood $B_0$ of the point
$\lambda_0$ in $B$ and a neighborhood $\mathcal N_0$ of the family $X$
in $\mathcal F(B)$ with the following property. For all $Y\in\mathcal N_0$
and $\lambda\in B_0$, no periodic orbit of the field $Y_\lambda$ meets both
disks.
\end{lem}
\begin{proof}
Take a regular point of the field $X_{\lambda_0}$ and a flow box around it
with a transversal $\Sigma$, which we take to be a closed segment. Choose
two disjoint closed subsegments of $\Sigma$
and an interior point on each of them. We choose small closed disks $A_1,A_2$
around these points so that the
projection of
the disk $A_i$ along the flow to $\Sigma$ lies in the $i$-th subsegment. By
continuous dependence of solutions on short time intervals and by
transversality, the same is true, with the same transversal, for all nearby
parameters and nearby families. Figure~\ref{fig:twodisks} shows the construction.

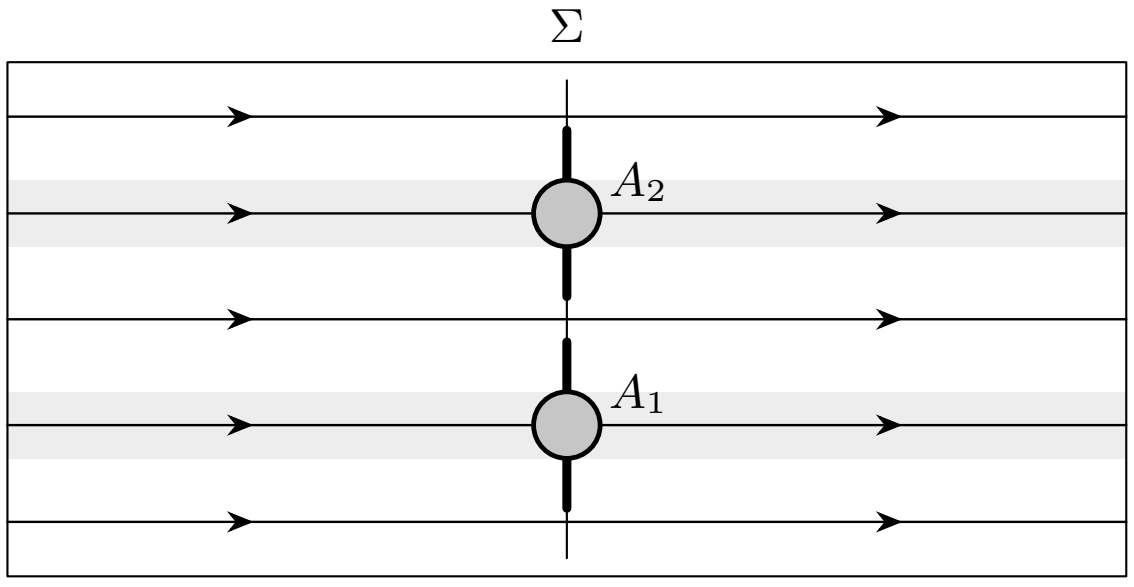
\begin{figure}[ht]
\centering
\input{figures/fig-twodisks}
\caption{The disks $A_1$ and $A_2$ of Lemma~\ref{twodiscs} in a flow box with
the transversal $\Sigma$. The flow lines through the disk $A_i$ meet $\Sigma$
inside the $i$-th subsegment, drawn thick. A periodic orbit meeting both
disks would cross $\Sigma$ at two distinct points.}
\label{fig:twodisks}
\end{figure}

Suppose that a periodic orbit $\gamma$ of such a field meets both disks.
Then it meets $\Sigma$ at two distinct points. Let us show that this is
impossible. The crossings are transversal, hence isolated, and there are
finitely many of them on the closed transversal. Take two adjacent ones. By
continuity of the transverse direction, the field crosses $\Sigma$ in the
same direction at all points.

On the other hand, the closed curve $\gamma$
separates the sphere into two components and is the boundary of each of
them. The curve $\gamma$ has
a neighborhood diffeomorphic to the annulus $\gamma\times(-\delta,\delta)$.
Each of the two halves of this annulus is connected and therefore lies in one
component of the complement, and the halves lie in different components.
Hence one of the components adjoins the curve $\gamma$ on the left with
respect to the direction of the field at all points of $\gamma$, and the
other on the right. As we move along $\Sigma$, each crossing with $\gamma$
takes us from one component of the complement to the other.
Therefore at one of the two adjacent crossings the transversal passes from
the right side of the curve $\gamma$ to the left, and at the other from the
left to the right; that is, the curve $\gamma$ crosses $\Sigma$ in opposite
directions at these crossings. This is a contradiction.
\end{proof}

\begin{proof}[Proof of Proposition~\ref{transfer}]
Fix a countable dense set of points of the sphere. For each point
$p$ of this set and each integer $R\ge1$ consider, in the stereographic
chart with pole $p$, the closed disks of radii $R$, $R+1$ and $R+2$ centered
at the origin. By Lemma~\ref{chart} the set $\mathcal U(p,R)$ constructed
from the first of them is open and dense. Let $\mathcal R$ be the
intersection of all the sets $\mathcal U(p,R)$ and the set of
Lemma~\ref{nonzero}. The space $\mathcal F(B)$ is a Baire space, so the
residual set $\mathcal R$ is dense.

Let $X\in\mathcal R$ and $\lambda_0\in B$. Take the disks $A_1,A_2$
and the neighborhoods $B_0$, $\mathcal N_0$ of Lemma~\ref{twodiscs}. In the
interior of the disk $A_i$ choose a pole $p_i$ from our set.
The complement of the interior of $A_i$ is a compact set in the chart with
pole $p_i$, so it lies in the disk of some integer radius $R_i$ of this
chart. Since $X\in\mathcal U(p_i,R_i)$, there are a neighborhood
$\mathcal N_i$ of the family $X$ and a number $M_i$ as in the definition of
this set.

Let $Y\in\mathcal N_0\cap\mathcal N_1\cap\mathcal N_2$ and
$\lambda\in B_0$. Let us show that the field $Y_\lambda$ has at most
$M_1+M_2$ periodic orbits. Suppose there are more. Every periodic
orbit misses at least one of the disks $A_1,A_2$ and therefore lies
entirely in the disk of radius $R_1$ of the first chart or in the disk of
radius $R_2$ of the second. Hence for some $i$ there are $M_i+1$ periodic
orbits in the disk of radius $R_i$ of the chart with pole $p_i$. By
Lemma~\ref{hyper}, $\mathcal N_i$ contains a family for which these curves
are hyperbolic periodic orbits of the fiber over $\lambda$. This contradicts
the choice of $\mathcal N_i$ and $M_i$.

Thus every point $\lambda_0$ has a neighborhood in $B$, and the family $X$
has a neighborhood in $\mathcal F(B)$, with a common bound on the number of
periodic orbits. Choose a finite subcover of the base from the neighborhoods
of the points, intersect the corresponding neighborhoods of the family $X$,
and take the largest of the bounds. We obtain a neighborhood $\mathcal N(X)$
and a number $M(X)$ such that for all $Y\in\mathcal N(X)$ and $\lambda\in B$
the field $Y_\lambda$ has at most $M(X)$ periodic orbits.

Set
\[
 \mathcal U_B=\bigcup_{X\in\mathcal R}\mathcal N(X).
\]
This set is open and contains the dense set $\mathcal R$.
Every family $V\in\mathcal U_B$ lies in some neighborhood
$\mathcal N(X)$. This neighborhood serves as the neighborhood $\mathcal O$ of
Theorem~\ref{reduction}, with the bound $M=M(X)$.
\end{proof}

\begin{rem}\label{rem:allorbits}
The proof of Proposition~\ref{transfer} applies to all periodic orbits,
isolated or not. Thus the
number $M$ bounds the number of all periodic orbits of the field $Y_\lambda$,
not only of the limit cycles. In particular, the fields of the families in
$\mathcal U_B$ have no annuli filled with periodic orbits.
\end{rem}

\subsection{Jets of the marked field}\label{sub:jets}
We use the following lemma in Sections~\ref{final} and~\ref{poly}. Recall
that $E_{D,d}$ denotes the subspace of polynomial fields of degree at most
$d$ all of whose coefficients of degree less than $D$ vanish.

\begin{lem}[Jets of the marked field]\label{jetopen}
Let $d\ge D$. The map from $\mathcal V_D$ to $E_{D,d}$ that assigns to
a family $V$ the jet $T^d_0F_*$ of its marked field is continuous and takes
open sets to open subsets of $E_{D,d}$.
\end{lem}
\begin{proof}
The jet $T^d_0F_*$ lies in $E_{D,d}$ because $J_V(a_*(V))=0$.
Continuity of the map follows from the continuous dependence of the point
$a_*(V)$ and of the finite jets of the marked field on $V$, which was
verified in Remark~\ref{rem:VD}.

Let us prove openness. Let $V\in\mathcal V_D$ and $p\in E_{D,d}$. Fix
a smooth function $\chi$ on the phase chart, equal to one near the origin and
with compact support in the chart, and a smooth function $\psi$ on the torus,
equal to one near the point $a_*(V)$ and supported in the parameter chart. Set
$V'_a=V_a+\psi(a)\,\chi\,p$. For every $a$ the jet of order
$D-1$ of the added field at the origin vanishes. Hence $J_{V'}=J_V$ and
$a_*(V')=a_*(V)$. The marked
field of the family $V'$ equals $F_*+\chi p$, and its jet of order $d$ at the
origin equals $T^d_0F_*+p$.

As the coefficients of the polynomial $p$ tend to
zero, the added term tends to zero in every $C^h$ norm. Hence the family $V'$
lies in any given neighborhood of the family $V$, in particular
in $\mathcal V_D$, provided the coefficients of $p$ are sufficiently small.
Consequently, the image of every neighborhood of the family $V$ contains
a neighborhood of the point $T^d_0F_*$ in $E_{D,d}$.
\end{proof}

%% file: figures/fig-scales.tex
\begin{tikzpicture}
  \fill[gray!12] (0,0) circle (1.9);
  \draw[aux] (0,0) circle (1.9);
  \draw[aux] (0,0) circle (1.4);
  \draw[aux] (0,0) circle (0.9);
  \node[lbl] at (0,0) {$K_0$};
  \node[lbl] at (0,1.15) {$K_1$};
  \node[lbl] at (0,1.65) {$K_2$};
  \node[lbl,align=center] at (0,-2.55)
    {chart $z$:\quad $Z_{\epsilon,\lambda}\approx P_\lambda+cH_*$ on $K_2$};
  \draw[aux] (6.1,-1.9) rectangle (10.9,1.9);
  \node[lbl,anchor=north east] at (10.85,1.85) {$K^+$};
  \draw[aux] (8.5,0) circle (1.55);
  \node[lbl] at (8.5,1.22) {$U$};
  \fill[gray!12] (8.5,0) circle (0.3);
  \draw[aux] (8.5,0) circle (0.3);
  \draw[aux] (8.5,0) circle (0.221);
  \draw[aux] (8.5,0) circle (0.142);
  \draw[aux] (8.70,-0.24) -- (8.92,-0.58);
  \node[lbl,anchor=north west,inner sep=1pt] at (8.86,-0.56) {$\epsilon K_2$};
  \node[lbl,align=center] at (8.5,-2.55)
    {chart $x$:\quad $Y_{\epsilon,\lambda}\approx F_*$ on $K^+$};
  \draw[aux,densely dotted] (0,1.9) -- (8.5,0.3);
  \draw[aux,densely dotted] (0,-1.9) -- (8.5,-0.3);
  \draw[->,line width=0.6pt] (2.5,0) -- (5.5,0);
  \node[lbl,above] at (4.0,0.02) {$x=\epsilon z$};
\end{tikzpicture}

%% file: figures/fig-twodisks.tex
\begin{tikzpicture}
  \fill[gray!14] (0,0.78) rectangle (7.4,1.22);
  \fill[gray!14] (0,2.18) rectangle (7.4,2.62);
  \draw[aux] (0,0) rectangle (7.4,3.4);
  \foreach \y in {0.36,1.0,1.7,2.4,3.04}
    \draw[thinorbit,midarrow=0.22,midarrow=0.80] (0,\y) -- (7.4,\y);
  \draw[aux] (3.7,0.12) -- (3.7,3.28);
  \node[lbl,above] at (3.7,3.4) {$\Sigma$};
  \draw[line width=1.7pt] (3.7,0.45) -- (3.7,1.55);
  \draw[line width=1.7pt] (3.7,1.85) -- (3.7,2.95);
  \draw[orbit,fill=gray!45] (3.7,1.0) circle (0.22);
  \draw[orbit,fill=gray!45] (3.7,2.4) circle (0.22);
  \node[lbl,anchor=south west,inner sep=1.5pt] at (3.92,1.02) {$A_1$};
  \node[lbl,anchor=south west,inner sep=1.5pt] at (3.92,2.42) {$A_2$};
\end{tikzpicture}

%% file: sections/03-variations.tex
\section{Polynomial variations of smooth passages}\label{var}

In this section we prove two uniform properties of fields close to the marked
field; the deformation of \sect{neutral} uses both. By
Theorem~\ref{variation}, the first variations of finitely many observations
along orbit arcs in a direction $WZ$, where $W$ is a polynomial weight,
coincide with the variations in a direction $WQ$, where $Q$ is a polynomial
field of bounded degree whose coefficients are bounded in terms of a norm of
$Z$. By
Proposition~\ref{graphs}, every periodic orbit is cut into a bounded number
of regular graphs.

\subsection{Observations on a single fiber}\label{sub:observations}

We return to the auxiliary family of \sect{red}.
In this section we use Grigoriev's theorem~\cite[Theorem~A]{G}
on the restriction of a single generic smooth function to a cube
and Fratarcangeli's theorem~\cite[Theorem~1.8]{F} on formulas with successive
Rolle leaves. From the latter we need a uniform bound on the number of
components for a fixed formula and variable admissible leaves.
First we fix a structure for a given family; later we pass to open bounds by
means of the Baire theorem.

Let us recall the notions used. In an o-minimal expansion of the real
field every definable subset of the line is a finite union of
points and intervals. We allow real parameters. A Rolle leaf
of a nonsingular Pfaffian form on an open set is a connected integral
manifold of codimension one that is relatively closed in this set
(such a manifold is automatically maximal) and has the Rolle
property~\cite[Definition~1.4]{F}: every connected one-dimensional curve of
class $C^1$ in the domain either meets the leaf at most once or is somewhere
tangent to the kernel of the form. In the examples below we verify a stronger
property: every smooth curve in
the domain with endpoints on the
leaf has a tangent vector in the kernel of the form at some interior
point. When leaves are added successively, the form for the next leaf may
use the predicates added earlier.

We work in a small open phase square \(K\) whose closure
lies in the interior of a larger closed square \(K^+\), and in a parameter
box with the same margin. We assume that the boxes are chosen near the origins
of the corresponding charts. If necessary, we shrink $\mathcal V_D$ so that
all the marked parameters remain inside the chosen box. The square $K^+$
serves as the rectangle of Theorem~\ref{local} and of the sequential form of
the local problem (Remark~\ref{rem:sequential}). In Sections~\ref{neutral}
and~\ref{rings} all norms of
fields and the convergence of sequences of fields refer to it. As in
\sect{red}, we assume that fields on $K^+$ are smooth up to the
boundary.

\begin{defn}[Format]\label{def:format}
A format is a triple of nonnegative integers $(n,r,w)$. The number $n$
bounds the number of arcs and the number of marked points, the number $r$
the orders of the jets, and the number $w$ the degree of the weight. The
format is specified before a fiber and particular arcs are chosen. Below we
also call a format a set of bounds.
\end{defn}

\begin{defn}[Passage]\label{def:passage}
Let $X$ be a smooth field on $K^+$. A \emph{passage} of the field $X$ is
a compact arc of an orbit of the
field $X$ that lies in $K$ and is a regular graph over one of the axes
(Definition~\ref{def:graph}), together with two lines transverse
to the field: the \emph{input transversal} through the beginning of the arc
and the
\emph{output transversal} through its end. Regular coordinates are chosen on
the
transversals. The beginning of the arc is called the \emph{marked input}. The
\emph{passage map} assigns to a point of the input transversal close to the
marked
input the point where its trajectory meets the output transversal near the
end of the arc.
\end{defn}

\begin{defn}[Configuration and observations]\label{def:config}
Let $X$ be a smooth field on $K^+$. A \emph{configuration} of format
$(n,r,w)$ on
the field $X$ consists of at most $n$ passages of the field $X$ and at most
$n$ marked points in $K$.
The \emph{observations} of a configuration are the following numbers. For each
passage these are the value of the passage map at the marked input and its
derivatives with respect to the input coordinate up to order $r$. For each
marked point these are the coefficients of the jet of order $r$ of the field
$X$ at this point.
\end{defn}

\begin{defn}[First variation]\label{def:firstvar}
An observation
is regarded as a function of the field: when the field changes, the
transversals, the marked inputs and the marked points stay in place, and the
passage map is continued as a local branch of the crossing with the output
transversal. The \emph{first variation} of an observation $A$ in the
direction of
a field $Z$ is the derivative
\[
 DA_X[Z]=\left.\frac{d}{dt}A(X+tZ)\right|_{t=0}.
\]
\end{defn}

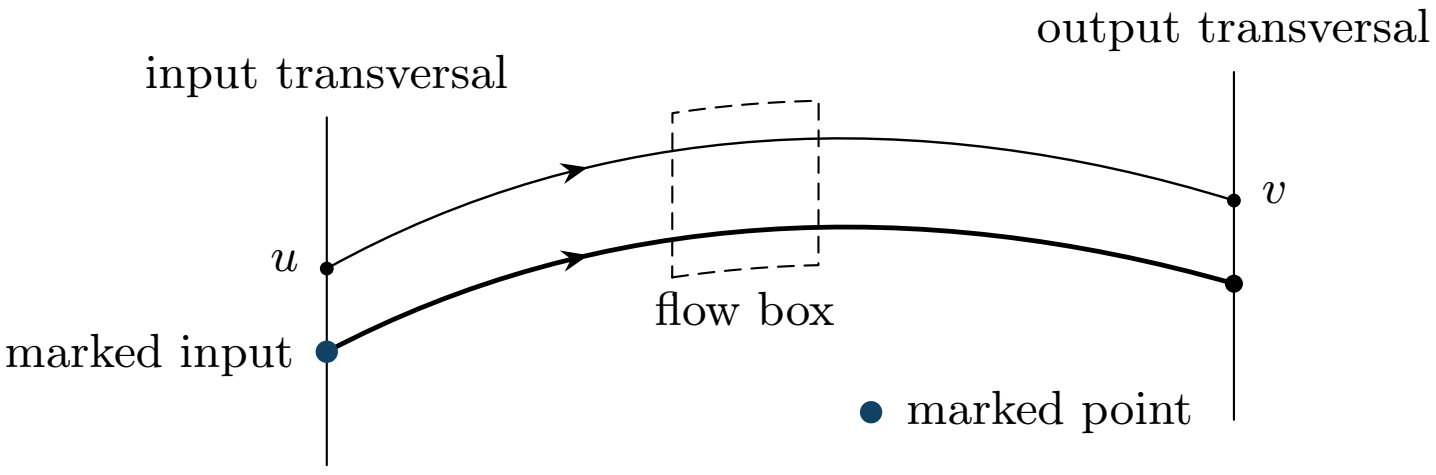
\begin{figure}[ht]
\centering
\input{figures/fig-passage}
\caption{A passage and a marked point of a configuration. The passage map
takes a point $u$ of the input transversal near the marked input to the point
$v$ where its trajectory meets the output transversal. The dashed box is a flow
box that the arc visits once. In the part on independence of
Theorem~\ref{variation} it must also avoid the other arcs and the marked
points.}
\label{fig:passage}
\end{figure}

Figure~\ref{fig:passage} shows a passage with its transversals, a marked
point, and a flow box of the kind required in the second part of the
following theorem.

\begin{thm}[Simultaneous variations]\label{variation}
For a generic family $V\in\mathcal V_D$ and each format $(n,r,w)$
there exist an open neighborhood of the family $V$
in $\mathcal F(\mathbb T^q)$ and numbers \(D_0,s,C\) with the following
properties. Let $X$ be the fiber of any family in this neighborhood over any
point of the parameter box, let a configuration of format
$(n,r,w)$ be given on the field $X$, and let \(W\) be a scalar polynomial of
degree at most $w$.
\begin{enumerate}
\item \emph{Reproduction.} For every smooth field \(Z\) on $K^+$
there is a polynomial field $Q$ such that
\[
 \deg Q\le D_0,\qquad |\operatorname{coeff} Q|\le C\|Z\|_{C^s(K^+)} ,
\]
and the first variations of all the observations of the configuration in the
directions \(WZ\) and \(WQ\) coincide.
\item \emph{Independence.} Suppose that each arc of the configuration
has an interior flow box which this arc visits once
and which is disjoint from the other arcs and from the marked points, and
that \(W\ne0\) in these boxes and at the marked points. Write each
observation, including the values of order zero, once. Then the linear map
that assigns to a smooth field $Z$ the collection of the first variations of
all the observations in the direction $WZ$ is surjective.
\end{enumerate}
\end{thm}

\begin{rem}[On the statement of Theorem~\ref{variation}]\label{rem:variation}
The numbers $D_0,s,C$ depend only on the family and the format. They do not
depend on the fiber, on the distances between the arcs, on the durations of
the passages, or on the coefficients of $W$. The fiber is arbitrary, but it
is the same for the whole configuration. In the part on reproduction,
coinciding arcs and linear dependences between the observations are allowed,
and only the degree of $W$ is restricted, so $W=0$ is also admitted. The
polynomial $Q$ is chosen after the configuration, the weight $W$ and the
field $Z$; it may depend on all of them.

Each passage refers to a single marked input. If there are several inputs on
one transversal, we include the corresponding
arcs in the configuration. The passage map is a local branch of the crossing
near the
finite time of traversal of the arc. This crossing need not be the first
crossing of the trajectory with the
extended transversal. Instead of
lines one may take any smooth transversals, provided the observations are
taken in fixed coordinates on them. In the part on independence the condition
on the boxes refers to all the arcs of the configuration at once, and
coinciding point observations are written once.
\end{rem}

We prove the theorem in Section~\ref{varproof}. The proof relies on
Lemma~\ref{mom}, which bounds a signed measure in terms of its moments and is
proved in Section~\ref{moments}. In Section~\ref{fieldnbhd},
Corollary~\ref{fieldcor} replaces the
neighborhoods of the family in Theorem~\ref{variation} and
Proposition~\ref{graphs} by neighborhoods of the marked field in
finite norms.

\subsection{Bounding a signed measure in terms of its moments}\label{moments}
The analytic basis of Theorem~\ref{variation} is the following lemma. It
bounds the value of a signed measure on a smooth function in terms of the
moments of the measure of bounded order. Instead of a bound on the total
variation of the measure, the lemma assumes
that for all one-dimensional projections of the measure the distribution
function changes sign a bounded number of times. In the proof of
Theorem~\ref{variation} the measure is a linear combination of first
variations of observations, regarded as a functional of the test field, and
Lemma~\ref{signs} derives the condition on the sign changes from the bounds
for Rolle leaves. The lemma itself does not use definability; definability is
used only to
verify its hypothesis, in Lemma~\ref{signs}.

\begin{lem}[Moment bound]\label{mom}
Let $\mu$ be a finite real signed measure on $\overline K$,
and let $\overline K$ lie in the disk of radius $R$ centered at the origin.
For a unit vector $e$ denote by $\nu_e$ the image of the measure $\mu$ under
the projection $z\mapsto e\cdot z$ and set
\[
 G_e(t)=\nu_e((-\infty,t])-\nu_e(\mathbb R)\,\mathbf 1_{[0,\infty)}(t).
\]
Let $\sigma\ge0$ be an integer. Suppose that for each $e$ there are
$m\le\sigma$ points $t_1<\cdots<t_m$ of the interval $[-R,R]$ such that the
function $G_e(t)\prod_{j=1}^m(t-t_j)$ is almost everywhere nonnegative or
almost everywhere nonpositive. Set $D_0=\sigma+1$ and
$E=\max_{|\alpha|\le D_0}|\mu(z^\alpha)|$. Then for every function
$g\in C^{D_0+3}(K^+)$
\begin{equation}\label{eq:mom}
|\mu(g)|\le C E\|g\|_{C^{D_0+3}(K^+)} .
\end{equation}
The constant $C$ depends only on $K$, $K^+$ and $\sigma$.
\end{lem}

\begin{proof}
Fix $e$ and write $\nu=\nu_e$, $G=G_e$. The binomial formula gives
$|\int t^j\,d\nu|\le
C E$ for $0\le j\le D_0$, independently of $e$. By integration by parts for
a compactly supported function of bounded variation,
\[
\int t^kG(t)\,dt=-\frac{1}{k+1}\int t^{k+1}\,d\nu(t),
\qquad 0\le k\le\sigma.
\]
The contribution of $\delta_0$ here is zero.

Let $t_1<\cdots<t_m$, $m\le\sigma$, be the points from the hypothesis of the
lemma, and let $p(t)=\prod_{j=1}^m(t-t_j)$. The coefficients of $p$ are
bounded in terms of the size of the common interval and $\sigma$. Since $pG$
has one weak sign almost everywhere, $\int|pG|=|\int pG|\le C E$.

For $g\in C^\sigma([-R,R])$ the interpolant $I$ of degree $<m$ at these
points has coefficients $\le
C\|g\|_{C^\sigma}$. In the Newton basis this follows from the bound of
divided differences in terms of derivatives, even if the nodes almost
coincide: order $j$
gives the upper bound $\sup|g^{(j)}|/j!$, so the denominators of the divided
differences do not lead to
a dependence on the minimal distance between the nodes. The change to the
monomial basis is bounded on a compact
interval. Moreover,
$|g-I|\le C\|g\|_{C^\sigma}|p|$: for the remainder we apply the same argument
with the added node $t$, and
if it coincides with
a previous
node, the remainder is zero. For $m=0$ we take $I=0$, $p=1$. Hence
\[
|\int gG|\le |\int IG|+\int|g-I||G|
\le C E\|g\|_{C^\sigma}.
\]
For a complex test function we apply the bound
to both parts.

For $\phi(t)=\exp(-i\rho t)$, integration by parts
for the measure $\nu-\nu(1)\delta_0$ of zero total mass gives
\[
 \widehat\mu(\rho e)=\nu(1)\phi(0)-\int \phi'(t)G(t)\,dt.
\]
Here $\nu(1)$ denotes the signed total mass, and
$|\nu(1)|=|\mu(1)|\le E$. Applying the bound to the derivative of the
exponential gives
\(|\widehat\mu(\rho e)|\le CE(1+|\rho|)^{D_0}\).

After multiplying the test function by a fixed cutoff function equal to one
near \(\overline K\) and supported in the interior of $K^+$,
we use the decay of the Fourier transform of the extended test function
at the rate $(1+|\xi|)^{-D_0-3}$. For this decay it suffices to integrate by
parts $D_0+3$ times
in the coordinate with $|\xi_j|\ge|\xi|/\sqrt2$, and for $|\xi|<1$
to use the bound in terms of the volume of the support. After multiplication
by the bound for
$\widehat\mu$ there remains the factor
$(1+|\xi|)^{-3}$, which is integrable in dimension two. The interchange of
the integrals is legitimate for each fixed finite measure. The Fourier
inversion formula now gives
\[
 |\mu(g)|\le CE\|g\|_{C^{D_0+3}(K^+)} ,
\]
which is~\eqref{eq:mom}.
\end{proof}

\begin{rem}[Sharpness of Lemma~\ref{mom}]\label{rem:mom}
The bound on the number of sign changes in Lemma~\ref{mom} is essential. The
measure
\[
 \sum_{j=0}^{m+1}(-1)^j\binom{m+1}{j}\delta_{j/(m+1)}
\]
is nonzero and annihilates all monomials of degree $\le m$, being
a difference of order $m+1$. Hence an arbitrary signed measure, even on an
interval, cannot be bounded in
terms of moments fixed in advance. An affine change places the interval
$[0,1]$ in $\overline K$. The distribution function of this measure has
exactly $m$ sign changes. Hence the example also shows that the order
$D_0=\sigma+1$ in the lemma cannot be replaced by $\sigma$.
\end{rem}

\subsection{Proof of Theorem~\ref{variation}}\label{varproof}
We now prove Theorem~\ref{variation}. The proof uses Lemma~\ref{mom} and the
results of~\cite{G} and~\cite{F} quoted at the beginning of this section.
First we prove the bound on a residual set of families by means of
definability. After writing the bound as an inequality for all linear
combinations of
observations, we pass to an open neighborhood.

We divide the argument into eight lemmas. Lemma~\ref{definable} constructs,
for a residual set of
families, an o-minimal structure in which both
components of the family are definable together with the parameters.
Lemma~\ref{firstvar} gives formula~\eqref{eq:first} for the first variation
of a passage, and Lemma~\ref{leaves} introduces the orbit arcs as Rolle
leaves. In Lemma~\ref{signs} we apply Fratarcangeli's bound twice. It
shows that a linear combination of variations is a signed measure such that
for all its one-dimensional projections the distribution function changes
sign a bounded number of times. In Lemma~\ref{dual}, Lemma~\ref{mom} gives
the dual
inequality~\eqref{eq:dual}, first for finite differences and in the limit for
jets, and Lemma~\ref{reproduce} obtains the reproducing polynomial from it.
Lemma~\ref{openbounds} carries
inequality~\eqref{eq:dual} over, by the Baire theorem, from the
residual set to an open neighborhood of the family.
Lemma~\ref{independence} proves independence. At the end of the subsection we
deduce the theorem from the lemmas.

\begin{lem}[One structure for both components and the parameters]
\label{definable}
For a residual set of families $V\in\mathcal F(\mathbb T^q)$ the following
holds. The restrictions of the two components of $V$ to the working
phase-parameter box, as functions of the phase point and of the parameter,
are jointly definable in some o-minimal structure. The partial derivatives of
the components in the interior of the box are definable in the same
structure. The structure may depend on the family.
\end{lem}
\begin{proof}
It suffices to use \cite[Theorem~A]{G} for a single
scalar function. Let $\mathcal V$ be the whole space of smooth
families, and $\mathcal H=C^\infty(\mathbb R^{q+2},\mathbb R)$
with the topology of convergence on compact sets with all derivatives,
where $q$ is the dimension of the auxiliary torus.
Place two copies of the working phase-parameter box,
with a margin, inside the unit cube by disjoint affine embeddings.
There are a continuous linear operator $\iota:\mathcal V\to\mathcal H$
that writes the first and the second component, respectively, on the copies,
and $\pi:\mathcal H\to\mathcal V$ that reads these restrictions as
the components of a family on the working box. For both operators
we use fixed smooth cutoff functions outside the required
boxes, followed by extension by zero.

In $\mathcal H$ we take the residual class of~\cite[Proposition~2.9]{G}.
We can impose its countably many transversality conditions along compact
exhaustions of the source and of smooth test submanifolds of the
target. On a pair of compact sets the condition is open by continuity
of the divided differences with the first derivative, and density follows
from the same transversality.

For density in the verification of transversality on a compact set one can
use tensor products of Newton polynomials at the nodes of the divided
differences. In one variable the functional of order $j$ equals one on
the corresponding monic polynomial of degree $j$ and zero on lower
degrees, including the case of coinciding nodes. We obtain full rank in the
tensor product as well. The degrees are bounded by the size of the test. It
suffices to multiply the whole space of these polynomials by one cutoff
function near the compact set of all coordinate combinations of the nodes and
to apply parametric transversality, as in~\cite[Proposition~2.9]{G}.
The cutoff makes the perturbations admissible in the topology used.
Hence the indicated topology
on $\mathcal H$ suffices.

We pass from scalar functions to families on the product of the spaces
$\mathcal V$ and $\mathcal H$. By a shift we mean
a homeomorphism of the product whose inverse is the shift of the opposite
sign. First we show that the preimage of the class of scalar functions under
$(V,h)\mapsto h+\iota V$ is residual: the shift of the second coordinate
$(V,h)\mapsto(V,h+\iota V)$ takes this preimage to a product with a residual
set.
Thus for a residual set of pairs $(V,h)$
the function $h+\iota V$ satisfies the conclusion of~\cite[Theorem~A]{G}.
Both components of $V+\pi h$ on the working
box are then definable in one o-minimal structure as two
affine restrictions of this function: the family
$V+\pi h$ on the working box is read off from two copies of one good
scalar function. This
removes the need to intersect two o-minimal structures obtained beforehand.
The cutoff functions need not be definable.

The shift of the first coordinate $(V,h)\mapsto(V+\pi h,h)$ is also
a homeomorphism. The spaces $\mathcal V$ and $\mathcal H$ are separable and
metrizable, and by the Kuratowski--Ulam theorem, for a residual set of first
coordinates the good sections are residual, in particular nonempty.
Hence such a representation exists for a residual set of resulting
families, and the derivatives in the interior are definable as well.
\end{proof}

In what follows we intersect the residual set of Lemma~\ref{definable} with
the open neighborhood $\mathcal V_D$.

\begin{lem}[First variation of a passage]\label{firstvar}
Let $X$ be a smooth field, let $\gamma(t)$, $0\le t\le T$, be an arc of one
of its orbits that starts on an input transversal and ends on an output
transversal, and let the output transversal be parametrized as $s_1(v)$ in
a local coordinate $v$. Let $W$ be a smooth function and $Z$ a smooth field.
For a fixed input, the first variation $\delta v$ of the output coordinate in
the direction $WZ$ equals
\begin{equation}\label{eq:first}
\delta v=\frac{J(T)}{\det(X(\gamma(T)),s_1'(v))}
\int_0^T J(t)^{-1} W(\gamma(t))\det(X(\gamma(t)),Z(\gamma(t)))\,dt ,
\end{equation}
where
\[
 J(t)=\exp\int_0^t\operatorname{div}X(\gamma(\tau))\,d\tau .
\]
\end{lem}
\begin{proof}
For a fixed input the variation $\zeta$ of the solution
solves
\[
 \dot\zeta=DX\,\zeta+WZ,\qquad \zeta(0)=0 .
\]
For $\omega=\det(X,\zeta)$ the identity
$\det(Au,v)+\det(u,Av)=\operatorname{tr}(A)\det(u,v)$ gives
\[\omega'=(\operatorname{div}X)\,\omega+W\det(X,Z).\]
At the
moment $T$ of the crossing we have
\[
 s_1'(v)\,\delta v=\zeta(T)+X(\gamma(T))\,\delta T .
\]
Taking the determinant with $X(\gamma(T))$
eliminates $\delta T$. We obtain~\eqref{eq:first}.
\end{proof}

In formula~\eqref{eq:first}, $v$ denotes the output coordinate; we recover
the dependence on the input when passing to differences. Transversality
ensures that the denominator does not vanish, without a common lower bound.
The output transversal may be an arbitrary smooth transverse curve: it enters
the formula only through scalars at the endpoint. For negative time we include
the corresponding sign in the factor.

Next we describe how the orbit arcs enter the formulas to which we
apply~\cite[Theorem~1.8]{F}. That theorem concerns a fixed finite list of
formulas. Each next
predicate is
interpreted by a Rolle leaf of a nonsingular $C^1$ form on an open set
defined with the use of the predicates already introduced. For the resulting
set the number of components is bounded independently of the choice of
admissible leaves. Since each orbit is introduced by its own leaf, the family
of all orbits
need not be definable. We name all the variable real parameters (the point of
the base, the endpoints of the intervals, the coordinates of the direction of
projection, the coefficients of the weight and of the linear combination, the
prefactors) by separate point leaves of the form \(dt\) on the line and
introduce these leaves first. Only in this way do the formulas remain
fixed and the bound of~\cite[Theorem~1.8]{F} uniform in these numbers.

\begin{lem}[Arcs and weights as Rolle leaves]\label{leaves}
Let \(X\) be a fiber, over a point of the parameter box, of a family of the
residual set of Lemma~\ref{definable}, and let $y=g(x)$ be a regular graph of
the field $X$ over the $x$-axis, taken with its endpoints removed.
\begin{enumerate}
\item Let the domain be the set of points of the strip over the
interval of the arc, in the interior of $K^+$, at which $X_1\ne0$. This
domain is an open set defined by means of the components of the family and
of the named parameters, the form \(X_1\,dy-X_2\,dx\) is nonsingular on it,
and the graph is a Rolle leaf of this form in this domain.
\item Set
\[
 a(x)=\frac{\operatorname{div}X(x,g(x))}{X_1(x,g(x))} .
\]
Once the graph has been introduced as a predicate, the function $a$ is
definable on its base by means of the predicates already introduced. The
weight \(\kappa=J^{-1}\) over the graph, where $J$ is the function of
Lemma~\ref{firstvar}, is a Rolle leaf of the nonsingular form
$d\kappa+a(x)\kappa\,dx$ on the product of the base with the line. It is
again a graph over the whole open interval.
\end{enumerate}
For graphs over the $y$-axis the same holds with the indices interchanged.
\end{lem}
\begin{proof}
In the open strip over the interval of the arc,
restricted by the condition that the longitudinal component \(X_1\) is
nonzero, the graph is closed relative to the domain, maximal by uniqueness,
and separates the regions above and below it.
In~\cite[Definition~1.7]{F} the form normal to the leaf is used; here this is
\(X_1\,dy-X_2\,dx\).

Let us verify the Rolle property.
In~\cite[Definitions~1.3 and~1.4]{F} the connectedness of a test
curve is understood in the sense of definability in $\mathbb R_{\rm proj}$.
Here this is sufficient. The connected components of an embedded
one-dimensional manifold are open and closed in it, they are Borel
and hence definable in this structure, as are the smooth graphs used.
On a connected curve we choose an orientation.

Let a smooth curve $C$ in the domain
be everywhere transverse to the field. Then the sign of transversality is
constant. The sign
of a crossing of the curve $C$ with the graph equals the sign of the ratio
$\det(X,C')/X_1$: the numerator keeps its sign on a connected
curve everywhere transverse to the field, and the denominator keeps its sign
on the graph. Hence all the intersections with the graph go in the same
direction.
On the other hand, for a graph $y=g(x)$ the sign of an intersection equals,
up to
the constant sign of the longitudinal velocity, the sign of the derivative of
$y-g(x)$ along the curve at the point of intersection, and two consecutive
simple zeros require opposite signs. So the curve cannot cross the graph
twice. This also explains why relative closedness in the open strip suffices,
and
completes the proof of the first assertion.

For the second assertion, recall that $J(t)=\exp\int_0^t\operatorname{div}X$
along the arc and that $dt=dx/X_1$ on the graph, so that
\(d\kappa/dx=-(\operatorname{div}X/X_1)\kappa\). As soon as the graph
$y=g(x)$ has been introduced, the smooth
function $a$ is definable on its base. On the product of the base with the line
the form $d\kappa+a(x)\kappa\,dx$ is nonsingular because of
the unit coefficient of $d\kappa$. The form for the weight uses only the graph
introduced before it, and the
limiting values of $\kappa$ at the endpoints are not needed; this agrees with
the order of the predicates in~\cite[Theorem~1.8]{F}. Maximality in the strip,
closedness and
the Rolle condition follow by the same graph argument as for the first
assertion. This proves the second assertion.
\end{proof}

\begin{lem}[Sign changes]\label{signs}
Let $V$ be a family of the residual set of Lemma~\ref{definable}, and let
integers $n,w\ge0$ be given. Then there is an integer $\sigma$, depending
only on the family and on $n$ and $w$, with the following property. Let $X$
be the fiber of the family $V$ over a point of the parameter box, let
a configuration of format $(n,0,w)$ be given on $X$, and let $W$ be
a polynomial of degree at most $w$. Denote by $A$ the operator that assigns
to a smooth field $Z=(Z_1,Z_2)$ on $K^+$ the vector of the first variations
of all the observations of the configuration in the direction $WZ$. For
a real column $c$ define the functionals $\mu_1,\mu_2$ by the equality
\[
 c^TAZ=\mu_1(Z_1)+\mu_2(Z_2) .
\]
Then $\mu_1$ and $\mu_2$ are finite signed measures on $\overline K$, and for
each of them and for every unit vector $e$ the function $G_e$ satisfies the
hypothesis of Lemma~\ref{mom} with the number $\sigma$.
\end{lem}
\begin{proof}
Take one component of \(Z\). By formula~\eqref{eq:first} of
Lemma~\ref{firstvar} and the equality
$\det(X,Z)=X_1Z_2-X_2Z_1$, any linear combination
of a bounded number of the functionals~\eqref{eq:first}, with weighted
point values added, is a finite signed measure \(\mu\): it is a sum of
measures on the arcs, with
densities proportional to $J^{-1}WX_2$ for the component $Z_1$ and to
$J^{-1}WX_1$ for the component $Z_2$, and of
point masses.
When projecting to an arbitrary unit direction \(e\), we divide
the arcs according to the sign of \(e\cdot X\). By~\cite[Theorem~1.8]{F},
applied with the arcs as the leaves of Lemma~\ref{leaves},
the number of parts is bounded.
A constant projection gives an atom of arbitrary mass; on strictly
monotone parts the density is the corresponding coefficient of the
integrand divided by \(|e\cdot X|\). We name the prefactor by a number.

After the first bound on the number of parts we name their endpoints by real
parameters. On each open part there is a unique preimage over the projection,
determined by membership in the arc and a linear equality. Outside the
interval of the projection we extend the contribution by zero. Hence the sum
of the densities over all inverse branches is given by a fixed formula with
these leaves and parameters.

Growth of the density
near an endpoint is allowed; it is integrable by the change of variable on
the given finite arc. On intervals of zero speed the projection is constant,
and isolated points of zero speed have zero time measure.
Thus the singular part consists only of the atoms mentioned.
Their masses and the scalar factors may depend on unnamed integrals, and the
formula admits arbitrary values of these numbers.

On a monotone branch with inverse point $z_i(u)$
the contribution to the density has the form
\[
 c_i\,\kappa_i(z_i(u))W(z_i(u))
 \frac{\pm X_j(z_i(u))}{|e\cdot X(z_i(u))|}.
\]
Here $\kappa_i$ is the weight of Lemma~\ref{leaves} on the $i$-th arc, and
$j$ is chosen according to the component of the test field under
consideration. The factor $c_i$ includes the endpoint determinant and the
coefficient of the linear combination. We may use different predicates for
different branches, because the first application of the theorem has already
bounded their number. In the second application we fix the list of formulas
anew. First we introduce all the scalars, including the endpoints of the
pieces, then the graphs, and only after them the weights, as in
Lemma~\ref{leaves}. If there are fewer
branches, we take one of the finitely many shortened lists. In this way the
three sign conditions on the sum are formulas of bounded complexity,
even when the densities almost completely cancel one another.

By the same theorem the number of components of each sign of the sum of the
densities is bounded. Let \(\nu\) be the image of the measure, let $\nu(1)$
denote its signed total mass, and let $G(t)=(\nu-\nu(1)\delta_0)((-\infty,t])$
be the distribution function of the measure \(\nu-\nu(1)\delta_0\). Between
the atoms
and the boundaries of the sets where the density has constant sign, the
function $G$ is monotone. Monotonicity on $M$ intervals, between which jumps
are possible, gives at most $2M$ essential sign changes. Therefore $G$ has
a bounded number \(\sigma\) of sign changes, up to isolated values;
definability of the antiderivative $G$ is not needed. Isolated values at the
jump points do not affect integrals with respect to $dt$. For a purely atomic
projection $G$ is piecewise constant, and when the projections of several arcs
coincide, we use their total density.

All the supports lie in one interval $[-R,R]$ containing zero. The number
$\sigma$ depends only on the family, the format and the number of terms of the
linear combination, and the number of terms is bounded by the number of
observations of a configuration of format $(n,0,w)$. Thus for each unit vector
$e$ the function $G=G_e$ satisfies the hypothesis of Lemma~\ref{mom} with
a number $\sigma$ that depends only on the family and on $n$ and $w$.
\end{proof}

\begin{lem}[Dual inequality]\label{dual}
Let $V$ be a family of the residual set of Lemma~\ref{definable}, and let
$(n,r,w)$ be a format. Then there are integers $D_0$, $s=D_0+3$ and $C$ with
the following property. Let $X$ be the fiber of the family $V$ over a point
of the parameter box, let a configuration of format $(n,r,w)$ be given
on $X$, and let $W$ be a polynomial of degree at most $w$. Denote by $A$ the
operator that assigns to a smooth field $Z$ on $K^+$ the vector of the first
variations of all the observations of the configuration in the direction
$WZ$, and by $M$ the matrix whose columns are the values of $A$ on the fields
$z^\alpha e_j$ with $|\alpha|\le D_0$ and $j=1,2$. Then for every smooth
field $Z$ on $K^+$ and every real column $c$
\begin{equation}\label{eq:dual}
|c^TAZ|\le C\|Z\|_{C^s}|M^Tc| .
\end{equation}
\end{lem}
\begin{proof}
For the derivative of order $k$ with respect to the input $u$ we use
\[
 h^{-k}\sum_{j=0}^k(-1)^{k-j}\binom{k}{j}\,\delta v(u+jh).
\]
We replace the point derivatives of $WZ$ by analogous tensor differences.
The number of terms is determined by the original bounds before $h$ is
chosen: the differences
are linear combinations of the first variations of values for a configuration
of format
$(n(r+1)^2,0,w)$ composed of shifted passages on the same transversals
and of shifted points.
It is to this enlarged number that we apply the count
of sign changes of Lemma~\ref{signs}, thereby fixing $D_0=\sigma+1$. The
admissible smallness of $h$
depends on each configuration. All the shifted arcs remain regular
graphs, by continuous dependence on a finite time interval. For a fixed
transverse output the dependence is smooth jointly in the input and the
perturbation, so the limit indeed gives the first variation of the input jet.

Let $A_h$ be the operator that assigns to a test field the vector of
differences of first variations, and let the columns of
$M_h$ be its values on the fields $z^\alpha e_j$. For a linear combination
with column $c$ define
the measures $\mu_{h,1},\mu_{h,2}$ by the equality
$c^TA_hZ=\mu_{h,1}(Z_1)+\mu_{h,2}(Z_2)$
for a field $Z=(Z_1,Z_2)$. By Lemma~\ref{signs} they satisfy the hypothesis
of Lemma~\ref{mom}. Substituting $Z=z^\alpha e_j$ shows that the moments of
these
measures are the components of the vector $M_h^Tc$. Applying
Lemma~\ref{mom} separately to the two components, we obtain
\[
|c^T A_h Z|\le C\|Z\|_{C^s}|M_h^Tc|,\qquad s=D_0+3.
\]
Although the coefficients of the differences may grow like $h^{-k}$, the
constant in this inequality does not depend on them.

In the limit, a finite list converges on the left, and on the right it
suffices to consider the same
limit on the finite monomial basis. Since $A$ is the limit of the operators
$A_h$ and $M$ is the limit of the matrices $M_h$, we obtain~\eqref{eq:dual}
for every $c$, and after enlarging the constant we
may take $C$ to be an integer.
\end{proof}

\begin{lem}[Reproducing polynomial]\label{reproduce}
Let $D_0\ge0$ be an integer, let $A$ be a linear map from the space of smooth
fields on $K^+$ to a space
$\mathbb R^k$, and let $M$ be the matrix whose columns are the values of $A$
on the fields $z^\alpha e_j$ with $|\alpha|\le D_0$ and $j=1,2$. Suppose that
for a smooth field $Z$ and numbers $C$ and $s$ inequality~\eqref{eq:dual},
with these $A$, $M$, $C$ and $s$,
holds for every column $c$. Then there is a polynomial field $Q$ of degree at
most $D_0$ such that
\[
 AZ=AQ,\qquad |\operatorname{coeff}Q|\le C\|Z\|_{C^s} .
\]
\end{lem}
\begin{proof}
Consider the linear functional \(M^Tc\mapsto c^TAZ\) on the image of \(M^T\).
It is well defined:
if $M^Tc_1=M^Tc_2$, then the inequality for $c_1-c_2$ gives
$c_1^TAZ=c_2^TAZ$. In particular, the argument remains valid when the rank
of $M$ drops. By~\eqref{eq:dual} and
the representation theorem for linear functionals on a Euclidean
space, this functional is given by a vector $u$ of norm at most
$C\|Z\|_{C^s}$.
The equality $c^TAZ=c^TMu$ for all $c$ means $AZ=Mu$.
The field $Q$ with coefficients $u$ reproduces the whole list at once.
\end{proof}

\begin{lem}[Open bounds]\label{openbounds}
For a generic family $V\in\mathcal V_D$ and each format $(n,r,w)$ there exist
an open neighborhood of the family $V$ in $\mathcal F(\mathbb T^q)$ and
integers $D_0,s,C$ with the following property. Let $X$ be the fiber of any
family in this neighborhood over any point of the parameter box, let
a configuration of format $(n,r,w)$ be given on $X$, and let $W$ be
a polynomial of degree at most $w$. Then inequality~\eqref{eq:dual} holds
for every smooth
field $Z$ on $K^+$ and every column $c$. Here $A$ is the operator of
Lemma~\ref{dual} for this configuration and this $W$, and $M$ is the matrix of its values
on the fields $z^\alpha e_j$ with $|\alpha|\le D_0$ and $j=1,2$, for the
number $D_0$ of the present lemma.
\end{lem}
\begin{proof}
For fixed bounds and integers $D_0,s,C$ we require~\eqref{eq:dual} in all
configurations, including dependent and coinciding ones. A strict violation
has specific witnesses. A nearby family has, on the same fiber, continuations
of all the passages, finite times and transversal crossings. We keep the
inputs, the transversals, the point observations, the test field and the
weights. Coincidence of the outputs with points is not imposed as
a condition. Consequently, violation is an open condition.

The closed
conditions cover a residual set by Lemma~\ref{dual}. In each nonempty open
subset at least one of them has nonempty interior, by Baire: an open subset
of a Baire space is not covered by a countable collection of nowhere dense
closed sets together with a meager set. The union of the interiors is open
and dense. The intersection over the countable collection of original bounds
selects
a generic family. For the given bounds such a family has a neighborhood and
integers $D_0,s,C$ with the required property; they may depend on the
bounds.
\end{proof}

\begin{lem}[Independence]\label{independence}
Let $X$ be a smooth field on $K^+$, let a configuration of format $(n,r,w)$
be given on $X$, and let $W$ be a scalar polynomial.
Suppose that each arc of the configuration
has an interior flow box which this arc visits once
and which is disjoint from the other arcs and from the marked points, and
that \(W\ne0\) in these boxes and at the marked points. Write each
observation, including the values of order zero, once. Then the linear map
that assigns to a smooth field $Z$ the collection of the first variations of
all the observations in the direction $WZ$ is surjective.
\end{lem}
\begin{proof}
By hypothesis, each arc has an interior box, visited once, that
is free of the other arcs and of the point observations, and $W$ is nonzero
there and at the required points. We prescribe the finite jets of the field
arbitrarily by local polynomials
with disjoint cutoff functions, divided by $W$, and then compensate their
influence on the outputs.

In the box of an arc we take
\[
 Z=\chi\,u^j X^\perp/W ,
\]
where the field $X^\perp$
is obtained from $X$ by rotating the vectors through a right angle, $u$ is
the shifted input coordinate, constant along the original
flow, and $\chi\ge0$ is positive on a part of the arc.
Here $\chi$ has compact support inside the
box.
Formula~\eqref{eq:first} gives $u^j a(u)$ with
$a(0)\ne0$, because $\det(X,X^\perp)=|X|^2$. The matrix of values and
derivatives up to order $r$, for
$j=0,\ldots,r$, is triangular with nonzero diagonal.
The entry in the diagonal position of order $j$ is $j!a(0)$. The other rows
are not
affected. One point
component is written only once.

If necessary, we shrink the neighborhoods of the inputs. The compactness of
the other arcs and the separation of the support guarantee that the
neighboring passages, when
their input derivatives are computed, do not see the added term either.
If only
some rows of the jet are required, we first realize the whole jet and then
forget the superfluous coordinates. Thus the map is surjective.
\end{proof}

\begin{proof}[Proof of Theorem~\ref{variation}]
Let $V$ be a generic family of Lemma~\ref{openbounds}, and let $(n,r,w)$ be
a format. Take the neighborhood of the family $V$ and the numbers $D_0,s,C$
of that lemma. Let $X$ be the fiber of a family in this neighborhood over
a point of the parameter box, let a configuration of format $(n,r,w)$ be
given on $X$, and let $W$ be a polynomial of degree at most $w$.

The families of the open neighborhood obtained need not be definable, but
Lemma~\ref{reproduce} does not use definability. By this lemma,
inequality~\eqref{eq:dual} implies that for every smooth field $Z$ on $K^+$
there is a polynomial field
$Q$ of degree at most $D_0$ with coefficients at most $C\|Z\|_{C^s(K^+)}$
such that $AZ=AQ$, that is, the first variations of all the observations in
the directions $WZ$ and $WQ$ coincide. This is the part on reproduction.

The part on independence is Lemma~\ref{independence}. Surjectivity for
smooth directions
carries over to
polynomial ones by the equality of images already proved. This completes the
proof of the theorem.
\end{proof}

\begin{rem}\label{rem:surjective}
Surjectivity alone gives no single bound on the cost of an arbitrary
right-hand side. Such a bound is not needed in \sect{neutral}.
\end{rem}

\subsection{Cutting an arbitrary simple orbit}\label{sub:cutting}
For the continuation of orbits we need one more uniformity.
Here $d/dx$ denotes the total derivative along the graph.
\begin{prop}\label{graphs}
For a generic family $V\in\mathcal V_D$ there exist an open
neighborhood of it in $\mathcal F(\mathbb T^q)$ and a number $L$ with the
following property. Let $X$ be the fiber of any family in this neighborhood
over any point of the parameter box. Then every periodic orbit
of the field $X$ lying in \(K\) can be cut into at most $L$ arcs so
that on each arc, after a choice of the axis, \(|X_1|\ge |X|/\sqrt2\) holds
and the expression
\begin{equation}\label{eq:sign}
\partial_y(X_2/X_1)-2\,d(\log|X|)/dx
\end{equation}
has constant weak sign.
The formulas are written for the $x$-axis. For the $y$-axis the coordinates
are interchanged.
\end{prop}

\begin{rem}\label{rem:sign}
Each arc of Proposition~\ref{graphs} is a regular graph in the sense of
Definition~\ref{def:graph}. The expression~\eqref{eq:sign} will appear
in \sect{neutral} as the coefficient of the linear term
of equation~\eqref{eq:tube} for the deviation of the deformed graph from the
original one. The constancy of its sign will make it possible to integrate
this equation in the direction in which the linear term does not increase the
deviation.
\end{rem}

\begin{proof}[Proof of Proposition~\ref{graphs}]
A simple closed orbit is itself a leaf of the form
$X_1dy-X_2dx$ on the regular part of the square. It is compact, and the Rolle
condition follows from the separation of the plane by a Jordan curve. The
presence of holes in the open domain does not interfere with this.

On a fiber of a definable family we introduce the orbit by a single leaf.
Consider $S=X_1^2-X_2^2$ and the globally smooth numerators $T_1,T_2$. The
first of them equals

\[
T_1=|X|^2(X_1\partial_y X_2-X_2\partial_y X_1)-2X_1\,X\cdot(DX\,X).
\]
For $X_1\ne0$ this is the product of $|X|^2X_1^2$ and the
expression~\eqref{eq:sign}, because $d/dx=X\cdot\nabla/X_1$ along the graph.
In particular,
\[
 \frac{d\log |X|}{dx}=\frac{X\cdot(DX\,X)}{X_1|X|^2}.
\]
For $T_2$ we interchange the axes. Unlike the fraction, the numerator $T_1$
is defined also at the points where $X_1=0$. Hence we can make the partition
before choosing the working axis on each
piece. By~\cite[Theorem~1.8]{F}
the number of components of the strict signs of the three functions is
bounded. Hence the
number of cyclic strict alternations for each test is bounded.

The closedness of the leaf here is relative to the regular part. Every
everywhere transverse oriented curve would have one and the same
sign of crossing. Two crossings are impossible by separation, as in the
proof of Lemma~\ref{twodiscs}. This verifies that the theorem on leaves
applies.

For a fixed integer bound the condition on the alternations on
hyperbolic orbits is closed. A counterexample contains a finite set of
points with strict signs in cyclic order. The orbit and the points continue,
and the order is preserved. Baire gives an open neighborhood with a single
bound. For any simple orbit in it, a finite strict violation can be
transferred to a hyperbolic one, keeping the curve and choosing an
arbitrarily small change of the linear transverse term, as in
Lemma~\ref{hyper}. We obtain a contradiction. Zeros without a change of sign
need not be counted.

On the circle, for each test with both strict signs we take a maximal
alternating sample. Between neighboring points one cannot first meet the
final sign and then the initial one, otherwise two more points could be
inserted. Hence one can make a single cut at a zero, possibly inside an interval
of zeros. If there is one sign, no cut is needed.

The common refinement of
the three partitions has bounded length. On each piece we choose the axis
according to the weak sign of $S$. The longitudinal velocity is $\ge
|X|/\sqrt2>0$ in absolute value, has constant sign, and gives a graph with
a margin. We remove pieces of zero length; the whole circle cannot be a single
such
piece, by the periodicity of the coordinate. Thus the orbit is cut into a
bounded number of arcs with
the required properties.
\end{proof}

\subsection{A neighborhood of the marked field}\label{fieldnbhd}
In Sections~\ref{neutral} and~\ref{rings} we use the two uniform properties
of this section together, and it is convenient to give a name to the
families that have both.

\begin{defn}[Admissible family]\label{def:admissible}
A family $V\in\mathcal V_D$ is called \emph{admissible} if the conclusions of
Theorem~\ref{variation} for all formats and of Proposition~\ref{graphs} hold
for it. In other words, for each format $(n,r,w)$ the family $V$ has an open
neighborhood in $\mathcal F(\mathbb T^q)$ and numbers $D_0,s,C$ with the
two properties of Theorem~\ref{variation}, and it has an open neighborhood
and a number $L$ with the property of Proposition~\ref{graphs}.
\end{defn}

By Theorem~\ref{variation} and Proposition~\ref{graphs}, a generic family
$V\in\mathcal V_D$ is admissible.
These two statements give bounds for the
fibers of all families close to $V$. In Sections~\ref{neutral} and~\ref{rings}
we apply the bounds to individual
fields close to the marked field $F_*$. Such fields do not belong to the
family $V$. The
following statement shows that the bounds apply to them and that closeness
need only be understood in a single finite norm.

\begin{cor}[Neighborhood of the marked field]\label{fieldcor}
Let $V\in\mathcal V_D$ be an admissible family, and let $F_*=V_{a_*(V)}$ be
its marked field.
\begin{enumerate}
\item There exist an integer $h_2\ge0$ and a number $\varepsilon_2>0$ with
the following property. If $X$ is a smooth field on $K^+$
and $\|X-F_*\|_{C^{h_2}(K^+)}<\varepsilon_2$, then the conclusion of
Proposition~\ref{graphs} holds for $X$ with the same number $L$.
\item For each format $(n,r,w)$ there exist an integer $h_3\ge0$ and a number
$\varepsilon_3>0$ with the following property. If $X$ is a smooth field on
$K^+$ and $\|X-F_*\|_{C^{h_3}(K^+)}<\varepsilon_3$, then for every
configuration of format $(n,r,w)$ on $X$ and every polynomial $W$ of degree
at most $w$ both assertions of Theorem~\ref{variation} hold with the same
numbers $D_0,s,C$.
\end{enumerate}
\end{cor}
\begin{proof}
Fix a smooth function $\chi$ on the phase chart, equal to one
in a neighborhood of the closure of $K$ and with compact support in the
interior of $K^+$.
Fix
also a smooth function $\rho$ on the torus, equal to one in a neighborhood of
the point $a_*(V)$ and supported inside the parameter chart. To a smooth
field $X$ on $K^+$ we assign the family
\[
 V^X_a=V_a+\rho(a)\,\chi\,(X-F_*),\qquad a\in\mathbb T^q .
\]
The field $\chi(X-F_*)$ extends by zero to a smooth field on the sphere, so
$V^X\in\mathcal F(\mathbb T^q)$. The fiber of the family $V^X$ over the point
$a_*(V)$ equals $F_*+\chi(X-F_*)$ and coincides with $X$ in a neighborhood of
the closure of $K$. By the Leibniz rule, for every integer $h\ge0$
\[
 \|V^X-V\|_{C^h}\le C_h\|X-F_*\|_{C^h(K^+)} .
\]
The norm on the left is taken jointly in the parameters and the phase
variables, and the constant $C_h$ depends only on $h$, $\chi$, $\rho$ and the
charts in which the norms are taken.

Every open neighborhood of the family $V$ in the $C^\infty$ topology contains
all families $V'$ with $\|V'-V\|_{C^h}<\varepsilon'$, for some
$h$ and $\varepsilon'>0$. Take such $h$ and $\varepsilon'$ for the
neighborhood of Proposition~\ref{graphs} and set $h_2=h$,
$\varepsilon_2=\varepsilon'/C_h$. If
$\|X-F_*\|_{C^{h_2}(K^+)}<\varepsilon_2$, then the family $V^X$ lies in this
neighborhood. The point $a_*(V)$ belongs to the parameter box by the choice
of the boxes at the beginning of the section. Every
periodic orbit of the field $X$ lying in $K$ is a periodic orbit of the fiber
$V^X_{a_*(V)}$, and the two fields coincide in a neighborhood of it. This
gives the first assertion.

We obtain the second assertion in the same way from the neighborhood of
Theorem~\ref{variation} for the given format. A configuration on $X$ is
a configuration on the fiber $V^X_{a_*(V)}$, because its arcs and marked
points lie in $K$. The observations and their first variations are determined
by the restrictions of the field and of the direction of variation to
a neighborhood of the arcs and the marked points. Therefore they are the same
for the two fields, and the part on reproduction carries over to $X$.
Suppose now that the premises of the part on independence hold for $X$. We can
shrink the flow boxes, preserving the properties from these premises,
so that they lie in the neighborhood of the closure of $K$ where
$X$ coincides with the fiber. Then the premises hold also for the fiber
$V^X_{a_*(V)}$, and the map that assigns to a field $Z$ the collection of the
first variations in the direction $WZ$ is the same for
the two fields. Hence the part on independence also carries over to $X$;
together with the
part on reproduction, this proves the second assertion.
\end{proof}

\begin{rem}\label{rem:fieldcor}
In Corollary~\ref{fieldcor} the numbers $h_2$ and $\varepsilon_2$ do not
depend on the format, whereas
$h_3$ and $\varepsilon_3$ do. The field $X$ need not be definable in any
o-minimal structure: the proof uses only the statements of
Theorem~\ref{variation} and Proposition~\ref{graphs}, in which the
bounds already refer to an open neighborhood of the family.
\end{rem}

%% file: figures/fig-passage.tex
\begin{tikzpicture}[declare function={
    bx(\t)=5.4*\t*(1-\t)^2+11.7*\t^2*(1-\t)+6*\t^3;
    arcy(\t)=2.85*\t*(1-\t)^2+3.15*\t^2*(1-\t)+0.45*\t^3;
    neary(\t)=0.55*(1-\t)^3+4.65*\t*(1-\t)^2+4.95*\t^2*(1-\t)+\t^3;}]
  \draw[aux] (0,-0.75) -- (0,1.55);
  \draw[aux] (6,-0.45) -- (6,1.85);
  \node[lbl,above] at (0,1.55) {input transversal};
  \node[lbl,above] at (6,1.85) {output transversal};
  \draw[aux,densely dashed]
    plot[domain=0.40:0.56,samples=20,variable=\t] ({bx(\t)},{arcy(\t)-0.25})
    -- plot[domain=0.56:0.40,samples=20,variable=\t]
      ({bx(\t)},{neary(\t)+0.25}) -- cycle;
  \node[lbl,below] at ({bx(0.48)},{arcy(0.48)-0.27}) {flow box};
  \draw[thinorbit,midarrow=0.30] (0,0.55) .. controls (1.8,1.55) and (3.9,1.65) .. (6,1.0);
  \draw[orbit,midarrow=0.30] (0,0) .. controls (1.8,0.95) and (3.9,1.05) .. (6,0.45);
  \fill[ink] (0,0) circle (2.1pt);
  \fill (6,0.45) circle (1.7pt);
  \fill (0,0.55) circle (1.3pt);
  \fill (6,1.0) circle (1.3pt);
  \node[lbl,left] at (-0.08,-0.02) {marked input};
  \node[lbl,left] at (-0.05,0.6) {$u$};
  \node[lbl,right] at (6.05,1.05) {$v$};
  \fill[ink] (3.6,-0.4) circle (2.1pt);
  \node[lbl,right] at (3.7,-0.4) {marked point};
\end{tikzpicture}

%% file: sections/04-neutral.tex
\section{A stable bound on the number of neutral orbits}\label{neutral}

In this section we prove Theorem~\ref{ban}: fields close to the marked field
$F_*$ cannot have $b=q+1$ nested neutral periodic orbits in a small disk. The
proof is by contradiction. Using Lemmas~\ref{division} and~\ref{move}, we
deform fields having such orbits to polynomial fields of one and the same
degree, preserving the orbits and their neutrality. The resulting polynomial
fields lie in one of the sets $S_{d,L,b,K}$ and converge to a jet of the
field $F_*$, which contradicts the avoidance property of
Definition~\ref{def:avoid}.
Section~\ref{sub:division} contains the statement of the theorem and the
smooth division lemma, Section~\ref{sub:deformation} the deformation lemma,
and Section~\ref{sub:banproof} the proof of the theorem.

\subsection{The choice of the marked fiber and smooth division}\label{sub:division}

We use simultaneously the avoidance property and the admissibility of the
family $V$ in the sense of Definition~\ref{def:admissible}, that is,
Theorem~\ref{variation} for all formats and Proposition~\ref{graphs}. We apply
the last two statements in the form of Corollary~\ref{fieldcor},
that is, to fields close to the marked field.
The countability of the intersections allows us to choose $V$ before
the degree of the polynomial approximation and the size of the list of
observations are known.

\begin{thm}[Exclusion of nested neutral orbits]\label{ban}
Let $D\ge2$, \(q=D(D+1)\), \(b=q+1\), and suppose that the avoidance
property holds for $(D,b)$. For a generic family
$V\in\mathcal V_D$ there exist a disk centered at the origin, an integer
$h_1\ge0$ and a number $\varepsilon_1>0$ with the following property. No
smooth field $X$ on $K^+$ with $\|X-F_*\|_{C^{h_1}(K^+)}<\varepsilon_1$
has \(b\) nested neutral periodic orbits lying in this
disk.
\end{thm}

The exclusion applies to all small perturbations of a single phase
field \(F_*=V_{a_*(V)}\), and smallness is required in a single finite norm.
We prove the theorem in Section~\ref{sub:banproof}.

\begin{rem}[Finite length]\label{rem:length}
Denote by $\mathfrak m$ the maximal ideal of smooth germs
at the origin. The field $F_*$ has zero terms of degree $<D$,
and the products of its two forms of degree $D$ with the forms
of degree \(D-1\) generate all the forms of degree \(2D-1\), by the third
condition of Definition~\ref{def:VD}. The component $F_{*,i}$ differs from its
form of degree $D$ by an element of
the ideal $\mathfrak m^{D+1}$, and the ideal $\mathfrak m^{2D-1}$ is generated
by the monomials of degree $2D-1$. Hence in the ring of smooth germs
\(\mathfrak m^{2D-1}\subset I_*+\mathfrak m^{2D}\), where
\(I_*=(F_{*,1},F_{*,2})\). By Nakayama's lemma applied to the finitely
generated
module formed by the image of \(\mathfrak m^{2D-1}\) in the quotient, we have
\(\mathfrak m^u\subset I_*\), \(u=2D-1\). Finite generation
follows from Hadamard's formula for $\mathfrak m=(x,y)$. In particular,
the quotient by $I_*$ is finite-dimensional over $\mathbb R$.
\end{rem}

\begin{lem}[Preparation with a prescribed limit of the coefficients]\label{division}
Let \(F(t,z)\) be the germ at the origin of a smooth family of planar fields
with parameter $t\in\mathbb R^l$, with \(F(0,z)=F_*(z)\). Denote
by $I$ the ideal generated by the components $F_1,F_2$ in the ring of germs
of smooth functions of $(t,z)$, and suppose that \(\mathfrak m^u\subset I_*\)
in the ring of germs of smooth functions of $z$. Then for all integers
\(m\ge1\) and \(d\ge um-1\) there exists a field \(P(t,z)\), polynomial in $z$
of degree at most $d$ with coefficients smooth in $t$, such that
\begin{equation}\label{eq:division}
F-P\in I^m,\qquad P(0,z)=T^d_0 F_*(z).
\end{equation}
Membership of a pair of functions in an ideal is understood componentwise.
\end{lem}
\begin{proof}
The ring of germs in $(t,z)$ modulo $I^m$, after factoring out the
parameters, becomes the phase ring modulo \(I_*^m\), which is generated by the
monomials of degree \(\le um-1\) because
of the inclusion \(\mathfrak m^{um}\subset I_*^m\). Hence, by Malgrange's
smooth preparation theorem~\cite{M} in its module form, each class modulo
\(I^m\) is represented by a polynomial of degree \(\le um-1\) with
coefficients depending on \(t\).

Here we apply \cite[Chapter~V, Theorem~4.1 and Corollary~4.4]{M} to the
module of smooth germs in $(t,z)$ factored
by $I^m$ and to the projection to $t$. This module is cyclic over the full
ring. Factoring by the maximal ideal of the parameters is
restriction to $t=0$, by Hadamard's formula, and the image of a power of an
ideal equals the power of its image. If $r=um$, there are at most
$r(r+1)/2$ special generators. The fact that the system $F=0$ is square would
not by itself give finiteness of this quotient.

We can also derive the module step directly, in the required dimension, from
Malgrange's scalar smooth division theorem with parameters. Set $r=um$. We
still denote the number of parameters by $l$, so the sums below are taken over
$i=1,\ldots,l$. Lifting the representations of
$x^r,y^r$ on the zero fiber, we obtain two elements in $I^m$,
\[
 g=x^r+\sum t_i U_i,\qquad h=y^r+\sum t_i V_i .
\]
Division by $g$ in $x$ shows that the classes
$1,x,\ldots,x^{r-1}$ generate the quotient by $(g)$ over the germs
in $(t,y)$. For multiplication by $V_i$ on this list we choose
a matrix $M_i$ by dividing each product; any choice of the remainders will
do. In the quotient by $(g,h)$
the matrix $y^r I_r+\sum t_iM_i$ (transposed if necessary)
annihilates the column of generators. By the adjugate matrix formula its
determinant annihilates the unit as well.

For $t=0$ this determinant
equals $y^{r^2}$. We divide by it in $y$ with the parameter $t$.
Thus the quotient by $(g,h)$ and its quotient by $I^m$ are finite
as modules over the germs in $t$. Now Nakayama's lemma applies to
the latter module and to the listed monomials of total degree
$\le r-1$, which generate it on the fiber $t=0$.

To prescribe the limit, we first write
\[
 F_*-T^d_0F_*=\sum_{|\alpha|=m} \psi_\alpha(z)F_*^\alpha .
\]
This is possible by the same inclusion. Subtract from \(F\) the polynomial
\(T^d_0F_*\) and the sum with the same \(\psi_\alpha\) in which \(F_*\)
in the powers is replaced by \(F\). The remainder vanishes identically for
\(t=0\) and is therefore equal to \(\sum t_i G_i(t,z)\). We apply the
preparation to the \(G_i\) and obtain representatives \(P_i\). Then
\(P=T^d_0F_*+\sum t_i P_i\) is suitable.
\end{proof}

\begin{rem}\label{rem:division}
In Lemma~\ref{division} all the coefficients of $P$ have the required limit
as $t\to0$
simultaneously, even if the representative of the class on each individual
fiber is not unique. Moreover, the identity in the ideal gives smooth
multipliers on one neighborhood in $(t,z)$. We need this to estimate the
derivatives uniformly over a sequence of
fibers.
\end{rem}

\subsection{Deformation of a finite list of nested orbits}\label{sub:deformation}

\begin{defn}[Double orbit]\label{def:double}
A periodic orbit is called \emph{double} if its displacement has a zero
of multiplicity exactly two, that is, $\Delta=\Delta'=0$, $\Delta''\ne0$.
\end{defn}

We shall need two versions of one construction. In the first, all
the chosen neutral orbits are double. In the second, between any two
chosen neutral orbits there is a chosen hyperbolic one.
It is convenient to combine the conditions locally for each pair of
neighbors.

\begin{setting}[Selected orbits]\label{set:move}
Let $V\in\mathcal V_D$ be an admissible family
(Definition~\ref{def:admissible}), let $F_*$ be its marked
field and $L$ the number from Proposition~\ref{graphs}, and set $u=2D-1$.
Let smooth fields $Y_n$
converge to $F_*$ in $C^\infty(K^+)$, where $K\subset K^+$ are the squares of
\sect{var}, and suppose that for each $Y_n$,
in the disk of radius $R_n\downarrow0$ centered at the origin, $k\ge1$
nested periodic orbits surrounding a common equilibrium $a_n$ are selected.
Assume that in each pair of neighboring selected orbits at least one is
hyperbolic or both are double. Cut the selected orbits into regular
graphs by Proposition~\ref{graphs}, which applies to the fields $Y_n$
with large indices by Corollary~\ref{fieldcor}. The vertices of this cutting
are called simply vertices below.
Let integers $h_0\ge0$ and $j_0\ge4$ be given. Denote by $D_0$ and $s$
the numbers from Theorem~\ref{variation} for the format
$(k(L+j_0),2,4(2u-1))$, and by $h_2$ and $h_3$ the orders
of the norms from Corollary~\ref{fieldcor} for this format.
\end{setting}

\paragraph{Plan of the construction.}
Let fields $Y_n$ converge to $F_*$, and suppose that for each of them
$k$ nested periodic orbits near the origin are selected. We want to join
$Y_n$ to a polynomial field by a path along which the selected orbits are
preserved together with the second jets of the return maps.

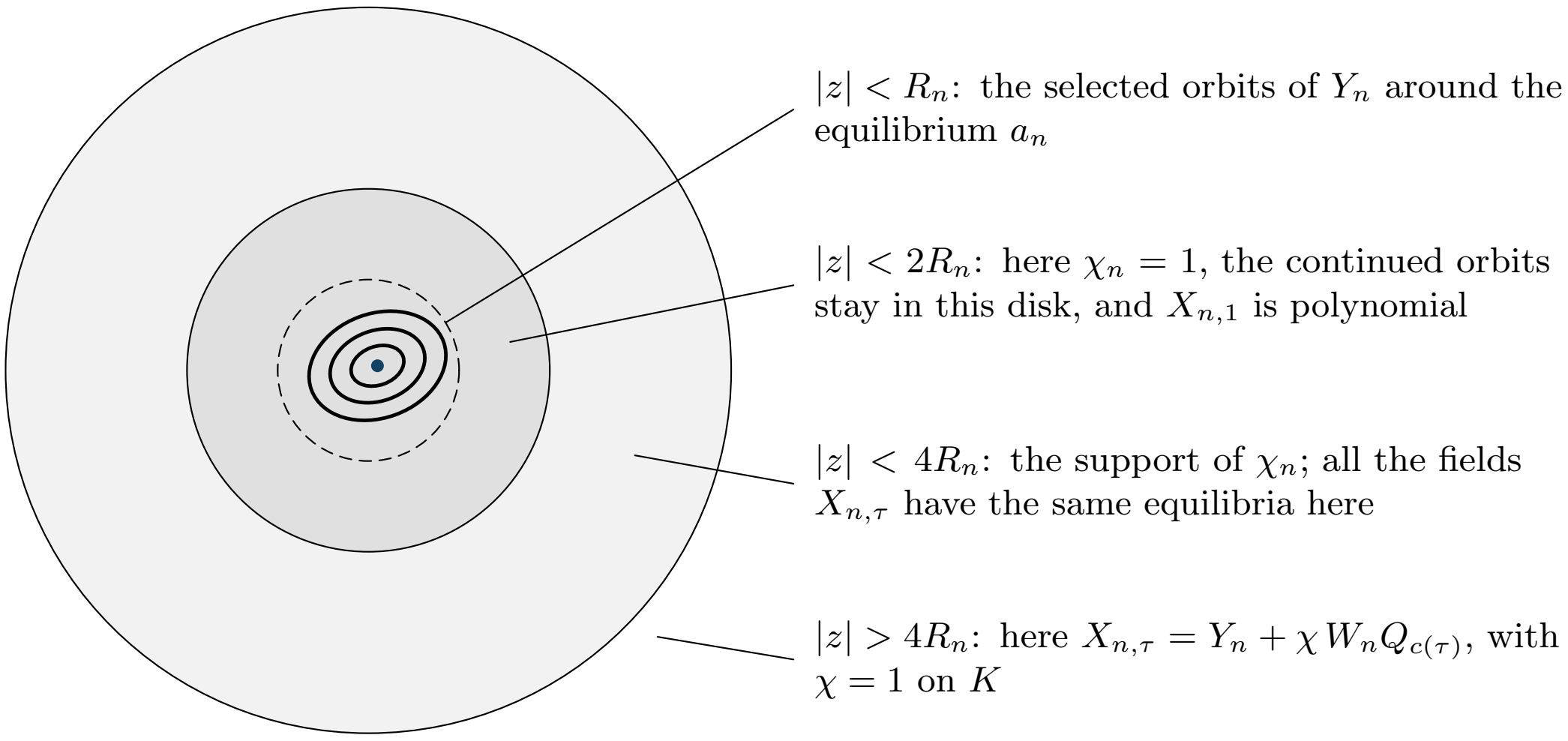
\begin{figure}[ht]
\centering
\input{figures/fig-disks}
\caption{The regions in the deformation of Lemma~\ref{move}. The cutoff
function $\chi_n$ equals one in the disk of radius $2R_n$ and vanishes
outside the disk of radius $4R_n$. The cutoff function $\chi$ equals one on
the working square $K$, which contains the three disks for large $n$. The
vertices of the selected orbits stay in place during the deformation, and the
arcs between them move by $O(R_n^2)$, see Figure~\ref{fig:vertices}.}
\label{fig:disks}
\end{figure}

Lemma~\ref{division} gives a polynomial $P$ of degree $d$ independent of $n$
for which the difference $P-Y_n$ lies in a high power of the ideal generated
by the components of the field $Y_n$. Such a difference is small near the
equilibria. The straight-line path from $Y_n$ to $P$ does not preserve the
selected orbits, so we add a correction to it:
\[
 X_\tau=Y_n+\tau\chi_n(P-Y_n)+\chi\,WQ_{c(\tau)},\qquad 0\le\tau\le1 .
\]
Here $\chi_n$ and $\chi$ are cutoff functions, $W\ge0$ is a polynomial weight,
and $Q_c$ is a polynomial field of degree at most $D_0$ with coefficient
vector $c$. We find the function $c(\tau)$ from a differential equation
expressing the
constancy of a finite list of observations along the cut orbits. The proof of
the lemma verifies that this equation is solvable with small $c$ up to
$\tau=1$. Figure~\ref{fig:disks} shows the regions involved in the
construction, and Figure~\ref{fig:vertices} shows how an orbit moves between
its vertices.

\begin{rem}[The roles of the weight]\label{rem:weight}
We use the weight $W$ in the construction in four ways.
\begin{enumerate}
\item \emph{Preservation of the equilibria.} In the working disk the weight
vanishes exactly at the equilibria of the field $Y_n$, and $W\asymp|Y_n|^4$.
Hence the correction $\chi WQ_c$, like the difference $P-Y_n$, is small
compared with $|Y_n|$, and equilibria neither appear nor disappear along the
path.
\item \emph{Division of the error.} The rate of change of the field along the
straight-line part of the path equals $\chi_n(P-Y_n)$. It is divisible by
$W$, and the quotient $Z_n$ is small in the $C^{s+1}$ norm. By
Theorem~\ref{variation} the action of the direction $WZ_n$ on
the observations is reproduced by a field $WQ$ with small coefficients. This
yields the smallness of the derivative $c'$.
\item \emph{Full rank.} There are no equilibria on the selected orbits, so
$W>0$ there. This is the hypothesis of the part on independence of
Theorem~\ref{variation}. It gives
full rank of the matrix of derivatives of the observations with respect to
$c$ and hence solvability of the equation for $c$.
\item \emph{Order of choice of the constants.} The degree of the weight does
not exceed $4(2u-1)$, where $u=2D-1$, and depends only on $D$. Hence we fix
the format of the observations, and with it the numbers $D_0$
and $s$ of Theorem~\ref{variation}, before choosing the order of preparation
$m$ and the degree $d$. If the weight were constructed from the
polynomial $P$ itself, the number $D_0$ would depend on the degree
$d$ not yet chosen.
\end{enumerate}
In addition, at the polynomial end of the path the field equals
$P+WQ_{c(1)}$, and its degree does not exceed $d$ if $d\ge D_0+4(2u-1)$.
\end{rem}

\begin{lem}[Deformation with pinned vertices]\label{move}
In Setting~\ref{set:move}, after passing to
a subsequence, there exist
an integer $d$, polynomials $W_n\ge0$ of degree at most $4(2u-1)$ and
families of smooth fields $X_{n,\tau}$, $0\le\tau\le1$, which for all
sufficiently large $n$ have the following properties.
\begin{enumerate}
\item $X_{n,0}=Y_n$, and $\sup_\tau\|X_{n,\tau}-F_*\|_{C^{h}(K^+)}\to0$ as
$n\to\infty$, where $h=\max(h_0,h_2,h_3)$. The map
$\tau\mapsto X_{n,\tau}$ is continuous in every norm $C^j(K^+)$.
\item In the disk of radius $4R_n$ all the fields $X_{n,\tau}$ have the same
equilibria.
\item Each selected orbit continues, continuously in $\tau$, to
a periodic orbit of the field $X_{n,\tau}$ lying in the open disk of radius
$2R_n$.
The order of nesting is preserved. The continued orbits pass through the
same vertices and are cut by them into regular graphs over the same axes.
The second-order jets of the return maps at the vertices do not depend on
$\tau$. In particular, the multipliers are preserved, and double orbits
remain double.
\item In the disk of radius $2R_n$ the field $X_{n,1}$ coincides with
a polynomial field of degree at most $d$ whose coefficients tend, as
$n\to\infty$, to the coefficients of the jet $T_0^dF_*$.
\item The weight $W_n$ is positive at all points of the disk of radius
$4R_n$ that are not equilibria of the field $Y_n$, its coefficients are
bounded uniformly in $n$, and $d\ge D_0+4(2u-1)$.
\end{enumerate}
\end{lem}

\begin{rem}[The reserve $j_0$]\label{rem:reserve}
The number $j_0$ provides a reserve: at the end of the path we can add up to
$j_0$ new arcs and vertices to the
cutting of each orbit. The new arcs
must be regular graphs lying in $K$. By the first property,
Corollary~\ref{fieldcor} for the format of Setting~\ref{set:move} applies to
the field
$X_{n,1}$ for large $n$, and by the last property the degree of the fields
$W_nQ$ does not exceed $d$. Therefore the variations of the
observations of the resulting configuration in directions of the form $W_nZ$
are reproduced by polynomial fields $W_nQ$ of degree at most $d$.
\end{rem}

\subsection{Proof of Lemma~\ref{move}}\label{sub:moveproof}
We divide the proof into lemmas. Lemmas~\ref{curve} and~\ref{weight}
construct a smooth
curve of fields containing the sequence $Y_n$ and the weight $W$, and
Setting~\ref{set:path}
fixes the order of choice of the constants and the path~\eqref{eq:path}.
Lemma~\ref{errordiv} proves that the
error $P-Y_n$ is divisible by the weight with a small quotient and that the
equilibria are preserved. Then we compile the list of observations $\Omega$
and write down
equation~\eqref{eq:ode} for the correction $c(\tau)$. Lemma~\ref{correction}
gives the estimate $c'=o(1)$.
Lemmas~\ref{tubelimit}, \ref{separation} and~\ref{fullrank} verify that the
solution extends up to $\tau=1$: the
graphs remain in narrow tubes around the original ones, the orbits remain
simple and do not merge, and the rank of the matrix $\Omega_c$ is again full
in the limit. At the end of the subsection we deduce the lemma.

\begin{lem}[Embedding into a smooth curve]\label{curve}
Let smooth fields $Y_n$ converge to a smooth field $F_*$ in $C^\infty(K^+)$.
After passing to a subsequence, there is a smooth
family of fields \(F(t,z)\), $t\in\mathbb R$, on $K^+$ such that
\(F(0,z)=F_*(z)\) and $F(t_n,\cdot)=Y_n$ for \(t_n=2^{-n}\).
\end{lem}
\begin{proof}
After passing to a subsequence we have \(\|Y_n-F_*\|_{C^n}\le2^{-n^2}\).
To \(F_*\) we add \(Y_n-F_*\) with smooth cutoff functions in \(t\)
equal to one at \(t_n=2^{-n}\) and supported in intervals
of radius \(2^{-n-3}\). These intervals are pairwise disjoint, so
$F(t_n,\cdot)=Y_n$. The derivative of order \(j\) of a cutoff function costs
\(C_j2^{nj}\). For $n$ larger than a fixed order of the phase derivative,
the norm of the corresponding mixed derivative of the added term on the
$n$-th support does not exceed $C_j2^{nj-n^2}$. After division by any
fixed power of $|t|$ it still tends to zero.
On the complement of the supports the added term is zero. This gives
smoothness across $t=0$ by induction on the order of the derivative, with
a flat added term at zero.
\end{proof}

We use the curve of Lemma~\ref{curve} only for the preparation, and it need
not be generic.
When the numbering changes, we keep the notation $R_n$ for the original
radii of the chosen terms.

\begin{lem}[A weight of small degree]\label{weight}
In Setting~\ref{set:move}, let $F$ be the family of Lemma~\ref{curve} for
the fields $Y_n$, let \(p=|F|\), and let $I$ be the
ideal generated by the components of $F$ in the ring of germs of smooth
functions of $(t,z)$. There is a field $\Phi(t,z)$, polynomial in $z$ of
degree at most $2u-1$ with coefficients smooth in $t$, with the following
properties.
\begin{enumerate}
\item $F-\Phi\in I^2$, and on a common neighborhood of the point $(0,0)$ we
have $p/2\le|\Phi|\le 2p$.
\item The weight \(W=(\Phi_1^2+\Phi_2^2)^2\) is a nonnegative polynomial
in $z$ of degree at most $4(2u-1)$, and its coefficients are bounded along
the curve.
\item For large $n$, in the disk of radius \(5R_n\) on the fiber $t=t_n$ we
have $p\le CR_n$ and $W\asymp p^4$. In particular, in this disk the zeros of
the weight are exactly the equilibria of the field $Y_n$.
\end{enumerate}
\end{lem}
\begin{proof}
By Lemma~\ref{division} with \(m=2\), which applies by
Remark~\ref{rem:length}, there is a polynomial \(\Phi\)
of degree \(\le 2u-1\) with $F-\Phi\in I^2$. The inclusion
$F-\Phi\in I^2$ implies $|\Phi-F|\le C_0p^2$ on a common neighborhood of the
point $(0,0)$. Since $F(0,0)=0$, after shrinking the neighborhood we have
$p\le1/(2C_0)$ and hence $p/2\le|\Phi|\le 2p$. This is the first assertion.
The degree of the weight is bounded in advance in terms of
\(D\), and its coefficients are bounded along the curve, which is the second
assertion.

In the disk of radius \(5R_n\) on the fiber $t=t_n$
we have $p\le CR_n$ by the common Lipschitz bound and the equality
$Y_n(a_n)=0$; the point $a_n$ lies in the disk of radius $R_n$. For large
$n$ the disk of
radius $5R_n$ on the fiber $t=t_n$ lies in the neighborhood of the first
assertion. Consequently
$W\asymp p^4$, including the coincidence
of the zero sets.
\end{proof}

\begin{setting}[Constants and the path]\label{set:path}
In Setting~\ref{set:move}, let $F$, $\Phi$ and $W$ be as in
Lemmas~\ref{curve} and~\ref{weight}. In what follows all
formulas on a fiber are read at \(t=t_n\), and $W_n$ in the statement of
Lemma~\ref{move} is the weight $W$ on this fiber. Increasing the order
\(s\) of the test field if necessary, we assume that $s\ge4$; the estimate
of Theorem~\ref{variation} remains valid when $s$ is increased. We fix an
integer \(\bar h\ge\max(2,h_0)\) that is at least the
orders $h_2$ and $h_3$. Then we take integers
\[
 m>\bar h+s+10,\qquad d\ge\max(um-1,\,D_0+4(2u-1),\,2k,\,D),
\]
and the polynomial \(P\) of Lemma~\ref{division} for these
\(m\) and $d$, so that $F-P\in I^m$ and $P(0,z)=T^d_0F_*(z)$.
Take a cutoff function \(\chi_n\) of scale \(R_n\), equal to one in the disk
of radius \(2R_n\) and zero outside radius \(4R_n\), and a fixed cutoff
function \(\chi\) supported in the interior of \(K^+\) and equal to one in
a neighborhood of the closure of the working square \(K\). We write
\begin{equation}\label{eq:path}
X_{\tau,c}=Y_n+\tau\chi_n(P-Y_n)+\chi W Q_c,\qquad
 0\le\tau\le1,\quad \deg Q_c\le D_0 ,
\end{equation}
where \(c\) denotes the coefficients of the polynomial field $Q_c$.
All the subsequent assertions refer to sufficiently large $n$.
\end{setting}

\begin{rem}[Order of choice of the constants]\label{rem:constants}
By Corollary~\ref{fieldcor} the bounds of Proposition~\ref{graphs}
and Theorem~\ref{variation} apply to all fields sufficiently close
to \(F_*\) in a finite norm on $K^+$.
The degree of the weight is already bounded in terms of $D$. This makes it
possible to choose the degree of the correcting polynomial independently of
the order $m$ of the future approximation.
First, from Proposition~\ref{graphs} we fix the number of graphs for \(k\)
orbits. We apply Theorem~\ref{variation} for this number, with a reserve for
an additional horizontal crossing of each orbit and a change of axes,
with the second jets of the passages and the first jets of the field at all
vertices. This is the format of Setting~\ref{set:move}, so the degree it
provides is \(D_0\). We require $s\ge4$. This suffices for the continuity of
all the observed
first variations with respect to the test field for fixed field and arcs,
since we differentiate the equation of the first variation with respect to the
input at most twice and compute the crossing time from a regular implicit
equation. Closeness in \(C^{\bar h}\) ensures both neighborhoods of
Corollary~\ref{fieldcor}.

If each orbit is divided into $\le L$ arcs, it suffices to
provide four more arcs and as many vertices per orbit for
one new crossing with a horizontal line away from the vertices. On a small
segment around a transversal crossing one can choose the vertical axis and
divide this segment in half, leaving both parts of the previous graph over
the old axis. This is why $j_0\ge4$ in Setting~\ref{set:move}, and any larger
fixed
reserve may be taken. If there are fewer observations, we apply the bounds
for the corresponding shortened list.

The dependences are ordered as follows:
\[
 (D,k,L,\deg W,\text{reserve})\longrightarrow (D_0,s)
 \longrightarrow \bar h\longrightarrow m\longrightarrow d .
\]
The order $m=2$ for $\Phi$ is chosen once and does not grow together with the
order of preparation of the main polynomial.
\end{rem}

\begin{lem}[Division of the error and preservation of the equilibria]
\label{errordiv}
In Setting~\ref{set:path} the following holds.
\begin{enumerate}
\item On the support of the cutoff function $\chi_n$ we have
\(|\partial^j(P-Y_n)|\le C_j p^{m-j}\), and away from the zeros,
\(|\partial^j W^{-1}|\le C_j p^{-4-j}\).
\item The quotient $\chi_n(P-Y_n)/W$, extended by zero to the set of
equilibria and beyond the support of $\chi_n$, is a field $Z_n$ of class
$C^{s+1}$, and
\begin{equation}\label{eq:small}
\|\chi_n(P-Y_n)/W\|_{C^{s+1}}=O(R_n^{m-5-s}),\qquad
 \|\chi_n(P-Y_n)\|_{C^{\bar h}}=O(R_n^{m-\bar h}) .
\end{equation}
\item The part on reproduction of Theorem~\ref{variation} applies to the
test field $Z_n$, although it is only of class $C^{s+1}$. Namely, for every
smooth field on $K^+$ that satisfies the condition of the second assertion of
Corollary~\ref{fieldcor} for the format of
Setting~\ref{set:move}, and for every configuration of this format on it,
there is a polynomial field $Q$ of degree at most $D_0$ such that the first
variations of all the observations in the directions $WZ_n$ and $WQ$
coincide, and its coefficients are estimated by the
$C^s$ norm of $Z_n$ with the same constant.
\item In the whole disk of radius $4R_n$
\[
 |X_{\tau,c}-Y_n|\le C(p^m+|c|p^4).
\]
For bounded $c$ all the fields $X_{\tau,c}$ have in this disk the same
equilibria as the field $Y_n$.
\end{enumerate}
\end{lem}
\begin{proof}
The first estimate follows from membership in the ideal and the Leibniz
rule. In each term
at least $m-j$ undifferentiated components of $F$ remain.
For the second we use $|\partial^jW|\le C_jp^{4-j}$ for $p>0$, which holds
for the same reason and by the boundedness of the derivatives of $\Phi$.
Differentiating
$WW^{-1}=1$, we move all the terms containing a derivative of $W$ to the
right-hand side and divide by $W\asymp p^4$. Induction gives the claimed
power. The norm $p$ never has to be differentiated at a zero.

Let us prove the second assertion.
The quotient is defined on the support of $\chi_n$, and we extend it by zero
beyond this support. Outside the working neighborhood $W$ may have other
zeros. With $i$ derivatives of the cutoff function, the corresponding
estimate inside has the form $C R_n^{-i}p^{m-4-j+i}$ for a total derivative
of order $j\le s+1$, which gives the powers in~\eqref{eq:small}.
The extension by zero on the set of equilibria is legitimate by induction on
the order of the derivative,
since \(p(z)\le C|z-a|\) near each zero \(a\).
Namely, for $j\le s$ this estimate, for fixed $n$,
is $o(|z-a|)$ near any zero $a$, and for $j=s+1$ it
tends to zero. This proves the existence and continuity
of the derivatives of the extension even without assuming that the zeros are
isolated. We denote the extended quotient by $Z_n$.

For the third assertion, finite
smoothness of the quotient suffices. The part on reproduction of
Theorem~\ref{variation} carries over to it by smoothing after extension by
zero. Namely, for
smoothings $Z_\varepsilon$ converging to the quotient in $C^s$, the
reproducing polynomials $Q_\varepsilon$ have bounded coefficients. A limiting
polynomial $Q$ reproduces the variations in the direction of the quotient
multiplied by $W$,
because the first variations of the observations are continuous in the test
field in $C^2$, and its coefficients are estimated by the $C^s$ norm of the
quotient with the same constant.

Finally, the estimate of the fourth assertion follows
from~\eqref{eq:path}, the first assertion and the relation $W\asymp p^4$.
For bounded $c$ the right-hand side is less than $p/2$ for $p>0$
and large $n$. For $p=0$ it is zero. This verifies that the equilibria are
preserved exactly.
\end{proof}

We now turn to the choice of $c=c(\tau)$ in~\eqref{eq:path}.
For \(c=o(1)\) the fields $X_{\tau,c}$
remain in the neighborhoods of Corollary~\ref{fieldcor}, by~\eqref{eq:small}.

\begin{defn}[The list of observations]\label{def:Omega}
In Setting~\ref{set:path}, consider the cutting of the selected orbits of the
field $Y_n$ into regular graphs fixed in Setting~\ref{set:move}. For each
graph we fix,
as its end transversals, lines of constant longitudinal coordinate.
The list $\Omega$ consists of each output and its first two derivatives with
respect
to the input, and also of the first jet of the field at each distinct vertex,
exactly once each. The inputs and the transversals are fixed. For the fields
$X_{\tau,c}$ the list is regarded as a function $\Omega(\tau,c)$, computed
along the continued local crossings. We denote by $\Omega_c$ and
$\Omega_\tau$ its derivatives with respect to $c$ and $\tau$.
\end{defn}

\begin{figure}[ht]
\centering
\input{figures/fig-vertices}
\caption{A selected orbit between its pinned vertices. Left: a vertex $a$ at
which the axis changes. The graph over the $x$-axis ends on the vertical line,
and the next graph starts on the horizontal line. The passage from the first
line to the second takes positive time on one side of the orbit and negative
time on the other. Right: a graph $y(x)$ of the cutting, the tube of
half-width $c_0p_0(x)^2$ around it (Lemma~\ref{tubegeom}), and the continued
graph $\widetilde y(x)$, which has the same endpoints. The tube is narrow where
the speed $p_0$ is small. The picture is not to scale: the half-width is
$O(R_n^2)$. The tubes of different selected orbits may overlap; the orbits
themselves stay disjoint by Lemma~\ref{separation}.}
\label{fig:vertices}
\end{figure}
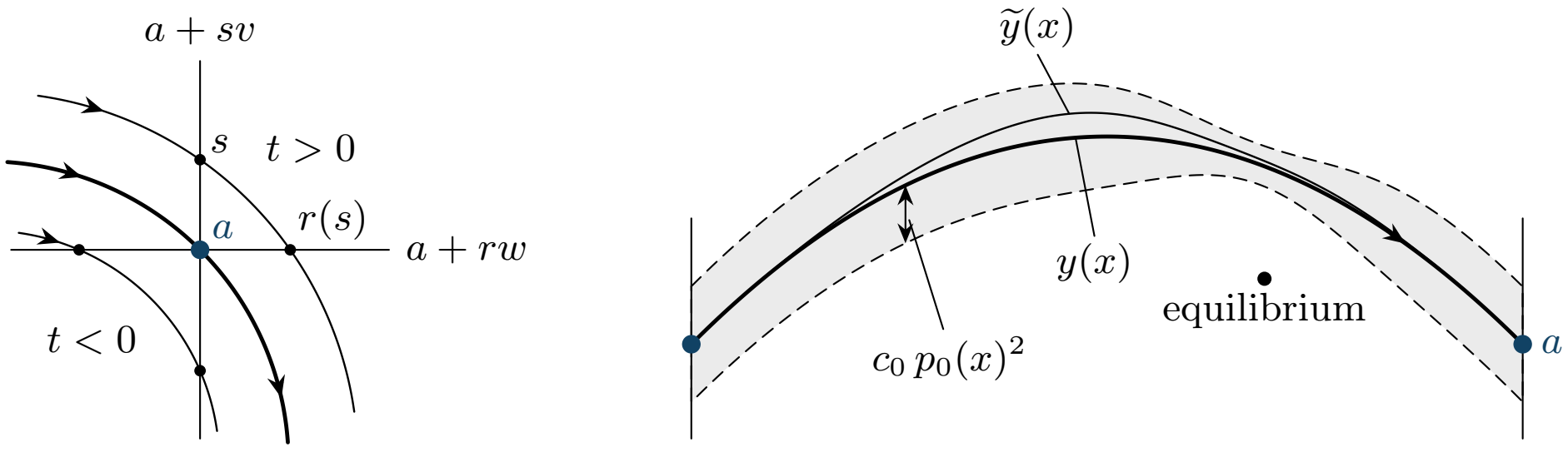

When the axis
changes at a junction, we get different lines through one vertex $a$
(Figure~\ref{fig:vertices}, left). The
next lemma shows that the jet of the passage between them need not be added
to $\Omega$.

\begin{lem}[Passage between two lines at a vertex]\label{junction}
Let $X$ be a smooth field, and let two lines through a point $a$,
parametrized as $a+sv$ and $a+rw$, be transverse to the field at this point.
Consider the passage from the first line to the second one near the point
$a$, with crossing time $t=t(s)$ and output $r=r(s)$ near $t=r=0$, times of
both signs being allowed. Then the numbers $t'(0),r'(0),t''(0),r''(0)$ are
determined by $X(a)$ and $DX(a)$.
\end{lem}
\begin{proof}
For the field $X$ the equation of the crossing has the
form
\[
 sv+tX(a)+st\,DX(a)v+\tfrac12t^2 DX(a)X(a)-rw
      +O((|s|+|t|)^3)=0 .
\]
The matrix $(X(a),-w)$ is invertible. We first determine $t'(0),r'(0)$ and
then, with the same matrix,
$t''(0),r''(0)$; the right-hand sides are determined by $X(a),DX(a)$ and the
numbers already
found. Hence all four numbers are determined by $X(a)$ and $DX(a)$.
\end{proof}

By Lemma~\ref{junction}, preserving $\Omega$
keeps all the vertices and the second jets of the full returns
under composition.
In particular, the multipliers are preserved, and so is doubleness wherever
it was present. The passage between the lines at a vertex itself has zero
time.

To keep the list $\Omega$ constant along the path we solve
\begin{equation}\label{eq:ode}
\Omega_c c'=-\Omega_\tau,\quad c(0)=0
\end{equation}
choosing the solution of minimal Euclidean norm. When the rank is full,
this solution is
\[
 c'=-\Omega_c^T(\Omega_c\Omega_c^T)^{-1}\Omega_\tau ,
\]
and locally the right-hand side is smooth.
It gives $\Omega'=0$ identically on the branch and is taken anew along
the continued local crossings. On an overlap of descriptions of one
continued crossing the germs of the observations coincide, and consequently
so do the right-hand sides of the ODE.
We denote by $a'_n$ the number $C\|Z_n\|_{C^s}+1/n$, where $C$ is the constant
of Theorem~\ref{variation} for the format of Setting~\ref{set:move}.
By~\eqref{eq:small}, $a'_n\to0$.

\begin{lem}[The tube around a graph]\label{tubegeom}
In Setting~\ref{set:path}, let \(y=y(x)\) be one of the graphs into which the
selected orbits of the field $Y_n$ are cut, written over the $x$-axis, and set
\(p_0(x)=p(x,y(x))>0\) and
\(f=Y_{n,2}/Y_{n,1}\). There is a number $c_0>0$, which is fixed and does
not depend on $n$, such that the tube of half-width \(c_0p_0^2\) around the graph
has the following properties.
\begin{enumerate}
\item The whole tube lies in the disk of radius $2R_n$. In the tube
the speed is comparable to \(p_0\), the longitudinal component is bounded
away from zero in fractions of \(p_0\), and \(|f_{yy}|\le C/p_0^2\).
\item For bounded $c$ the change of the field $X_{\tau,c}-Y_n$ in the tube is
\(O((R_n^{m-4}+|c|)p_0^4)\), and that of the slope is worse by one power.
\end{enumerate}
For graphs over the $y$-axis the same holds with the coordinates
interchanged.
\end{lem}
\begin{proof}
For a point $z_0$ of the original graph
$p_0\le CR_n$, and the variation of $Y_n$ over the tube from its value at
$z_0$ does not exceed $C c_0p_0^2$. This is less than a fixed small fraction
of $p_0$. In this way the bound on the longitudinal component, initially
at least $p_0/\sqrt2$ in absolute value, is preserved. Differentiating the
quotient twice, we obtain the indicated bound on $f_{yy}$.
The whole tube lies in the disk of radius $2R_n$ for large $n$.
By the fourth assertion of Lemma~\ref{errordiv} and the homotopy formula,
the change of the field in the tube is
\(O((R_n^{m-4}+|c|)p_0^4)\). In passing to the
new slope $\widetilde f$ the formula for the difference of two quotients
loses only one factor $p_0$, because both speeds are of order $p_0$. This
proves the second assertion.
\end{proof}

\begin{defn}[Regular continuation]\label{def:continuation}
In Setting~\ref{set:path}, a \emph{regular continuation} on an interval
$[0,\tau_1)$, $0<\tau_1\le1$, is a solution $c(\tau)$ of
equation~\eqref{eq:ode} on this interval, with $c'$ of minimal Euclidean
norm, such that for all $\tau$ of the interval the fields
$X_{\tau,c(\tau)}$ have the following properties.
\begin{enumerate}
\item The crossings of the list $\Omega$ are defined: every graph of the
cutting continues to a regular graph of the field $X_{\tau,c(\tau)}$ over the
same axis with the same endpoints, which lies strictly in the tube of
Lemma~\ref{tubegeom}.
\item The continued graphs remain simple and separate on different orbits.
\item The rank of the matrix $\Omega_c$ is full.
\item $|c(\tau)|<\sqrt{a'_n}$.
\end{enumerate}
\end{defn}

As long as the graphs are in the tubes (Figure~\ref{fig:vertices}, right),
they are regular over the same axes. They need no longer
satisfy the sign condition of Proposition~\ref{graphs}. For the application
of Theorem~\ref{variation} it suffices that they be graphs.

\begin{lem}[Bound for the correction]\label{correction}
Let $c(\tau)$ be a regular continuation on an interval $[0,\tau_1)$. Then
the list $\Omega$ is constant along it, and
\[
 |c'(\tau)|\le a'_n,\qquad |c(\tau)|\le a'_n<\sqrt{a'_n}
\]
on the whole interval.
\end{lem}
\begin{proof}
On the working
square $K$ we have $\chi=1$,
so the polynomial columns after multiplication by $W$ are
exactly the columns of $\Omega_c$, and $\Omega_\tau$ is the variation with the
divided test field $Z_n$. As long as
the graphs remain in the working disk and the rank is full, by
the third assertion of Lemma~\ref{errordiv}
\(|c'|\le C\|\chi_n(P-Y_n)/W\|_{C^s}=o(1)\).
Here we use~\eqref{eq:small} together with the part on reproduction of
Theorem~\ref{variation}, carried over to the test field $Z_n$.
The constant is the one of Theorem~\ref{variation} and does not depend
on the singular values of $\Omega_c$.

The estimate obtained for the solution of~\eqref{eq:ode} refers to a special
right-hand side: the inverse of $\Omega_c\Omega_c^T$ may be large, but the
representation of $\Omega_\tau$ through $WZ_n$, together with
Theorem~\ref{variation}, gives a small solution. Minimality of the norm
transfers the
estimate to the smoothly chosen solution. Thus $|c'|\le a'_n$.

Until
$|c|=\sqrt{a_n'}$ is first reached, all the required neighborhoods are
ensured for large $n$. But on such an interval $|c|\le a_n'<\sqrt{a_n'}$.
This removes a possible circular dependence of the estimate on the smallness
of $c$. The constancy of $\Omega$ follows from~\eqref{eq:ode}.
\end{proof}

\begin{lem}[Estimate in the tube and the limit at the right end]
\label{tubelimit}
Let $c(\tau)$ be a regular continuation on an interval $[0,\tau_1)$. For
a graph \(y=y(x)\) of the cutting and its continuation $\widetilde y$ set
$e=(\widetilde y-y)/p_0^2$.
\begin{enumerate}
\item If $L_0$ bounds the lengths of the bases, then
\[
 \sup |e|\le C L_0\exp(Cc_0L_0)(R_n^{m-4}+a'_n)=o(1).
\]
Hence on the whole interval we have the margin
$|e|<c_0/2$.
\item The limit $c_*$ of $c(\tau)$ at the right end exists. The graphs
exist also at the limit of the continuation: the limiting graphs are regular
graphs of the field $X_{\tau_1,c_*}$, remain strictly inside the tubes and
have the same
endpoints. The time of the turn converges, and the branches of the
observations and their finite jets
continue smoothly as local functions of the field
in the finite-dimensional family used.
\end{enumerate}
\end{lem}
\begin{proof}
We have exactly, with an intermediate
point $\zeta$ between $y$ and $\widetilde y$,
\begin{equation}\label{eq:tube}
e'=(f_y-2p'_0/p_0)e+
 \tfrac12 f_{yy}(x,\zeta)p_0^2 e^2+
 (\widetilde f-f)(x,\widetilde y)/p_0^2 .
\end{equation}
Here $f_y$ in the linear term is taken on the original graph.
By~\eqref{eq:sign} the coefficient of $e$ in~\eqref{eq:tube} has constant
weak sign. If it is nonpositive, we go from left to right, otherwise
from right to left. Both initial points are admissible, because both
endpoints are pinned on the whole interval of continuation. At the start
$e=0$. With respect to the length $\ell$ in the chosen direction, as long as
$|e|\le c_0$, by Lemmas~\ref{tubegeom} and~\ref{correction}
\[
 D^+_\ell|e|\le C c_0|e|+C(R_n^{m-4}+a'_n).
\]
At zero we take the upper right derivative.
Gronwall's inequality gives the first assertion.

The limit of $c$ at the right end exists by the estimate of the
derivative in Lemma~\ref{correction}.
For fixed \(n\) all the speeds along the original graphs
have a positive minimum. On the closed tube of each segment, for the given
$n$, the slopes are
uniformly bounded and Lipschitz in the state. Since \(c\) has a limit, the
dependence theorem shows that the graphs exist also at the limit of the
continuation: the limiting graph is a uniform limit, remains strictly inside
the tube and has the same endpoints. The time of the turn converges by
integration of the inverse
longitudinal speed. The branches of the observations and their finite jets
therefore continue smoothly as local functions of the field
in the finite-dimensional family used.
\end{proof}

\begin{lem}[Single turns and separation]\label{separation}
Let $c(\tau)$ be a regular continuation on an interval $[0,\tau_1)$, and
consider the closed curves composed of the limiting graphs of
Lemma~\ref{tubelimit}.
\begin{enumerate}
\item Each of these curves is a periodic orbit of the field
$X_{\tau_1,c_*}$ traversed once, and different parts of one turn do not
overlap.
\item The limiting curves of different selected orbits are disjoint, and the
order of nesting is the same as for the field $Y_n$.
\end{enumerate}
\end{lem}
\begin{proof}
Each composed curve goes forward along the field, because the signs of the
longitudinal speeds and the order of the endpoints are preserved. The point
$a_n$ remains a zero by the ideal estimate. The winding number around it
equals the original $\pm1$. This can also be checked by a straight-line
homotopy, since $p_0\le C|z-a_n|$
and the shift is of order $p_0^2$. A closed turn along a regular orbit
consists of an integer number of its
minimal periods. The index $\pm1$ excludes a multiple turn, as well as
a turn that passes by the common zero on the outside.
In particular, different parts of one turn cannot overlap. This is the first
assertion.

By uniqueness, two limiting orbits either are disjoint
or coincide. As long as they are separate, the order of nesting is constant;
this can be seen from the index of each
curve with respect to a pinned vertex of the other. Suppose that two
non-neighboring ones have coincided. Outside any small annular neighborhood of
the common limiting curve the indices of the two extreme curves are equal in
absolute value for sufficiently close parameters, so the intermediate curves
must lie in this neighborhood, and all of them have coincided as well.
It therefore suffices to exclude the coincidence of neighbors.

Suppose that two neighbors have a common limiting orbit. On a short
transversal to the common limiting orbit we take the return after one turn.
The convergence of the graphs and of the times for fixed $n$ and the single
traversal proved above show that the two crossings of the nearby orbits give
different fixed points of one branch of this return. The multiplier and the
order of the zero of the displacement do not change when the transversal is
moved: if $g$ is the local
diffeomorphism of the passage to another transversal, then
\[
 g(T(x))-g(x)=(T(x)-x)\int_0^1 g'(x+v(T(x)-x))\,dv
\]
and the last factor is nonzero at a fixed point.

If one neighbor is hyperbolic, then the common limiting orbit has its
multiplier, because the observations $\Omega$ are constant along the path and
in the limit.
Hence the limiting zero is simple and locally
unique for all nearby fields, which contradicts the existence of two
different fixed points. Otherwise both neighbors are double.
Between two zeros of the first derivative of the displacement there is a zero
of the second derivative. Passing to the limit, we obtain a zero second
derivative on the common orbit, contrary to the pinned doubleness. This
exhausts the cases, including the simultaneous merging of several
curves, and proves the second assertion.
\end{proof}

\begin{lem}[Full rank]\label{fullrank}
In Setting~\ref{set:path}, let $X=X_{\tau,c}$ with $|c|\le\sqrt{a'_n}$ be
one of the fields of the
path for which the selected orbits continue to simple, pairwise disjoint
periodic orbits that pass through the same vertices and are cut by them into
regular graphs lying in the tubes of Lemma~\ref{tubegeom}. Then the rank of
the matrix $\Omega_c$ is full. This applies to $(\tau,c)=(0,0)$ and to the
limit $(\tau_1,c_*)$ of a regular continuation.
\end{lem}
\begin{proof}
Since $|c|\le\sqrt{a'_n}=o(1)$, the field $X$ lies in the neighborhoods of
Corollary~\ref{fieldcor}, so Theorem~\ref{variation} applies to it.
Each arc has an interior point that does not belong to the other arcs or to
the vertices. Compactness and simplicity give around this point a small flow
box
which the arc itself traverses once and which contains no vertices and no
points of the other arcs. The box may depend on the field and on the arc. On
an arc $p>0$, whence $W>0$: the weight is
positive on the graphs by the
estimate in the tube.
At each vertex the jet of the field is included once. Hence
the assertion on the independence of the observations applies, and by the
part on independence of
Theorem~\ref{variation}
the rank of $\Omega_c$ is full. For the field $Y_n$ the hypotheses hold by
the choice of the cutting, and for the limit of a regular continuation by
Lemmas~\ref{correction}, \ref{tubelimit} and~\ref{separation}.
\end{proof}

\begin{proof}[Proof of Lemma~\ref{move}]
We pass to the subsequence of Lemma~\ref{curve} and use the objects of
Setting~\ref{set:path}. The fifth property follows from the second and third
assertions of Lemma~\ref{weight} and the choice of $d$.

For \((\tau,c)=(0,0)\) the rank of \(\Omega_c\) is full by
Lemma~\ref{fullrank}, and for $\tau=0$ all the requirements of
Definition~\ref{def:continuation} hold.
Existence of a regular continuation on an initial interval follows from the
local theorem for a smooth ODE, and
closedness of the gluing along the solution follows from $\Omega'=0$.
We work on the maximal initial interval $[0,\tau_1)$ on which a regular
continuation exists, that is, on which these
crossings are defined, the graphs remain simple and separate on different
orbits, lie strictly in the tubes, the rank is full and
$|c|<\sqrt{a'_n}$.
Let us check all the possible obstructions at the right end.

By Lemma~\ref{correction} we have $|c|\le a'_n<\sqrt{a'_n}$ on the
interval, so the bound on $c$ is not violated in the limit. By
Lemma~\ref{tubelimit} the graphs keep the margin $|e|<c_0/2$, the limit
$c_*$ exists, and the graphs, the times of the turns and the observations
have limits at the right end. By Lemma~\ref{separation} the limiting orbits
are simple and separate, and by Lemma~\ref{fullrank}
the rank of $\Omega_c$ is again full. We now compute the local functions
$\Omega$ along the limiting crossings. By uniqueness
of continuation on short overlaps these are the same functions as at the end
of the preceding branch.

Thus at $\tau_1$ all four requirements of
Definition~\ref{def:continuation} hold with strict margins. The solution of
the local ODE through $(\tau_1,c_*)$ keeps the list $\Omega$ constant, so the
endpoints of the graphs stay pinned along it. The other requirements are open
conditions: the graphs lie strictly inside the tubes, the curves are simple
and separate, the rank is full, and the bound on $c$ is strict.
Hence, if $\tau_1<1$, this solution is a regular continuation on a larger
interval, contrary to maximality. Therefore $\tau_1=1$, and at one the final
data are taken by continuity.
Thus the path is defined up to $\tau=1$, and we set
$X_{n,\tau}=X_{\tau,c(\tau)}$. Since $|c(\tau)|\le a'_n$, the fourth
assertion of Lemma~\ref{errordiv} gives the second property.

For each $\tau\in(0,1]$ the restriction of $c$ to $[0,\tau)$ is a regular
continuation. Applying Lemmas~\ref{tubelimit} and~\ref{separation} to it, we
see that for every $\tau$ the continued curves are periodic orbits of the
field $X_{n,\tau}$ traversed once, and that they are pairwise disjoint and
keep the order of nesting. They depend continuously on $\tau$, because
$c(\tau)$ is continuous and regular graphs with pinned endpoints depend
continuously on the field.
By Lemma~\ref{junction} and the constancy of
the list $\Omega$, the
continued orbits pass through the same vertices, and the second-order jets
of the return maps at the vertices do not depend on $\tau$. This gives the
third property:
the continued orbits lie in the tubes around the
original ones and hence in the open disk of radius $2R_n$, and
transversality at the endpoints of the graphs provides
the required margin of extension.

Convergence in $C^{\bar h}$ with the
exponent $\bar h$ of Setting~\ref{set:path} is uniform
in $\tau$, by the estimate of the cutoff error in~\eqref{eq:small} and
$|c|\le a'_n$. This gives
the first property, since $\bar h\ge\max(h_0,h_2,h_3)$. Continuity of the path in
$\tau$ in every norm $C^j(K^+)$ follows from~\eqref{eq:path} and the
continuity of $c(\tau)$. On the disk of
radius $2R_n$ the end equals $P(t_n,\cdot)+WQ_{c(1)}$. Its degree does not
exceed $d$, and its coefficients tend to the prescribed ones by
Lemma~\ref{division}, the boundedness of the coefficients of $W$ and the
smallness of $c(1)$. This gives the fourth property and completes the proof.
\end{proof}

\subsection{Full rank at the polynomial end: proof of
Theorem~\ref{ban}}\label{sub:banproof}
In this subsection we prove Theorem~\ref{ban}, using Lemma~\ref{move} and
the avoidance property.

\begin{proof}[Proof of Theorem~\ref{ban}]
The proof is by contradiction and consists of four steps: reduction
to double orbits, deformation to a polynomial field by
Lemma~\ref{move}, computation of the rank at the polynomial end, and
a passage to the limit that contradicts the avoidance property.

\step{Step 1. Reduction to double orbits}
We take \(V\) simultaneously from the residual set of the avoidance property
for $(D,b)$ and from the residual set of admissible families.
If the theorem fails, there exist smooth fields \(Y_n\to F_*\) in
\(C^\infty(K^+)\), each with \(b\) nested neutral
orbits in disks of radius \(R_n\downarrow0\).

We may assume that all
these orbits are double. In a separate interior box
of each orbit, disjoint from the other orbits and from the equilibria, we add
to the transverse equation an arbitrarily small
quadratic term with a cutoff. In rectified coordinates the equation is
\(v'=\kappa\chi(s)v^2\) near \(v=0\), and we choose $\int\chi\ne0$.
The passage inside the rectified box equals
$v\mapsto v/(1-\kappa v\int\chi)$ near zero. Thus the added term
does not change the value and the first
derivative of the passage there and changes the second by
\(2\kappa\int\chi\).
In composition with diffeomorphisms the coefficient of the change is nonzero.
On each turn at most one value of its
own coefficient $\kappa$ is excluded. Even if the orbit originally
belonged to a period annulus, this choice gives exact doubleness.

For each \(n\) we ensure the additional smallness \(2^{-n}\)
in the \(C^n\) norm.
Convergence is preserved, because we impose the additional smallness in
increasing order.

\step{Step 2. Deformation to a polynomial field}
Inside the smallest orbit there is an equilibrium $a_n$,
by the index. Thus we are in Setting~\ref{set:move} with $k=b$, the selected
orbits being the $b$ neutral orbits. We apply Lemma~\ref{move} with $j_0=4$
and any $h_0$,
which leaves a reserve for
additional transversals. By its first property, Corollary~\ref{fieldcor} for
the format $(b(L+4),2,4(2u-1))$ applies to the fields $X_{n,1}$ for
large $n$. In what follows we use the notation of this lemma and of
Section~\ref{sub:moveproof}.
All \(b\) orbits of the field \(P+WQ_{c(1)}\) surround \(a_n\): by the second
property the point $a_n$ remains an equilibrium, and the orbits continue
continuously and do not pass through
it, so the winding number is preserved.

\step{Step 3. The rank at the polynomial end}
We choose a regular horizontal line through the interior
of the common part of the disks bounded by them, and one crossing on it for
each orbit. We choose the height away from the finite list of vertices; it
tends to
zero.
We add these crossings to the cutting,
if necessary singling out a short arc with vertical longitudinal
axis.

Choose an inner link $f$ of each turn, writing the return
as $A\circ f\circ B$ in the coordinate of the new crossing. Consider
variations that leave the other observed passages and the vertex jets
unchanged to first order. By Theorem~\ref{variation} such variations
with an arbitrary pair $(\delta f,\delta f')$ exist, independently
for each turn. The hypotheses of the part on independence hold: by the second
and fifth properties of Lemma~\ref{move} the weight $W_n$ is positive on the
orbits of the field
$X_{n,1}$; the boxes exist because the orbits are pairwise disjoint
simple curves; and the number of arcs and vertices does not exceed $b(L+4)$.

If $A$ or $B$ change as functions, their variations
in the required fixed jets are zero by the composition rule and the
computation at the junctions. We take the change of the argument of $A$ into
account explicitly. For the return $T$
we obtain
\begin{equation}\label{eq:rank}
\binom{\delta T}{\delta T'}=
 \begin{pmatrix} A'&0\\ A'' f' B'& A'B'\end{pmatrix}
 \binom{\delta f}{\delta f'} .
\end{equation}
All the factors are taken at the corresponding points of the turn. The
diagonal in~\eqref{eq:rank} is nonzero by
the regularity of the passages. The displacement has the same matrix.

Altogether we obtain rank $2b$. On an open neighborhood of all these arcs
the resulting smooth field and the polynomial coincide, as do the variations
$\chi WQ$ and $WQ$. For a fixed fiber and finite times this gives coincidence
of the germs of the passages for small variations. Hence, by the fifth
property of Lemma~\ref{move}, the rank $2b$ is attained already by
polynomials $WQ$ of degree $\le d$.
Thus the rank with respect to the physical coefficients equals \(2b\).
After the origin is moved to the chosen horizontal line the rank is
preserved.

\step{Step 4. Passage to the limit}
In the computation of the rank the translation is fixed for the given $n$, so
it is an invertible linear change in the coefficient space. For
the passage to the limit, the translation itself tends to zero, and the
degree is the same. When the horizontal line is moved by a parallel
translation tending to zero, the limit of the coefficients of bounded degree
does not change.
After the cutting we have a single bound on the number of graphs.
The fields lie in one bounded box and the orbits in one square.

All the coefficients tend to \(T^d_0F_*\) by the lemma and \(c(1)=o(1)\).
The multipliers are preserved, so $\Theta=0$, and by the fifth property
of Lemma~\ref{move} we have $d\ge4(2u-1)\ge D$. Choose from the exhaustion
a pair of boxes
$K'$, the first of which contains $T^d_0F_*$ in its interior and the second of
which contains the disk of radius $4R_1$. For large $n$ the polynomial fields
obtained lie in $S_{d,L+4,b,K'}$, so $T^d_0F_*$ belongs to the closure of
this set. This contradicts the avoidance property for $(D,b)$ assumed in the
theorem, because $V$ was taken from its residual set.
\end{proof}

%% file: figures/fig-disks.tex
\begin{tikzpicture}
  \fill[gray!10] (0,0) circle (3.2);
  \fill[gray!24] (0,0) circle (1.6);
  \draw[aux] (0,0) circle (3.2);
  \draw[aux] (0,0) circle (1.6);
  \draw[aux,densely dashed] (0,0) circle (0.8);
  \draw[orbit,rotate around={20:(0.08,0.04)}] (0.08,0.04) ellipse (0.24 and 0.17);
  \draw[orbit,rotate around={20:(0.08,0.04)}] (0.08,0.04) ellipse (0.43 and 0.31);
  \draw[orbit,rotate around={20:(0.08,0.04)}] (0.08,0.04) ellipse (0.62 and 0.46);
  \fill[ink] (0.08,0.04) circle (1.6pt);
  \draw[aux] (0.68,0.42) -- (3.75,2.3);
  \node[lbl,anchor=west,align=left,text width=6.6cm] at (3.8,2.3)
    {$|z|<R_n$: the selected orbits of $Y_n$ around the equilibrium $a_n$};
  \draw[aux] (1.25,0.25) -- (3.75,0.75);
  \node[lbl,anchor=west,align=left,text width=6.6cm] at (3.8,0.75)
    {$|z|<2R_n$: here $\chi_n=1$, the continued orbits stay in this disk, and
     $X_{n,1}$ is polynomial};
  \draw[aux] (2.35,-0.75) -- (3.75,-1.0);
  \node[lbl,anchor=west,align=left,text width=6.6cm] at (3.8,-1.0)
    {$|z|<4R_n$: the support of $\chi_n$; all the fields $X_{n,\tau}$ have the
     same equilibria here};
  \draw[aux] (2.55,-2.35) -- (3.75,-2.55);
  \node[lbl,anchor=west,align=left,text width=6.6cm] at (3.8,-2.55)
    {$|z|>4R_n$: here $X_{n,\tau}=Y_n+\chi\,W_nQ_{c(\tau)}$, with $\chi=1$
     on $K$};
\end{tikzpicture}

%% file: figures/fig-vertices.tex
\begin{tikzpicture}
  \pgfmathsetmacro{\q}{-2.4*cos(45)}
  \draw[aux] (0,-1.5) -- (0,1.5) node[above,lbl] {$a+sv$};
  \draw[aux] (-1.5,0) -- (1.5,0) node[right,lbl] {$a+rw$};
  \draw[orbit] plot[domain=86:4,samples=60,smooth,variable=\t]
    ({\q+2.4*cos(\t)},{\q+2.4*sin(\t)});
  \foreach \r in {1.85,2.95}
    \draw[thinorbit] plot[domain=82:8,samples=60,smooth,variable=\t]
      ({\q+\r*cos(\t)},{\q+\r*sin(\t)});
  \foreach \r/\ang/\st in {2.4/74/orbit,2.4/15/orbit,2.95/74/thinorbit,
                           1.85/74/thinorbit}
    \draw[\st,-{Stealth[length=5pt,width=4pt]}]
      ({\q+\r*cos(\ang)},{\q+\r*sin(\ang)}) --
      ({\q+\r*cos(\ang-2.5)},{\q+\r*sin(\ang-2.5)});
  \pgfmathsetmacro{\so}{\q+sqrt(2.95*2.95-\q*\q)}
  \pgfmathsetmacro{\si}{\q+sqrt(1.85*1.85-\q*\q)}
  \foreach \u in {\so,\si} {\fill (0,\u) circle (1.3pt);
                            \fill (\u,0) circle (1.3pt);}
  \fill[ink] (0,0) circle (2.1pt);
  \node[lbl,ink,anchor=south west,inner sep=2.5pt] at (0,0) {$a$};
  \node[lbl,anchor=south west,inner sep=1.5pt] at (0.02,\so) {$s$};
  \node[lbl,anchor=south west,inner sep=1.5pt] at (\so,0.02) {$r(s)$};
  \node[lbl] at (0.88,0.80) {$t>0$};
  \node[lbl] at (-0.86,-0.72) {$t<0$};
  \begin{scope}[shift={(3.9,-0.75)},
      declare function={hw(\x)=0.46-0.30*exp(-(\x-4.5)*(\x-4.5)/0.9);
                        gr(\x)=\x-\x*\x/6.6;
                        cont(\x)=gr(\x)+0.46*sin(180*\x/6.6)^3*hw(\x);}]
    \draw[aux,densely dashed,fill=gray!16]
      plot[domain=0:6.6,samples=80,smooth,variable=\x] ({\x},{gr(\x)+hw(\x)})
      -- plot[domain=6.6:0,samples=80,smooth,variable=\x]
        ({\x},{gr(\x)-hw(\x)}) -- cycle;
    \draw[aux] (0,-0.75) -- (0,1.0);
    \draw[aux] (6.6,-0.75) -- (6.6,1.0);
    \draw[orbit] plot[domain=0:6.6,samples=80,smooth,variable=\x]
      ({\x},{gr(\x)});
    \draw[thinorbit] plot[domain=0:6.6,samples=80,smooth,variable=\x]
      ({\x},{cont(\x)});
    \draw[orbit,-{Stealth[length=5pt,width=4pt]}]
      (5.55,{gr(5.55)}) -- (5.67,{gr(5.67)});
    \fill[ink] (0,0) circle (2.1pt) (6.6,0) circle (2.1pt);
    \node[lbl,ink,anchor=west,inner sep=4pt] at (6.6,0) {$a$};
    \fill (4.55,0.52) circle (1.6pt);
    \node[lbl,anchor=north,inner sep=3pt] at (4.55,0.52) {equilibrium};
    \draw[<->,aux] (1.7,{gr(1.7)}) -- (1.7,{gr(1.7)-hw(1.7)});
    \draw[aux] (1.73,{gr(1.7)-0.6*hw(1.7)}) -- (2.0,0.12);
    \node[lbl,anchor=north,inner sep=1.5pt] at (2.05,0.12) {$c_0\,p_0(x)^2$};
    \draw[aux] (3.05,{gr(3.05)}) -- (3.2,0.86);
    \node[lbl,anchor=north,inner sep=1.5pt] at (3.2,0.86) {$y(x)$};
    \draw[aux] (3.0,{cont(3.0)}) -- (2.75,2.3);
    \node[lbl,anchor=south,inner sep=1.5pt] at (2.75,2.3)
      {$\widetilde y(x)$};
  \end{scope}
\end{tikzpicture}

%% file: sections/05-annuli.tex
\section{Induction on the number of marked annuli}\label{rings}

In this section we prove the local bound, Theorem~\ref{local}.
A bound on the number of neutral orbits still allows many simple zeros of the
displacement. To apply Theorem~\ref{ban}, we shall create
neutral orbits in different annuli. After each such event,
during the next deformation we preserve the orbits already found.
Lemmas~\ref{constant} and~\ref{path} prepare the proof, which is given in
Section~\ref{sub:localproof}.

\subsection{Orbits between hyperbolic boundaries}\label{sub:constancy}
The first lemma shows that, along a path of fields, the number of periodic
orbits in an annulus without equilibria between two hyperbolic orbits can
change only when a neutral orbit appears in the annulus.

\begin{defn}[Moving periodic orbit]\label{def:moving}
By a \emph{moving periodic orbit} of a path of fields we mean a continuously
chosen curve with a local continuation over one turn.
\end{defn}

\begin{lem}[Local constancy]\label{constant}
Let $X_\tau$, $\tau\in[0,1]$, be a family of smooth fields in a planar
domain, continuous in $\tau$ in the \(C^1\) topology, and let $\gamma^-_\tau$
and $\gamma^+_\tau$ be hyperbolic periodic orbits of the field $X_\tau$
depending continuously on $\tau$, the first lying inside
the second. Suppose that the closed annulus $A_\tau$ between them contains
no equilibria. Then the set of those $\tau$ for which there are no neutral
periodic orbits inside $A_\tau$ is open in $[0,1]$. On this
set the number of periodic orbits of the field $X_\tau$ lying strictly
inside $A_\tau$ is finite and locally constant.
\end{lem}
\begin{proof}
The proof consists of two steps. In the first, the periods of the periodic
orbits lying in the annulus are bounded above and below uniformly over nearby
values of the parameter. In the second, from these bounds we derive the
closedness of the set of parameters for which the annulus contains a neutral
orbit, and the local constancy of the number of orbits.

\step{Step 1. Bounds on the periods}
Fix a value of the parameter. Cover the annulus by finitely many
small open flow boxes, with a margin. For all nearby
values each point of the corresponding small open set
lies on an arc of time \([-T,T]\) issuing from a fixed short
transversal of the given box. This follows, with a margin, from the local
invertibility of the flow map from the transversal and the continuity of the
inverse chart. We take a common \(T\) and shrink the neighborhood of the
parameter. The cover contains the nearby annuli by continuity of the
boundaries (outside narrow collars, membership is determined by the winding
numbers). A simple periodic orbit crosses each such
transversal at most once during its minimal period, because the
sign of the crossing is the same everywhere and a Jordan curve separates the
plane.

If a point of the orbit lies in a small box,
it can be written as $\varphi_t(z)$ with $|t|\le T$ and $z$ on
the fixed transversal. Then $z$ also belongs to this orbit.
Uniqueness of the crossing means that all such times, modulo the
period, are measured from a single point of the time circle.
On the time circle all the visits to one box
therefore lie in the image of one interval of length \(2T\). Hence
the lengths of the intervals are added, even if the visits to a small box
do not form a single interval, and
the periods are bounded above by the number of boxes multiplied by \(2T\).

For the lower bound we shrink the boxes so that from each point of the
smaller part the flow remains in the larger part for some common positive
time; this is possible by compactness and the upper bound on the speed. One
longitudinal coordinate is strictly monotone there, so a return within this
time is impossible. Hence the periods are bounded away from zero. All the
bounds are local in the parameter of the given path.

\step{Step 2. The limit of a sequence and possible multiplicity}
Let $\tau_i\to\tau_0$, and on each fiber choose an interior orbit with its
minimal period. After passing to a subsequence the initial points and the
periods converge, and the limiting period is finite and positive.
By continuity of the flow we obtain a closed regular turn in the limiting
annulus.

If its multiplicity is $m_0>1$, the derivative of the return equals
$\rho^{m_0}$,
where $\rho>0$ is the multiplier of the simple turn. The derivatives converge
by the $C^1$ dependence on the field (for example, through the integral of the
divergence). If the original orbits are neutral, then
$\rho^{m_0}=1$,
hence $\rho=1$. The limit cannot
be a hyperbolic boundary. Consequently, the set of parameters with an
interior neutral orbit is closed on the path.

If there are no neutral orbits at $\tau_0$, the limiting turn is hyperbolic
even as an iterate. On a small
transversal the derivative of the corresponding displacement is nonzero.
Exactly one solution remains nearby. For a path continuous in the parameter,
strict monotonicity of the displacement with different
signs at the ends of an interval suffices, and it persists under $C^1$
closeness. This solution is already given by the continuation
of the simple orbit. In particular, no new orbits can appear near
a boundary.

For fixed
$\tau_0$ an infinite list of distinct orbits would give the same
contradiction with uniqueness. There are
finitely many interior orbits, and each persists strictly between the
boundaries. If additional ones appeared arbitrarily
close, the choice of one such orbit would give a forbidden limiting
sequence. The number is locally constant.
\end{proof}

\subsection{Deformation of several annuli}\label{sub:several}
The next lemma applies the deformation of Lemma~\ref{move} to several annuli
at once, preserving their boundaries and the neutral orbits already marked.

\begin{defn}[Marked collection of annuli]\label{def:annuli}
Let $Y$ be a smooth field on $K^+$. A \emph{marked collection of annuli} of
the field $Y$ in a disk centered at the origin consists of pairwise
separated closed annuli lying in this disk, with the following properties.
\begin{enumerate}
\item The boundaries of the annuli are hyperbolic periodic orbits of the
field $Y$.
All the boundaries are nested and surround at least one common equilibrium.
\item The annuli contain no equilibria.
\item In some of the annuli one neutral periodic
orbit lying inside that annulus is marked. These annuli are called
\emph{marked}, and the remaining annuli are called \emph{free}.
\end{enumerate}
\end{defn}

The equilibrium inside the smallest boundary need not be unique. This is why
the first condition speaks of at least one common equilibrium.

\begin{lem}[A path with marked boundaries]\label{path}
Let $V\in\mathcal V_D$ be an admissible family and $F_*$ its marked field,
and let smooth fields
$Y_n$ converge to $F_*$ in $C^\infty(K^+)$. Suppose that each
$Y_n$ has a marked collection of annuli in the disk of radius
\(R_n\downarrow0\) centered at the origin, consisting of at least one annulus
and of at most a fixed number of annuli.
Then for every integer \(h_0\ge0\), after passing to a subsequence,
there exist an integer $d$ and families of smooth fields $X_{n,\tau}$,
$0\le\tau\le1$, with $X_{n,0}=Y_n$, having the following properties.
\begin{enumerate}
\item $\sup_\tau\|X_{n,\tau}-F_*\|_{C^{h_0}(K^+)}\to0$ as $n\to\infty$,
and the map $\tau\mapsto X_{n,\tau}$ is continuous in every norm $C^j(K^+)$.
\item All the boundaries and the marked orbits continue, continuously in
$\tau$, to periodic orbits of the field $X_{n,\tau}$ with the same
multipliers. They
lie in the disk of radius \(2R_n\) and are nested in the same order. The
annuli between the continued boundaries contain no equilibria.
\item In the disk of radius \(2R_n\) the field $X_{n,1}$ coincides with
a polynomial field of degree at most $d$, and $d$ does not depend on $n$.
\end{enumerate}
\end{lem}
\begin{proof}
Passing to a subsequence, we fix the number of annuli and the number of
marks. Each interior periodic orbit is essential in its
annulus. Otherwise the disk bounded by it would lie in the annulus and would
contain an equilibrium, by the index of the field along a periodic orbit.
Consequently, all the curves under consideration are nested and surround the
common equilibrium.
In each annulus we include in the list both boundaries and the single mark,
if one is given. Among any two neighbors there is a hyperbolic boundary,
including at the junction of two annuli.

Thus the curves of the list are selected orbits in the sense of
Setting~\ref{set:move}.
We apply Lemma~\ref{move} with the given $h_0$ and $j_0=4$. Lemma~\ref{move}
preserves the second jets in full, although here only the
first ones are needed; hence the marked orbit need not be double. All the
boundaries and marks
continue with the same multipliers.

Let us verify that there are no
equilibria in the moving annuli. In the disk of radius $4R_n$ the set of
zeros is preserved exactly. For each such zero the winding number of any
moving boundary around it is constant, because the speed is nonzero on the
boundary. Membership in an annulus is determined by these two indices.
Zeros outside the disk certainly lie outside the moving annuli. We obtain all
three assertions.
\end{proof}

\subsection{Stopping at the first new neutral return: proof of
Theorem~\ref{local}}\label{sub:localproof}
In this subsection we prove Theorem~\ref{local}. Recall its statement: under
the avoidance property for $(D,b)$ and condition \Pc{2}, for a generic
family $V\in\mathcal V_D$ all smooth fields sufficiently close to the marked
field $F_*$ in a finite norm on $K^+$ have at most $M$ hyperbolic periodic
orbits in a disk $U$ centered at the origin.

The proof is by
contradiction. If there is no local bound, there are fields $Y_n\to F_*$ for
which the number of hyperbolic periodic orbits in shrinking disks
grows without bound. In Steps 1 and 2, from these orbits we select $b$
pairwise separated nested annuli without equilibria. The boundaries of the
annuli are hyperbolic, and the number of orbits inside each annulus tends to
infinity. The idea is
to supply the annuli with marked neutral orbits one after another: when
all $b$ annuli are marked, we obtain a contradiction with
Theorem~\ref{ban}.

In
Step~3 we consider the largest number $r$ of marked annuli attainable
in the sense of Definition~\ref{def:marks} and show that $r<b$. In Steps
4 and 5 we apply the deformation of Lemma~\ref{path} to a sequence with $r$
marks. At the end of the path the field is polynomial, and by condition
\Pc{2} at most $\Nhyp(d,L)$ hyperbolic orbits remain in a free
annulus. Hence, by Lemma~\ref{constant}, a neutral orbit appears in some free
annulus along the path. At the first such
moment the number of marked annuli becomes greater than $r$. In Step~6
a diagonal argument turns these stops into a sequence for which a number
greater than $r$ is attainable. This contradicts the choice of $r$.

Fix $D\ge2$ and set \(b=D(D+1)+1\), as in \sect{neutral}. Let
$V\in\mathcal V_D$ be a generic family that is admissible and for which the
conclusion of Theorem~\ref{ban} holds, and let $F_*$ be its marked field.
We also assume that condition \Pc{2} holds.

\begin{defn}[Attainable number of marks]\label{def:marks}
A number \(r\in\{0,\ldots,b\}\) is called attainable if there exist
smooth fields $Y_n$ converging to \(F_*\) in \(C^\infty(K^+)\)
such that each $Y_n$ has, in the disk of radius $R_n\downarrow0$ centered
at the origin, a marked collection of \(b\) annuli
\textup{(}Definition~\ref{def:annuli}\textup{)} with the following
properties.
\begin{enumerate}
\item Exactly \(r\) of the annuli are marked.
\item In each free annulus all the interior periodic orbits
are hyperbolic, and their number tends to infinity as $n\to\infty$.
\end{enumerate}
\end{defn}

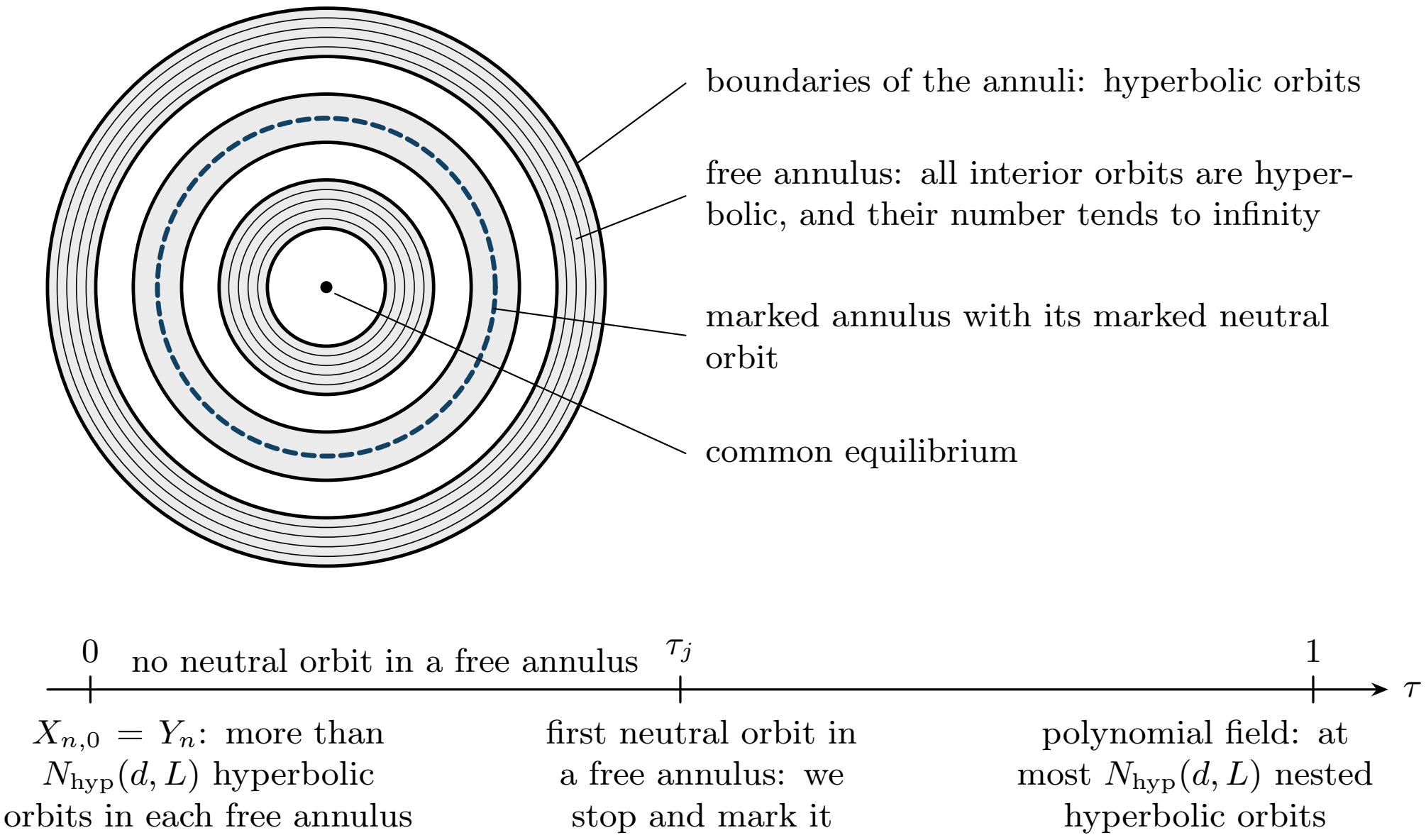
\begin{figure}[ht]
\centering
\input{figures/fig-annuli}
\caption{Above: three of the $b$ annuli of Definition~\ref{def:marks}, one
of them marked. Below: the deformation path of Step~5. As long as a free annulus
contains no neutral orbit, the number of periodic orbits in it is constant
by Lemma~\ref{constant}, whereas at $\tau=1$ it contains at most
$\Nhyp(d,L)$ hyperbolic orbits. Hence a neutral orbit appears in a free
annulus, and $\tau_j$ is the first such moment. The marks made earlier are
preserved along the path. Other periodic orbits of the marked annulus are not
drawn.}
\label{fig:annuli}
\end{figure}

Figure~\ref{fig:annuli} shows three of the $b$ annuli of such a collection,
one of them marked, together with the deformation path of Step~5 below.

\begin{proof}[Proof of Theorem~\ref{local}]
Recall that \(b=D(D+1)+1\). If the conclusion fails for
the chosen generic \(V\), there are \(Y_n\to F_*\) smoothly with growing
finite samples of hyperbolic orbits in disks of radius \(R_n\downarrow0\).

\step{Step 1. The number of equilibria}
The number of equilibria in these disks is bounded after passing to
a subsequence.
To see this, embed a subsequence into a single smooth curve
by Lemma~\ref{curve}. By the proof of Lemma~\ref{division} with $m=1$, the
module of germs modulo the ideal of the components, over
the ring of the parameters, is generated by a finite list of monomials
containing the unit: one can take the column $v$ of all monomials of degree
$<u$, of length $s=u(u+1)/2$. Multiplication by each phase coordinate is
expressed on
this list by a square matrix with coefficients smooth in the parameters.
Namely, for $i=1,2$ we obtain the identities
\[
 z_i v(z)-M_i(t)v(z)=F_1(t,z)U_i(t,z)+F_2(t,z)V_i(t,z)
\]
with smooth columns $U_i,V_i$.

There are finitely many representations,
so they have a common neighborhood.
At each common zero in a sufficiently small common neighborhood, the vector
of values of the monomials is nonzero, because the first entry
of $v$ equals one, and is an eigenvector
with eigenvalue equal to this coordinate (up to transposition). Thus $z_i$
belongs to the spectrum of $M_i(t)$, and
we have a finite grid over the two spectra with a common bound on its
cardinality:
even without commutativity of the chosen matrices there are at most
$S=s^2$ admissible pairs. This is a bound on the number of geometric zeros in
our disks on the tail of the subsequence.

\step{Step 2. Selection of the annuli}
Each orbit surrounds an equilibrium. Choosing the most frequent
equilibrium, from a sample of cardinality $m_n$ we keep at least
$\lceil m_n/S\rceil$ curves around one zero. The disks bounded by them
are nested, by separation and because trajectories do not intersect.
Thus we keep a nested chain of growing cardinality. Each
other zero falls into at most one gap between neighbors.
Cutting the chain between neighbors separated by some zero, we obtain at
most $S$ blocks. The length of the largest is at least
$m_n/S^2$, so we obtain an arbitrarily long block without zeros
between its extreme curves.

We divide the block into \(b\) consecutive groups
with growing minimum of the lengths, keeping in each group its two extreme
cycles as the boundaries of its annulus: one can take groups of length
$\lfloor m_n/(bS^2)\rfloor$, discarding the remainder. The annuli are pairwise
separated: between the last
boundary of a group and the first boundary of the next one there is a gap,
since these are different closed curves.
If there is a neutral orbit inside, we mark one. The remaining annuli have
only hyperbolic orbits, whose number in each grows
at least like the length of the group minus two. Passing
to a subsequence, we assume that the set of annuli in which
a neutral orbit is marked does not depend on $n$.

\step{Step 3. The maximal attainable number of marks}
The previous step, after passing to a subsequence, gives a sequence as in
Definition~\ref{def:marks}, so the set of attainable numbers is nonempty. Let
\(r\) be the largest attainable number. If the number $b$ were attained by
fields $Y_n$, their $b$ marked orbits would be distinct and pairwise nested:
each of them is essential in its annulus, as shown in the proof of
Lemma~\ref{path}, and the annuli are pairwise separated and nested. Moreover,
for large $n$ the disk of radius $R_n$ would lie in the disk of
Theorem~\ref{ban}, and the field $Y_n$ would lie in its neighborhood of the
field $F_*$. Hence the value \(r=b\) is impossible by Theorem~\ref{ban}.

In the definition of the maximum we allow the whole sequence to change.
The free annuli contain no neutral
orbits, by the definition of attainability.

\step{Step 4. Choosing the degree before choosing the term}
Let \(r<b\). First fix any integer \(j>0\). Apply
Lemma~\ref{path} with \(h_0=\max(j,h_2)\), where $h_2$ is the order of the
norm from the first assertion of Corollary~\ref{fieldcor}: closeness in
\(C^{h_2}\) ensures the conclusion of Proposition~\ref{graphs}. Then at the
end of the path as well, for sufficiently late terms, all simple orbits in
the disk have a common bound \(L\) on the number of regular graphs. For each
closed arc the nonzero longitudinal velocity gives a margin for extension.
The interior orbits of one annulus are nested, because by the index each of
them surrounds its inner boundary.

We take the number \(\Nhyp(d,L)\) from
condition \Pc{2} for the degree obtained. We take a term of this subsequence so
late that along the whole path the distance
from \(F_*\) in \(C^j\) is less than \(2^{-j}\), the radius satisfies
\(2R_n<2^{-j}\), and the initial number of orbits in each unmarked annulus is
greater than \(\max(j,\Nhyp(d,L))\).

The order of choice can be written in the form
\[
 \forall j\quad\exists d(j),\ \exists\text{ an infinite subsequence}
 \quad\exists n=n(j)
\]
with the listed properties. In particular, the quantity
$\Nhyp(d(j),L)$ is already fixed when $n$ is chosen.  The condition on
the minimum over the free annuli holds simultaneously because their number is
finite.

\step{Step 5. The first stop}
On the path there is necessarily a parameter value at which some
unmarked annulus contains a neutral orbit. By Lemma~\ref{path}, the hypotheses
of Lemma~\ref{constant} hold: the path is continuous in $\tau$ in $C^1$, the
boundaries are hyperbolic and continue continuously, and the annuli between
them contain no equilibria. Otherwise,
by Lemma~\ref{constant} the number of hyperbolic orbits in each such annulus
is constant, and then the final polynomial field has more than \(\Nhyp(d,L)\)
of them.
They stay hyperbolic for the polynomial on the whole plane, because the
annuli lie strictly inside the domain where the fields coincide, so their
number contradicts condition \Pc{2}.

For each unmarked annulus the set of parameters at which
a neutral orbit appears is closed, by Lemma~\ref{constant}.
There are finitely many annuli, so the union of these sets is closed.
We take its smallest element. At this moment
we mark one orbit in every newly affected annulus.
In the remaining unmarked annuli there are no neutral orbits at this
moment either, so more than \(j\) hyperbolic orbits are preserved
in each of them. The old marks are preserved by Lemma~\ref{path}.

For the indices in the original free list $I$ set
\begin{equation}\label{eq:event}
E_i=\{\tau\in[0,1]\mid
 \text{annulus }i\text{ contains an interior neutral orbit}\},
 \qquad \tau_j=\min\bigcup_{i\in I}E_i .
\end{equation}
The union of the sets $E_i$ is nonempty by what has been proved and closed by
Lemma~\ref{constant}, and $0\notin E_i$ by the second condition
of Definition~\ref{def:marks}. Hence the minimum in~\eqref{eq:event} exists
and $0<\tau_j\le1$. If $\tau_j\notin E_i$, the whole closed
interval $[0,\tau_j]$ does not meet $E_i$, and local constancy
gives the same number at the endpoint as well. If $\tau_j\in E_i$,
one new mark suffices regardless of the number of neutral orbits.
This includes simultaneous events, tangency in the parameter and the
emergence of a period annulus, so no transversal birth of a fold has to be
assumed.

\step{Step 6. The diagonal sequence}
Now we let \(j\) tend to infinity. The fields taken at the first
events converge to \(F_*\) in all finite norms. We choose
a subsequence with a constant new number of marked annuli.

For each fixed $h$ and $j\ge h$ the distance in $C^h$
is at most $2^{-j}$, and all the annuli lie in the disk of radius $2^{-j}$.
Hyperbolicity of the boundaries, absence of zeros and the common interior
equilibrium are given by Lemma~\ref{path} and its proof. The annuli are
pairwise separated, and the old marks lie inside their annuli, because the
continued curves are nested in the same strict order. If free
annuli remain, the minimal number of interior orbits in them exceeds $j$.
If all the annuli are marked, this requirement is vacuous. Thus the new
number of marks is indeed attainable.

It is strictly greater than \(r\), which contradicts maximality. Here the
degree \(d\) may depend on \(j\) and
on the whole original sequence, but for each fixed \(j\) it is determined
before a late term is chosen. At
the next step of the induction a completely new degree is allowed.

Thus the original sequence is excluded. It remains to recall the passage
to the stable bound described in Remark~\ref{rem:sequential} as the
sequential form of the local problem. In the space of smooth fields on $K^+$ take
a countable base of decreasing neighborhoods of $F_*$ and disks of radii
tending to zero. If there were no common bound for any pair,
one could choose from the $n$-th neighborhood a field with more than $n$
hyperbolic orbits in the $n$-th disk. This would give precisely the excluded
sequence. Theorem~\ref{local} is proved.
\end{proof}

%% file: figures/fig-annuli.tex
\begin{tikzpicture}
  \fill[gray!16,even odd rule] (0,0) circle (2.6) (0,0) circle (2.15);
  \fill[gray!16,even odd rule] (0,0) circle (1.8) (0,0) circle (1.35);
  \fill[gray!16,even odd rule] (0,0) circle (1.0) (0,0) circle (0.55);
  \foreach \r in {0.64,0.73,0.82,0.91,2.24,2.33,2.42,2.51}
    \draw[line width=0.3pt] (0,0) circle (\r);
  \foreach \r in {0.55,1.0,1.35,1.8,2.15,2.6}
    \draw[orbit] (0,0) circle (\r);
  \draw[ink,line width=1.3pt,densely dashed] (0,0) circle (1.575);
  \fill (0,0) circle (1.6pt);
  \draw[aux] (2.33,1.15) -- (3.35,1.9);
  \node[lbl,anchor=west,align=left,text width=6.3cm] at (3.4,1.9)
    {boundaries of the annuli: hyperbolic orbits};
  \draw[aux] (2.33,0.45) -- (3.35,0.85);
  \node[lbl,anchor=west,align=left,text width=6.3cm] at (3.4,0.85)
    {free annulus: all interior orbits are hyperbolic, and their number
     tends to infinity};
  \draw[aux] (1.56,-0.2) -- (3.35,-0.45);
  \node[lbl,anchor=west,align=left,text width=6.3cm] at (3.4,-0.45)
    {marked annulus with its marked neutral orbit};
  \draw[aux] (0.08,-0.06) -- (3.35,-1.55);
  \node[lbl,anchor=west,align=left,text width=6.3cm] at (3.4,-1.55)
    {common equilibrium};
  \draw[->,line width=0.6pt] (-2.6,-3.75) -- (9.9,-3.75) node[right,lbl] {$\tau$};
  \foreach \x in {-2.2,3.3,9.2} \draw[line width=0.6pt] (\x,-3.63) -- (\x,-3.87);
  \node[lbl,above] at (-2.2,-3.63) {$0$};
  \node[lbl,above] at (3.3,-3.63) {$\tau_j$};
  \node[lbl,above] at (9.2,-3.63) {$1$};
  \node[lbl,above] at (0.55,-3.72) {no neutral orbit in a free annulus};
  \node[lbl,below,align=center,text width=3.9cm] at (-1.1,-3.9)
    {$X_{n,0}=Y_n$: more than $\Nhyp(d,L)$ hyperbolic orbits in each free
     annulus};
  \node[lbl,below,align=center,text width=3.9cm] at (3.5,-3.9)
    {first neutral orbit in a free annulus: we stop and mark it};
  \node[lbl,below,align=center,text width=3.9cm] at (8.1,-3.9)
    {polynomial field: at most $\Nhyp(d,L)$ nested hyperbolic orbits};
\end{tikzpicture}

%% file: sections/06-reduction-proof.tex
\section{Proof of Theorem~\ref{reduction} and necessity of condition
\texorpdfstring{\textup{(P2)}}{(P2)}}\label{final}

In this section we complete the proof of Theorem~\ref{reduction} and prove
Proposition~\ref{necessity} and Corollary~\ref{equiv}.
Let us assemble what has been proved. In \sect{red},
Proposition~\ref{transfer} reduced the problem
to a local bound near a single field. We proved this local bound,
Theorem~\ref{local}, in \sect{rings} by
induction on the number of marked annuli. The induction uses
Theorem~\ref{ban}, the exclusion
of $b$ nested neutral orbits, and condition \Pc{2}, the bound for
the polynomial end of the deformation. We obtained the exclusion in
\sect{neutral} from the avoidance property of
Definition~\ref{def:avoid} by means of the deformation of Lemma~\ref{move},
which rests on Theorem~\ref{variation}, Proposition~\ref{graphs} and
Lemma~\ref{division}. It remains to derive the avoidance property from
condition \Pc{1}.

\subsection{Proof of Theorem~\ref{reduction}}\label{sub:reductionproof}

Recall that the set $S_{d,L,b,K}$ was introduced in
Definition~\ref{def:S}. No closure is taken in that definition, and in
condition \Pc{1} the closure is taken in the whole coefficient space, before
the intersection with the subspace $E_{D,d}$.

\begin{proof}[Proof of Theorem~\ref{reduction}]
Fix one of the numbers $D$ of condition \Pc{1} and set $b=D(D+1)+1$.
The map that assigns to a family $V\in\mathcal V_D$ the jet $T^d_0F_*$ of
its marked field is continuous and takes open sets to open
subsets of $E_{D,d}$, by Lemma~\ref{jetopen}. Hence, since the closed set
$E_{D,d}\cap\overline{S_{d,L,b,K}}$ has no interior points relative to
$E_{D,d}$, the preimage
of its complement is open and dense in $\mathcal V_D$. Intersecting over
the countable collection of triples $(d,L,K)$, we obtain the avoidance
property for $(D,b)$.

Thus for each $D$ of condition \Pc{1}
both hypotheses of Theorem~\ref{local} hold, and its conclusion is true for
these $D$. Let us recall how these hypotheses are used. The avoidance
property serves as a hypothesis of Theorem~\ref{ban}, which we proved in
\sect{neutral} for families in the intersection of the
residual set just obtained with the residual sets of \sect{var}. We apply
condition \Pc{2} in \sect{rings} when we choose the number
$\Nhyp(d(j),L)$.

The set $\mathcal V_D$ is open and nonempty, and the space of families is
a Baire space. Hence a generic family $V\in\mathcal V_D$ exists, and by
Theorem~\ref{local} its marked field $F_*$ has a local bound. Thus for
each $D$ of condition \Pc{1} there is a field whose jet of order $D-1$ at the
origin vanishes and which satisfies the conclusion of Theorem~\ref{local}.
Proposition~\ref{transfer} requires one such field for each order $D$ in
an unbounded set. It constructs, for every base $B$, an open dense set
$\mathcal U_B\subset\mathcal F(B)$ with the required property.
\end{proof}

\begin{rem}[Localization of condition \textup{(P1)}]\label{rem:localization}
In condition \Pc{1} it suffices to require empty interior relative to
a nonempty open set of marked jets that is consistent across the degrees.
The precise version is as follows. Choose a nonempty open
$\mathcal W_D\subset\mathcal V_D$, where the neighborhood $\mathcal V_D$ has
already been shrunk as at the beginning of \sect{var}. For each degree $d$
denote by $J_d(\mathcal W_D)$ the set of all marked jets attained on it. It
is open in $E_{D,d}$ by Lemma~\ref{jetopen}: small shifts are realized by
means of a cutoff function, without changing the marked parameter. The same is
true for the image of any nonempty open part of $\mathcal W_D$.

If each set $E_{D,d}\cap\overline{S_{d,L,b,K}}$ has
empty interior in the corresponding $J_d(\mathcal W_D)$, then the preimages
of the complements are open and dense in one and the same $\mathcal W_D$,
the residual conditions of \sect{var} are preserved, and the rest of the
proof does not change. A common domain $\mathcal W_D$ is needed in order to
apply the Baire theorem: nonempty open domains chosen independently for
different degrees may have empty intersection.
\end{rem}

\subsection{Necessity of condition \texorpdfstring{\textup{(P2)}}{(P2)}:
proof of Corollary~\ref{equiv}}\label{converse}

Condition \Pc{2} is necessary: the assertion of the Hilbert--Arnold problem
implies even the finiteness of the numbers $H(d)$.

\begin{prop}\label{necessity}
Let $d\ge1$, $D=d+1$ and $q=D(D+1)$. Suppose that
in $\mathcal F(\mathbb T^q)$ the set of families in which the number of
limit cycles is bounded uniformly in the parameter is dense. Then
$H(d)<\infty$.
\end{prop}
\begin{proof}
The proof consists of two steps.

\step{Step 1. A bound on the number of hyperbolic orbits}
We show that the number of hyperbolic periodic orbits of
fields of degree at most $d$ is bounded. By assumption, the open set
$\mathcal V_D$ of \sect{red} contains a family $V$ with
$\#\LC(V_a)\le M$ for all $a$. Let $F_*=V_{a_*(V)}$ be its marked
field, and let $H_*$ denote the homogeneous part of degree $D$ of the field
$F_*$ at the origin.

Take an arbitrary field $P$ of degree at most $d$ and
a number $c>0$. The coefficients of the field
$c^{-1}\epsilon^DP(x/\epsilon)$ tend to zero as $\epsilon\to0$,
because $\deg P<D$. Let $u_\epsilon$ be the vector of these coefficients.
For small $\epsilon$ we have $|u_\epsilon|<\rho/4$, and by
Remark~\ref{rem:VD} the equation $J_V(a)=u_\epsilon$
has in the ball of radius $\rho$ a unique solution
$a(\epsilon)=a_V(u_\epsilon)$, which depends continuously
on $u_\epsilon$. Hence $a(\epsilon)\to a_V(0)=a_*(V)$, and the jet
of order $D-1$ of the fiber $V_{a(\epsilon)}$ at the origin equals
$c^{-1}\epsilon^DP(x/\epsilon)$. Then
\[
 c\,\epsilon^{-D}V_{a(\epsilon)}(\epsilon z)=P(z)+cH_\epsilon(z)+O(\epsilon),
\]
where $H_\epsilon\to H_*$ is the homogeneous part of degree $D$ of the fiber
$a(\epsilon)$, and the remainder is estimated in $C^1$ on compact sets by
Taylor's formula, uniformly over the fibers. Thus the rescaled fields
converge to $P+cH_*$ in $C^1$ on compact sets.

Hyperbolic periodic orbits persist under $C^1$-small perturbations,
and the continuations of distinct orbits lie in disjoint neighborhoods
and are therefore distinct. The rescaling $z=x/\epsilon$, together with
multiplication of the field by a positive number, takes the hyperbolic
periodic orbits of the rescaled field to hyperbolic periodic orbits of the
fiber $V_{a(\epsilon)}$ lying in the chart. A hyperbolic orbit is isolated,
that is, it belongs to $\LC(V_{a(\epsilon)})$. Consequently, the field
$P+cH_*$ has at most $M$ hyperbolic periodic orbits. If the field $P$ has
$m$ hyperbolic periodic orbits, then for small $c$ the field $P+cH_*$ also
has at least $m$ of them. Hence $m\le M$.

\step{Step 2. From hyperbolic orbits to limit cycles}
The argument of this step essentially coincides with the
proof of \cite[Lemma~11.8]{Poly}, see \sect{app:matching}. We give it for
completeness. Suppose that a field $P$ of degree at most $d$ has limit cycles
$\gamma_1,\ldots,\gamma_m$. Consider the fields
\[
 P_\theta=\cos\theta\,P+\sin\theta\,P^\perp,\qquad P^\perp=(-P_2,P_1).
\]
They are obtained by rotating the vectors of the field $P$ through the angle
$\theta$, their degree is at most $d$, and
$\partial_\theta P_\theta=P^\perp$ at $\theta=0$.

On an analytic
transversal to $\gamma_i$ with coordinate $x$, the displacement
$\Delta_i(x,\theta)$ after one turn is analytic, and $\Delta_i(x_i,0)=0$ at
the point $x_i$ of the cycle. By
formula~\eqref{eq:first} with $W=1$ and $Z=P^\perp$ the derivative
$\partial_\theta\Delta_i(x_i,0)$ is nonzero, since
$\det(P,P^\perp)=|P|^2>0$ on the cycle. Hence near $(x_i,0)$ the zero set of
$\Delta_i$ is the graph of an analytic function $\theta=g_i(x)$, and
$\partial_\theta\Delta_i\ne0$ in this neighborhood. The cycle $\gamma_i$ is
isolated, so $g_i$ does not vanish identically and has a zero of finite
multiplicity $\mu_i$ at $x_i$.

We choose the transversals so short, and the
neighborhoods of the cycles $\gamma_i$ so small and pairwise disjoint, that
a periodic orbit lying in the neighborhood of the cycle $\gamma_i$ crosses
its transversal exactly once per turn. Then the periodic orbits of the field
$P_\theta$ in this neighborhood are in one-to-one correspondence with the
solutions of the equation $g_i(x)=\theta$, and orbits close to different
cycles are distinct. The identity
$\Delta_i(x,g_i(x))=0$ implies
\[
 \partial_x\Delta_i=-\partial_\theta\Delta_i\cdot g_i' ,
\]
so the orbit is
hyperbolic if $g_i'(x)\ne0$. For small $\theta\ne0$ the equation
$g_i(x)=\theta$ has near $x_i$ one solution if $\mu_i$ is odd, and two
solutions if $\mu_i$ is even and the sign of $\theta$ coincides with the
sign of the derivative $g_i^{(\mu_i)}(x_i)$. At these solutions $g_i'\ne0$.

Let $m_0$ be the number of cycles with odd $\mu_i$, and let $m_+$ and $m_-$
be the numbers of cycles with even $\mu_i$ and, respectively, positive and
negative derivative $g_i^{(\mu_i)}(x_i)$. For small $\theta>0$ the field
$P_\theta$ has at least $m_0+2m_+$ hyperbolic periodic orbits, and for small
$\theta<0$ at least $m_0+2m_-$. One of these numbers is at least
$m_0+m_++m_-=m$. By Step~1 we obtain $m\le M$.
\end{proof}

\begin{proof}[Proof of Corollary~\ref{equiv}]
The first statement implies the second, because an open dense set is
residual. A residual set in a Baire space is dense, so by
Proposition~\ref{necessity} the second statement implies the third for
$d\ge1$. For $d=0$ there are no limit cycles. The third
statement implies \Pc{2}, and the first follows by Theorem~\ref{reduction}.
\end{proof}

%% file: sections/07-polynomial.tex
\section{Polynomial returns with common coefficients: conditions
\texorpdfstring{\textup{(P1)} and \textup{(P2)}}{(P1) and (P2)}}\label{poly}

In this section we derive conditions \Pc{1} and \Pc{2} from the results of the
manuscript~\cite{Poly}. The main statement is
Theorem~\ref{closure}, which
bounds the number of cubes needed to cover the closure of the set
$S_{d,L,b,K}$ of polynomial fields with $b$ neutral periodic orbits of full
rank. Proposition~\ref{avoid} deduces from this bound that the jets of
the marked field avoid the closures of these sets, which is the avoidance
property of Definition~\ref{def:avoid}. Along the way we also obtain
condition \Pc{1} itself, see Remark~\ref{rem:P1}.
Proposition~\ref{endbound} is condition \Pc{2}; it follows directly from the
finiteness of the Hilbert numbers \cite[Theorem~1.1]{Poly}.
Sections~\ref{red}--\ref{final} do not depend on this section.

The section is organized as follows. In Section~\ref{sub:closure} we state
Theorem~\ref{closure}. In Section~\ref{analytic} we list in detail
the results of~\cite{Poly} that we use and prove
Lemma~\ref{open}, which extends the absolute finiteness of~\cite{Poly} to
systems composed of several non-closed returns. In
Section~\ref{sub:components} we derive from it Lemma~\ref{components},
a uniform bound on the number
of components of regular fibers. We prove
Theorem~\ref{closure} in Section~\ref{sub:projection} and the two
propositions in Section~\ref{sub:corollaries}.

\subsection{A bound on the closure}\label{sub:closure}

Recall from Section~\ref{defs} that $P$ denotes both a planar field of degree
at most $d$ and the
vector of all its coefficients in the standard monomial basis, so that
$P\in\mathbb R^N$, $N=(d+1)(d+2)$, and that a box is a product of bounded
intervals. Regular graphs, witnesses, the sets $S_{d,L,b,K}$ and the fixed
countable exhaustion were introduced in Definitions~\ref{def:graph}
and~\ref{def:S}.

\begin{thm}[Closure of neutral returns]\label{closure}
For all
integers $d,L,b\ge1$ and every pair of boxes $K$ there exists a constant $C$
such that for each $\delta\in(0,1)$ the closure of the set $S_{d,L,b,K}$
is covered by at most $C\delta^{-(N-b)}$ cubes of side $C\delta$.
If $2b>N$, the set $S_{d,L,b,K}$ is empty.
\end{thm}

\begin{rem}[Where the difficulty lies]\label{rem:difficulty}
For a fixed return, the condition $\Delta_i=0$ closes the orbit,
and $\partial_{x_i}\Delta_i=0$ means neutrality. If the
$b$ inputs are allowed to vary, a formal dimension count gives
$N+b-2b=N-b$. The difficulty lies in passing to the closure over all
admissible turns, including the case when the transversals degenerate.

To see this, consider a special case. Suppose that all the marked
data have compact closure in an atlas of analytic branches of the return map
and that the rank $2b$ is preserved at all limiting zeros. Then near each
such zero the equations define a smooth graph over $N-b$ variables. On
a smaller closed box it is Lipschitz. A finite cover by such boxes and an
ordinary grid in their bases give the bound of Theorem~\ref{closure} directly.

When transversality is lost or the time of a turn is unbounded, this
argument does not apply. A countable union of sets with good local bounds
may be dense, like the set of rational points in a cube. For this reason we
need a single bound, obtained before passing to the
closure.
\end{rem}

We first establish two auxiliary lemmas, in Sections~\ref{analytic}
and~\ref{sub:components}, and then prove the theorem in
Section~\ref{sub:projection}.

\subsection{Results of \texorpdfstring{\cite{Poly}}{[O]} and non-closed
systems}\label{analytic}

Fix the degree, the phase square and the coefficient box, with a small
enlargement. In this subsection page numbers that are given without
a citation refer to~\cite{Poly}. Appendix~\ref{app:O} collects the notions of
the manuscript that we use and
the statements of the cited results, and \sect{app:glossary} gives a glossary
of terms.

The argument separates three tasks. Geometry must
provide a finite choice of types of links. Analysis must exclude
an infinite sequence of isolated solutions of a single extended
system. Finally, when the parameters vary, we need one bound on the number of
components of regular fibers; we prove this last step directly.

\begin{defn}[Links, words and non-closed returns]\label{def:objects}
The geometric preparation divides the domain into finitely many pieces
with data chosen subanalytically jointly with the field. We use the following
terms.
\begin{itemize}
\item \emph{Links} are the passages and connectors from which words are
composed, see \sect{app:matching}. On a single link the relation between
input and output
is given by a regular system in extended coordinates. For a short passage
at a regular point the local connector \cite[(11.3)]{Poly} is used.
The auxiliary coordinates of different links are initially independent.
\item \emph{Margins} are positive functions that define the strict
conditions of a domain.
\item A \emph{word} is an ordered list of links with conditions that
adjacent endpoints coincide. Different copies of one link may have
different inputs.
\item The \emph{preparation parameters} describe the geometry of a link, and
the \emph{clocks}, in the notation of \cite{Poly}, are the variables in which
its traversal is described.
\item A \emph{non-closed return} is cut into links like a closed
orbit, but its output on the initial transversal may differ from its input.
\end{itemize}
\end{defn}

Figure~\ref{fig:turn} in Section~\ref{sub:projection} shows one turn of
a non-closed return cut into links.

\paragraph{The results of \cite{Poly} that we use.}
We use the following nine groups of statements of \cite{Poly}. For each group
we indicate what exactly is used and where.
\begingroup
\renewcommand{\theenumi}{\textup{(O\arabic{enumi})}}
\renewcommand{\labelenumi}{\theenumi}
\setlength{\leftmargini}{3.1em}
\begin{enumerate}
\item\label{pr:geom}\emph{Geometric preparation.} \cite[Theorem~9.1]{Poly}
with the explanations on pp.~118--119, \cite[Theorem~9.7]{Poly}
together with the joint description of the subdivisions on p.~127 and the
further finite refinements of \cite[Theorem~10.1]{Poly}, see \sect{app:geometry}.
From here we take the finite lists of pieces, charts and passage rules common
to all fields of a given degree, and the bounded analytic families with
extension to larger boxes. All cuts are globally subanalytic jointly in the
phase coordinates and the coefficients of the field \cite[p.~127]{Poly}. From
this result, from the description of the external coordinates
in~\ref{pr:link} and from the constructions of \cite[\S\S\,9--10]{Poly} one
derives the following property, which is needed in the proof of
Theorem~\ref{closure}.
\begin{itemize}
\item[\textup{(SA)}] For each word, the values of all the preparation data
that depend only on the field and enter the external coordinates $p_w$ of the
systems of \cite[Theorem~11.4]{Poly} are globally subanalytic functions of the
coefficients of the field on the cells of a finite globally subanalytic
partition of the coefficient space. In \cite{Poly} these data are called
parameter-only preparation data, see pp.~128 and~149.
\end{itemize}
In \cite{Poly} property \textup{(SA)} is not stated as a single assertion. Global
subanalyticity is asserted there for the parameter functions of
\cite[Theorem~9.1]{Poly} and for the cuts. The remaining data are obtained
from them by
rational powers on sign cells, selection of algebraic roots, bounded
analytic operations and fixed comparisons, and these operations
preserve global subanalyticity \cite[pp.~119 and~127]{Poly}. We prove property
\textup{(SA)} by going through the constructions of
\cite[\S\S\,9--10]{Poly} in Appendix~\ref{app:SA}, Lemma~\ref{SAlemma}. For a
single field the values
$p_w$ are fixed by~\cite[Theorem~11.4(2)]{Poly}. But
this alone would not be enough, nor would the existence of
a partition separately for each $P$.
\emph{Used} in the proof of Proposition~\ref{representation}: the finite
choice of
types of links and properties B and C. Property \textup{(SA)} is used in
Step~1 of that proof.
\item\label{pr:link}\emph{Link.} \cite[Theorem~10.1(1) and~(2),
Lemma~10.3]{Poly} and the following places in the construction of the
systems in \cite[\S\,11.2]{Poly}:
the description of the external coordinates $p_w$ on p.~149,
the encoding rules 1--4 on pp.~149--150, the list of domains and their
positive-margin completeness on pp.~150--151, the local form of the mismatch
and formula \cite[(11.6), p.~151]{Poly}, see \sect{app:terminal} and
\sect{app:matching}. A link
is given by a transfer equation, regular ties of the
arguments and a domain with a finite list of margins to be checked. At
fixed parameters, on the graph of the ties near an actual passage,
the equation equals the physical mismatch at independently proposed nearby
endpoints, multiplied by a nonzero analytic factor. The \emph{physical
mismatch} is the difference, in the transverse coordinate, between the
proposed final endpoint and the point where the trajectory of the proposed
initial endpoint meets the transversal line through the final endpoint
(Figure~\ref{fig:turn}, right). In particular, the equation and the mismatch
have the same zeros, and at the zeros the derivative of the equation with respect
to the proposed final state coordinate is nonzero. It is exactly this form
that we need: under normalization by an endpoint and under a change of clock
the mismatch itself is obtained only up to such a factor. Off the graph the
kernel is defined on an open domain of
its own
arguments.
A bounded limit with positive margins is a point of analyticity.
The geometric tolerances are fixed before a limiting slope
and a finite request are chosen \cite[pp.~129 and~145]{Poly}.
\emph{Used} in Remark~\ref{rem:class}, in Lemmas~\ref{margins}
and~\ref{constants} and in the proof of
Proposition~\ref{representation} in the verification of properties A and B.
\item\label{pr:conn}\emph{Connector.} Formula \cite[(11.3), p.~148]{Poly} and its
behavior in a bounded limit on p.~155, see
\sect{app:matching}. A short physical connector is written
in a normalized regular box and gives the ordinary analytic case.
Its normalized coefficients remain in a larger analytic box
when the divisors tend to zero.
\emph{Used} in Lemmas~\ref{lift} and~\ref{bounded} and in cutting the paths
in the proof of
Proposition~\ref{representation}.
\item\label{pr:exact}\emph{Exact decomposition.} \cite[Theorem~10.1(3),
Lemmas~10.5 and~10.6]{Poly}, see \sect{app:terminal}. For
an arbitrary sequence in the domain of independent arguments and any
finite list of derivatives fixed in advance, the transfers and these
derivatives reduce to primitives and bounded analytic operations.
The reduction may introduce bounded ratios and one finite internal
subdivision chosen for this sequence after passing
to a subsequence \cite[p.~144]{Poly}. If all the enlarged normalized
arguments are bounded, the kernel factors extend analytically near
the limiting arguments. All this remains true when margins
vanish. This assertion is different from the analytic
extension with positive margins of~\ref{pr:link}. \emph{Used} in
Lemmas~\ref{lift}, \ref{bounded}, \ref{constants} and~\ref{retest}. In
Lemma~\ref{lift} it prevents an unbounded growth of the
number of unknowns.
\item\label{pr:lift}\emph{Lifting and clearing.}
\cite[Lemmas~11.5--11.7, pp.~152--154]{Poly}, see \sect{app:matching}.
Replacing a transfer by its exact
finite decomposition, together with the graphs of finite jets, preserves
isolated solutions locally at the selected points \cite[Lemma~11.5]{Poly}. If
after one exact enlargement the primitives and the graphs extend
analytically near a finite limit, then the constructed equations can be
replaced by equations analytic near the limit with the same germs of solutions
at the selected points \cite[Lemma~11.6]{Poly}. A free input of the flag that is
recoverable from the enlarged tuple cannot vary while the original tuple
stays fixed \cite[Lemma~11.7]{Poly}. \emph{Used} in Lemmas~\ref{lift},
\ref{bounded} and~\ref{retest} and in the proof of Lemma~\ref{open}.
\item\label{pr:flag}\emph{Flags.} The results of \cite[\S\,2]{Poly}, in particular
\cite[Lemmas~2.2 and~2.9]{Poly}, see \sect{app:flags}. They provide
a simultaneous affine organization of the large coordinates, insertions of
logarithms, saturation and common safe columns. \emph{Used} in
Lemmas~\ref{flag}, \ref{column}
and~\ref{retest}, where one set of scales is needed for the whole tuple.
\item\label{pr:prim}\emph{Primitives.} \cite[Theorems~6.1, 7.1 and~8.1,
Lemmas~8.6 and~8.11, Proposition~8.12]{Poly}, see
\sect{app:primitives}. They provide prepared primitives with derivatives,
common estimates for a fixed finite request, and invariance of the terminal
coefficient germs under the permitted refinements of the flag. \emph{Used}
in Lemmas~\ref{flag}, \ref{constants}, \ref{column} and~\ref{retest} when
these results are carried over to the combined library.
\item\label{pr:calc}\emph{Calculus and elimination.} \cite[Theorems~3.2
and~4.4, Lemma~4.13, Proposition~5.5(1) and Theorem~5.7]{Poly}, see
\sect{app:packets} and \sect{app:elimination}. They are
stated in terms of \cite[Definitions~3.1, 4.1, 4.3 and~5.6]{Poly} and under
\cite[Assumption~4.2]{Poly} on the library of primitives. For
individual primitives this assumption is supplied by~\ref{pr:prim},
and for the combined library of all copies it is verified in
Lemmas~\ref{constants} and~\ref{column}.
These results provide
separation, finite operations on a single
flag, controlled retests, the exact mode with preservation of the
free inputs, and a retest after a small change of an input.
We apply \cite[Theorem~5.7]{Poly} in its sequential form, which is written out
in the proof of Lemma~\ref{open}.
\emph{Used} in Lemmas~\ref{flag}, \ref{constants} and~\ref{retest} and in the
proof of Lemma~\ref{open} for handling the equations
and the additional functions and for the contradiction with isolation.
\item\label{pr:final}\emph{Finiteness of the Hilbert numbers.} The final
theorem \cite[Theorem~1.1, p.~3]{Poly}: for each $d$ the number $H(d)$ is
finite, see \sect{app:structure}. \emph{Used} only in the proof of
Proposition~\ref{endbound}, which is condition \Pc{2}.
\end{enumerate}
\endgroup

We do not reproduce the proofs of these statements, including the estimates
of complex continuations. Lemma~\ref{open} verifies the step
from individual copies of links to their joint use. In particular, when the
arguments approach the boundary, it uses joint comparisons of scales on
a refined flag and retests of the primitives, by~\ref{pr:flag}--\ref{pr:calc}.
Retests on the
permitted refinements are asserted in \cite{Poly} explicitly, see
\cite[Definition~5.6, Theorems~6.1, 7.1 and~8.1, Lemma~4.13]{Poly}. We derive
property \textup{(SA)}, which \cite{Poly} asserts only in part, in
Appendix~\ref{app:SA}, as explained in~\ref{pr:geom}.

Two more places in \cite{Poly} play a different role. First,
\cite[Definition~11.1, p.~145]{Poly}, see \sect{app:matching}, specifies open
analytic systems, complete
lists of strict margins, and finite differential and algebraic
extensions. It determines the admissible operations in Definition~\ref{def:systems}
and the compactness of sublevel sets in Lemma~\ref{components}. Second,
\cite[Theorem~11.2]{Poly} bounds the number of components of a fiber if
absolute finiteness
has already been established for all extensions. Instead of referring to it,
we repeat its method in the proof of
Lemma~\ref{components}.

\begin{rem}[Independent arguments and ties]\label{rem:ties}
Two operations are distinguished in Lemmas \ref{lift}--\ref{retest} and in
the proof of Lemma~\ref{open}. When we verify analytic identities, we regard
the arguments of the
individual functions as independent. When we compute the derivatives of
a return, we restore all the ties between them. For example, the derivative of
the
expression $P-u$ with respect to $P$ at fixed $u$ equals one,
whereas after the substitution $u=P$ it vanishes. There we indicate how
to apply the results of \cite{Poly} after new tie equations have been introduced. For
this purpose it is essential to keep all the variables until the rank of the
projection is computed.
\end{rem}

\begin{rem}[{Why the proof of \cite[Theorem~11.4(1)]{Poly} has to be
repeated}]\label{rem:repeat}
In a closed word the last link returns to the initial point.
We shall shift the levels of the return equations and of their derivatives
independently. If an equation is removed from a system, the finiteness of the
set of isolated solutions may be lost. For example, $\sin t=0$, $t=0$ has one
solution, while after the second equation is dropped there are infinitely
many. An independent bound on the isolated points of each copy does not help
either. An additional tie may cut new isolated points out of
a positive-dimensional part. Therefore from the very beginning we consider
one combined system with all the ties.

The statement of \cite[Theorem~11.4(1)]{Poly} does not apply to such systems, for three
reasons. In the systems of \cite{Poly} adjacent links of a word share endpoints
cyclically, and the closure of \cite[Definition~11.1]{Poly} only allows one to add
equations and does not allow one to remove this tie. We need several copies
of the kernels in independent arguments, and evaluating a kernel at new
arguments is not among the closure operations.
Finally, in our setting the preparation data are tied to the coefficients of
the field by analytic uniformization charts, whereas in \cite{Poly} the parameters $p_w$
are free. At the same time, the proof of
\cite[Theorem~11.4(1), pp.~150--151 and 152--157]{Poly} does not use the
closedness of the word: it deals with one
fixed system with finitely many transfers. The closed geometry
is needed in \cite{Poly} for assertions
\cite[Theorem~11.4(2) and~(3), pp.~127--128, 148 and 151--152]{Poly}. In the
proof of Proposition~\ref{representation} we replace it by
a different argument, see Step~2 of that proof.
\end{rem}

\begin{defn}[Non-closed systems]\label{def:systems}
A \emph{non-closed system} is a system that is constructed in three stages.
\begin{enumerate}
\item[\textup{(a)}] Take finitely many copies of individual links from
\cite[\S\,11.2]{Poly}, including the ordinary connectors \cite[(11.3)]{Poly}, see
\sect{app:terminal} and \sect{app:matching}. For each of them we keep the
transfer equation, the regular argument graphs and all the strict conditions
of the domain. The endpoints of different links are at first independent.
\item[\textup{(b)}] One may add finitely many coordinates, polynomial
ties, graphs of fixed analytic functions that are defined on bounded boxes
and extend beyond their closures, and strict conditions on the boundaries of
the boxes. The
arguments of the graphs are taken as separate coordinates with tie equations.
\item[\textup{(c)}] We allow finite extensions in the sense of \cite[Definition~11.1]{Poly}.
These are additions of equations and strict conditions by means of algebraic
operations, inversion on a specified nonzero domain, independent partial
derivatives of the data and of the margins, new variables and fixed constants.
The previous equations and restrictions are retained.
\end{enumerate}
Stages \textup{(b)} and \textup{(c)} may be alternated and repeated finitely
many times. The functions from \textup{(b)}, together with their partial
derivatives with respect to their own arguments, are included in the data for
\textup{(c)}. All coordinates, including those defined by graphs, are regarded
as coordinates of the ambient space, and the partial derivatives in
\textup{(c)} are taken with respect to them. All the strict conditions are
included in the list of margins, and the domain of the system is specified by
this list. The conventions stated in Remark~\ref{rem:class} below are part of
this definition: the notation for one link, coincidences written as linear
rows, additional analytic functions with extension across the faces, and
parameters treated as coordinates.
\end{defn}

\begin{rem}[The class of systems and the order of quantifiers]
\label{rem:class}
Lemma~\ref{open} and Setting~\ref{set:sequence} below concern one system
fixed in advance. The number of
copies, the lists of types, the orders
of the derivatives and all the additional functions are already given.

To explain the notation for one link, denote its external variables by $u$,
its
arguments by $v$, and the regular tie equations by $G(u,v)=0$. We add one
scalar mismatch. Before gluing, each endpoint and each argument has its own
coordinate. Coincidences are specified by linear rows. A copy may be
eliminated by means of such a row with unit derivative when full rank is
required. Algebraic ties between different blocks remain equations. We retain
all the original equations of the individual passages and all the
domains, including the positivity conditions and the choice of sign.

By an additional analytic function in stage \textup{(b)} we mean
a function that is fixed in advance and defined on a neighborhood of the
closure of
a bounded rectangle of its independent arguments. We add its graph and the
distances from the arguments to the faces. If an argument is computed from
other variables, we introduce a separate coordinate and a tie, that is,
a polynomial equality or an equality obtained by stage (c). The extension
across the faces is essential: an arbitrary analytic germ on an open
unbounded set, or a function without extension across a finite face, cannot
be allowed, since already $\sin(1/t)$ on $(0,1)$ would destroy
the result. The number of additions in one system is finite.

The parameters are coordinates as well. We realize a specialization $p=p_0$ by
adding linear equations. In the
subsequent use of Sard's theorem the Lagrange multipliers are also unknowns,
and we include them in the same tuple. The ties, the cuts, the levels, the
uniformization variables and the
equations for the minors do belong to this class, provided the geometric
preparation described in the proof of Proposition~\ref{representation} has
been carried out.
\end{rem}

\begin{lem}[Non-closed systems]\label{open}
For the non-closed systems of Definition~\ref{def:systems} the
following two assertions hold.
\begin{enumerate}
\item Each fixed system has only finitely many isolated
solutions in the whole tuple of variables.
\item The limit of a convergent sequence of points of the domain with
a common positive lower bound for all the margins belongs to the open domain
of analyticity.
\end{enumerate}
\end{lem}

The proof occupies the rest of this subsection. Lemma~\ref{margins} gives the
second assertion. We prove the first
assertion by contradiction, following the scheme of the proof of
\cite[Theorem~11.4(1), pp.~154--157]{Poly}, see \sect{app:matching}. As noted
in Remark~\ref{rem:repeat}, that proof deals with one fixed system
with finitely many transfers and does not use the closedness of the word.
Therefore its steps carry over to our systems, and
below we indicate what has to be checked in doing so.

Suppose that one fixed
system has an infinite sequence of distinct isolated solutions.
In Lemma~\ref{lift} we lift it to an enlarged system in which each link is
replaced by one finite exact decomposition into primitives,
using~\ref{pr:exact} and~\ref{pr:lift}. If the enlarged tuple
of coordinates is bounded, then by Lemma~\ref{bounded} a contradiction
follows from the
local finiteness of the number of components of a semianalytic set. If at
least one coordinate diverges, then in Lemma~\ref{flag} we construct,
by~\ref{pr:flag}, a single saturated flag for all the copies at once.
In Lemmas~\ref{constants}, \ref{column} and~\ref{retest} we verify,
using~\ref{pr:prim}, that
the results of \cite{Poly} on primitives, stated for individual kernels, apply to all
the copies simultaneously: with common constants, with one common
safe column, and with preservation of the terminal germs and of at
least one free input under a retest. In the proof of Lemma~\ref{open} exact
elimination, by~\ref{pr:calc}, produces, next to
each solution of the sequence, another solution of the same system, which
contradicts isolation.

\begin{lem}[A limit with positive margins]\label{margins}
For every non-closed system the limit of a convergent sequence
of points of the domain with
a common positive lower bound for all the margins belongs to the open domain
of analyticity.
\end{lem}
\begin{proof}
For the original arguments the assertion is given in
\cite[Theorem~10.1(1) and pp.~150--151]{Poly}. For a product we verify it on each
projection. When a box is added we use the distances to the faces; when $h$ is
inverted, the margin $h^2>0$. By continuity on the previous
domain the property is preserved at each step.
Here, and when the margins are differentiated, p.~151 of the manuscript is
essential. The conditions on the amplitudes and on the state are given by
finitely many inequalities in the coordinates, bounded analytic functions,
products and the clock exponentials already allowed. A minimum along a
trajectory is not among these functions, and the
existence estimate on the whole interval is a consequence of these
conditions. This proves the lemma.
\end{proof}

It remains to prove the first assertion of Lemma~\ref{open}, that is,
absolute finiteness.

\begin{setting}[A sequence of isolated solutions]\label{set:sequence}
Suppose, contrary to the first assertion of
Lemma~\ref{open}, that one fixed non-closed system has an infinite sequence
of
distinct isolated solutions $u_n$.
The parameter coordinates are always included in $u_n$. A specialization of
a parameter is an added equation.
\end{setting}

\begin{lem}[Lifting one sequence]\label{lift}
In Setting~\ref{set:sequence}, after finitely many extractions of
subsequences there are one enlarged system
and a sequence $(u_n,v_n)$ of its isolated solutions with the following
properties.
\begin{enumerate}
\item Every copy of a terminal passage is replaced by its exact
decomposition of \cite[Theorem~10.1(3)]{Poly} into primitives, with all the
required derivatives. All the
internal subdivisions and branches are fixed on the subsequence.
\item The added coordinates $v$ are defined by graphs that
are regular at each point of the sequence. For each unbalanced mixed kernel
they include the ratio $C_{\rm aux}$ required in \cite[Theorem~8.1]{Poly},
with the regular equation of the ratio of large clocks at positive points.
\item The enlarged system retains all the strict conditions of the original
system and the conditions that the cleared denominators and determinants are
nonzero. Near each point $(u_n,v_n)$ the projection of a solution of the
enlarged system to the original coordinates is a solution of the original
system.
\end{enumerate}
\end{lem}
\begin{proof}
We apply \cite[Lemmas~11.5 and~11.6]{Poly} as follows;
\cite[Lemma~11.7]{Poly} will be needed in Lemma~\ref{retest} and in the proof
of Lemma~\ref{open}.

For each copy of a terminal passage we apply \cite[Theorem~10.1(3)]{Poly} to all the required
derivatives at once. This is possible also for solutions that do not
correspond to actual orbits, because the domains of independent arguments
are used. The number of internal subdivisions may depend on the limit. It is
constant on the remaining subsequence. The choice of the regime and of the
number of subdivisions is determined by
the finite limits or the divergence of finitely many clocks and ratios
\cite[p.~144]{Poly}, and these properties are inherited by subsequences. Hence
successive extractions for a finite list preserve what has already been
achieved. We treat connectors separately at the end of this proof.

For an internal composition we introduce the intermediate states
$z_{j+1}=\Phi_j(a_j,z_j)$. The matrix with respect to the new states is
triangular with ones on the diagonal. For an implicit regular graph, $G_v$ is
invertible at every point. The derivative with respect to $u_i$ is
$-G_v^{-1}G_{u_i}$. In order $m$ the highest unknown derivative enters with
the same matrix, and the remaining terms depend on lower orders. The order of
the operations is finite, so finitely many independent derivatives of the
primitives suffice. When we use the derivative with respect to a common
coefficient after
gluing, we add the contributions of all the copies. We perform the gluing
itself after the independent formulas have been written down.

We now describe what is done with the derivatives. Let the
added coordinates $v$ be defined by a graph $G(u,v)=0$, $\det G_v\ne0$.
The equation for the first differential has the form $G_v v'=-G_u u'$.
For any multi-index $\alpha$ of positive order, differentiation
with respect to the independent arguments gives
\[
 G_v\,\partial^\alpha v
 =-R_\alpha\bigl(u,v,(\partial^\beta v)_{0<|\beta|<|\alpha|}\bigr),
\]
where $R_\alpha$ is polynomial in the indicated derivatives and in the
derivatives of $G$. This is because the highest derivative can
arise only when all subsequent differentiations fall on the single factor
$v'$.

If the derivatives are introduced as additional variables, their block
is triangular with the repeated diagonal $G_v$. If instead they are
eliminated, we obtain denominators that are powers of $\det G_v$.
When two arguments coincide, the derivative along the diagonal adds
two independent partial derivatives. It is therefore important to have the
identities of \cite[Lemma~10.5]{Poly} on the open domain of independent arguments before
gluing.

Consider, for example, the change $S=Q-q$, $M=S/q$ for $q>0$, as
in \cite[(10.46) and (11.7)]{Poly}.
For $\Phi(Q,q)=\Psi(S,M)$ we obtain
\[
 q\Phi_Q=q\Psi_S+\Psi_M,\qquad
 q^2\Phi_q=-q^2\Psi_S-Q\Psi_M.
\]
These are exact equalities on the whole domain of independent arguments. We
retain the graph $qM-S=0$ as an equation, so its invertibility in the
limit is not needed.

Isolation carries over to the enlarged tuple. Local invertibility of the
projection on the selected branch over each point under consideration is
sufficient. The radius and the lower bound of the determinant may tend to
zero. We never replace an old function by another one that merely coincides
with
it on the physical set: two functions $a,b$
coincide on the graph $a=b$ but have different partial derivatives. For the
old derivatives we therefore apply the identities of \cite[Lemma~10.5]{Poly} on the open
independent domains.

After finitely many steps, the derivatives of inverses and the implicit
derivatives contain only finite powers of the previous denominators and
determinants. We multiply the equalities by them, retaining all the conditions
that these quantities are nonzero. For isolation it
suffices to keep the strict conditions as open restrictions. If the
derivative of a margin enters an equality, we treat it as part of the
expression. By \cite[Lemma~11.5]{Poly}, with the graph equations retained,
the solution set of the enlarged system is locally analytically isomorphic
to that of the original system near each point of the sequence. Together with
the retained strict conditions and the conditions that the cleared quantities
are nonzero, this gives the third property.

For each unbalanced mixed kernel we include among the added coordinates the
ratio $C_{\rm aux}$ required in \cite[Theorem~8.1]{Poly}, with the regular
equation of the ratio of large clocks at positive points. Its role is
described in the proof of Lemma~\ref{flag}.

The connector \cite[(11.3)]{Poly} does not produce a new primitive. With the choice
$r^2=\Delta>0$ the normalized coefficients are tied by polynomial equalities
after the nonzero $r$ and the longitudinal velocity have been cleared. The
transfer on the normalized segment is analytic, with extension to a larger
box. Derivatives and additional analytic graphs preserve this property.

By the sequential form of \cite[Theorem~10.1(3)]{Poly}, for each copy one
finite internal subdivision serves the whole subsequence, so its length does
not grow with
$n$. Thus after finitely many extractions we have one enlarged system and
a sequence $(u_n,v_n)$ of its isolated solutions, with all the internal
subdivisions and branches fixed on this subsequence. This proves the
lemma.
\end{proof}

\begin{lem}[Bounded tuples]\label{bounded}
In Setting~\ref{set:sequence}, let $(u_n,v_n)$ be the sequence of
Lemma~\ref{lift}. Then the sequence of enlarged tuples $(u_n,v_n)$ is
unbounded.
\end{lem}
\begin{proof}
Suppose that the sequence of enlarged tuples is bounded, and take
a convergent subsequence. By
\cite[Lemma~10.6]{Poly} the normalized kernels extend to a neighborhood of the limiting
arguments. We write equalities of ratios in polynomial form, such as $bv-a=0$.
Positive rational powers give polynomial equations. For finite clocks the
exponential ties are analytic. The additional functions extend by
definition. The margins of the links are coordinate, polynomial and bounded
analytic expressions with the clock exponentials already allowed \cite[pp.~150--151]{Poly}. Hence for a bounded tuple they are analytic in a neighborhood
of the limit, and their derivatives and inverses give analytic equalities
after the denominators have been cleared by \cite[Lemma~11.6]{Poly}. The normalized
coefficients of a connector remain in a larger analytic box, and their ties
are polynomial after multiplication by $r$ and by the longitudinal velocity
at the initial point \cite[pp.~148 and~155]{Poly}.

In this proof the letters $L$ and $W$ denote clocks, as in \cite{Poly}. At
a finite limit of two clocks $L,W\to0$ in the mixed normalization, for
instance, what matters are the expressions $-Wv+Lg$ and $LG$ with analytic
$g,G$, and they extend across the corner. The ratio $W/L$, if it is required
and remains bounded, has its own coordinate $c$ and the equation $Lc-W=0$. An
unbounded ratio takes us to the case of Lemma~\ref{flag}; this is why we
check boundedness of the whole lifted tuple.

After clearing we have analytic equalities in a neighborhood of the limit. The
Jacobian at the limit itself may be degenerate. Each selected point lies in
the interior of all its strict domains. Hence isolation in the original germ
implies that the zero of the equalities is isolated even without the
inequalities. Local finiteness of the components of a semianalytic set
excludes an accumulation of such points. Hence the sequence of enlarged tuples
is unbounded.
\end{proof}

Before treating unbounded tuples, we recall the part of the terminology
of \cite{Poly} that is used in the remaining lemmas, see also
\sect{app:flags}. Positive variables tending to infinity are called
large. We factor out the sign of a negative divergent coordinate beforehand.
Ordinary variables remain bounded in local analytic
charts. The points of the selected sequence $(u_n,v_n)$ of Lemma~\ref{lift}
are called anchors.

A flag is a finite hierarchy of scales
$Z_1\gg\cdots\gg Z_m\gg1$, where the ratio of each scale to the preceding one
tends to zero. At a free node the value is an independent
argument. For a dependent node there is an exact equality
\begin{equation}\label{eq:flag}
 \log Z_i=\sum_{j>i} a_{ij}Z_j+b_i ,
\end{equation}
where $b_i$ is bounded and the first nonzero coefficient is positive.
We recover the dependent values starting from the end. For example, if two
divergent arguments $L,W$ have $W/L\to c>0$, the difference $W-cL$
may remain bounded or, after its sign is factored out, give one more
large scale.
The equivalence $W\sim cL$ alone does not allow one to replace $W$ by $cL$
in an exact equation.

In \cite[Lemma~2.2]{Poly}, after an extraction, fixed linear changes are applied,
successively subtracting the leading multiples of the largest coordinate.
When logarithms are added, the previous values are also retained.
By saturation one means the additional condition \cite[(2.2)]{Poly}.
In a height block (each scale is bounded by some
finite iterate of the exponential of any other) the dependent nodes precede
the free ones. If both groups are present, the logarithm of the first free
node has smaller order than the logarithm of the last dependent one.

Two different applications of the external lemma are important. At first it
is permissible to redescribe some of the free coordinates as dependent when
logarithms are inserted. Later, when in a saturated chart an ordinary
coordinate $t\to0$ of known sign is replaced by the large input $-\log|t|$,
the further saturation keeps the previous free coordinates free.
It is to this second stage that the requirement of preserving an input
under elimination refers.

\begin{lem}[Unbounded tuples: a common flag]\label{flag}
In Setting~\ref{set:sequence}, let $(u_n,v_n)$ be the sequence of
Lemma~\ref{lift}, and suppose that at least one coordinate of the enlarged
tuple is unbounded. Then, after passing to a subsequence and after locally
invertible changes, there is a single saturated flag for all the copies at
once with the following properties. All the primary inputs of each copy are
affine
in the common scales with bounded remainders. The large basis
nodes have the required dependent logarithms. For each unbalanced mixed
kernel in a regime where both primary clock coordinates tend to infinity,
the flag also has among its inputs the additional argument $C_{\rm aux}$ of
Lemma~\ref{lift}.
\end{lem}
\begin{proof}
The construction of the flag repeats the proof of \cite[Theorem~11.4(1)]{Poly} for
divergent tuples \cite[p.~156]{Poly}, and \cite[Theorem~5.7]{Poly} will be
needed only in the proof of Lemma~\ref{open}. The enlarged system has been chosen along a subsequence, and we
assume nothing about other sequences of its solutions.
Namely, we extract a subsequence with finite or signed
infinite limits of all the coordinates. Following~\cite[\S\,2]{Poly}, we
construct an affine flag for all the large coordinates at once. We keep the
bounded remainders, introduce the dependent logarithmic nodes of the initial
scales and the logarithms needed by at least one kernel, and then saturate
the flag. These are locally invertible changes. We express the old clocks of
each
kernel in the same basis and insert
additional unused nodes by identity transitions. Even if only a new
multiplier diverges, its scale is read off from the tuple, and a kernel with
bounded normalized arguments enters as an ordinary analytic function.
Here we apply \cite[Lemma~2.2]{Poly}.

For each unbalanced
mixed kernel the enlarged tuple contains, by Lemma~\ref{lift}, the ratio
$C_{\rm aux}$ required in \cite[Theorem~8.1]{Poly}, with the regular equation of the ratio
of large clocks at positive points. It is needed only in regimes where both
primary clock coordinates tend to infinity \cite[pp.~143 and~156]{Poly}. For
bounded clocks a large ratio remains an algebraic input.
In an independent test we keep the exact ratio $W/L$ prescribed
in the kernel itself. An additional copy tied
on the anchor sequence does not replace this ratio in the
generator.

We make two choices here in a definite order. The number of physical pieces
is bounded before a particular sequence is chosen, whereas the length of the
internal analytic subdivision of one piece in \cite[Theorem~10.1(3)]{Poly} may
depend on the sequence. This subdivision is used in the proof by contradiction
inside an already fixed system, and the bounds on the number of components are
not summed below over such subdivisions.

All the primary inputs of each copy are now affine in the common scales with
bounded remainders, and the large basis nodes have the required dependent
logarithms. Together with the ratio $C_{\rm aux}$ discussed above, this proves
the lemma.
\end{proof}

\begin{lem}[Compatibility by types and common constants]\label{constants}
In the situation of Lemma~\ref{flag}, on the common flag the uniformity
required in \cite[Definition~4.1 and Assumption~4.2]{Poly} for a fixed finite
request holds for the combined library of all the copies, apart from the
simultaneous choice of safe columns, which is the subject of
Lemma~\ref{column}. Namely, a family controlled
for the combined request is controlled also for the request of each copy,
and the constants, thresholds and moduli of smallness can be taken common to
all the copies. These assertions concern the common flag and its regime:
they hold for every sequence of points in the same regime of this flag.
\end{lem}
\begin{proof}
We list the data kept in the passage to a single flag, according to the type
of the copy after \cite[Theorem~10.1(3)]{Poly}.
\begin{itemize}
\item \emph{Ordinary, including finite clocks.} All the normalized arguments
lie in a box with analytic extension. Such functions have ordinary
coefficients and add no losses on safe columns.
\item \emph{Additive, \cite[Theorem~6.1]{Poly}.} The exact primary arguments
are kept. The inner endpoint $q\ge q_*>1$ either tends to infinity or lies in
an ordinary neighborhood of a fixed positive value. In the latter case the
prescribed normalized limiting jets are used. The theorem allows derivatives,
insertions of unused nodes and retests with the same germs.
\item \emph{One rate, \cite[Theorem~7.1]{Poly}.} The chosen regular flow with
endpoint layers or the stable orientation of the linear generator is kept.
The finite fractions of the interval are fixed on the subsequence. There are
no losses on exceptional columns.
\item \emph{Two rates, \cite[Theorem~8.1]{Poly}.} The signs of the regime, the
affine large arguments, the dependent logarithms and the bounded ordinary
data are kept. For a finite positive ratio the difference $W-c_0L$ is also
taken into account. For unbalanced limits the additional argument
$C_{\rm aux}$ of Lemma~\ref{lift} is needed. The common safe column is
verified in Lemma~\ref{column}.
\end{itemize}

The reference to \cite[Theorem~10.1]{Poly} is essential for the order of quantifiers. The
smallness of the actual amplitudes in the geometric preparation is fixed
before the limiting ratio and the order of a future derivative.
In \cite[pp.~144--145]{Poly} this is derived using a designated fast layer in each
relevant mixed monomial. Our operation takes copies of the very same
functions. The new ties are left as equations and add no monomials to the
right-hand side of the ODE of a kernel. Hence, by this result, no new
smallness arises that would have to be chosen after the degree of the
extension has been fixed.

In \cite[Definition~4.1 and Assumption~4.2]{Poly} uniformity is required, for a fixed finite request, over
a controlled family on the full forward domains. Pointwise convergence along
each separately chosen sequence does not replace this premise.

\substep{What exactly is required of the asymptotic results}
For one finite request one fixes the number of derivatives, the required
remainder estimates, the angular rooms and the sizes of the backstep of the
domain. In the sense of \cite[Definition~4.1]{Poly} the constants and the
moduli of smallness must be common on the forward domains, including the
prescribed backstep, and, for the corresponding ordinary jets near moving
anchors, also on every fixed window. If $r_i(T)$ denote a finite list of error
moduli, then $\max_i r_i(T)\to0$. This explains why, after the reduction to
one flag, we pass below to common
moduli. We take the assertions about the existence of
the expansions themselves, including the complex estimates on the indicated
domains, from \cite{Poly}. A separate verification is required for
a restriction in which, for each member of the list, the existence of a point
of choice is given. Taking the maximum of the constants, as we do below, does
not solve the
problem of a simultaneous choice here. This is the subject of
Lemma~\ref{column}.

To compare the applications of \cite[Assumption~4.2]{Poly} it is useful to
distinguish analytic operations from new restrictions. We make no
substitution into an independent argument on the basis of a physical equality
alone, so we never have to assume that an arbitrary smooth function of the
parameters is holomorphic. The bounded analytic uniformization graphs are
ordinary analytic functions on boxes, and we include the additional conditions
on them in the list of equalities. On the subsequent charts only the
operations of \cite[Theorem~4.4]{Poly} are allowed. In particular, the
implicit operation at the level of coefficients requires invertibility of the
limiting ordinary Jacobian. If there is only pointwise invertibility, we keep
the equations and the cleared derivatives.

\substep{The combined request}
On one common flag we take the finite union of the required orders,
comparisons and controls. For each copy this is an admissible test by
\cite[Theorem~10.1(3)]{Poly} and the corresponding primitive theorem, which we
apply directly on this flag. The arguments are affine with bounded ordinary
parts, and additional unused inputs leave identity transitions. We take the
compact box of the combined request inside the product of the boxes of the
individual kernels, and in the common ordinary coordinates inside their
intersection; the limiting point lies in the interior of each of them. We take
common angular rooms and backsteps, the smallest of those required.

Then a family controlled for the combined request is controlled also for the
request of each copy, since its list of jets and comparisons contains the
lists of the individual copies. We take strict smallness bounds and sizes of
neighborhoods as the minimum over the finite list, and thresholds and
estimates as the maximum. The common modulus of vanishing of finitely many
errors again tends to zero. This proves the lemma.
\end{proof}

\begin{lem}[One safe column for all mixed kernels]\label{column}
In the situation of Lemma~\ref{flag}, for a fixed request and for
sufficiently high thresholds, in each band $j$ of \cite[\S\,8.7]{Poly} there
is a safe
column common to the pole lattices of all those mixed copies on the common
flag for which the leading index of the ratio $C_{\rm aux}$ is at least $j$.
The positive margin is common to all
tests, while the position of the column may vary from test to test. Thus the
third item of
\cite[Assumption~4.2]{Poly}, which requires that safe
columns be chosen simultaneously for every finite collection of labels,
holds for the combined library. This assertion concerns the common flag and
its regime: it holds for every sequence of points in the same regime of
this flag.
\end{lem}
\begin{proof}
In the notation of \cite[Lemma~8.6]{Poly}, denote by $\Lambda_{k(a)}$
the corresponding positive rate scale and by $\delta$
the half-width of the excluded neighborhood of a pole. Let us make precise
the application of \cite[Assumption~4.2]{Poly}, whose third item requires that safe
columns be chosen simultaneously for every finite collection of labels.

The existence of a separate suitable safe column for each kernel would not
imply the existence of one column for all of them. A common safe column for
a finite list of lattices is provided by \cite{Poly} itself, see
\cite[Lemmas~2.9 and~8.6]{Poly} and the quantitative argument on
pp.~117--118. We apply them to the whole finite list of lattices of all the
mixed copies on the common flag. Conditions \cite[(2.26)]{Poly} and the complex
part of \cite[Lemma~2.9]{Poly} are verified in \cite[Lemma~8.6]{Poly} for each lattice
separately and carry over to a finite list without change. For completeness,
we reproduce the real part of the argument below.

For a fixed request we
take all the pole lattices of the mixed copies. For their increasing
coordinates $x_a$, period $h_a>0$ and $x_a\ge X$ we have
\[
x'_a/x_a\ge \Lambda_{k(a)}/2,\qquad
|x''_a/(x'_a)^2|\le C_a/x_a .
\]
The second estimate bounds the derivative of the logarithm of the inverse
speed with respect to $x_a$. Hence the ratio of the maximum and the minimum
of the inverse speed over a full period is at most $\exp(C_a h_a/X)$. On
a time interval of length $T$ the proportion of forbidden time for this index
is at most
\[
\frac{4\delta}{h_a}\exp(C_a h_a/X)+\frac{2h_a}{T\inf x'_a}.
\]
The second term accounts for the two incomplete end cells.

The first term arises as follows. We take the forbidden half-width equal to
$2\delta$, as in \cite[Lemma~2.9]{Poly}, so on a full period of length $h_a$
we discard a set of length at most $4\delta$ in the variable $x_a$. Passing to
time multiplies the proportion by at
most the ratio of the extreme values of $1/x'_a$. Integrating
\[
 \Bigl|\frac{d\log(1/x'_a)}{dx_a}\Bigr|\le \frac{C_a}{x_a}
\]
gives the factor indicated. Summation over the indices is legitimate even when
lattices coincide.

We choose one
$\delta$ for the whole finite list so that the sum of the first terms is less
than one half for sufficiently large $X$. Then we raise the thresholds for
$X$ and for the speeds so that the sum of the second terms is also less than
one half. There is a common admissible point.

When an entering collar is needed, that is, under condition
\cite[(2.27)]{Poly}, the change of each coordinate on it is less than the chosen margin,
by the estimate of \cite[pp.~117--118]{Poly}. In band $j$ the list includes only the
lattices of those copies for which the leading index of the auxiliary ratio
$C_{\rm aux}$ is at least $j$. After
its own index, the meromorphic coefficients of a copy are replaced by
polynomials in the inverse ratio and have no poles \cite[\S\,8.7, pp.~113--114]{Poly}. For the remaining lattices the condition of \cite[Lemma~2.9]{Poly}
on the speed on the entering collar is verified in \cite[p.~107]{Poly}. The other
primitives add no prohibitions: additive
and one-rate passages have no losses on safe columns by
\cite[Theorems~6.1 and~7.1]{Poly}. The position of the point may
vary from test to test. What matters is the common positive margin. This
proves the lemma.
\end{proof}

\begin{lem}[Retest and a free input]\label{retest}
In the situation of Lemma~\ref{flag}, consider the flag constructed there,
after all the insertions and the saturation made in its construction.
\begin{enumerate}
\item Under the permitted refinements, and along every sequence of points
in the same regime of the flag, all the copies are retested
simultaneously with the same terminal coefficient germs.
\item At least one free input of the flag is recovered from the original
tuple $u$ in a neighborhood of each point $(u_n,v_n)$ in which the added
graphs are single-valued (a \emph{graph-uniqueness neighborhood}), as
\cite[Theorem~5.7]{Poly} requires. This input remains free under the
permitted refinements and in the exact mode of
\cite[Proposition~5.5(1)]{Poly}.
\end{enumerate}
\end{lem}
\begin{proof}
For each kernel we apply the assertions of
\cite[Theorems~6.1, 7.1 and~8.1]{Poly} about the same
terminal coefficient germs and the verification in \cite[p.~144]{Poly}.
These assertions are stated for a flag and a regime, not for an individual
sequence of anchors, so they apply along every sequence of points in the
same regime. Under
a refinement we fix all the necessary determinations of branches, including
both lateral sides, the ratios, the affine ties, the signs, the limiting
ordinary coordinates and the finite list of comparisons. This can be done
simultaneously because the initial data are chosen on one flag.
Functions on bounded boxes have one and the same analytic germ as long as
their limiting arguments are preserved. Ordinary polynomial equations involve
no choice of branch. At the refinement stage the insertions of
\cite[Lemmas~2.2 and~4.13]{Poly}
are allowed, with the previous active free inputs preserved. What is needed
is at least one free input for the whole tuple, not an independent free input
for each kernel.

Let us verify the existence of such an input. An unbounded hierarchy contains
a large node. By~\eqref{eq:flag}, a dependent node expresses its logarithm in
terms of strictly later nodes with a nonzero leading coefficient and
a bounded remainder. Hence the last large node of a finite
hierarchy is free. It is recovered from the lifted tuple by the affine and
logarithmic transformations. All the added coordinates are defined by graphs
that are regular at each point of the sequence. Therefore, by \cite[Lemma~11.7]{Poly}, this input is recovered also from the original
tuple $u$ in the graph-uniqueness neighborhood, as \cite[Theorem~5.7]{Poly}
requires; see item~4 in the proof of Lemma~\ref{open}.

The argument refers to
the final flag, after
all the insertions and the saturation of Lemma~\ref{flag}.
If a large parameter has appeared only from an additional
coordinate, it is still included in this tuple. In the exact mode of
\cite[Proposition~5.5(1)]{Poly}
the old free inputs are preserved.

What is needed here is precisely the assertions of \cite{Poly} for independent
arguments on the refined flag. If a retest were allowed only on the set of
closed physical turns, the application to the new system would not follow.
In an independent test a common coefficient may have several copies.
Their equality is restored among the equations together with the other ties.

Let us make precise what preservation of germs means. In \cite[Definition~5.6]{Poly} the local
definition of the coefficients on the selected branch is fixed. Under
a retest the auxiliary numerical cutoff choices must disappear from the
terminal coefficients. This property of the individual kernels is taken from
\cite[Theorem~10.1(3)]{Poly}, with the verifications for the corresponding types.

The
additional graphs on boxes are defined by single analytic functions. For them
the equality of germs follows from the preservation of the limiting argument.

After the insertion of a node not used by one of the copies, the transition
of that copy at this node is the identity. The formal rules of the operations
of \cite[Theorem~4.4]{Poly} act on the
coefficients at successive prefixes and do not depend on the numerical values
of the inputs \cite[\S\,4.7, p.~51]{Poly}: these are the convolution of
exponents, formula \cite[(4.6)]{Poly}, the Taylor expansion in strict
increments and the recursion \cite[(4.16)]{Poly}. An identity transition has
a single exponent, equal to zero, and each of these rules again gives an
identity transition. Hence, by induction over the finitely many operations of
\cite[Theorem~4.4]{Poly}, the coincidence is preserved under differentiation,
addition, multiplication and the admissible regular changes, and the
dependence on the choice of conventions in the individual copies disappears.
This proves the lemma.
\end{proof}

\begin{proof}[Proof of Lemma~\ref{open}]
The second assertion is Lemma~\ref{margins}. To prove the first assertion,
suppose the contrary, so that we are in Setting~\ref{set:sequence}. We lift
the sequence by Lemma~\ref{lift}. By Lemma~\ref{bounded} the enlarged tuple
is unbounded, and Lemmas~\ref{flag}, \ref{constants}, \ref{column}
and~\ref{retest} apply. It remains to carry out the exact elimination.

When a scale is replaced by its logarithm, differentiation adds inverse
powers. The relation~\eqref{eq:flag} expresses positive and negative powers
of the initial large scales through exponential monomials and ordinary
analytic factors. The exponential ties of the clocks have fixed affine
exponents in the enlarged variables. New derivatives, sums and products are
admissible by \cite[Theorem~4.4]{Poly}.

Iterated left-finiteness of the supports implies the
existence of a lexicographically first nonzero exponent on each side, if the
support is nonempty. For the two sides together we take the smaller one.
A shift by a nonzero monomial normalizes the equation to nonnegative order.
For formally zero data the separation theorem \cite[Theorem~3.2]{Poly} is used.
Positivity in \cite[Definition~4.3]{Poly} refers to the order of the exponents. On the real domain
the sum of the squares of the normalized real equations vanishes if and only
if all the equalities hold.

Now we apply \cite[Theorem~5.7]{Poly}. It is stated for a system in which one of two
descriptions holds for every sequence of distinct solutions. We need its
\emph{sequential form}: if a fixed system has a sequence of distinct
isolated solutions with description~2 of \cite[Theorem~5.7]{Poly}, then
a contradiction results. This is exactly what is proved in \cite[pp.~65--66]{Poly},
and this is how the theorem is applied in \cite[p.~157]{Poly}.

The sequential form also follows from the statement itself. To see this,
shrink the domain of the
system to the union of pairwise disjoint balls centered at the points of the
sequence and containing no other solutions. In the shrunk domain the only
solutions are the points of the sequence. Hence every sequence of distinct
solutions has a subsequence that is a subsequence of the original one and
inherits description~2. By the theorem, the number of isolated solutions in
the shrunk domain is finite, although there are infinitely many of them.

We have verified description~2 for the sequence $u_n$ above. The graph
constructions and the charts are given in Lemmas~\ref{lift}
and~\ref{flag}, the common saturated
flag in Lemma~\ref{flag}, \cite[Assumption~4.2]{Poly} for the combined
library in Lemmas~\ref{constants}
and~\ref{column}, the retest and a recoverable free input in
Lemma~\ref{retest}, and the
normalizations of the equations at the beginning of this proof. For
completeness we repeat the argument of \cite{Poly} as applied to the sequence already
chosen.

Let us specify which conclusion of \cite[Proposition~5.5(1)]{Poly} is used.
After finitely many ordinary restrictions, the chart passes through the
retained anchors. On it the formal data of the normalized
sum are identically zero, and the old free inputs are not lost. Formal
vanishing alone, outside the conditions of separation,
would not mean exact equality. Therefore the retest is essential in what
follows.

The following sequential argument suffices.
\begin{enumerate}
\item For each $n$ take a proposed isolation neighborhood of the original
solution $u_n$. Over it take a neighborhood of the lifted point $(u_n,v_n)$
in which the additional graphs are single-valued. Intersect it with the
preimage of the first neighborhood, with all the strict domains, with the
neighborhood of the third property of Lemma~\ref{lift} and with the
local flag chart.
\item In the final chart we change a surviving free input by a nonzero
amount, so small that we stay in this intersection and preserve the regime.
One can require that the lifted coordinates be closer than $1/n$ and that the
limiting comparisons be preserved, decreasing the perturbation for successive
finite lists. The specific smallness depends on $n$.
\item We retest the resulting sequence, with the same terminal
germs. The perturbations of item~2 preserve the data listed in \cite[Definition~5.6]{Poly}: the affine ties of the flag, the regime gaps, the limiting
ordinary data and the choice of branches. Hence the perturbed
sequence lies in the same regime of the common saturated flag. The results
\cite[Theorems~6.1, 7.1 and~8.1]{Poly} are stated for a flag and a regime, not
for an individual sequence of anchors. Therefore along the perturbed sequence
they give not only the same germs but also the estimates of \cite[Assumption~4.2]{Poly} themselves; for mixed passages this is stipulated in \cite[p.~116]{Poly}.
Lemmas~\ref{constants} and~\ref{column} concern the common flag and the
regime, so they apply to the perturbed sequence without change.
By Lemma~\ref{retest}, the chart recipe
of \cite[Proposition~5.5(1)]{Poly}, that is, the same finite list of operations, is replayed on
the perturbed sequence with the same terminal germs, by
\cite[Theorems~6.1, 7.1 and~8.1, Lemma~4.13]{Poly}. The formal data of the
normalized sum remain zero, and by the separation theorem \cite[Theorem~3.2]{Poly} the
equalities hold at all sufficiently far perturbed points after the necessary
extraction. The retained strict restrictions and nonzero denominators restore
the original system: by the third property of Lemma~\ref{lift} the projection
of the perturbed point is a solution of the original system.
\item If the projection of the new point equals $u_n$, then the local
uniqueness of all the graph additions gives the previous $v_n$. Then the
recovered free input is also the previous one, which is impossible. We have
obtained another original solution inside the isolation neighborhood.
\end{enumerate}
Thus a sequence of distinct isolated solutions of one fixed system is
excluded, which proves the first assertion.
\end{proof}

\begin{rem}\label{rem:open}
In the proof of Lemma~\ref{open} the choice of one perturbation at
each member, followed by a test
of the whole sequence, is essential. It does not require an assertion that
the equations vanish identically on a whole interval through
every point given in advance.
The lemma verifies the absolute property for one
fixed list. We obtain uniformity over levels and slices in
Lemma~\ref{components} by the
method of~\cite[Theorem~11.2]{Poly}. In the verification of the absolute
property we regard the parameter coordinates as unknowns as well, unless their
values are fixed by added equations. Therefore moving some of the
external coordinates to the unknowns creates no new specialization of the
kernels.
\end{rem}

\subsection{From absolute finiteness to a uniform bound}\label{sub:components}
Below we apply the finiteness of the number of isolated solutions without
parameters to systems different from the original one. We list all the
operations that are added. When full rank is ensured by the
choice of a minor, we include its square in the list of margins. If no such
choice has been made yet, we split the
regular part according to the finite list of nonzero minors and add up the
bounds.

\begin{lem}[Number of components of a regular fiber]\label{components}
Let the coordinates in one of the non-closed systems of
Definition~\ref{def:systems} be divided into
parameters $p$ and unknowns $x$. If for the system $F(p,x)=0$ the rows of
the matrix $F_x$ are independent at the solutions, then the number of
connected components of the fiber $\{x:F(p,x)=0\}$ is bounded by a constant
independent of $p$.
\end{lem}
\begin{proof}
We give a variant of the proof of \cite[Theorem~11.2]{Poly}. In \cite{Poly} a countable list of
fibers is used only for rectangular systems, while in the square case the
tilt is chosen at once for almost all values of the parameter. We argue by
contradiction in both cases, and it suffices to choose the tilt for
a countable list of fibers.

First, for square systems we prove a bound on the number of points
by induction on the number of parameters, simultaneously for all extensions.
The base case without parameters is Lemma~\ref{open}. If the bound fails,
choose $(b_i,t_i)$ with more than $i$ points in the fiber, having split off
the last parameter $t$. For $b=b_i$, in the variables $y=(t,x)$ we obtain
a smooth curve. On it $dt$ does not vanish: a tangent vector with $dt=0$
satisfies
$F_x\,dx=0$, whence $dx=0$. A connected one-dimensional manifold
without boundary is a circle or an interval. On a circle the function $t$
would have
an extremum, and on an interval its derivative has constant sign. Hence on
each component of the curve $t$ is injective, and each
of the solutions over $t_i$ requires a separate component, even if the
projection of this component covers only a proper interval of the axis.
Thus there are more than
$i$ components.

On each of them a minimum is attained by the function
\begin{equation}\label{eq:barrier}
\rho+\ell\cdot y,\qquad
 \rho=1+|y|^2+\sum_j g_j^{-2},
\end{equation}
where $g_j>0$ are all the margins of the system. Here and at the subsequent
steps of the induction $y$ denotes all the unknowns of the current system,
including the multipliers, and the $g_j$ include all its strict conditions,
among them the added squares of determinants. For fixed $\ell$ we have
\[
 |y|^2+\ell\cdot y\ge \tfrac12|y|^2-\tfrac12|\ell|^2 .
\]
Therefore on a sublevel set
both $y$ and each $1/g_j$ are bounded. The limit of a sequence of points of
a sublevel set lies in the domain of analyticity by the second assertion of
Lemma~\ref{open}. All the margins are positive at it by continuity, so
it lies in the domain of the system, and the equations pass to the limit
by continuity. The sublevel set is compact. A component is closed in the
fiber, which proves that the minimum is attained on each component.

At a minimum of the function~\eqref{eq:barrier} there exist multipliers
$\lambda$, and the square system
\[
 F=0,\qquad \nabla_y\rho+\ell-F_y^T\lambda=0
\]
holds.

\substep{A simultaneous tilt}
Let $m$ be the number of rows and $n'$ the
number of variables $y$. On the manifold
$\{y:F(b_i,y)=0\}\times\mathbb R^m$ of dimension $n'$, for each $i$ consider
\[
(y,\lambda)\longmapsto F_y^T\lambda-\nabla\rho.
\]
At a regular value $\ell$ the stationarity system with multipliers is
nondegenerate, since every vector in the kernel of its square Jacobian is
tangent to $F=0$ and lies in the kernel of the displayed differential.
By Sard's theorem almost every tilt works. For a countable list of fibers
a single tilt suffices. At all the selected minima multipliers exist because
the original rows are independent. We add the square of the new determinant as
a strict margin. For other fibers only regular points remain.

We have thus constructed one new square system whose
parameter is $b$. The tilt is fixed by numerical constants.
The construction uses only allowed operations: derivatives of the
data and of the margins up to second order, inversions of the margins, and
a determinant, which is a polynomial in these derivatives, in the multipliers
and in the inverses of the margins. Such operations are admissible because
the extensions \textup{(c)} can be repeated. Over each $b_i$ more than $i$
solutions have survived. Since there is one parameter fewer, we obtain
a contradiction with the simultaneous induction.

For a rectangular system, if the bound fails, we choose at once $p_i$
with more than $i$ components, take $y=x$, and by the same argument
obtain a square system with the same number of parameters.
The case of a system without equations is included; then there are no
multipliers. The result already proved applies to the square system and gives
a contradiction. This proves the lemma.
\end{proof}

\begin{rem}[Depth of the extensions]\label{rem:depth}
If initially there are $p$ scalar parameters, then in the rectangular
case the first block of multipliers keeps $p$. Each subsequent block
turns one parameter into a variable. After at most $p+1$ such operations we
apply absolute finiteness. The orders
of differentiation need not be bounded uniformly over all the original
types.
\end{rem}

\subsection{Projection to the space of fields: proof of
Theorem~\ref{closure}}\label{sub:projection}
In this subsection we prove Theorem~\ref{closure}. The proof uses
Lemmas~\ref{open} and~\ref{components}, property \textup{(SA)}, and the
elementary Lemma~\ref{gridlemma} of Appendix~\ref{app:grid}.

We divide the argument into three parts. Proposition~\ref{representation}
is an intermediate
statement: there is a finite collection of regular systems with properties
A, B, C and D. In its proof we tie the data of the geometric preparation
to the coefficients of the field and construct a finite collection of forms
of cutting the paths, which gives property C. Then we write down the
equations and verify property A. Finally we prove property B, and
from A--C we deduce property D: for almost all fields
and inputs the extended system gives the actual displacements together with
their derivatives. In Lemma~\ref{projection} we estimate the projection of one
regular level
to the space of fields. In the proof of the theorem we pass from levels in
general
position to the zero level and to the closure. Witnesses are understood in the
sense of Definition~\ref{def:S}.

\begin{setting}[Extended systems]\label{set:systems}
Fix $d,b,L$, a closed box of fields and a closed phase square. We call them
the \emph{enlarged} box and square: in the proof of Theorem~\ref{closure}
they are chosen so that their interiors contain the box and the square of the
pair $K$.
The preparation of \cite[\S\,9]{Poly} is carried out on a fixed bounded square whose
choice is not specified there \cite[p.~118]{Poly}. We take the enlarged phase square
in this role. If the square of \cite{Poly} is regarded as given once and for all, one
reduces to it by an affine change of the phase coordinates with a positive
dilation, as in \cite[p.~158]{Poly}. It preserves the degree, regular graphs, the
condition $\Theta=0$ and the rank of $\Theta_P$, takes the horizontal line
$y=0$ to a fixed horizontal line for which the constructions below go through
without change, and acts on the coefficients by an invertible linear map, so
that the bound on the number of cubes changes by a constant factor.

For finitely many types we use the systems
\begin{equation}\label{eq:charts}
G(P,x,s,z)=0,\qquad g_j(P,x,s,z)>0,\qquad \det G_z\ne0 .
\end{equation}
Here $x=(x_1,\ldots,x_b)$ are the inputs, $s$ are the free longitudinal
positions of the \emph{internal cuts}, that is, of the common endpoints of
adjacent links, and $z$ are all the other unknowns. Their numbers may differ
for different types. Among the
margins $g_j$ are the distances from $P$ to the faces of the enlarged box, so
that in the domain of each system the field lies in the interior of this box.

For each type the outputs $\widehat Y_i$, $i=1,\ldots,b$, are fixed functions
of these variables. We call them the \emph{represented outputs}. For
a function $f$ on the domain of a system, differentiation on the manifold of
the equations with respect to $v=P_j$ or $v=x_i$, the other coordinates
among $(P,x,s)$ being fixed, has the form
\begin{equation}\label{eq:physical}
 \mathcal D_v f=\partial_v f-f_z G_z^{-1}G_v.
\end{equation}
We set
\[
 \widehat\Delta_i=\widehat Y_i-x_i,\qquad
 \widehat\Theta=(\widehat\Delta_i,\mathcal D_{x_i}\widehat\Delta_i)_{i=1}^b .
\]

By a \emph{candidate} we mean a tuple
$(P;\gamma_1,\ldots,\gamma_b;x_1,\ldots,x_b)$ that satisfies items 1 and~2 of
Definition~\ref{def:S}, where the box and the square of item~1 are replaced
by the interiors of the enlarged box and of the enlarged square. For
a candidate and for $(\widetilde P,\widetilde x)$ close to $(P,x)$, the
\emph{actual outputs} $Y_i(\widetilde P,\widetilde x)$ are the abscissas of
the returns to the horizontal line after one turn, defined by continuation of
the marked crossings as in item~3 of Definition~\ref{def:S}
(Figure~\ref{fig:witness}). Accordingly,
$\Delta_i=Y_i-\widetilde x_i$ and
$\Theta=(\Delta_i,\partial_{x_i}\Delta_i)_{i=1}^b$. Every witness for a pair
of boxes that lie in the interiors of the enlarged box and square is
a candidate, namely one that also satisfies item~3 of that definition.
\end{setting}

\begin{prop}[Representation by finitely many systems]\label{representation}
In Setting~\ref{set:systems} there is a finite collection of
types of systems~\eqref{eq:charts} with the following properties.
\begin{itemize}
\item[\textup{A.}] The systems~\eqref{eq:charts}, together with the
represented outputs and their derivatives computed by~\eqref{eq:physical},
and the systems obtained from them by adding levels of the outputs and of
their derivatives, coordinate slices and margins equal to squares of minors,
are non-closed systems of Definition~\ref{def:systems}. In~\eqref{eq:charts}
the matrix $G_z$ is nondegenerate. Consequently, each of these systems
satisfies the hypotheses of Lemma~\ref{components} as soon as its rows are
independent at the solutions with respect to the chosen unknowns.
\item[\textup{B.}] For every candidate, in some product of open neighborhoods
of $(P,x)$, for almost every $P$ and almost every $x$ there are a type and
a nonempty open set of $s$ on which the solutions represent exactly the
chosen outputs.
\item[\textup{C.}] The types and their equations are common to all
candidates,
including the coefficients in the functions that have not been made variables.
The radius of the neighborhood and the particular branch of the solution may
depend on the candidate.
\item[\textup{D.}] For every candidate there are a neighborhood $\Pi$ of the
point $(P,x)$, which is a product of open rectangles and on which the actual
outputs are defined and analytic, and an open set
$\Pi_0\subset\Pi$ of full measure in $\Pi$ with the following property. Every
point of $\Pi_0$ is the projection of a point of an \emph{identity chart}.
This is a chart of the manifold of one of the systems that is a graph over
a connected open rectangle in $(P,x,s)$ lying over $\Pi$ and on which the
represented outputs
coincide identically with the actual outputs. On an identity chart we have
$\widehat\Theta=\Theta$ together with all
derivatives with respect to $(P,x)$, and the dependence on $s$ disappears.
For a witness, $\Pi$ can be chosen so that, in addition, the rank of
$\Theta_P$ equals $2b$ on the whole of $\Pi$.
\end{itemize}
\end{prop}

\begin{rem}[On properties B and C]\label{rem:ABC}
In property B coincidence of the values is sufficient, even without initial
knowledge of how the choice depends on $P$.
By an open set in B we mean an open piece of a single graph over
$s$ for given $(P,x)$. If there are no $s$, it is simply a point.
In other words, there is one branch $z(P,x,s)$ of solutions of the system
over an open set of values of $s$ on which all the margins hold and the
outputs coincide with the continuations of the chosen crossings for all $b$
orbits at once. The type is the same for all $b$ orbits.
Since the whole collection of the chosen orbits with their crossings is taken
into account, one field may have many candidates, and in particular many
witnesses. We choose the systems in C before a candidate is fixed. This is
essential for the subsequent summation.

Property B contains two independent assertions about measure. We first remove
exceptional fields in the coefficient space. After that, for
each remaining field one may exclude a set of inputs depending on the field.
We obtain the assertion about full measure in the product, property D,
separately, by means of open analytic charts.
\end{rem}

\begin{proof}[Proof of Proposition~\ref{representation}]
The proof consists of four steps. In Steps 1 and~2 we obtain property C, in
Step~3 property A, and in Step~4 properties B and D.

\step{Step 1. Property C: the preparation data as functions of the coefficients}
We need finite collections of external data of the geometric preparation
that are piecewise globally subanalytic in \(P\), see
\cite[\S\,9, especially pp.~118--128]{Poly}. This is property \textup{(SA)},
see Lemma~\ref{SAlemma}. We take the initial parameters of the bounded
analytic families. The
logarithms of the clock variables and the values of the passages themselves
remain in the graphs of the links, and we do not assume that they are
subanalytic. If the choice of geometric data in
a subanalytic family is not unique, we fix a subanalytic choice.
We collect all the data of one preparation for all the pieces at once.
This is important also for the subsequent exclusion of tangential arcs.

The objects of the preparation are handled as follows.
\begin{itemize}
\item \emph{Coefficients, roots and their order, signs, allowed rational
powers, geometric units and boundaries of the pieces.} The joint preparation
of \cite[\S\,9, statements 9.1--9.7]{Poly}. We choose sections of the families
after a finite partition by signs. The base functions, not the values
along a trajectory, enter the geometric data.
\item \emph{Alternatives for the normalization of an actual passage
from \cite[Theorem~10.1]{Poly}.} A finite collection of types. The choice
depending on the endpoints is stored inside the type. Several overlapping
alternatives are allowed.
\item \emph{Clocks, residual, amplitude with a correction by the proposed
endpoint.} We keep separate unknowns, with the exact equations and rules of
\cite[(10.18), (11.4), (11.5) and pp.~149--150]{Poly}. We do not require
subanalyticity of the logarithm at an unbounded end.
\item \emph{Analytic units, coordinate changes, linearizers and regular
inverse graphs.} We use the same bounded analytic families with extension
from \cite{Poly}, leaving the arguments as variables. If an inverse is
needed, we require the corresponding minor or denominator to be nonzero.
\item \emph{Passage integrals and internal states.} These remain in the
non-closed systems of Definition~\ref{def:systems}. The assertion about a subanalytic choice is not
applied to them. An internal subdivision made in the verification of absolute
finiteness does not form a new geometric type.
\end{itemize}

Let us specify where the boundary of this choice lies in the manuscript.
In \cite[Theorem~9.7]{Poly} we take the finite subdivision in the coefficients and the
phase variables made before the endpoints are chosen, and in \cite[Theorem~10.1]{Poly} its
further real subanalytic subdivisions. Here we use precisely the global
preparation of \cite[\S\,9]{Poly} on bounded boxes. We keep as external
the parameters of the families that enter the prepared formulas.
The choice of roots with their order, of signs, comparisons, rational powers
and of the values of bounded analytic units with extension
preserves global subanalyticity \cite[p.~119]{Poly}. This applies
also to a free choice of an admissible representative from such a cell, see
below.

If a subsequent expression depends only on the field even when the
endpoints of the piece are fixed, it can still be computed inside the
graph. For example, in \cite[(10.18) and (11.4)]{Poly} we keep the logarithmic length
with its equation and all the original ties. The same
applies to dependent normalizations, linearizers on smaller boxes
and states in intermediate subdivisions. Therefore the geometric data suffice
for the tying. The assertion of \cite[p.~149]{Poly} only about
the constancy of the external quantities for a single field would by itself
be too weak for this step.

If a free choice from a finite-dimensional globally subanalytic set is
allowed, we can make it globally subanalytically after a partition, using the
standard choice by means of a cell decomposition. Namely, in
a cell decomposition with the parameters in the first places \cite[p.~119]{Poly}, the
fiber of a cell in the next coordinate is a point or an interval between two
boundary functions. In the first case we take this point, in the second the
midpoint of the interval, and for an unbounded interval the point at unit
distance from its endpoint, or zero. The resulting functions are globally
subanalytic.

We take jointly the data of the finite preparation of
the whole field, fixing them before an input is chosen. A coordinate
function inside a piece may depend on the point of the piece. We then compute
it by means of a finite formula with a variable argument.

At this point we use property \textup{(SA)} (Lemma~\ref{SAlemma}) and the
common lists of formulas of \cite[pp.~127--129, 144--151]{Poly}. It is the
common list of formulas that makes property C a consequence of the
construction rather than an additional hypothesis, and it is the subanalytic
dependence of the data on the field that allows us to tie them to the
coefficients by analytic equations.

We compactify each unbounded external real
argument \(a\) by the change \(a/\sqrt{1+a^2}\), keeping the inverse
regular algebraic tie inside. On full-dimensional cells
we obtain graphs of dimension \(N\). By
the uniformization theorem of Bierstone and
Milman~\cite[Theorem~0.1]{BM}
for a closed subanalytic set, we cover their compact closures by proper
analytic images of compact
manifolds of dimension \(N\): the dimension of the subanalytic closure is the
same, and the full preimage of a compact set under a proper map is
compact. In finitely many smaller coordinate
boxes the charts extend to larger boxes.

We add the variables
\(\xi\) of these charts, all the equations of the graph and the condition
\(\det(\partial P/\partial\xi)\ne0\). By Sard's theorem only
a set of \(P\) of measure zero and the cells of smaller dimension
in the coefficient space are lost. Here we take a common refinement of the
projections of all the cells whose data enter the word. Now
it is precisely the \(P\) that are locally independent. The equations of the
chart itself are regular in the variables being determined and \(\xi\).
Superfluous branches of the closure are allowed. The analytic count applies
to all of them.

Explicitly, for a compactified coordinate $v$ we introduce
\[
 w^2=1-v^2,\qquad w>0,\qquad aw=v .
\]
When the two equalities are solved for $(w,a)$, the determinant equals
$2w^2$. Its square serves as a margin. The points $v=\pm1$ are not used.
We choose the open smaller boxes of the cover with closures inside the
coordinate domains. Hence their coordinate functions are indeed
admissible in Definition~\ref{def:systems}.

Let us specify the choice of independent rows. With $k$ external numbers
(after compactification) we write the chart as $(A(\xi),C(\xi))$.
We take exactly $N+k$ equations
\[
 A(\xi)-P=0,\qquad C(\xi)-u=0
\]
in the $N+k$ variables $(\xi,u)$, with nondegenerate diagonal
of blocks $A_\xi,-I$. Undoing the compactification adds one regular row per
variable.

We use the conditions on the type of a geometric cell, in particular the
identical vanishing of some original coefficient, in choosing the formula and
its actual representatives. We do not adjoin a second equation that already
holds
on the image of the chart, and we do not require that an arbitrary point of
the analytic system come from the same physical cell. All the argument
equations belonging to the chosen formula, and its open restrictions,
remain. See rules 1--4 in \cite[pp.~149--150]{Poly}, in particular the use of
an invariant at one end only. If one and the same external number
is needed by many copies, we use one variable, or separate
copies with one equality row for each additional copy.

\step{Step 2. Property C: cutting paths with different endpoints}
The geometric argument of \cite[Lemma~9.6]{Poly} uses a simple closed
curve. Here a neighboring path with a changed input may arrive at a different
point of the transversal. We replace the use of the separation of the plane
by the following estimate. The hypothesis on the number of graphs in
Theorem~\ref{closure} is important for it.

\substep{\textup{(a)} A bounded number of graphs}
In Theorem~\ref{closure} the
number $L$ is given. We extend each of the at most $L$ compact graphs slightly
beyond the junctions, using the nonzero longitudinal velocity. We choose
regular transversals and the branches of the crossings of the first
continuation of the chosen turn. For nearby $(P,x)$ all this is possible by
continuous dependence on finite time intervals. If necessary, we add short
graphs at the junctions. The number of new graphs is bounded by a constant
per old junction. The margin need not be uniform over the candidates.

For each fixed field we take the actual boundaries
in its phase fiber. An equality that holds on a whole open
piece of this fiber does not create a one-dimensional boundary. As in \cite[p.~127]{Poly}, a cell decomposition with the coefficients in the first places makes
it possible to distinguish the cases simultaneously in the parameters. In
particular, the dimension of the actual boundary does not exceed one for
special values of the coefficients as well.

\substep{\textup{(b)} Splitting the boundary}
By the joint subanalytic preparation
the boundary has a uniformly finite partition into points and regular arcs.
We make it separately for each of the two physical projections. The arcs are
either graphs over the chosen axis or lie on a line vertical with respect to
it. We also fix the sign of the normal component of the field, including the
case of identical tangency and the zeros of the field.

\substep{\textup{(c)} Intersections}
Let a trajectory $y=f(x)$ meet the boundary
$y=g(x)$ over a common interval. At each transversal intersection
\[
(f-g)'=\frac{X_2-g'X_1}{X_1}.
\]
The numerator has a fixed sign on the boundary arc, and the denominator has
a fixed sign on the trajectory. Hence two intersections are impossible.
Between any two of them one can restrict to a compact interval on which the
transversal zeros are isolated. A vertical piece or a point is also met at
most once per graph. A zero of the field on a regular path is impossible.

\substep{\textup{(d)} Tangential arcs}
A connected regular arc along which the
field is nonzero and tangent lies on a single maximal trajectory, by
uniqueness. Each such trajectory has at most countably many transversal
crossings with the fixed horizontal line. The corresponding times are
isolated in the interval of definition and hence countable, even if the
trajectory itself returns many times. For a fixed field and a finite
preparation chosen in advance, the exceptional set of inputs is countable.
For $b$ independent inputs a finite union of cylinders of measure zero is
lost. The key point is the order: we fix the geometry before choosing the
inputs.

\substep{\textup{(e)} Connectors}
We call the meetings of a remaining path with the points and arcs of the
boundary \emph{events}. For each path their number is
finite and uniformly bounded. At each of them we choose a nonzero component
of the velocity and a sufficiently short connector \cite[(11.3)]{Poly}. We can
make the intervals disjoint in the parameter of the turn. If the path begins
or
ends on the boundary, the connector is one-sided. The normalization uses the
nonzero velocity at the event and a small positive length. For the opposite
orientation we change the sign of the longitudinal axis or use the locally
inverse graph. The left part of Figure~\ref{fig:turn} shows a turn cut in this
way.

\begin{figure}[ht]
\centering
\input{figures/fig-turn}
\caption{Left: one turn of a non-closed return cut into links. It starts at the
input $x_i$ and ends at the output $Y_i\ne x_i$. The gray curves are arcs of
the boundary of the pieces. The thick arcs are connectors: one at each event
and a one-sided one at each end. The arcs between them are passages. The
links of the dotted part of the turn are not shown. The turn meets the arc
$\beta$ twice, in the same direction and on different regular graphs, whereas
a closed orbit meets such an arc at most once \cite[Lemma~9.6]{Poly}. The
short segments mark the internal cuts, which lie on lines $x=s_j$ or $y=s_j$
and can be moved along the turn. The connectors are not drawn to scale. Right: one
link with independently proposed endpoints.}
\label{fig:turn}
\end{figure}
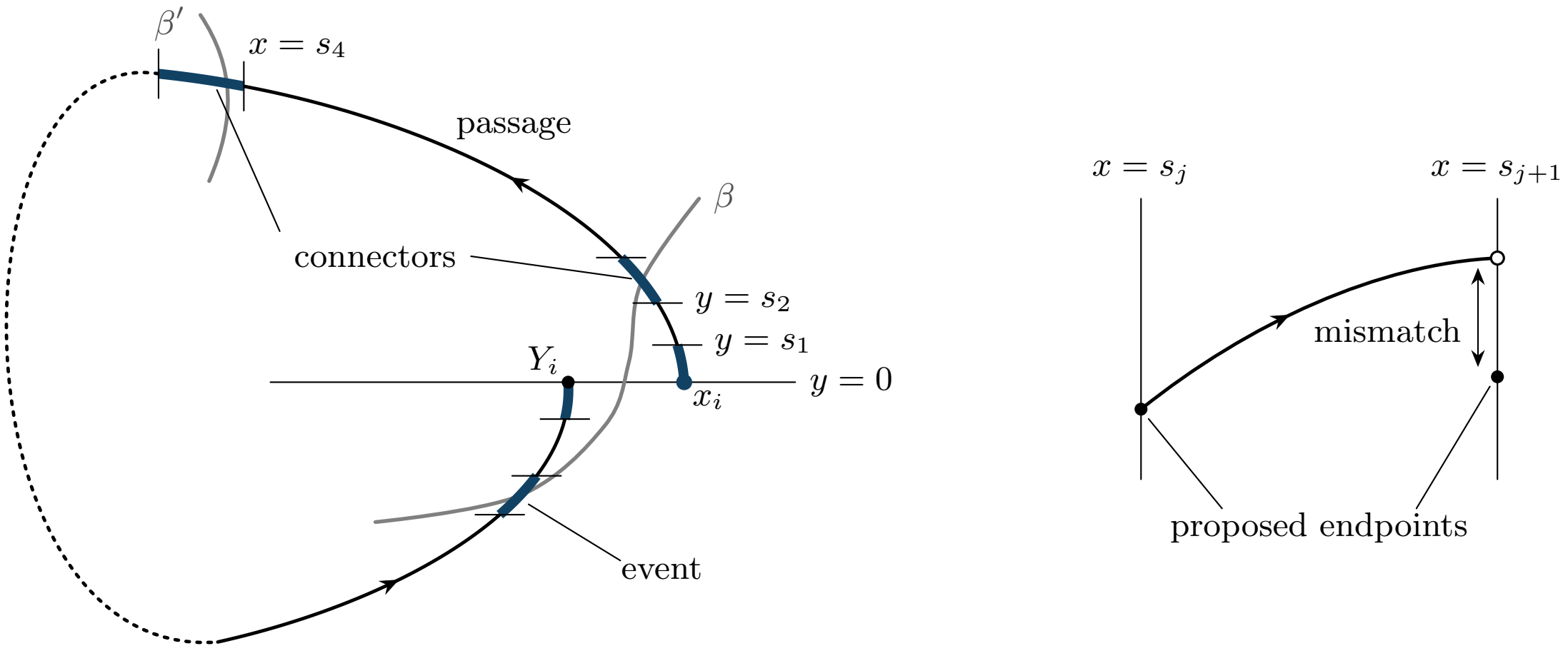

If the whole short link fits into an ordinary box, no
separate singular passage is needed. The remaining compact segments lie in
open pieces. We choose the internal cuts with a strict margin; no common
positive
minimum of the length is required, here or in Lemma~\ref{open}.

Items \textup{(a)}--\textup{(e)} give a finite collection of forms
simultaneously for all
candidates. They treat only the chosen finite turn with the given $L$.

We always begin and end a path with a short one-sided connector
\cite[(11.3)]{Poly} with clock $y$: the second component of the field is nonzero near
the marked crossing, by transversality. Then the input and the output are the
values of the second coordinate of the connector, that is, $x$, at that end
of it where the clock equals zero. This works also when an entire segment of the
input horizontal line lies on the boundary of pieces.
A connector needs only a nonzero longitudinal velocity and a small length;
its initial point need not belong to the interior of a piece.

If
different events occur at the same place of the turn, we take one connector
for them.
The choice of the axis for the longitudinal coordinate at each internal
endpoint and of the orientation in which each link is written belongs to the
finite data and is included in the type.
The number of possibilities for the order of the events is bounded by
a function of their total number and of the number of types. We take all the
boxes and types from the finite preparation before
a candidate is chosen. This gives C.

\step{Step 3. Property A: equations and independent coordinates}
In the extended system we keep the beginning and the end of each
turn on the given horizontal line distinct. The internal endpoints have
a free longitudinal coordinate \(s_j\) along one of the axes with nonzero
velocity. For each arc we take one transfer equation and all the
regular graphs. In the actual germ, at a fixed field, this
equation is the physical mismatch (Figure~\ref{fig:turn}, right) with
a nonzero factor, by
\cite[Theorem~10.1(2), Lemma~10.3 and p.~151]{Poly}. With the longitudinal \(s_j\)
fixed, one can solve successively for the transverse endpoints, including the
last one. After the graphs are eliminated the matrix is triangular with
nonzero diagonal. We keep the corresponding minor as a margin.

As a result we
have local analytic coordinates \((P,x,s)\) on the manifold of the equations,
\(x=(x_1,\ldots,x_b)\). We compute the outputs \(\widehat Y_i\) and their
derivatives with respect to \(x_i\) at fixed \(P,s\) by implicit
differentiation. These are finite rational operations with the indicated
minors. This gives the vector \(\widehat\Theta\) of displacements and
derivatives of Setting~\ref{set:systems}. In the extended systems it may in
general depend on \(s\).

To verify property A, recall that $z$ denotes the collection
of all the variables solved for and $G$ the system before the levels are
specified. For the system~\eqref{eq:charts} the geometry block is invertible
by construction. Next we eliminate the argument graphs one by one. On their
solutions the transfer row has a simple zero
in the proposed output coordinate, by \cite[Lemma~10.3]{Poly}. We use only
this form of the assertions of \cite{Poly}, concerning an
individual link.

If
a link is written in the reverse orientation, the nonzero derivative with
respect to the physically next endpoint follows from writing the equation as
the product of a nonzero factor and the physical mismatch and from formula
\cite[(11.6), p.~151]{Poly} with $h_j\ne0$. On a physical
transversal this remains true, since the coordinate change on it is
regular: the line on which the longitudinal coordinate equals $s_j$
is transverse to the flow.

Each subsequent row uses the input already found.
When there are several turns, we eliminate the common geometry block only
once. The remaining diagonal blocks are independent. In this way we obtain
a square nondegenerate $G_z$, even if the numerical values of some inputs
coincide. In particular, if one were now to identify the last output
with the first input, the triangular argument would cease to work for
a neutral return.

For a function $f$ on the extended domain, differentiation on the graph
with respect to $v=P_j$ or $x_i$, the other independent
coordinates being fixed, is given by~\eqref{eq:physical}.
Thus the rows taken into account have the form
\[
 \widehat\Delta_i=\widehat Y_i-x_i,\qquad
 \mathcal D_{x_i}\widehat\Delta_i=\mathcal D_{x_i}\widehat Y_i-1.
\]
At the next differentiation
the inverse matrix must be differentiated as well. The formula
\[
 \partial A^{-1}=-A^{-1}(\partial A)A^{-1}
\]
shows that all the resulting expressions are admissible.

We include $(\det G_z)^2$ in the margins. The derivatives computed
by~\eqref{eq:physical} lie in class
\textup{(c)} of Definition~\ref{def:systems}, by \cite[Lemma~10.5]{Poly}.
We add levels and slices as polynomial ties with new parameters, and squares
of minors as margins. All these are
operations of Definition~\ref{def:systems}, which gives A.
Where such systems are introduced, in the proof of Lemma~\ref{projection},
we verify the independence of the rows after levels and slices have been
added.

\step{Step 4. Properties B and D: recovering the physical rank}
For a given candidate take a small neighborhood $\Pi$ in $(P,x)$.
In it the actual outputs $Y(P,x)$ are analytic, by the theorem on analytic
dependence of the flow on a finite time interval and by the transversality
of the final crossing. We fix the continuation of this very crossing, even
if the trajectory crosses the horizontal line several times during one turn.
For a witness we shrink $\Pi$ so that the rank of $\Theta_P$ remains full.

Let us verify the existence of an open section for the actual branch. For
a fixed field outside the exceptions and for admissible inputs there is
a specific representation with strict margins. All its internal cuts can be
shifted slightly along the same trajectory. Their longitudinal positions
serve as independent coordinates. The external data remain fixed, and the
argument graphs and the outputs extend in the same domains. Validity for
nearby endpoints is ensured by \cite[Lemma~10.3]{Poly}.

At a fixed field the actual points of the trajectory on the lines where the longitudinal
coordinates equal $s_j$, the actual auxiliary quantities and the actual
outputs satisfy the system, because the physical mismatch is zero, see
\cite[Theorem~10.1(2)]{Poly}. These data depend continuously on $s$. Since
$\det G_z\ne0$, the solution over $(P,x,s)$ is locally unique, and the branch
given by the implicit function theorem coincides with the actual data on an
open set of values of $s$. The strict margins are preserved by openness. Even
if a different type were chosen when the selection rule is run again, the
equations already chosen continue to hold locally. We can shrink the section
so that it stays in one chart of the countable
cover.

This proves B. Only the transversality
of the marked crossings and the cutting into regular graphs were used in the
construction, that is, items 1 and~2
of Definition~\ref{def:S}. The condition $\Theta=0$ and the rank of
$\Theta_P$ were not used. This is why property B, and the rest of the
argument of this step except for the requirement of full rank, are stated
for candidates. Now from A--C we obtain
property D.
For almost every base point $(P,x)\in\Pi$ there is a representation in which
the equality of the outputs is an analytic identity in a neighborhood in
all the variables $(P,x,s)$. In particular, it persists when the
coefficients of the field change.

Shrink $\Pi$ to a product of open rectangles. We choose the charts of the
cover after this shrinking and take all the
sections below relative to this $\Pi$. The manifold of each regular extended
system is second countable.
Take a countable cover by charts that are graphs over connected open
rectangles in $(P,x,s)$, shrinking them to the domain of comparison. On each
chart we consider the analytic sum of the squares of the differences between
the actual and the represented outputs. If it is not identically zero, its
zero set has measure zero. By Fubini's theorem, only for a null set of base
points $(P,x)$ can the section of the zero set along $s$ contain an open set.
If there are no $s$, this is simply the theorem on the zeros of an analytic
function.

Denote by $\mathcal Z$ the union of the exceptional sets of base points from
the last argument. We may assume that they are measurable, replacing them if
necessary by the
measurable null hulls from Fubini's theorem. For different types
the dimension of $s$ may be different, but $\mathcal Z$ is constructed in the
single space $\Pi$. If $(P,x)\notin\mathcal Z$ and B holds, the open piece
from B, after shrinking, falls into one chart of the cover. This chart
is necessarily an identity chart, that is, the sum of squares vanishes
identically on it. The projections of all the identity rectangles
form an open set $\Pi_0$. By Fubini's theorem, for almost every
$P$ the section of $\mathcal Z$ is null, and then by B the section of $\Pi_0$
has full measure among the inputs. One more application of Fubini's theorem,
to the measurable set $\Pi_0$, gives the required statement.

On an identity chart we have $\widehat\Theta=\Theta$ together with all
derivatives with respect to $(P,x)$, and the dependence on $s$ disappears.
We used the countable cover to exclude a set of measure zero; the bounds
on the number of components will be summed only over the finite list of C.
This gives D and completes the proof of the proposition.
\end{proof}

\begin{lem}[Projection of one level]\label{projection}
Let $2b\le N$. In Setting~\ref{set:systems} take the
finite collection of systems of Proposition~\ref{representation}, and set
$e=N-b$. For each fixed $t\in\mathbb R^{2b}$ we add to a system the equations
$\widehat\Theta=t$
and, as a strict margin, the square of a minor of order $2b$ of the matrix of
the derivatives of $\widehat\Theta$ with respect to the coefficients $P$,
taken according to~\eqref{eq:physical}.
There is such a level system for each type and each minor.
We keep, as a whole, those connected components of the level on
which the projection to the space of $P$ has rank $\le e$ everywhere, and
denote by $\Gamma_t$ the image of the kept
components of the level under the projection to the coefficient space, taken
over all the systems of the finite list and over all minors.
\begin{enumerate}
\item Every component of a level that meets an identity chart of some witness
is kept.
\item The set $\Gamma_t$ lies in the enlarged box of fields.
\item There is a constant $C$, which does not depend on $t$ and $\delta$,
such that for every $t$ and every $\delta\in(0,1)$ the lattice of step
$\delta$ can be shifted so that the set $\Gamma_t$ meets at most
$C\delta^{-e}$ lattice cells.
\end{enumerate}
\end{lem}
\begin{proof}
In local independent
coordinates each level system is a regular level. Together with $G$ all the
rows are
independent: the level equations have full rank
together with $G$, because on the tangent space of $G=0$ already the
differentials with respect to $P$ are independent.

The condition that selects
the kept components
does not depend on the witnesses. Let us show that it is satisfied
by every component that meets an open identity chart of some witness. On the
corresponding open piece the projection to the space of $P$ has rank $\le e$:
the variables $s$ are free and do not change $P$, and in
$(P,x)$ the dimension $N+b-2b$ remains. In other words, on an identity piece
the
kernel of the projection contains all the $s$ directions, and with these
free parameters taken into account, the rank bound equals
\[
 (N+b+\dim s-2b)-\dim s=e .
\]

The exterior power of order $e+1$ of
the differential of the projection is an analytic tensor.
We verify its identical vanishing in local analytic coordinates; the vanishing
propagates along overlapping charts of the connected
component, so the tensor vanishes on the whole of such a component. The
component itself may be
noncompact. Other parts of the component may
be physically superfluous. This is harmless.
This proves the first assertion.

\substep{Simultaneous choice of the shift of the lattice}
Fix $t$ and the
step $\delta$. For each set of $j$ coordinates of $P$ we map the level
manifold to these coordinates. The critical values have measure zero. For
$j>e$ the whole image of the selected components is critical. All the
components form an at most countable family, by second countability. We
choose the shift vector of the lattice outside the countable union of the
preimages of these bad sets taken with all integer shifts. Each preimage has
measure zero by Fubini's theorem for a coordinate projection. Different
positions of the lattice for different $t$ are allowed. With this choice, the
lattice planes of codimension $j>e$ do not meet the image of the kept
components, and for $j\le e$ the lattice values of the chosen $j$ coordinates
are regular for the corresponding projection.

\substep{Slices}
For $j\le e$ we intersect with all the coordinate planes of
the given type. After $j$ equations are added, full rank follows from the
regularity of the slice on the level. We split according to the finite list
of open conditions of nonzero full minors. By property A of
Proposition~\ref{representation} the resulting systems are non-closed systems
of Definition~\ref{def:systems}, so we may apply Lemma~\ref{components}
with parameters $(t,\text{coordinates of the plane})$ and unknowns
$(P,x,s,z)$. The splitting by minors gives a cover, so the sum of the bounds
suffices even when there are overlaps. Keeping only whole components of the
original level does not increase the number of components of a slice. Each
connected part of a slice lies in one original component. This is why we keep
whole components rather than arbitrary pieces of actual
orbits inside a slice.

\substep{Counting cells}
The set $\Gamma_t$
lies in the enlarged box of fields, because the distances to its faces are
among the margins of the systems. This is the second assertion.

By the choice
of the shift, the set
$\Gamma_t$ does not meet the lattice planes of codimension greater than $e$.
The intersection of $\Gamma_t$ with a lattice plane of codimension $j\le e$
is the image of the corresponding slice of the kept components. By the
argument on slices above, this slice is a union of connected sets whose number is
bounded by a constant independent of $t$, $\delta$ and the plane. These are
the components of the fibers of the systems with a fixed minor that lie in
the kept components. Each of them is connected and therefore lies in one
component of the level, and together they cover the slice. We add up the
constants over the finite list of systems and minors. For
$j=0$ the same bound is given by Lemma~\ref{components} for the level system
itself with parameter $t$. The image of a connected set is
connected.

Thus both
hypotheses of Lemma~\ref{gridlemma} of Appendix~\ref{app:grid} are satisfied;
Figure~\ref{fig:cells} illustrates the lemma for $N=2$, $e=1$.
By this lemma $\Gamma_t$ meets at most $C\delta^{-e}$ lattice cells, and
$C$ does not depend on $t$ and $\delta$. This is the third assertion.
\end{proof}

\begin{proof}[Proof of Theorem~\ref{closure}]
Set $e=N-b$. For $2b>N$ the set $S_{d,L,b,K}$ is empty, since the rank of the
matrix $\Theta_P$ cannot exceed $N$. Let $2b\le N$, so that $e\ge b\ge1$.
We work in Setting~\ref{set:systems}, taking for the enlarged box and square
a closed box and a closed square whose interiors contain the box and the
square of the pair $K$. They are fixed before the systems of
Proposition~\ref{representation} are chosen, and every witness for $K$ is
a candidate.
It remains to return from levels in general position to the zero level and to
pass to the closure.
All the points of the zero level we are interested in might fall into the
exceptional set. Therefore the assertion about full measure cannot be applied
directly at
$t=0$.

Fix any finite $\delta$-separated sample of fields of the set
$S_{d,L,b,K}$ and a witness for
each of them. For each witness take the neighborhood $\Pi$ and the set
$\Pi_0$ of property D of Proposition~\ref{representation}, with the rank of
$\Theta_P$ equal to $2b$ on $\Pi$. We shrink the open neighborhoods $\Pi$ so
that the distance in $P$ is
less than $\delta/10$; the actual rank $2b$ and the analyticity of the
actual outputs are kept. We
intersect the set $\Pi_0$ with the shrunk neighborhood; full
measure
is preserved.

In submersion coordinates one can in addition choose an open
product $T_i\times V_i$ near the given point, where $T_i$ is a ball around
the zero value of $\Theta$. A local diffeomorphism preserves sets of measure
zero, by a countable exhaustion by compact sets. The set $\Pi_0$ obtained
above has full measure. For almost all $t\in T_i$ the good section has full
measure in the nonempty $V_i$. A finite intersection of balls contains
a ball. We choose in it one good $t$ for all the witnesses at once.

In each case we have obtained a solution on an identity chart with the same
full rank. A nonzero minor of order $2b$ of the matrix $\Theta_P$ indicates
the system on whose level this point lies. Its component meets an identity
chart and is therefore kept, by the first assertion of
Lemma~\ref{projection}. Hence the shifted field belongs to
$\Gamma_t$. The shifted fields remain separated by at least
$4\delta/5$. One cube of size $O(\delta)$ contains a number of such points
bounded in terms of $N$. By the third assertion of Lemma~\ref{projection}, the
cardinality of the original
sample is $\le C\delta^{-e}$. All the small radii of the charts and the
admissible sizes of the shift of the level depended on the sample, but only
the numbers of types, of minors and of components of a slice and the packing
constants enter this bound.

The sample is arbitrary. Hence a maximal $\delta$-separated sample is finite:
one can build it greedily until it first becomes impossible to add
a point, and the number of steps is bounded by the bound just proved for
finite samples. The closed balls of radius $2\delta$ centered at its points
cover the closure of the set $S_{d,L,b,K}$: they cover the set itself by
maximality, and a finite union of closed balls is closed. Each ball fits into
a cube of the required side. Since
$e=N-b$, this is the covering asserted in the theorem.
\end{proof}

\begin{rem}[Why one cannot simply forget the preparation variables]
\label{rem:forget}
The identity charts of property D in Proposition~\ref{representation}
are essential.
For example, let the same data $u(P)$ enter two copies with
different inputs. After the uniformization $P=A(\xi)$, $u=C(\xi)$,
on a regular chart we have $u_P=C_\xi A_\xi^{-1}$. If after
local elimination of the other variables the outputs have the form
$\widehat Y_i(P,u,x_i,s_i)$, both rows of the derivative with respect to the
field contain
\[
 (\widehat Y_i)_P+(\widehat Y_i)_u C_\xi A_\xi^{-1}.
\]
In particular, even if the matrix of partial derivatives
with respect to independent copies of $u$ has full rank, the rank with
respect to $P$ could drop.
The identity rectangles allow us to take minors of precisely
the latter derivative. Full rank on them is ensured in
Lemma~\ref{projection} and in the proof of Theorem~\ref{closure} by
the original physical condition and by the openness of a nonzero minor.
\end{rem}

\subsection{The avoidance property and condition
\texorpdfstring{\textup{(P2)}}{(P2)}}\label{sub:corollaries}
The following two propositions are the two inputs of the proof of
Theorem~\ref{main} in \sect{mainproof}. The first gives the avoidance
property of Definition~\ref{def:avoid}, which is the form in which we use
condition \Pc{1} in
Sections~\ref{neutral}--\ref{final}, and the second is
condition \Pc{2}.

\begin{prop}[Avoidance of the closure on the marked fiber]\label{avoid}
Let $D\ge2$
and \(q=D(D+1)\). For a generic family $V\in\mathcal V_D$ the jet
$T^d_0F_*$ of its marked field does not belong to the closure of the set
$S_{d,L,b,K}$, simultaneously for all integers \(d\ge D\), \(L\ge1\), \(b>q\)
and all pairs of boxes $K$ from the fixed countable exhaustion. In
particular, the avoidance property holds for $(D,b)$ for every $b>q$.
\end{prop}
\begin{proof}
The jet lies in the plane $E_{D,d}$ where the \(q\) lower-order
coefficients vanish.
By Theorem~\ref{closure} the closure of the set $S_{d,L,b,K}$ is covered by
at most $C\delta^{-(N-b)}$ cubes of side $C\delta$, and
\(N-b<N-q\). The relative
volume of the plane in the intersection with one cube of side $O(\delta)$ is
$O(\delta^{N-q})$. For the cover of the bad closure we obtain
$O(\delta^{b-q})\to0$. The strict inequality $b>q$ is essential here.
Hence the closure contains no open
subset of this plane, even when all of it lies in the plane.

Avoiding the closure is an open condition: continuity of the map to the
marked jet gives openness of the preimage of the complement of the bad
closure. Density follows by adding
an arbitrary small polynomial with terms of degrees from \(D\) to \(d\),
multiplied by a cutoff function equal to one near the origin.
We also multiply the variation of the polynomial by a cutoff function in the
parameter equal to one near $a_*(V)$. This does not
change \(a_*(V)\): the lower-order coefficients
remain the same on the whole chart. For fixed $d$ the norm of the added term
in any topology of finite order prescribed in advance tends to zero together
with the coefficients.
Thus the image of every nonempty open part of $\mathcal V_D$ under
the map to the marked jet is open relative to $E_{D,d}$. This assertion is
stated separately as Lemma~\ref{jetopen}.

We take the pairs of boxes from the fixed countable exhaustion of
Definition~\ref{def:S}. Intersecting the countably many open dense sets so
obtained, over all $d$, $L$, $b$ and $K$, we obtain the required residual
set of families.
\end{proof}

\begin{rem}[Condition \textup{(P1)}]
\label{rem:P1}
The count in the proof of Proposition~\ref{avoid} does not involve the marked
field. It shows that for all $D\ge2$, $b>q$, $d\ge D$, $L\ge1$
and every pair of boxes $K$, the set $E_{D,d}\cap\overline{S_{d,L,b,K}}$ has
relative volume zero in $E_{D,d}$ and hence no interior points relative to
$E_{D,d}$. For $b=q+1$ this is condition \Pc{1}, with the set of all
integers $D\ge2$.
\end{rem}

\begin{prop}[Nested hyperbolic orbits]\label{endbound}
Condition \Pc{2} holds: for all
integers $d,L\ge1$ there exists a number $\Nhyp(d,L)$ with the following
property. If $\gamma_1,\ldots,\gamma_m$ are pairwise nested hyperbolic
periodic orbits of a planar field of degree at most $d$ lying
in the unit disk, and each of them is cut into at most $L$
regular graphs, then $m\le\Nhyp(d,L)$.
\end{prop}

\begin{proof}
A hyperbolic periodic orbit is isolated: its multiplier differs from one, so
its point on a transversal is an isolated zero of the displacement. Hence the
orbits $\gamma_1,\ldots,\gamma_m$ are limit cycles of a field of degree at
most $d$, and $m\le H(d)$. By~\ref{pr:final} the number $H(d)$ is finite, so
we can take $\Nhyp(d,L)=H(d)$. Neither nestedness nor the number $L$ is used.
\end{proof}

%% file: figures/fig-turn.tex
\begin{tikzpicture}[declare function={
    ff(\t)=1.30-0.26*\t/360;
    xx(\t)=ff(\t)*(2.3*cos(\t)+0.25*cos(2*\t));
    yy(\t)=ff(\t)*1.45*sin(\t);}]
  \begin{scope}[x=1.62cm,y=1.62cm]
    \draw[aux] (0.95,0) -- (3.95,0) node[right,lbl] {$y=0$};
    \draw[gray,line width=1pt] plot[smooth,tension=0.6] coordinates
      {(1.55,-0.80) (2.376,-0.648) (2.86,-0.25) (3.00,0.12) (3.07,0.57)
       (3.40,1.05)};
    \node[lbl,gray!60!black,anchor=west] at (3.40,1.05) {$\beta$};
    \draw[gray,line width=1pt]
      (0.55,2.1) .. controls (0.75,1.8) and (0.75,1.5) .. (0.6,1.15);
    \node[lbl,gray!60!black,anchor=east] at (0.55,2.05) {$\beta'$};
    \draw[orbit] plot[domain=0:78,samples=60,variable=\t] ({xx(\t)},{yy(\t)});
    \draw[orbit] plot[domain=290:360,samples=60,variable=\t]
      ({xx(\t)},{yy(\t)});
    \draw[orbit,dotted] ({xx(78)},{yy(78)})
      .. controls (-0.9,1.95) and (-0.9,-1.6) .. ({xx(290)},{yy(290)});
    \foreach \a/\b in {0/6.5,14/22.5,69/78,330.5/339.5,352/360}
      \draw[ink,line width=2.6pt,line cap=butt]
        plot[domain=\a:\b,samples=20,variable=\t] ({xx(\t)},{yy(\t)});
    \draw[orbit,-{Stealth[length=5pt,width=4pt]}]
      ({xx(38)},{yy(38)}) -- ({xx(39.5)},{yy(39.5)});
    \draw[orbit,-{Stealth[length=5pt,width=4pt]}]
      ({xx(312)},{yy(312)}) -- ({xx(313.5)},{yy(313.5)});
    \foreach \t in {6.5,14,22.5,330.5,339.5,352}
      \draw[aux] ({xx(\t)-0.14},{yy(\t)}) -- ({xx(\t)+0.14},{yy(\t)});
    \foreach \t in {69,78}
      \draw[aux] ({xx(\t)},{yy(\t)-0.14}) -- ({xx(\t)},{yy(\t)+0.14});
    \node[lbl,right] at ({xx(6.5)+0.13},{yy(6.5)}) {$y=s_1$};
    \node[lbl,right] at ({xx(14)+0.13},{yy(14)}) {$y=s_2$};
    \node[lbl,above right,inner sep=1pt] at ({xx(69)},{yy(69)+0.14})
      {$x=s_4$};
    \node[lbl,anchor=south west,inner sep=2pt] at ({xx(47)},{yy(47)})
      {passage};
    \node[lbl] (con) at (1.55,0.72) {connectors};
    \draw[aux] ({xx(72)+0.01},{yy(72)-0.05}) -- (con.north west);
    \draw[aux] ({xx(18.5)-0.05},{yy(18.5)}) -- (con.east);
    \draw[aux] ({xx(335)+0.05},{yy(335)-0.05}) -- (2.95,-1.02);
    \node[lbl,anchor=north west,inner sep=1pt] at (2.93,-0.98) {event};
    \fill[ink] ({xx(0)},0) circle (2.1pt);
    \fill ({xx(360)},0) circle (1.7pt);
    \node[lbl,anchor=north west,inner sep=2pt] at ({xx(0)},0) {$x_i$};
    \node[lbl,anchor=south east,inner sep=2pt] at ({xx(360)},0) {$Y_i$};
  \end{scope}
  \begin{scope}[xshift=9.6cm,yshift=0.1cm]
    \draw[aux] (0,-1.0) -- (0,1.6) node[above,lbl] {$x=s_j$};
    \draw[aux] (3.3,-1.0) -- (3.3,1.6) node[above,lbl] {$x=s_{j+1}$};
    \draw[orbit,midarrow=0.45] (0,-0.35)
      .. controls (1.0,0.45) and (2.2,1.0) .. (3.3,1.05);
    \fill (0,-0.35) circle (1.7pt);
    \fill (3.3,-0.05) circle (1.7pt);
    \draw[fill=white,line width=0.6pt] (3.3,1.05) circle (1.7pt);
    \draw[<->,aux] (3.12,0.04) -- (3.12,0.96);
    \node[lbl,left] at (3.1,0.38) {mismatch};
    \node[lbl] (pe) at (1.65,-1.45) {proposed endpoints};
    \draw[aux] (0.75,-1.27) -- (0.07,-0.44);
    \draw[aux] (2.55,-1.27) -- (3.23,-0.14);
  \end{scope}
\end{tikzpicture}

%% file: sections/08-main-proof.tex
\section{Proof of Theorem~\ref{main}}\label{mainproof}

Propositions~\ref{avoid} and~\ref{endbound} supply the two
hypotheses of the local bound, Theorem~\ref{local}, for every order $D\ge2$.
The results of~\cite{Poly} enter the proof of Theorem~\ref{main} only
through these two propositions. The rest of the argument is the same as in
the proof of Theorem~\ref{reduction} in Section~\ref{sub:reductionproof}.

\begin{proof}[Proof of Theorem~\ref{main}]
For every $D\ge2$ the set $\mathcal V_D$ is open and nonempty. Both hypotheses
of Theorem~\ref{local} hold
for every $D\ge2$: the avoidance property for $(D,q+1)$ holds by
Proposition~\ref{avoid}, and condition \Pc{2} holds by
Proposition~\ref{endbound}.
By Theorem~\ref{local} a generic family $V\in\mathcal V_D$ has a marked
field $F_*$ with a local bound. The space of families is a Baire space, so
such a family exists. Thus for every $D\ge2$ there is a field whose jet of
order $D-1$ at the origin vanishes and which satisfies the conclusion of
Theorem~\ref{local}. From these fields
Proposition~\ref{transfer} constructs, for every base $B$, an open dense set
$\mathcal U_B\subset\mathcal F(B)$ with the required property.
\end{proof}

\subsection{Families with prescribed values near the boundary}\label{sub:collar}

We can also apply Theorem~\ref{main} when the family is already given near
the boundary of the base and must not be changed there. Such a relative form
is convenient when one constructs a family piece by piece.

Denote by $\mathcal G$ the set of smooth fields on the sphere that have
a neighborhood in the space of fields with a common finite bound on the
number of limit cycles. The set $\mathcal G$ is open. We denote
by $\mathbb D^k$ the closed disk of dimension $k$.

\begin{cor}[Relative form]\label{collar}
Let a smooth family
$v$ with base $\mathbb D^k$ be such that $v_\lambda\in\mathcal G$ for all
$\lambda\in\partial\mathbb D^k$. Then $v$ can be approximated arbitrarily
closely in the $C^\infty$ topology by a family $\widetilde v$ all of whose
fibers lie in $\mathcal G$ and which coincides with $v$ near the boundary.
The family $\widetilde v$ has a neighborhood in $\mathcal F(\mathbb D^k)$
with a common bound on the number of limit cycles for all families in the
neighborhood and all fibers.
\end{cor}
\begin{proof}
By Theorem~\ref{main} the conclusion of Theorem~\ref{reduction} holds for the
base $\mathbb D^k$; let $\mathcal U_{\mathbb D^k}$ be the open dense set from
that conclusion.
First we show that all the fibers of any family $w\in\mathcal U_{\mathbb D^k}$
lie in $\mathcal G$. Let $\mathcal O$
and $M$ be the neighborhood and the bound from that conclusion for $w$. If
a field $X$ is sufficiently close to the fiber $w_{\lambda_0}$, then the
family $w+(X-w_{\lambda_0})$, obtained by adding a field that is constant
over the base, lies in $\mathcal O$, and its fiber over $\lambda_0$
equals $X$. Hence $\#\LC(X)\le M$. Since $\mathcal U_{\mathbb D^0}$ is dense,
this proves the corollary for
$k=0$.

Let $k\ge1$. The set $\mathcal G$ is open, so there is a closed collar of
the boundary such that all the fibers over it lie in $\mathcal G$. Choose
a smooth function $\eta$ on the disk that equals zero near the boundary and
one outside the relative interior of the collar. Approximate $v$ by a family
$w\in\mathcal U_{\mathbb D^k}$ and set
\[
 \widetilde v=v+\eta(w-v) .
\]
For
fixed $\eta$ the family $\widetilde v$ depends continuously on $w$
in the smooth topology. Near the boundary $\widetilde v=v$. Outside the
collar $\widetilde v=w$, and the fibers lie in $\mathcal G$ by what has been
proved. The fibers of the family $v$ over the collar form a compact subset
of the open set $\mathcal G$, so for a sufficiently close approximation the
fibers of $\widetilde v$ over the collar also lie in $\mathcal G$.

The set of fibers of the family $\widetilde v$ is compact. Cover it by
finitely many open sets of fields, on each of which the number of limit
cycles is bounded. A compact set in the metrizable space of fields has
a uniform neighborhood inside the union of these sets, and the distance
between the fibers of two families is bounded, uniformly in $\lambda$, in
terms of finitely many $C^h$ norms of the difference of the families.
Therefore the fibers of all families sufficiently close
to $\widetilde v$ lie in the union; these families need not coincide with
$v$ near the boundary. We used the same argument above for the fibers over the
collar. The largest
of the finitely many bounds works for all such families and all fibers.
\end{proof}

%% file: sections/09-remarks.tex
\section{Concluding remarks}\label{remarks}

\subsection{Ineffectiveness}\label{sub:ineffective}

None of the steps gives an explicit value of the bound $M$. The field $F_*$
is chosen by the Baire theorem. The constants of Theorem~\ref{variation} and
Proposition~\ref{graphs} are also obtained by a category argument, without
specifying their values.
Theorems~\ref{ban} and~\ref{local} are proved by contradiction, with passage
to subsequences. Absolute finiteness in Lemma~\ref{open} is also
obtained by contradiction, and the o-minimal structure in \sect{var} depends
on the family. Explicit bounds would require different tools at each of
these steps.

\subsection{Open problems}\label{sub:problems}

\begin{problem}[A direct proof of condition \textup{(P1)}]
\label{prob:P1}
Does \Pc{1} follow from the finiteness of the numbers $H(d)$? Can the bound
of Theorem~\ref{closure} be proved without resorting to the internal
constructions of~\cite{Poly}?
\end{problem}

\begin{problem}[The local Hilbert--Arnold problem]\label{prob:local}
Is the cyclicity of the
polycycles occurring in generic $k$-parameter families bounded by a number
depending only on $k$?
\end{problem}

The conclusion of Theorem~\ref{reduction} gives finiteness of the cyclicity
in every family in $\mathcal U_B$, but not uniformity over the families.

\begin{problem}[An explicit description of genericity]\label{prob:explicit}
The set $\mathcal U_B$
is obtained as a union of neighborhoods and is not defined by verifiable
conditions. Can one give explicit conditions on the jets of a family that are
sufficient for a uniform bound?
\end{problem}

\begin{problem}[Other classes of families]\label{prob:other}
The proof makes essential use of
the Jordan curve theorem on the sphere (Sections~\ref{red}, \ref{var}
and~\ref{rings}) and of infinite smoothness. Do analogous statements hold for
other surfaces, for families of finite smoothness and for generic analytic
families?
\end{problem}

%% file: sections/10-appendix.tex
\appendix
\section{Notions and results of the manuscript
\texorpdfstring{\cite{Poly}}{[O]}}\label{app:O}

This appendix collects the definitions and statements from~\cite{Poly} on
which \sect{poly} relies. The exposition is abridged. The complete statements
and the proofs are found at the indicated places of \cite{Poly}. Where a term used in
this paper differs from the term of the original, the latter is given in
parentheses. The statements are quoted in environments headed by their place
in~\cite{Poly}. Page numbers and section numbers with the sign~\S{} that are
given without a citation also refer to~\cite{Poly}, in the version listed
in the references. Nothing stated here is proved in the present paper.
Which of these statements are used and where is explained in
\sect{analytic}.

\subsection{Structure of the proof in
\texorpdfstring{\cite{Poly}}{[O]}}\label{app:structure}

The main result of \cite{Poly} is \cite[Theorem~1.1, p.~3]{Poly}: for each $d$
there exists a finite number that bounds the number of limit cycles
of a planar polynomial field of degree at most $d$. The proof consists
of four parts.
\begin{enumerate}
\item In \S\S\,2--5 an abstract criterion for absolute finiteness
of isolated zeros is proved, \cite[Theorem~5.7]{Poly}.
\item In \S\S\,6--8 the hypotheses of the criterion are verified for three
classes of analytic passages, \cite[Theorems~6.1, 7.1 and~8.1]{Poly}.
\item In \S\S\,9--10 a finite geometric description of fields of bounded
degree is given, \cite[Theorem~9.7]{Poly}, and each terminal passage is represented
by one transfer equation of one of four kinds, \cite[Theorem~10.1]{Poly}.
\item In \S\,11 the matching systems are constructed and their absolute
finiteness is proved, \cite[Theorem~11.4]{Poly}. The principle of counting the
components of fibers, \cite[Theorem~11.2]{Poly}, is also proved there, and the bound
is extended to the whole plane.
\end{enumerate}
Results of all four parts are used in \sect{poly}. The final
theorem \cite[Theorem~1.1]{Poly} is used only in the proof of
Proposition~\ref{endbound}, that is, for condition \Pc{2}.

\subsection{Flags}\label{app:flags}

The constructions of \cite[\S\,2]{Poly} and the constructions of \S\S\,3--5 that rely
on them concern a selected sequence of real points, and passing
to a subsequence is allowed everywhere. The coordinates are divided into
ordinary ones, which have a finite limit, and large ones.

A \emph{logarithmic flag} \cite[Definition~2.1, p.~8]{Poly} is a finite collection of
scales $Z_1\gg\cdots\gg Z_m\gg1$, each of which is declared free
or dependent. A dependent scale satisfies the exact relation
\[
 \log Z_i=\sum_{j>i}a_{ij}Z_j+b_i
\]
with constants $a_{ij}$, a positive first nonzero coefficient
and a bounded ordinary background $b_i$. The free scales serve as independent
arguments. The scales are also called nodes of the flag. Two scales lie
in the same height block if each of them is bounded by a finite iterate of
the exponential of the other. A flag is \emph{saturated} if in every block
containing a dependent node all the dependent nodes precede the free ones and
the logarithm of the first free node is small compared with the logarithm of
the last dependent one (condition \cite[(2.2)]{Poly}).

\begin{ostate}{Lemma~2.2, p.~9}
A finite collection of large real quantities
admits a flag after a fixed linear change of coordinates and the addition of
bounded ordinary coordinates. The logarithm of any free scale $S$ can be
inserted into the flag with the values of the old scales retained: the scale
$S$ is made dependent, and at most one positive free residual of order
$O(\log S)$ or one bounded ordinary residual is added. Every flag
admits a finite saturation by such insertions. After saturation, an ordinary
coordinate $t\to0$ of known sign can be replaced by the large coordinate
$-\log|t|$, followed by a further finite saturation in which all the old
free coordinates stay free and the number of ordinary coordinates does not
increase.
\end{ostate}

We state the real part of the lemma on common safe columns.

\begin{ostate}[Common safe columns, real part]{Lemma~2.9, p.~18}
Let a finite list of increasing functions $x_a(u)$ and real lattices
$c_a+h_a\mathbb Z$, $h_a>0$, be given, with $x_a\to\infty$,
$\inf_{u\ge U}x_a'(u)\to\infty$ as $U\to\infty$ and
$|x_a''/(x_a')^2|\le C_a/x_a$. Then for a sufficiently small
fixed $\delta>0$ every far interval of fixed length
contains a point $u_*$ for which the distance from $x_a(u_*)$ to the lattice
$c_a+h_a\mathbb Z$ is at least $2\delta$ for all $a$ at once.
\end{ostate}

In \sect{poly} such points are called safe columns.

\subsection{Packets, separation and the calculus}\label{app:packets}

A \emph{packet} \cite[Definition~3.1, p.~20]{Poly} is an actual
analytic function together with two trees of successive
asymptotic expansions in the exponential monomials
$\exp(-\sum_i\nu_iZ_i)$ and with the domain, transition and error estimates
relating the function to these trees. The two trees correspond to the two
lateral branches of the function on either side of the real path (in \cite{Poly},
lateral determinations). The leaves of the trees are ordinary analytic germs.
They are called \emph{terminal coefficient germs}, or terminal coefficients
for short. The exponents are ordered lexicographically, beginning with the
largest scale.

\begin{ostate}[Separation]{Theorem~3.2, p.~22}
Suppose that the data of
a packet satisfy \cite[Definition~3.1]{Poly} on a saturated flag. If all the paired
terminal coefficients vanish as analytic germs, then the function is
identically zero on the real part of the regime, sufficiently far out
and locally in the ordinary inputs. Otherwise the first nonzero exponent is
the same for both branches, the corresponding coefficients coincide,
and the function multiplied by the inverse monomial tends to this
coefficient.
\end{ostate}

All the estimates in \cite{Poly} refer to a \emph{finite request}. This is
a finite collection of packets, derivative orders, transition budgets and
Taylor accuracies. A \emph{controlled family}
\cite[Definition~4.1, p.~37]{Poly} is a family of test paths with common bounds
for the finitely many jets and remainders required by the request. The
estimates must have common constants on such a family. Uniformity over an
infinite collection of requests is not required.

The assumption \cite[Assumption~4.2, p.~38]{Poly} consists of
four items. Its main requirement is the following: the primitive packets
satisfy \cite[Definition~3.1]{Poly} together with any fixed number of
derivatives with respect to the independent arguments, uniformly on
controlled families.

An expression is called \emph{positive} \cite[Definition~4.3, p.~39]{Poly} if
in each of its two formal arrays all the coefficients
with lexicographically negative exponents vanish. Positivity refers
to the order of the exponents, not to the sign of the function. The ordinary
germ of a positive expression corresponding to the zero exponent is denoted
by $K_0$.

\begin{ostate}[Packet calculus]{Theorem~4.4, p.~39}
Under the estimates
of \cite[\S\,2]{Poly}, the separation theorem and
\cite[Assumption~4.2]{Poly}, the following operations
can be iterated a finite number of times.
\begin{enumerate}
\item Finite sums, products, any fixed derivatives with respect to the
independent arguments, and multiplication by a fixed real
exponential monomial again give expressions with differentiated packet
trees.
\item Positive expressions have cleaned realizations whose ordinary
derivatives are bounded and converge to the derivatives of the limiting germ
$K_0$. Real locally uniform boundedness of an expression implies its
positivity.
\item A regular analytic operation on finitely many positive
expressions whose limiting tuple lies in its domain of analyticity gives
a positive expression. This includes inversion of an expression with
a nonzero limiting value.
\item Let $K(S,t,x)$ be a real square vector of positive
expressions with $K_0(t_c,x_c)=0$ and $\det D_xK_0(t_c,x_c)\ne0$. Then
the actual regular branch $x=\chi(S,t)$ of the implicit solution near
$(t_c,x_c)$ and all the old expressions pulled back to this branch have
differentiated packet trees.
\end{enumerate}
For a fixed finite request all the assertions are uniform on
controlled families.
\end{ostate}

The theorem speaks of local lifted branches and does
not assert global single-valuedness.

\begin{ostate}[Retesting]{Lemma~4.13, p.~51}
Let
a saturated flag be enlarged by finitely many permitted insertions that do
not convert the old active free nodes into dependent ones. Suppose that the
primitive data can be retested on the new flag with
\cite[Assumption~4.2]{Poly}, with the
same recipes of the terminal germs and the same lateral branches, and with
identity transitions at the unused new nodes. Then every previously
constructed finite chain of operations (in \cite{Poly}, a finite ordinary chart recipe)
can be retested on the refined flag as well. Its real expressions on the old
inputs do not change, and its positivity, normalizing divisions, regular
implicit steps and formal compatibility are preserved.
\end{ostate}

\subsection{Elimination and absolute finiteness}\label{app:elimination}

\begin{ostate}[Exact mode]{Proposition~5.5(1), p.~60}
Along
the points at which a positive scalar expression $F$ vanishes,
finitely many regular changes, promotions of ordinary coordinates to large
ones and exact restrictions produce a chart through these points on which the
formal data of $F$ are identically zero. Then $F=0$ on the real part of the
regime. All the old free inputs are preserved in the process.
\end{ostate}

A packet library is \emph{retestable for elimination}
\cite[Definition~5.6, p.~65]{Poly} if
\cite[Theorem~4.4]{Poly} holds for it on each saturated extension that is used and the
following germ invariance holds. Namely, arbitrarily small absolute changes
of the retained old free inputs that preserve the affine ties of the flag,
the regime gaps, the limiting ordinary data and the choice of branches
are tested with the same terminal coefficient germs. A refinement
by unused nodes inserts identity transitions. The numerical choices
of anchors and cutoffs must disappear in the specified formal recursions or
normalized limiting jets before the terminal
coefficients are reached. The property concerns the selected local lifted
germs and does not assert single-valuedness over all histories of the free
inputs.

\begin{ostate}[Absolute finiteness of isolated zeros]{Theorem~5.7, pp.~65--66}
Let a finite real system of equations be given on
an open domain together with its strict inequalities and graph ties,
and let all the coordinates, including the parameters and the auxiliary
coordinates, be regarded as unknowns. Suppose that every sequence of distinct
solutions has a subsequence of one of two kinds. Either the equations extend
as ordinary real analytic functions to a neighborhood of its finite
limit. Or, after finitely many regular graph constructions and a choice
of coordinate charts, an anchored saturated flag regime arises for
a library that is retestable in the sense of \cite[Definition~5.6]{Poly},
at least one old free input being recoverable from the original solution
tuple, and every equation admitting the finite normalizations and positive
operations of \cite[Theorem~4.4]{Poly}. Then the system has finitely many
isolated
real solutions in its whole domain.
\end{ostate}

The assertion applies separately to each finite system in the
following closure, provided the same conditions on
sequences hold for it. The following are allowed: independent derivatives of
the equations and of the domain margins, finite sums, products and regular
analytic evaluations, inverses on specified nonzero domains, clearing of
denominators with these domains retained, fixed real specializations,
and the addition of real parameters, multipliers, polynomial equations
and regular graph ties, including graphs of finite derivatives.
The theorem contains no uniform bound over infinitely many such systems,
nor any assertion obtained after the original domains are discarded.

\subsection{Primitive passages}\label{app:primitives}

A passage is the map that assigns to the input
state of a scalar differential equation its output state. Its independent
arguments are the \emph{clocks}, that is, the logarithmic lengths
and the actions along the passage, the layer amplitudes, the input state and
the ordinary parameters of the field. The ties between these arguments and
the physical endpoints of the arc are imposed later. They are not taken into
account when the primitives are differentiated.
The function of the independent arguments that defines a passage is called
the \emph{kernel} in \sect{poly}.

The three theorems on primitives,
\cite[Theorems~6.1, 7.1 and~8.1, pp.~68, 90 and~99]{Poly},
concern three classes of equations and share a common condition on the flag.
The large inputs must be affine combinations of the nodes of the flag with
constant coefficients and bounded ordinary parts. All the participating large
basis nodes must be made dependent, that is, supplied with
logarithmic relations, and the flag must be saturated. Under this
condition the output maps satisfy
\cite[Definition~3.1 and Assumption~4.2]{Poly}
with any fixed number of derivatives with respect to the independent
arguments, and the corresponding libraries are retestable in the sense of
\cite[Definition~5.6]{Poly}. The first class consists of the additive passages with clocks
$q$ and $Q$. The second class consists of the passages with one large rate
$q$, regular or stable. The third class consists of the mixed passages
with two clocks $L$ and $W$ and the exact ratio $c=W/L$. In the unbalanced
case the primary inputs of a mixed passage are supplemented by an input
$C_{\rm aux}\to\infty$, which is tied on the anchor sequence (in \cite{Poly}, the
reference sequence) to the ratio of the larger of the two clocks to the
smaller.

Further, \cite[Lemma~8.6, p.~106]{Poly} gives growth estimates and
simultaneous
safe columns, together with any prescribed number of derivatives, for
formulas with poles of finite order on lattices. The lemma
\cite[Lemma~8.11, p.~114]{Poly} asserts for the mixed passages, and
\cite[Proposition~8.12, p.~116]{Poly} for all the primitives of
\cite[\S\S\,6--8]{Poly}, that for a fixed
finite request the constants and thresholds in the estimates depend only on
the common analytic boxes and margins, on the finite data of the field and of
the flag, and on the finite controls of \cite[Definition~4.1]{Poly}. In
particular, they
do not depend on when an individual test returns to a small neighborhood of
its ordinary germ.

\subsection{Geometric preparation}\label{app:geometry}

The preparation theorem \cite[Theorem~9.1, p.~118]{Poly} is the globally
subanalytic
Lion--Rolin preparation for a finite collection of functions with a common
center.

\begin{ostate}{Lemma~9.6, p.~127}
A periodic orbit meets at most once
any regular boundary arc on which the determinant $\det(V,T)$ of the field
and the tangent vector of the arc has a constant nonzero sign. A connected nonsingular boundary arc on which this determinant
vanishes identically lies on a single trajectory.
\end{ostate}

\begin{ostate}[Finite passage templates]{Theorem~9.7, p.~128}
For
each degree $d$ there are a finite collection of pieces, coordinate charts and
passage rules and numbers $N_d$, $E_d$ with the following properties.
\begin{enumerate}
\item Every field of degree at most $d$ has, on the fixed square,
a finite globally subanalytic subdivision whose interior scalar fields
belong to a finite list of types: constant-state fields,
boxes without zeros or with a simple root (in \cite{Poly}, nozero and simple-root
boxes), and monomial annuli. The changes
back to the physical coordinates use only data that depend on the parameters
alone, positive rational powers and bounded analytic operations.
\item The further real refinements in \S\,10 are finite.
\item Apart from at most $E_d$ periodic orbits containing tangential
boundary arcs, every periodic orbit is a cyclic concatenation of at
most $N_d$ interior passages and physical connectors. The resulting
\emph{words}, with all the choices of charts, signs, orientations and
endpoint passage rules taken into account, are finitely many.
\end{enumerate}
\end{ostate}

\begin{rem}[Subanalyticity of the data]\label{rem:SAdata}
The following is stated in \cite{Poly}. The
parameter functions in \cite[Theorem~9.1]{Poly} are globally subanalytic (p.~118).
Differentiation on a regular piece, selection of algebraic roots, finite
maxima and positive rational powers preserve global
subanalyticity (p.~119). All the cuts of \S\S\,9--10 are globally subanalytic
in the phase coordinates and the coefficients of the field (p.~127). The
preparation data that depend only on the field (in \cite{Poly}, parameter-only
preparation data) are fixed for
a field and a word (p.~128). They serve as the external coordinates $p_w$ of
the matching systems, and on the extended parameter domain these coordinates
vary independently (p.~149). The manuscript contains no single statement
that all these
data are globally subanalytic functions of the coefficients. This statement
is property \textup{(SA)} of \sect{analytic}, and it is derived from the
constructions of \cite{Poly} in Appendix~\ref{app:SA}.
\end{rem}

\subsection{Terminal passages}\label{app:terminal}

\begin{ostate}[Terminal reduction]{Theorem~10.1, pp.~128--129}
After
finitely many further real subanalytic subdivisions, every
terminal passage is represented by one scalar \emph{transfer equation}
and regular, locally unique argument graphs.
The transfer is ordinary analytic, additive, one-rate or
mixed. More precisely, three assertions hold.
\begin{enumerate}
\item The transfers are actual real transfers of differential
equations on open domains of independent arguments. The domains are given by
finite lists of strict \emph{margins}. A bounded limit
at which the margins remain positive is a point of analyticity of the family
of transfers.
\item At fixed physical parameters, on the graph of the argument ties
near an actual passage, the equation is the physical mismatch in regular
transverse coordinates. This holds for independently proposed nearby
endpoints, before the transfer equation is imposed.
\item For an arbitrary sequence of arguments and any fixed
finite collection of derivatives with respect to the independent arguments,
the transfers and these derivatives reduce to the primitives of \S\S\,6--8
and bounded analytic operations. This remains true when the strict margins
tend to zero. The reduction is organized as follows. If all the enlarged
normalized arguments are bounded, then after the finite graph additions the
kernel factors extend analytically, and the algebraic divisors can be
cleared. If an added argument diverges, its recoverable coordinate is
included in the packet test. The reduction may introduce bounded ratios
and a fixed finite internal subdivision chosen for the given
sequence. The determinations of the coefficients are fixed by the theorems
on the primitives and are preserved under the allowed retests.
\end{enumerate}
\end{ostate}

\begin{ostate}{Lemma~10.3, p.~139}
Every transfer constructed computes
the actual scalar mismatch for all nearby proposed endpoints on its
argument graph, and the derivative of the mismatch with respect to the
proposed final state coordinate is nonzero.
\end{ostate}

\begin{ostate}{Lemma~10.5, p.~140}
The kernels can be chosen on neighborhoods
of the independent arguments so that all the layer-vanishing identities
required by the theorems on the primitives hold
throughout the neighborhood. Every finite derivative of the physical identity,
or of an old kernel rewritten in a new regime, is a finite expression in
derivatives of these kernels, bounded analytic operations, fixed
affine exponential shifts and algebraic factors whose divisors are nonzero on
the domain.
\end{ostate}

\begin{ostate}{Lemma~10.6, p.~141}
The domains of the independent arguments
can be chosen so that for every sequence in them, including one
with vanishing margins, after passing to a subsequence and the finite
graph additions one of two things holds. Either there is a divergent enlarged
coordinate to which the packet alternative applies. Or the normalized
kernel factors extend analytically near all the limiting arguments,
with state room. This also applies to the old kernel with all its
fixed finite derivatives. Regularity of the auxiliary
algebraic graphs is required only at the points of the sequence, not
at the limiting boundary point.
\end{ostate}

\subsection{Matching systems}\label{app:matching}

An \emph{open analytic system}
\cite[Definition~11.1, p.~145]{Poly} consists of an open set
$U\subset\mathbb R^a\times\mathbb R^n$, real analytic equations
$F:U\to\mathbb R^m$ and a finite list of analytic margins
$g_1,\ldots,g_s>0$ specifying the open restrictions.
\emph{Positive-margin completeness} is required: if the coordinates
of a sequence in $U$ are bounded and all the margins are bounded away from
zero, then every finite limit of the sequence lies in $U$ and is a point of
analyticity of all the data. The \emph{finite differential and algebraic
closure} allows fixed constants, additional real coordinates,
finite sums and products, finitely many derivatives with respect to the
independent coordinates, and inverses of functions declared nonzero on the
domain. The operations can be iterated finitely many times. At any stage
fixed real values may be assigned to designated parameters; this is equivalent
to adding polynomial equations that fix these values. The original
equations, ties and restrictions are retained throughout. The data have
the \emph{property of absolute finiteness} (in \cite{Poly}, the absolute zero
property) if every fixed finite system in the closure has only finitely many
isolated real solutions in its open domain
when all the coordinates
are regarded as unknowns. The property concerns the whole system with all
the added coordinates, not merely the isolated points of the original
zero set.

\begin{ostate}[Counting components]{Theorem~11.2, pp.~145--147}
Let
$F(p,x)=0$ be such a system, with $m\le n$, let the rows of the matrix $F_x$
be independent on the zero set under consideration, and let the data have the
property of absolute finiteness. Then the number of connected components of
the fiber $\{x:(p,x)\in U,\ F(p,x)=0\}$ is bounded by a constant that depends
on the system and its domain but not on $p$. For $m=n$ this is a bound on the
number of points of the fiber.
\end{ostate}

A \emph{connector} \cite[(11.3), p.~148]{Poly} describes
a short arc near a boundary event. As the clock $X$ one takes
a coordinate for which the component $V_X$ of the field is nonzero; the other
coordinate is denoted by $Y$. One sets $\Delta=X_+-X_-=r^2>0$,
$X=X_-+\Delta s$, $Y=Y_-+rz$, $0\le s\le1$, and the equation takes the form
\[
 z_s=\frac{\widehat N(s,z)}{\widehat D(s,z)},\qquad
 \widehat D=\frac{V_X(X,Y)}{V_X(X_-,Y_-)},\qquad
 \widehat N=\frac{\Delta}{r}\,\frac{V_Y(X,Y)}{V_X(X_-,Y_-)} .
\]
Here $\widehat N$ and $\widehat D$ are polynomials in $(s,z)$ whose
coefficients are tied to the field and to the endpoints of the arc by
polynomial equations, and the divisor $V_X(X_-,Y_-)$ is retained as nonzero.
The scalar equation of the connector equates the value at $s=1$ of the
solution with $z(0)=0$ to the number
$(Y_+-Y_-)/r$.

A word records a sequence of passages and connectors together with
the choices of charts, signs, orientations and endpoint passage rules. The
passages and connectors of which a word is composed are called
\emph{links} in \sect{poly}, as in \cite{Poly}. For a word of $k$ links one introduces
physical endpoints, shared by adjacent links, and auxiliary coordinates:
terminal coordinates, clocks, amplitudes, bounded ordinary arguments and
residuals. There is no equation fixing the position of a cut along the orbit.
The encoding rules \cite[pp.~149--150]{Poly} are as follows.
\begin{enumerate}
\item Positive rational powers, products and ratios
are given by regular graph equations.
\item The logarithmic clock length $L>0$ is tied to the endpoints by the
equation $t_-=t_+e^{-L}$, where $0<t_-<t_+$.
\item The right amplitudes contain a prescribed correction, so that the
proposed final state cancels from them.
\item Each link has exactly one scalar transfer equation
in addition to its argument ties.
\end{enumerate}

\begin{ostate}[Matching systems]{Theorem~11.4, pp.~147--148}
For
each degree $d$ there are a number $T(d)$ and a finite collection of open
analytic systems with the following properties.
\begin{enumerate}
\item Their domains satisfy \cite[Definition~11.1]{Poly}, and every finite
system
in the closure has the property of absolute finiteness. The same is true for
the nonzero-minor charts with their additional margins.
\item For every field of degree at most $d$, all its periodic orbits
in the fixed square, except at most $T(d)$ of them, are represented in one
of the systems. The parameter value is the same for all orbits with the same
word and the same preparation choices, and the quantities depending on the
endpoints are unknowns.
\item At a representation of a hyperbolic periodic orbit the matrix of
derivatives with respect to the unknowns has full row rank. In each
nonzero-minor chart different hyperbolic orbits lie on different connected
components of the fiber.
\end{enumerate}
\end{ostate}

The proof of the property of absolute finiteness \cite[pp.~152--157]{Poly} rests on
three lemmas.

\begin{ostate}{Lemma~11.5, p.~152}
Suppose that an analytic transfer has an
exact decomposition into finitely many transfers whose auxiliary arguments
and intermediate states are given by regular, locally unique
graph equations. Then a system involving this transfer and finitely many of
its derivatives can be replaced locally by a system involving the constituent
transfers and their derivatives. With the graph equations retained, the
replacement is locally analytically isomorphic to the original solution set
and, in particular, preserves isolated solutions. The same holds along
a sequence with shrinking graph neighborhoods, provided one fixed finite
decomposition is used along it.
\end{ostate}

\begin{ostate}{Lemma~11.6, p.~153}
Consider a fixed finite collection of
primitive functions, their argument graphs and a finite differential
and algebraic construction from them. Suppose that after one
fixed exact graph enlargement the primitive functions
and the defining graph equations extend analytically near a finite
limiting tuple. Then the constructed equations can be replaced by equations
analytic near the limit, with all the graph equations and the original open
restrictions retained and with the same solution germs at the selected
points. The graph Jacobians and the declared divisors need be nonzero only
at the points of the sequence, not at the limit. Adding multipliers,
polynomial equations, copies of parameters and their specializations
preserves the assertion.
\end{ostate}

\begin{ostate}{Lemma~11.7, p.~154}
Let $u_i$ be a sequence of
isolated solutions of a fixed system, and let an exact finite enlargement
append coordinates $v_i$ by equations $G(u,v)=0$ whose Jacobian
$G_v(u_i,v_i)$ is invertible at every point. Then an old flag input
recoverable from the enlarged tuple cannot vary along the local lifted
solution set while $u$ stays fixed, provided the variation is taken within
the selected graph neighborhood. These neighborhoods may shrink along the
sequence.
\end{ostate}

The proof itself distinguishes two cases. If the enlarged tuple of
coordinates is bounded, \cite[Lemmas~10.6 and~11.6]{Poly} and the local
finiteness of the
number of components of a real analytic set are applied. If at least one
coordinate diverges, a saturated flag is constructed,
\cite[Definition~5.6]{Poly} is
verified and \cite[Theorem~5.7]{Poly} is applied. In
Lemmas~\ref{lift}--\ref{retest} and in the proof of Lemma~\ref{open} this
scheme is repeated for systems of several non-closed returns.

\begin{ostate}{Lemma~11.8, p.~157}
For any finite collection of limit
cycles of a planar polynomial field $(P,Q)$, a sufficiently small perturbation
$(P,Q)+\mu(-Q,P)$ with a suitable sign of $\mu$ has, in the union of
disjoint neighborhoods of these cycles, at least as many distinct hyperbolic
periodic orbits as there are cycles in the collection. The degree of the
field does not increase.
\end{ostate}

The same
device is applied in the second step of the proof of
Proposition~\ref{necessity}.

\subsection{Glossary}\label{app:glossary}

The terms used in this paper are, with few exceptions, those of \cite{Poly}. The table
lists them together with the places where they are introduced in \cite{Poly}.
\par\begingroup\small\setlength{\tabcolsep}{4pt}\begin{longtable}{@{}>{\raggedright\arraybackslash}p{0.30\linewidth}>{\raggedright\arraybackslash}p{0.32\linewidth}>{\raggedright\arraybackslash}p{0.32\linewidth}@{}}\toprule
\textbf{Term in \sect{poly}} & \textbf{Term in \cite{Poly}} & \textbf{Place in \cite{Poly}}\\
\midrule\endhead
Link & link: a passage or a connector & \S\,11.2\\
\addlinespace[3pt]
Passage (interior, terminal) & interior passage, terminal passage & Theorems 9.7, 10.1\\
\addlinespace[3pt]
Connector & connector & Theorem 9.7, formula (11.3)\\
\addlinespace[3pt]
Transfer equation & transfer equation & Theorem 10.1\\
\addlinespace[3pt]
Argument graphs or ties & argument graphs, ties & Theorem 10.1, pp.~149--150\\
\addlinespace[3pt]
Margin & margin & Theorem 10.1, Definition 11.1\\
\addlinespace[3pt]
Clocks & clocks & \S\S\,6--8\\
\addlinespace[3pt]
Kernel & kernel & \S\,10\\
\addlinespace[3pt]
Primitive & primitive packet & Theorems 6.1, 7.1, 8.1\\
\addlinespace[3pt]
Flag, node, free and dependent node & flag, node, free, dependent & Definition 2.1\\
\addlinespace[3pt]
Saturation & saturation & condition (2.2), Lemma 2.2\\
\addlinespace[3pt]
Safe column & safe column & Lemma 2.9\\
\addlinespace[3pt]
Finite request & finite request & pp.~7 and 37\\
\addlinespace[3pt]
Controlled family & controlled family & Definition 4.1\\
\addlinespace[3pt]
Positive expression & positive expression & Definition 4.3\\
\addlinespace[3pt]
Terminal coefficient germs & terminal coefficient germs & Definition 3.1, Theorem 4.4\\
\addlinespace[3pt]
Retest & retest & Lemma 4.13, Definition 5.6\\
\addlinespace[3pt]
Exact mode & exact mode & Proposition 5.5(1)\\
\addlinespace[3pt]
Open analytic system & open analytic system & Definition 11.1\\
\addlinespace[3pt]
Positive-margin completeness & positive-margin completeness & Definition 11.1\\
\addlinespace[3pt]
Absolute finiteness & absolute zero property & Definition 11.1, Theorem 5.7\\
\addlinespace[3pt]
Word & word & Theorem 9.7, \S\,11.2\\
\bottomrule\end{longtable}\endgroup

\section{Counting lattice cells}\label{app:grid}

Here we prove an elementary lemma that we use in the proof of
Lemma~\ref{projection}. Fix an integer $N\ge1$, a number
$\delta\in(0,1)$ and a shift $a\in\mathbb R^N$, and consider the lattice
$a+\delta\mathbb Z^N$. A value of the $i$-th coordinate is called a lattice
value if it equals $a_i+\delta k$ with an integer $k$. A \emph{plane of
codimension $j$} is the set of points for which $j$ chosen coordinates have
prescribed lattice values. For $j=0$ this is the whole space.

\begin{figure}[ht]
\centering
\input{figures/fig-cells}
\caption{Lattice cells for $N=2$: the open squares, the open edges and the
lattice points are the cells of codimension $0$, $1$ and $2$. The curve
$\Gamma$ meets no lattice point, as in the first condition of
Lemma~\ref{gridlemma} with $e=1$. The squares it meets are shaded, and the
edges it meets are drawn thick.}
\label{fig:cells}
\end{figure}
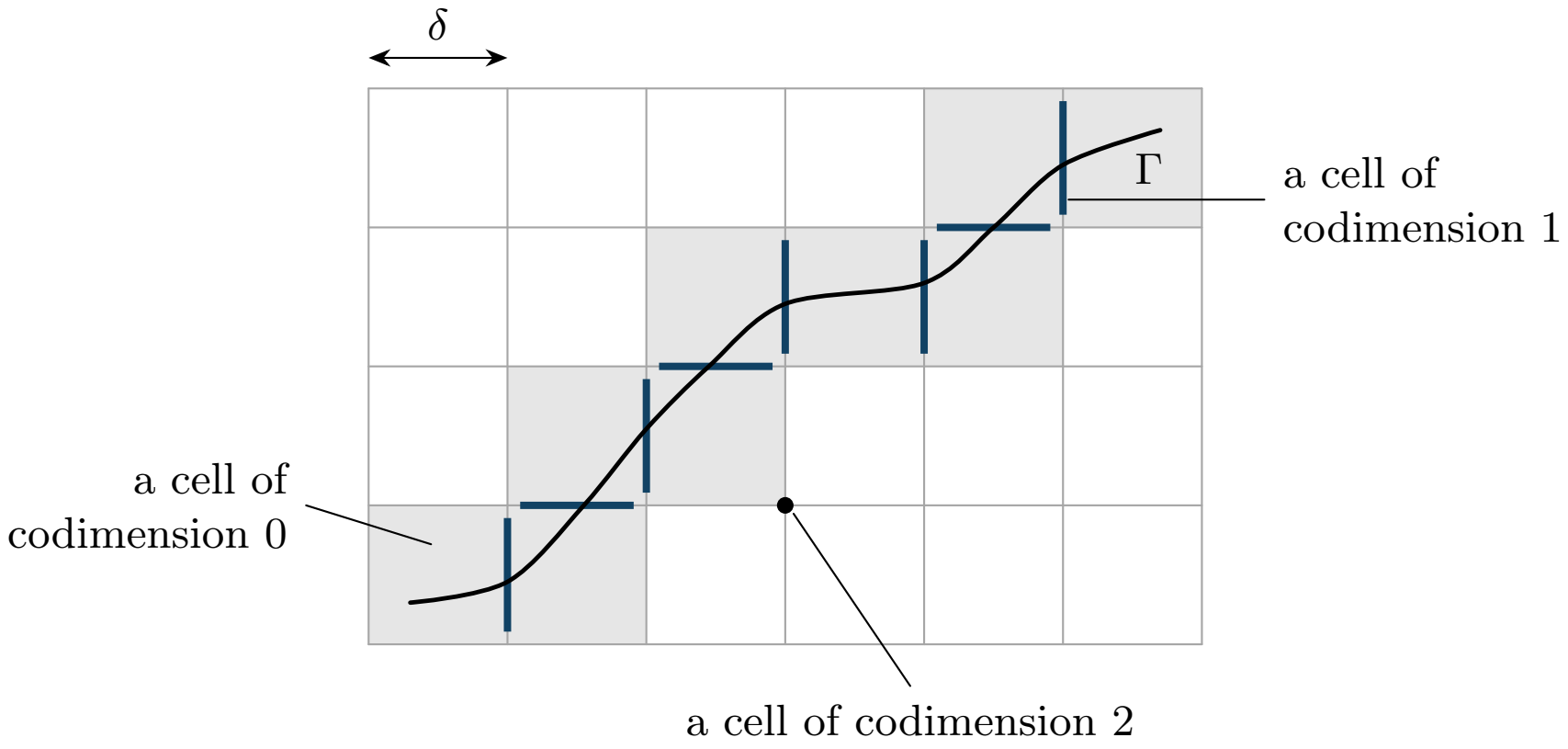

A \emph{cell of
codimension $j$} is a connected component of the set of those points of
a plane of codimension $j$ for which the values of the remaining $N-j$
coordinates are not lattice values. A cell is a product of $j$ points and
$N-j$ open intervals of length $\delta$. It is relatively open in its plane
and lies in a cube of side $\delta$. Every point of the space lies in exactly
one cell. As in \sect{poly}, a box is a product of bounded intervals.
Figure~\ref{fig:cells} shows the cells for $N=2$.

\begin{lem}[Counting cells]\label{gridlemma}
Let $\Gamma$ be a subset of a box in $\mathbb R^N$, let $0\le e\le N$ be an
integer and $C_0\ge1$. Suppose that the following two conditions hold.
\begin{enumerate}
\item The set $\Gamma$ does not meet planes of codimension greater than $e$.
\item The intersection of $\Gamma$ with each plane of codimension $j\le e$ is
a union of at most $C_0$ connected sets.
\end{enumerate}
Then $\Gamma$ meets at most $C\delta^{-e}$ cells, where $C$ depends
only on $N$, $C_0$ and the box and does not depend on $\delta$ or the shift
$a$. In particular, $\Gamma$ is covered by at most $C\delta^{-e}$ cubes of
side $\delta$.
\end{lem}
\begin{proof}
Denote by $A_j$ the number of cells of codimension $j$ that
$\Gamma$ meets. By the first condition $A_j=0$ for $j>e$. Let $j\le e$. A set
of $j$ coordinates can be chosen in at most $2^N$ ways, and an interval
of length $\ell$ contains at most $\ell/\delta+1\le(\ell+1)/\delta$ lattice
values, because $\delta<1$. Hence the number of planes of codimension $j$
meeting the box is at most $C_1\delta^{-j}$, where $C_1$ depends only on $N$
and the box. For each plane of codimension $j\le e$ fix one
representation of its intersection with $\Gamma$ as a union of at most
$C_0$ nonempty connected sets, as in the second condition.

Let $Q$ be a cell of codimension $j$ that $\Gamma$ meets. It
lies in exactly one plane of codimension $j$. Take one of the
fixed connected sets of this plane that meets $Q$. The cell $Q$
is relatively open in its plane. Hence the chosen connected set
either lies entirely in $Q$ or contains a point of the boundary of the cell
$Q$ relative to the plane.

The cells are pairwise disjoint. Hence the number of cells of the first kind
does not exceed the number of fixed connected sets in all the planes of
codimension $j$, that is, it is at most $C_0C_1\delta^{-j}$.

Consider the
second case. A point $x$ of the boundary of the cell $Q$ lies in its closure
and has at least one additional lattice value of a coordinate. Its remaining
non-lattice coordinates lie in the same open intervals as those of the points
of the cell $Q$. Hence the cell $Q'$ of the point $x$ has larger codimension
and lies in the closure of $Q$, and $\Gamma$ meets it. Assign to the cell $Q$
one such cell $Q'$. Each cell lies in the closures of at most $3^N$ cells: for
each coordinate with a lattice value there are three possibilities, and for
each of the others there is one. Hence the number of cells of the second kind
is at most $3^N\sum_{i>j}A_i$.

Consequently,
\begin{equation}\label{eq:grid}
A_j\le C_0C_1\delta^{-j}+3^N\sum_{i>j}A_i,\qquad
 A_i=0\quad(i>e).
\end{equation}
Backward induction on $j$, starting from $j=e$, gives $A_j\le C\delta^{-e}$
for all $j\le e$, because $\delta<1$. Summing over $j$, we obtain the first
assertion. The second follows from it, since each cell lies in a cube of
side $\delta$.
\end{proof}

\section{Subanalyticity of the preparation data}\label{app:SA}

Here we prove property \textup{(SA)} of \sect{analytic}. In \cite{Poly} it is not
stated as a single assertion, but it follows from \cite[Theorem~9.1]{Poly}
and the constructions of \cite[\S\S\,9--10]{Poly}. In this appendix page
numbers, section numbers with the sign~\S{} and formula numbers that are
given without a citation refer to~\cite{Poly}. In
\cite[\S\S\,9--10]{Poly} the vector of coefficients of the
field is denoted by $p$, the variable in which the preparation is carried out
by $x$, and the state by $z$, $u$ or $v$. Data that depend only on $p$ are
called parameter-only in \cite{Poly}. We abbreviate ``globally subanalytic'' to
``g.s.''

\subsection{Properties used}\label{sub:SAprops}

A set in $\mathbb R^n$ is called g.s.\ if its image under the map
$x_i\mapsto x_i/\sqrt{1+x_i^2}$ is subanalytic in $\mathbb R^n$. A function
is called g.s.\ if its graph is g.s. The globally subanalytic sets
are exactly the sets definable in the o-minimal structure
$\mathbb R_{\mathrm{an}}$. We need the following standard properties of such
sets and functions, see~\cite{DM} and \cite[p.~119]{Poly}.
\begin{enumerate}
\item\label{sa:bool} Finite unions, intersections, complements
and coordinate projections of g.s.\ sets are g.s.\ sets.
\item\label{sa:alg} Sums, products, quotients with nonzero denominator,
absolute values, finite maxima and compositions of g.s.\ functions are g.s.\
functions. A positive rational power of a positive g.s.\ function is a g.s.\
function.
\item\label{sa:root} Let the coefficients of a polynomial of fixed degree be
g.s.\ functions on a g.s.\ set. Then this set is partitioned into finitely
many g.s.\ pieces on each of which the roots of the polynomial are enumerated
so that their real and imaginary parts are g.s.\ functions.
\item\label{sa:an} The restriction of an analytic function to a compact box
lying in its domain of analyticity is a g.s.\ function. The same is true for
its composition with g.s.\ functions taking values in this box.
\item\label{sa:cell} A finite collection of g.s.\ functions on a g.s.\ set
admits a finite partition of this set into g.s.\ cells on which all the
functions are analytic. Their partial derivatives with respect to the free
coordinates of a cell are g.s.\ functions.
\item\label{sa:proj} If a g.s.\ function on a g.s.\ set in the space of the
variables $(p,y)$ does not depend on $y$, then it defines a g.s.\ function of
$p$ on the projection of this set.
\end{enumerate}

Property~\ref{sa:bool} for complements rests on
Gabrielov's theorem~\cite[Theorem~3.10]{BM}. Property~\ref{sa:proj} follows
from Property~\ref{sa:bool}, since the graph of the new function is
a projection of the graph of the original one. The logarithm on $(0,\infty)$
and the exponential on $\mathbb R$ are not g.s.\ functions. It is therefore
essential below that unbounded logarithms and exponentials do not occur in
those data that depend only on the field and enter the equations.

\subsection{Statement and proof}\label{sub:SAproof}

We now state property \textup{(SA)} as a lemma and prove it by going through
the constructions of \cite[\S\S\,9--10]{Poly}.

\begin{lem}[Property \textup{(SA)}]\label{SAlemma}
Let the preparation of the fields of degree at most $d$ be carried out
as in \cite[\S\S\,9--10]{Poly}. Then for each word all the preparation data that
depend only on the field and enter the external coordinates $p_w$ of the
systems of \cite[Theorem~11.4]{Poly} are globally subanalytic functions of the
vector of coefficients on the cells of a finite globally subanalytic
partition of the coefficient space.
\end{lem}
\begin{proof}
The proof consists in going through the constructions of \cite{Poly}. First we specify
what enters $p_w$. Then we list all such data and indicate for each of them
by which operations it is obtained.

\step{Step 1. The composition of the external coordinates}
By \cite[p.~149]{Poly}, the external coordinates $p_w$ are the coefficients of the
field and the preparation data of the word that depend only on the field.
Everything that depends on the endpoints of the arcs belongs to the unknowns
of the systems: the physical endpoints, the clocks and their logarithmic
lengths, the amplitudes, the residuals, the coefficients of a connector, the
normalizations by a proposed endpoint. The data that depend only on the field
are of three kinds.
\begin{enumerate}
\item[\textup{(a)}] Fixed rational exponents and thresholds, sizes of boxes
and constants of estimates chosen in advance. They do not depend on the field
\cite[p.~118]{Poly}.
\item[\textup{(b)}] Signs. The sign of a g.s.\ function is constant on the
cells of a suitable g.s.\ partition.
\item[\textup{(c)}] The coefficients, centers and bounded arguments
of the prepared expressions.
\end{enumerate}
We verify at the next step, by going through the constructions, that there
are no other kinds. Global subanalyticity has to be verified only for the data
of kind~\textup{(c)}. The analytic units, the normalized fields, the root
charts, the linearizers and the primitives of \cite[Lemma~10.2]{Poly} are not
numbers but analytic functions from a finite collection, defined on compact
boxes with extension to larger boxes, see
\cite[Theorem~9.7(1) and p.~129]{Poly}.
The data of kind~\textup{(c)} enter them as bounded arguments.

\step{Step 2. The list of data}
The following list contains the data of kind~\textup{(c)} that arise
in \S\S\,9--10, in the order of their appearance. For each item we give
its place in~\cite{Poly} and
the properties from Section~\ref{sub:SAprops} by which it is g.s. Functions
of $(p,x)$, such as roots or the scale of a box, do not themselves enter
$p_w$: what enters $p_w$ is the coefficients of their preparation by
\cite[Theorem~9.1]{Poly}.
\begin{enumerate}
\item The center $a(p)$, the coefficients $c_\nu(p)$, $b_{\nu j}(p)$, the bounded arguments with zero exponent. \emph{Place:} \cite[Theorem 9.1, pp.~118--119]{Poly}. \emph{Why g.s.:} The assertion of \cite[Theorem~9.1]{Poly}. It is applied to g.s.\ functions of $(p,x)$, and each new application again gives g.s.\ coefficients.
\item Change of Euler center: the coefficient $b\,|a_0-a|^{r}$ and the factor $1/(a_0-a)$. \emph{Place:} \cite[Lemma 9.2, p.~119]{Poly}. \emph{Why g.s.:} Property~\ref{sa:alg}.
\item Contact bins: $t=|b_j|^{-1/r_j}$, $\tau_*=ct$ with fixed $c$, the coefficients $b_j\tau_*^{r_j}$ and $A\tau_*^{\lambda-1}$. \emph{Place:} \cite[pp.~119--120, formula (9.1)]{Poly}. \emph{Why g.s.:} Property~\ref{sa:alg}.
\item The roots $p_j(p,x)$ of the denominator, the nearest pole $c$, the numerator coefficients $n_l$, the displacements $\varpi_j$, the radius list (9.4). \emph{Place:} \cite[p.~120]{Poly}. \emph{Why g.s.:} Properties \ref{sa:root}, \ref{sa:alg} and~\ref{sa:cell}. These are functions of $(p,x)$. They are then prepared by \cite[Theorem~9.1]{Poly}.
\item The representatives $s_\rho=C_\rho(p)\tau^{\gamma_\rho}$ of the radii. \emph{Place:} \cite[formula (9.5), p.~120]{Poly}. \emph{Why g.s.:} \cite[Theorem~9.1]{Poly}.
\item The coefficient $A$ and the amplitudes $b_j$ in the normal form (9.6), including the division by the value of the unit at zero profiles. \emph{Place:} \cite[p.~121]{Poly}. \emph{Why g.s.:} Products and quotients of the data of items 1--5 and of values of an analytic unit on a compact box: Properties \ref{sa:alg} and~\ref{sa:an}.
\item The box scale $L(p,x)$ and the normalized coefficients. \emph{Place:} \cite[Lemma 9.4, p.~122]{Poly}. \emph{Why g.s.:} Property~\ref{sa:alg}. Then preparation by \cite[Theorem~9.1]{Poly}.
\item The box induction: the root $c(p,x)$ of the equation $\partial_z^{i-1}F=0$, the coefficients $A_l$ of (9.10), including $A_0=F(c)-D_0c$, the quantity $S$ of (9.11), the representative $s=C\tau^\gamma$, the quantities $L_s$ and $d_l$ of (9.13); the coefficients of the annuli of power $i\ge2$. \emph{Place:} \cite[pp.~123--125]{Poly}. \emph{Why g.s.:} Properties \ref{sa:root}, \ref{sa:cell} and~\ref{sa:alg}. In \cite{Poly} this is noted on pp.~123 and~124. Then preparation by \cite[Theorem~9.1]{Poly}.
\item The coefficient $B$, the amplitudes $b_j$ and the bounded parameters in (9.9); the values of a root chart and of its derivative at zero profiles. \emph{Place:} \cite[pp.~123--124]{Poly}. \emph{Why g.s.:} Items 7 and~8 and \cite[Theorem~9.1]{Poly}. The root charts form a finite collection of analytic functions on compact sets of normalized coefficients (pp.~123 and~124): Property~\ref{sa:an}.
\item Repeated preparation at a resonance (the redo of \cite{Poly}): the field (10.42) is rational in $U=u/\tau^\alpha$ with g.s.\ base coefficients; all the new data. \emph{Place:} \cite[Lemma 9.5, p.~126; pp.~138--139]{Poly}. \emph{Why g.s.:} The same operations as in the other items of the list, applied once more.
\item Simple boxes: $H_0=b(0)/\lambda$; the invariants $\bar b$, $I=B\tau^\lambda R$, $\gamma=\sigma I/\lambda$; the coefficient $c=B|\bar b|$; the amplitudes of the profiles in the new clocks. \emph{Place:} \cite[pp.~131--133, formulas (10.10)--(10.14) on p.~132]{Poly}. \emph{Why g.s.:} $H_0$: Property~\ref{sa:an}. The invariants are values of g.s.\ functions of $(p,x)$ that do not depend on $x$ by the weight-zero identity: Properties \ref{sa:an}, \ref{sa:alg} and~\ref{sa:proj}. The rest: Property~\ref{sa:alg}.
\item Annuli: $A_0$ and $\chi_j$ in (10.21) are the coefficients and amplitudes of items 3, 6, 8 and~10; $k=(1-m)A_0/\lambda$; in the comparable range, the amplitudes $\chi_j|k|^{\beta_j/(1-m)}$ and the data of the resulting boxes; the normalizations $|A_0/\lambda|$, $|(1-m)A_0|$ and the amplitudes $\widetilde\chi_i$ in (10.24); $\gamma=w_0R$ in (10.26). \emph{Place:} \cite[pp.~133--135]{Poly}. \emph{Why g.s.:} The items indicated and Property~\ref{sa:alg}. The boxes of the comparable range: items 9 and~11. For $\gamma$, Properties \ref{sa:an} and~\ref{sa:proj}: it does not depend on the time or on the state, by the weight-zero identity.
\item The logarithmic annulus: the coefficient $1/A_0$ after the exchange of the variables for large $|A_0|$; $c=|A_0|$, the exponents $\rho_i=a_i+\beta_i\kappa c$; the invariant $b$ of (10.35) and the coefficient $p=A_0/b$. \emph{Place:} \cite[pp.~136--137]{Poly}. \emph{Why g.s.:} Property~\ref{sa:alg}. For $b$, Properties \ref{sa:an} and~\ref{sa:proj}: it does not depend on the state, by the identity (10.36).
\end{enumerate}

The weight-zero identity of \cite[Lemma~10.2]{Poly} is the following. If
$X_j=b_j\tau^{r_j}$ and $r\cdot\nu=-\lambda$, then the product
$\tau^\lambda X^\nu=b^\nu$ does not depend on $\tau$. Therefore, for example,
the quantity $I=B\tau^\lambda R(X)$ takes one and the same value at all points
where the profiles lie in the box of convergence, and not only along one
connected arc. In \cite{Poly} the invariants of items 11--13 are computed inside the
graph at one of the endpoints (rule~3 on pp.~149--150) and need not be
included among the external coordinates.
For completeness, we verify them as well.

\step{Step 3. Quantities that may fail to be globally subanalytic}
Among the quantities that depend only on the field there are also some that
may fail to be g.s.\ functions. These are the additive constants of the
antiderivatives in \cite[(10.15) and (10.27)]{Poly}, for example
$-(I/\lambda)\log|BH_0|$ with unbounded $B$. But
they do not enter the equations: equation \cite[(10.17)]{Poly} is obtained by
differentiating \cite[(10.15)]{Poly}, and the action $A(w)=w+\gamma\log(w/q)$ in
\cite[(10.18)]{Poly} is normalized by the endpoint $q$. They are not in $p_w$. Unbounded
logarithms and exponentials in the equations are taken only of clocks and
residuals, and these depend on the endpoints and are unknowns of the systems.
Logarithms and exponentials of bounded quantities, for example
$\log h$ in \cite[(10.13)]{Poly} and $\exp(H/\bar b)$ in \cite[(10.10)]{Poly}, are bounded
analytic operations and are covered by Property~\ref{sa:an}.

\step{Step 4. Finiteness of the partition}
The cuts of the preparation are defined by signs of g.s.\ functions, by
comparisons of such functions with one another and with fixed thresholds, and
by projections of g.s.\ sets. All of them are g.s.\ by
\cite[pp.~127 and~144]{Poly} and Property~\ref{sa:bool}. The box induction is
finite
uniformly in the field (p.~125), and the repeated preparation at a resonance
is performed once \cite[Lemma~9.5]{Poly}. Therefore the partition of the space of
the variables $p$, $x$ and the state into pieces is finite and g.s., and the
data of each piece are defined on
its projection to the coefficient space. These projections are g.s.\ by
Property~\ref{sa:bool}, and there are finitely many of them. Where \cite[Theorem~9.1]{Poly} or the
subsequent constructions allow several choices, we make the choice once for
the whole family of fields, not for each field
separately. The common
refinement of the projections gives the required partition.
\end{proof}

\begin{rem}\label{rem:SAproof}
The proof of Lemma~\ref{SAlemma} relies on how the data are defined in
\cite{Poly}, and not only on
the statements of its theorems. Some of the quantities listed are unbounded,
for example $A_0$, $B$, $C_\rho$, $k$, $\gamma$ and $\widetilde\chi_i$. They
enter the formulas as algebraic factors or graph coordinates,
and are substituted into bounded analytic arguments only after
normalization or on pieces where they are bounded \cite[p.~141]{Poly}. Unboundedness
does not interfere with property \textup{(SA)}, and in Step~1 of the proof of
Proposition~\ref{representation} such data are compactified. That step
uses less than the lemma asserts: a bounded box of coefficients and cells of
full dimension suffice.
\end{rem}

\section*{Index of notation}
\phantomsection

The table collects the notation whose meaning is the same throughout the
paper, together with the places where it is introduced.
\par\begingroup\small\setlength{\tabcolsep}{4pt}\begin{longtable}{@{}>{\raggedright\arraybackslash}p{0.25\linewidth}>{\raggedright\arraybackslash}p{0.52\linewidth}>{\raggedright\arraybackslash}p{0.19\linewidth}@{}}\toprule
\textbf{Notation} & \textbf{Meaning} & \textbf{Introduced in}\\
\midrule\endhead
$B$, $\lambda$ & The compact base of a family and a point of it & Definition~\ref{def:family}\\
\addlinespace[3pt]
$\mathcal F(B)$, $\mathcal U_B$ & The space of families with base $B$ and the open dense set of Theorem~\ref{reduction} & Definition~\ref{def:family}, Theorem~\ref{reduction}\\
\addlinespace[3pt]
$\LC(X)$ & The set of limit cycles of a field $X$ & Definition~\ref{def:orbits}\\
\addlinespace[3pt]
$H(d)$ & The Hilbert number: the supremum of the number of limit cycles of planar fields of degree at most $d$ & Section~\ref{problem}\\
\addlinespace[3pt]
$D$, $q=D(D+1)$, $b=q+1$ & The order of the zero of the marked field, the number of coefficients of degree less than $D$, the number of nested neutral orbits in Theorem~\ref{ban} & \sect{red}\\
\addlinespace[3pt]
$V$, $\mathcal V_D$, $a_*(V)$, $F_*$ & The auxiliary family with base $\mathbb T^q$, a neighborhood of the family $V^0$, the marked fiber and its field & Definition~\ref{def:VD}\\
\addlinespace[3pt]
$H_*$ & The homogeneous part of degree $D$ of the field $F_*$ at the origin & Lemma~\ref{scales}\\
\addlinespace[3pt]
$d$, $N=(d+1)(d+2)$, $P$ & The degree of the polynomial fields, the number of their coefficients, a field and the vector of its coefficients & Section~\ref{defs}\\
\addlinespace[3pt]
$L$ & The bound on the number of graphs into which a single orbit is cut & Definition~\ref{def:graph}\\
\addlinespace[3pt]
$E_{D,d}$, $S_{d,L,b,K}$ & The subspace of fields without terms of degree less than $D$ and the set of fields with $b$ neutral orbits of full rank; $K$ is a pair of boxes & Section~\ref{defs}, Definition~\ref{def:S}\\
\addlinespace[3pt]
$T$, $\Delta=T-\mathrm{id}$ & The return map and the displacement & Definition~\ref{def:orbits}\\
\addlinespace[3pt]
$\Theta$ & The vector of the displacements of the $b$ orbits and of their derivatives with respect to the points of the transversal & Definition~\ref{def:S}\\
\addlinespace[3pt]
$\Nhyp(d,L)$ & The bound on the number of nested hyperbolic orbits of a polynomial field & condition \Pc{2}\\
\addlinespace[3pt]
$W$, $Q$, $D_0$, $s$ & The polynomial weight, the reproducing polynomial, the bound on its degree, the order of the norm of the test field & Theorem~\ref{variation}\\
\addlinespace[3pt]
$\mathfrak m$, $I_*$, $u=2D-1$ & The maximal ideal of germs at the origin, the ideal of the components of the field $F_*$, the exponent in the inclusion $\mathfrak m^u\subset I_*$ & Remark~\ref{rem:length}\\
\addlinespace[3pt]
$Y_n$, $R_n$, $X_{n,\tau}$ & A sequence of fields converging to $F_*$, the radii of the shrinking disks, the deformation path & Setting~\ref{set:move}, Lemma~\ref{move}\\
\addlinespace[3pt]
$\Omega$ & The list of observations along the cut orbits that is preserved under the deformation & Definition~\ref{def:Omega}\\
\bottomrule\end{longtable}\endgroup

%% file: figures/fig-cells.tex
\begin{tikzpicture}[x=1cm,y=1cm]
  \foreach \i/\j in {0/0,1/0,1/1,2/1,2/2,3/2,4/2,4/3,5/3}
    \fill[gray!20] (\i,\j) rectangle ++(1,1);
  \foreach \x in {0,...,6} \draw[aux,gray!70] (\x,0) -- (\x,4);
  \foreach \y in {0,...,4} \draw[aux,gray!70] (0,\y) -- (6,\y);
  \foreach \a/\b/\c/\d in {1/0/1/1, 1/1/2/1, 2/1/2/2, 2/2/3/2, 3/2/3/3,
                           4/2/4/3, 4/3/5/3, 5/3/5/4}
    \draw[ink,line width=1.5pt,line cap=butt,shorten <=2.6pt,shorten >=2.6pt]
      (\a,\b) -- (\c,\d);
  \draw[orbit] plot[smooth,tension=0.55] coordinates
    {(0.3,0.3) (1,0.45) (1.55,1) (2,1.55) (2.45,2) (3,2.45)
     (4,2.6) (4.5,3) (5,3.45) (5.7,3.7)};
  \node[lbl] at (5.62,3.42) {$\Gamma$};
  \fill (3,1) circle (1.7pt);
  \draw[aux] (0.45,0.72) -- (-0.45,1.0);
  \node[lbl,anchor=east,align=right] at (-0.45,1.0) {a cell of\\codimension $0$};
  \draw[aux] (5.04,3.2) -- (6.45,3.2);
  \node[lbl,anchor=west,align=left] at (6.45,3.2) {a cell of\\codimension $1$};
  \draw[aux] (3.06,0.94) -- (3.9,-0.3);
  \node[lbl,anchor=north,align=center] at (3.9,-0.3) {a cell of codimension $2$};
  \draw[<->,aux] (0,4.22) -- (1,4.22);
  \node[lbl,above] at (0.5,4.22) {$\delta$};
\end{tikzpicture}

%% file: sections/references.tex
\phantomsection
\providecommand{\bysame}{\leavevmode\hbox to3em{\hrulefill}\thinspace}
\providecommand{\MR}{\relax\ifhmode\unskip\space\fi MR }
\providecommand{\MRhref}[2]{%
  \href{http://www.ams.org/mathscinet-getitem?mr=#1}{#2}
}
\providecommand{\href}[2]{#2}